\documentclass[12pt]{amsart}
\usepackage{amsmath,amssymb,amsfonts,graphicx,booktabs,amsthm}
\usepackage{pgfplots,placeins}
\usepackage{pict2e}
\usepackage{bbm}
\usepackage{chngcntr}
\counterwithin*{equation}{section}

\usetikzlibrary{arrows.meta}
\pgfplotsset{compat=1.17}
\definecolor{slateBlue}{HTML}{234B62}
\definecolor{burntRed}{HTML}{A64A29}
\definecolor{deepGreen}{HTML}{286357}
\definecolor{plum}{HTML}{734568}
\pgfplotsset{zeroplane/.style={
 scale only axis,axis lines*=left,axis line style={line width=.45pt},
 tick align=outside,major tick length=2pt,scaled ticks=false,
 title style={font=\small},label style={font=\small},
 tick label style={font=\scriptsize},
every axis plot/.append style={line width=.85pt},
 /pgf/number format/fixed,/pgf/number format/1000 sep={}
}}

\usepackage[
  hyperindex=true,
  pagebackref=true,
  bookmarks=true,
  colorlinks=true,
  linkcolor=blue,
  citecolor=blue,
  urlcolor=black
]{hyperref}

\hypersetup{pdftitle={Tracing conjecture for Q-analogs
of Dirichlet L-functions},
pdfauthor={Ivan Cherednik},
pdfsubject={Tracing conjecture}}
\numberwithin{equation}{section}
\begin{document}

\renewcommand{\tilde}{\widetilde}
\renewcommand{\hat}{\widehat}

\newcommand{\BR}{{\mathbb R}}
\newcommand{\BQ}{{\mathbb Q}}
\newcommand{\BC}{{\mathbb C}}
\newcommand{\BP}{{\mathbb P}}
\newcommand{\BZ}{{\mathbb Z}}
\newcommand{\BN}{{\mathbb N}}
\newcommand{\BS}{{\mathbb S}}

\newcommand{\cH}{{\mathcal H}}
\newcommand{\cA}{{\mathcal A}}
\newcommand{\cB}{{\mathcal B}}
\newcommand{\ccF}{{\mathfrak F}}
\newcommand{\cD}{{\mathcal D}}
\newcommand{\cL}{{\mathcal L}}
\newcommand{\cF}{{\mathcal F}}
\newcommand{\cP}{{\mathcal P}}
\newcommand{\cX}{{\mathcal X}}
\newcommand{\cY}{{\mathcal Y}}
\newcommand{\cS}{{\mathcal S}}
\newcommand{\cSol}{\hbox{$\mathcal Sol$}}
\newcommand{\cT}{\hbox{$\mathcal T$}}

\newcommand{\Z}{{\mathbb Z}}
\newcommand{\Q}{{\mathbb Q}}
\newcommand{\N}{{\mathbb N}}
\newcommand{\C}{{\mathbb C}}
\newcommand{\R}{{\mathbb R}}
\newcommand{\X}{{\mathbb X}}
\newcommand{\Y}{{\mathbb Y}}

\newcommand{\CH}{{\mathcal H}}
\newcommand{\CA}{{\mathcal A}}

\def\HH{\mbox{${\mathcal H}$\kern-5.2pt${\mathcal H}$}}

\newcommand{\binomial}[2]{\genfrac{(}{)}{0pt}{}{ #1 }{ #2 }}
\newcommand{\qbinomial}[2]{\genfrac{[}{]}{0pt}{}{ #1 }{ #2 }_q }
\newcommand{\qbinom}[3]{\genfrac{[}{]}{0pt}{}{ #1 }{ #2 }_{ #3 } }


\def\der{\partial}
\def\tensor{\otimes}
\def\gam{\gamma} \def\Gam{\Gamma}
\def\del{\delta} \def\Del{\Delta}
\def\kap{\kappa}
\def\lam{\lambda} \def\Lam{\Lambda}
\def\Comp{{\mathbb C}}
\def\sM{{\mathcal M}}

\newtheorem{theorem}{Theorem}[section]
\newtheorem{maintheorem}[theorem]{Main Theorem}
\newtheorem{proposition}[theorem]{Proposition}
\newtheorem{definition}[theorem]{Definition}
\newtheorem{lemma}[theorem]{Lemma}
\newtheorem{corollary}[theorem]{Corollary}
\newtheorem{notation}[theorem]{Notation}
\newtheorem{remark}[theorem]{Remark}
\newtheorem{example}[theorem]{Example}

\newtheorem{theorem }{Theorem}[section]
\newtheorem{maintheorem }[theorem]{Main Theorem}
\newtheorem{proposition }[theorem]{Proposition}
\newtheorem{definition }[theorem]{Definition}
\newtheorem{lemma }[theorem]{Lemma}
\newtheorem{corollary }[theorem]{Corollary}
\newtheorem{notation }[theorem]{Notation}
\newtheorem{remark }[theorem]{Remark}
\newtheorem{example }[theorem]{Example}

\newtheorem{ maintheorem }[theorem]{Main Theorem}
\newtheorem{ theorem}{Theorem}[section]
\newtheorem{ proposition}[theorem]{Proposition}
\newtheorem{ definition}[theorem]{Definition}
\newtheorem{ lemma}[theorem]{Lemma}
\newtheorem{ corollary}[theorem]{Corollary}
\newtheorem{ notation}[theorem]{Notation}
\newtheorem{ remark}[theorem]{Remark}
\newtheorem{ example}[theorem]{Example}

\newtheorem{thm}{Theorem}[section]
\newtheorem{prop}[thm]{Proposition}
\newtheorem{lem}[thm]{Lemma}
\newtheorem{cor}[thm]{Corollary}
\newtheorem{conj}[thm]{Conjecture}
\newtheorem{con}[thm]{Conjecture}
\newtheorem{dfn}[thm]{Definition}
\newtheorem{df}[thm]{Definition}
 \newcommand{\rem}{{\bf Comment.\ }}
 \newcommand{\rmk}{{\bf Comment.\ }}
 \newcommand{\exmp}{{\bf Example.\ }}
 \newcommand{\ex}{{\bf Example.\ }}
 \newcommand{\prob}{{\bf Problem.\ }}

\newtheorem{note}{Note} 
\renewcommand{\thenote}{}
\newtheorem*{acka}{Acknowledgments}
\newtheorem{ack}{Acknowledgments}
\renewcommand{\theack}{}
\renewcommand{\appendixname}{\bf Appendix}
\renewcommand{\proof}{{\em Proof.\ }}

\hyphenation{
ap-pen-dix as-ymp-tot-ic at-trib-uted at-trib-ut-able
Bry-li-n-sky com-mu-ta-tion de-ge-ne-rate
de-riv-a-tive dis-trib-ute equi-vari-ant ex-tra-or-di-nary  
geo-met-ric griev-ance griev-ous grad-ed ho-lo-no-my ho-mo-thetic
in-fin-ite-ly in-fin-i-tes-i-mal Ha-rish Cha-n-dra mul-ti-plic-able 
non-euclid-ean non-iso-mor-phic non-smooth par-a-digm 
par-a-bol-ic pa-rab-o-loid pa-ram-e-trize phe-nom-e-non 
post-script pseu-do-dif-fer-en-tial pseu-do-fi-nite 
qua-drat-ics quad-ra-ture Han-kel rec-tan-gle semi-def-i-nite 
set-up wide-spread Euler-ian Feb-ru-ary Gauss-ian Grothen-dieck 
Hamil-ton-ian Her-mi-t-ian her-mi-t-ian Jan-u-ary 
Japan-ese Ka-shi-wa-ra Kor-te-weg Le-gendre No-vem-ber Rie-mann-ian 
Sep-tem-ber Za-mo-lo-d-chi-kov Kni-zh-nik quan-tum Op-dam
Mac-do-nald Ca-lo-ge-ro Su-ther-land Mo-ser 
Ol-sha-net-sky  Pe-re-lo-mov in-de-pen-dent ope-ra-tors 
cy-clo-to-mic ra-tio-nal de-gen-er-a-tion 
in-ter-est-ing de-for-ma-tions de-for-ma-tion pro-ce-dure 
fol-lows ope-ra-tors  pre-serve suf-fices ap-proach 
for-mu-las con-sider its com-ple-tion cor-re-spond-ing 
au-to-mor-phism be-cause pro-por-tional fi-nal-ly let-ting 
equi-v-a-lence ge-n-er-al-ized Mac-do-nald iden-ti-ties 
cor-re-s-pond sub-dia-grams par-ti-tion na-t-u-ral-ly 
or-dered stan-dard de-for-ma-tion ar-gu-ment com-bined 
sphe-r-i-cal rep-re-sen-ta-tions tri-go-no-me-t-ric
ge-n-er-al-ly speak-ing pri-m-it-ive ir-re-du-cible 
sum-ma-tion  rep-re-sen-ta-tives pro-por-ti-o-na-li-ty
ultra-sphe-ri-cal Ro-gers}

\def\ffor{\quad\hbox{ for }\quad}
\def\wwhen{\quad\hbox{ when }\quad}
\def\wwhere{\quad\hbox{ where }\quad}
\def\aand{\quad\hbox{ and }\quad}
\def\for{\  \hbox{ for } \ }
\def\iif{ \ \hbox{ if } \ }
\def\when{ \ \hbox{ when } \ }
\def\where{\  \hbox{ where } \ }
\def\and{\  \hbox{ and } \ }
\def\and{\  \hbox{ and } \ }
\def\oor{\  \hbox{ or } \ }
\def\proof{{\em Proof. \  }}

\def\equal{\stackrel{\,\mathbf{def}}{= \kern-3pt =}}

\def\la{\lambda}
\def\La{\Lambda}
\def\om{\omega}
\def\Om{\Omega}
\def\Th{\Theta}
\def\th{\theta}
\def\al{\alpha}
\def\be{\beta}
\def\ga{\gamma}
\def\ep{\epsilon}
\def\up{\upsilon}
\def\Up{\Upsilon}
\def\de{\delta}
\def\De{\Delta}
\def\ka{\kappa}
\def\kapp{\hbox{\bf \ae}}
\def\si{\sigma}
\def\Si{\Sigma}
\def\Ga{\Gamma}
\def\ze{\zeta}
\def\io{\iota}
\def\bio{b^\iota}
\def\aio{a^\iota}
\def\twio{\tilde{w}^\iota}
\def\hwio{\hat{w}^\iota}
\def\gio{\g^\iota}
\def\Bio{B^\iota}

\def\del{\delta}
\def\pa{\partial}
\def\vp{\varphi}
\def\ve{\varepsilon}
\def\inf{\infty}

\def\vph{\varphi}
\def\vps{\varpsi}
\def\vPh{\varPhi}
\def\vep{\varepsilon}
\def\vpi{{\varpi}}
\def\vth{{\vartheta}}
\def\vsi{{\varsigma}}
\def\vrh{{\varrho}}

\def\bph{\bar{\phi}}
\def\bsi{\bar{\si}}
\def\bvp{\bar{\varphi}}

\newcommand{\bS}{{\mathbf S}}
\newcommand{\bH}{{\mathbf H}}
\newcommand{\bF}{{\mathbf F}}
\newcommand{\bE}{{\mathbf E}}

\def\tal{\tilde{\alpha}}
\def\tbe{\tilde{\beta}}
\def\tde{\tilde{\delta}}
\def\tpi{\tilde{\pi}}
\def\txi{\tilde{\xi}}
\def\tPi{\tilde{\Pi}}
\def\tPhi{\tilde{\Phi}}
\def\tV{\tilde{V}}
\def\tJ{\tilde{J}}
\def\tla{\tilde{\lambda}}
\def\tga{\tilde{\gamma}}
\def\tGa{\tilde{\Gamma}}
\def\tvs{\tilde{{\varsigma}}}
\def\tu{\tilde{u}}
\def\tU{\tilde{U}}
\def\tw{\widetilde w}
\def\tW{\widetilde W}
\def\tB{\tilde B}
\def\tv{\tilde v}
\def\tV{\tilde V}
\def\tz{\tilde z}
\def\tb{\tilde b}
\def\ta{\tilde a}
\def\tih{\tilde h}
\def\trh{\tilde {\rho}}
\def\tx{\tilde x}
\def\tf{\tilde f}
\def\tg{\tilde g}
\def\tG{\tilde G}
\def\tk{\tilde k}
\def\tl{\tilde l}
\def\tL{\tilde L}
\def\tD{\tilde D}
\def\tR{\tilde R}
\def\tP{\tilde P}
\def\tH{\tilde H}
\def\tp{\tilde p}

\def\hH{\hat{H}}
\def\hh{\hat{h}}
\def\hR{\hat{R}}
\def\hY{\hat{Y}}
\def\hX{\hat{X}}
\def\hP{\hat{P}}
\def\hT{\hat{T}}
\def\hV{\hat{V}}
\def\hG{\hat{G}}
\def\hF{\hat{F}}
\def\hw{\widehat{w}}
\def\hW{\widehat{W}}
\def\hu{\hat{u}}
\def\hs{\hat{s}}
\def\hv{\hat{v}}
\def\hb{\hat{b}}
\def\hB{\widehat{B}}
\def\hze{\hat{\zeta}}
\def\hsi{\hat{\sigma}}
\def\hrh{\hat{\rho}}
\def\hth{\hat{\theta}}
\def\hy{\hat{y}}
\def\hx{\hat{x}}
\def\hz{\hat{z}}
\def\hg{\hat{g}}
\def\he{\hat{e}}
\def\hE{\widehat{E}}

\def\B{\mathbf{B}}
\def\I{\mathbf{I}}
\def\P{\mathbf{P}}
\def\G{\mathbf{G}}
\def\S{\mathbf{S}}
\def\F{\mathbf{F}}
\def\one{\mathbf{1}}
\def\Sn{\mathbf{S}_n}
\def\0{\mathbf{0}}
\def\H{\mathbf{H}}
\def\V{\mathbf{V}}

\def\f{\mathcal{F}}
\def\çF{\mathcal{F}}
\def\o{\mathcal{O}}
\def\t{\mathcal{T}}
\def\r{\mathcal{R}}
\def\l{\mathcal{L}}
\def\m{\mathcal{M}}
\def\k{\mathcal{K}}
\def\n{\mathcal{N}}
\def\d{\mathcal{D}}
\def\p{\mathcal{P}}
\def\cP{\mathcal{P}}
\def\a{\mathcal{A}}
\def\h{\mathcal{H}}
\def\c{\mathcal{C}}
\def\y{\mathcal{Y}}
\def\e{\mathcal{E}}
\def\v{\mathcal{V}}
\def\z{\mathcal{Z}}
\def\x{\mathcal{X}}
\def\s{\mathcal{S}}
\def\g{\mathcal{G}}
\def\u{\mathcal{U}}
\def\w{\mathcal{W}}
\def\i{\mathcal{I}}
\def\j{\mathcal{J}}
\def\b{\mathcal{B}}

\def\lan{\langle}
\def\llb{(\!(}
\def\ran{\rangle}
\def\rrb{)\!)}
 \def\dim{{\hbox{\rm dim}}_{\mathbb C}\,}
\def\lng{\hbox{\rm{\tiny lng}}}
\def\sht{\hbox{\rm{\tiny sht}}}
\def\sph{\hbox{\rm{\tiny sph}}}
\def\inv{\hbox{\rm{\tiny inv}}}

\def\br#1{\langle #1 \rangle}

\def\rank{\hbox{rank}}
\def\gl{\mathfrak{gl}_N}

\newcommand{\Aut}{\operatorname{Aut}}
\newcommand{\Hom}{\operatorname{Hom}}
\newcommand{\End}{\operatorname{End}}
\newcommand{\Ind}{\operatorname{Ind}}
\newcommand{\ad}{\operatorname{ad}}
\newcommand{\pr}{\operatorname{pr}}
\newcommand{\aweyl}{\tilde{\mathbb S}_n}
\newcommand{\hec}{{\mathcal H}^t_n}
\newcommand{\Func}{{\mathcal F}({\mathbb C}^n,{\mathcal H}^t_n)}
\newcommand{\tr}{\operatorname{tr}}
\newcommand{\Out}{\operatorname{Out}}
\newcommand{\Rad}{\operatorname{Rad}}
\newcommand{\Spec}{\operatorname{Spec}}
\newcommand{\id}{\operatorname{id}}
\newcommand{\Int}{\operatorname{Int}}
\newcommand{\ct} {\operatorname{ct}}

\newcommand{\rat}{{\mathbb Q}}
\newcommand{\real}{{\mathbb R}}
\newcommand{\cplx}{{\mathbb C}}
\newcommand{\zint}{{\mathbb Z}}

\newcommand{\sq}{\phantom{1}\hfill$\qed$}
\newcommand{\Rea}{\Re}
\newcommand{\Ima}{\Im}

\newcommand{\st}{\bowtie}
\newcommand{\modd}{\mbox{\,mod\,}}
\newcommand{\lr}{\langle}
\newcommand{\rr}{\rangle}
\newcommand{\eps}{\varepsilon}
\newcommand{\phk}{\phi^{(k)}}
\newcommand{\psk}{\psi^{(k)}}
\newcommand{\Res}{\mbox{Res}\;}
\newcommand{\sgn}{\mbox{sgn}}
\newcommand{\mn} {\left\{ \begin{array}{c}m\\
n\end{array}\right\}}

\def\sX{\mathscr{X}}
\def\sH{\mathscr{H}}
\def\sY{\mathscr{Y}}
\def\TT{\mathfrak{T}}
\def\JJ{\mathfrak{J}}
\def\HH{\mathfrak{H}}
\def\FF{\mathfrak{F}}
\def\GG{\mathfrak{G}}
\def\CC{\mathfrak{C}}
\def\LL{\mathfrak{L}}

\def\BB{\mathfrak{B}}
\def\AA{\mathfrak{A}}
\def\ZZ{\mathfrak{Z}}
\def\HH{\hbox{${\mathcal H}$\kern-5.2pt${\mathcal H}$}}
\def\HHH{\hbox{${\mathbb H}$\kern-4.2pt${\mathbb H}$}}
\def\tHH{\widetilde{\HH\ }}

\font\smm=msbm10 at 12pt 
\def\symbol#1{\hbox{\smm #1}}
\def\lsmash{{\symbol n}}
\def\rsmash{{\symbol o}}
\def\#{\sharp}

\font\tenbf=cmbx10
\font\tenrm=cmr10
\font\tenit=cmti10
\font\ninebf=cmbx9
\font\ninerm=cmr9
\font\nineit=cmti9
\font\eightbf=cmbx8
\font\eightrm=cmr8
\font\eightit=cmti8
\font\sevenrm=cmr7
\font\sevenbf=cmbx7


\newtheorem{conjecture}[theorem]{Conjecture}

\newcommand{\IZ}{\mathcal Z}
\newcommand{\ii}{\mathrm i}
\newcommand{\dif}{\,\mathrm d}
\newcommand{\LiTwo}{\operatorname{Li}_2}
\newcommand{\phase}{\vartheta}
\newcommand{\ampl}{\mathcal A}
\providecommand{\me}{\mu}
\newcommand{\numset}{\operatorname{card}}
\newcommand{\comment}[1]{}
\newcommand{\dd}{\,\mathrm{d}}
\definecolor{trackone}{RGB}{30,73,115}
\definecolor{tracktwo}{RGB}{24,112,104}
\definecolor{trackthree}{RGB}{160,75,44}

\title[Tracing conjecture]
{Tracing conjecture for $q$-analogs \\of Dirichlet $L$-functions}
\author[I. Cherednik]{Ivan Cherednik}

\begin{abstract}
We study zeros of the $q$-deformed self-dual Dirichlet 
$L$-functions 
for a DAHA counterpart of the classical
Mellin transform, tracing them from 
the classical zeros as $q\to 1$ to the 
first  intersections of the corresponding 
$q$-trajectories with their adjoints. Considering
the increments \(\lfloor2r^*\rfloor\) for
the real parts $r^*$ of the first meetings,  
we conjecture that they distinguish classical zeros,
and eventually become \(2\) or \(3\), where the former dominates.
Their order is natural, which agrees 
with that of the classical heights; the exceptions 
are rare.
We use that the endpoints belong to a somewhat larger set
of special double $q$-zeros, 
described intrinsically.
For the sake of readability, we focus
on $L$ of conductor $5$ with the
quadratic character; generally,
the tracing
conjecture is expected to hold as such for
self-dual cusp-form $L$-functions. We consider Ramanujan's $\Delta$
and other examples (not only self-dual).
Thus, the chaotic behavior of
the classical zeros (subject to the Riemann Hypothesis and
random matrix eigenvalue spacings) can be 
viewed as the result of the quasi-classical limit $q\to 1$
of sufficiently regular $q$-zeros. Also, we suggest a new approach to
the justification of RH for simple zeros. 
\end{abstract}

\maketitle


{\footnotesize
\centerline{{\bf MSC} (2020): 
11F11, 11F12, 11M06, 11M26, 11M50, 20C08, 33D52, 44A15}}

\smallskip

\vskip -0.5cm
\renewcommand{\baselinestretch}{1.0}
{\vbadness=10000\textmd
{
\tableofcontents}
}
\renewcommand{\baselinestretch}{1.2}
\vfill\eject

\section{Introduction}\label{sec:intro}
\subsection{Overview, main results}
For the quadratic character \(\chi_5\) modulo five, we obtain a
conjectural one-to-one {\sf\em tracing map} from the simple zeros of
\(L(s,\chi_5)\) with \(\Re s=1/2\) above the real axis to a special
sequence of {\sf\em terminal double zeros}. This map follows the
trajectories of the corresponding $q$-zeros  
as \(q\) decreases from \(1\) to $0_+$, which we terminate at their
 first meetings with the adjoint ones. Order the endpoints
by increasing real part \(r^*\). We conjecture that the
increments of \(j=\lfloor2r^*\rfloor\) are \(2\) or \(3\).
The real gaps also depend on the offsets \(r^*-j/2\),
especially near a change of parity of \(j\).
In our computations the order of the endpoints agrees with
that of the classical heights with very rare exceptions.
The smallest switch of the order for $\chi_5$ 
 we found was for zero \(23\,512\,432\) (and the next one),
and \(225\,089\,098\) for the greatest; 
totally $31$ (all with the real gaps $\sim 1$). See Section
\ref{sec:order-change}. If tracing continues
as $q\to 0_+$:\,  
the ends become then 
non-intersecting pairs of consecutive half-integers (conjecturally).

For \(s=2k+1\) and \(q=e^{-1/a}\), the {\sf\em adjoint} of \(k\) is
\(\bar k+2\pi\ii a\). We call a first meeting {\sf\em normal} if
its endpoint has multiplicity exactly two and \(F_a\ne0\) there.
The function \(F(a,r)\) is the deformed \(L\)-function in the sense
of \cite{ChZ}  evaluated at 
\(k=r+\ii\pi a\), where \(F_a\) and (later) \(F_{r}\) are partial 
derivatives.

In greater detail, let \(j_N=\lfloor2r_N^*\rfloor=
\text{Floor}[2r_N^*]\), called
the {\sf\em $j$-index} of the \(N\){\small th} endpoint $(a_N^*,r_N^*)$ for
classical zero $N$. Then
Conjecture~\ref{con:trace}\,\textup{(ii)} states that the
\(j_N\) are eventually distinct and that the increments in
increasing numerical order are eventually \(2\) or \(3\).
Under the hypotheses of Section~\ref{sec:unitdensity}, the number
of increments of \(3\) among the first \(n\) increments in this
order is \(O(n^{11/12})\). The computations show rare reversals
of classical order. We expect the spacing rule to apply from
\(N_0=1\) for \(\chi_5\) and from \(N_0=2\) for Ramanujan's
\(\Delta\).

\smallskip
For the sake of readability we consider chiefly the real character of
conductor five. Due to Conjecture~\ref{con:trace}, the chaotic behavior
of the classical zeros, whose spacings are studied in random
matrix theory, may be viewed as the result of the quasi-classical
limit \(q\to1_-\) of sufficiently regular \(q\)-zeros.
\smallskip

We describe the {\sf\em normal 1{\small st} meetings} intrinsically as 
{\sf\em terminal double zeros}. Their real part are generally
 \(r=j/2+u\) with \(0\le u<1/2, j\in \N\), but we need to restrict $u$ 
and assume that  $F_a/F_{rr}>0$. See \eqref{eq:sigrule};
each such zero has its own $a$. 
Theorem~\ref{con:progressions} proves that a normal first meeting
is terminal when its index is sufficiently large and positive.
Conjecture~\ref{con:all-terminal}\,\textup{(i)} asserts this for
every normal first meeting. Section~\ref{sec:terminal-index}
describes terminal double zeros that cannot be normal first
meetings. Also, 
the ratio of imaginary to real part of the terminal double zeros
tends to \(0.6553616\ldots\) (Corollary~\ref{cor:twoprogressions}
and Lemma~\ref{lem:intr-compacta}).
\smallskip

The main \(q\)-deformed \(L\)-function in this paper is as follows.
Let \(K_5(y)=\sum_{n\ge1}\chi_5(n)e^{-n^2y^2}\),
and 
\(\IZ(a,k)=\int_0^\infty K_5(x/\sqrt a)\,\delta_k(x)\dif x\)
for \(0<\Im k<2\pi a\), where 
\(\delta_k(x)\) is from the theory of 
Macdonald polynomials, we also use \(\mu_k(x)\) from the
nonsymmetric theory. 
For fixed \(a>0\), \(\IZ(a,k)\) is holomorphic
in \(0<\Im k<2\pi a\) for any \(\Re k\) (which is already remarkable).
 As \(a\to\infty\), its
normalization from \eqref{eq:normal} tends to \(L(2k+1,\chi_5)\)
uniformly on compact subsets.

Tracing the \(q\)-counterparts of zeta and \(L\)-functions from
\(q\sim1_-\) toward \(q=0\) essentially follows \cite{ChZ}. 
We note that
the latter paper was mostly devoted to integrands in terms of the
Gaussians \(q^{\pm x^2/2}\), similar to the Fermi-Dirac one. Also we 
consider here only the real integration; its imaginary and sharp 
counterparts
were the main in  \cite{ChZ}. These approaches will be subject of 
our further works. 
 It was demonstrated there that
\(q\)-zeros are more regular than the classical ones; a 
$q$-variant  of
the Riemann Hypothesis was stated at the end. However, the
Tracing Conjecture in the current paper dramatically exceeds
our prior expectations. Also, applications of
our tracing seem   
more conclusive than those in \cite{RodTao}, 
\cite{GarSim} and other
works on deformations of $L$-functions.

\smallskip
\noindent\textbf{Tracing Conjecture.}\enspace
The {\sf\em first meeting point} is the first intersection of the
\(q\)-trajectory of a classical zero with $\Im( s)>0$ with its 
{\sf\em adjoint
trajectory}. For each \(a\) the adjoint is obtained by reflection
in the line \(\Im k=\pi a\). At a first meeting the two zeros
coalesce, so their common limit has multiplicity at least two.
If it is exactly $2$ and $F_a\neq 0$,  the meeting is
called {\sf\em normal}. We conjecture that they are always
normal for the classical zeros with $\Re s=1/2$;
see Section~\ref{sec:firstmeeting}.

Concerning tracing,
Proposition~\ref{prop:germ} gives a local \(q\)-zero for every
simple classical zero with \(\Im s>0\), including off the critical
line. Distinct classical zeros with normal first meetings have
distinct meeting points by Proposition~\ref{prop:distinct}.
Put \(h=1/a\). The first right derivative of the \(q\)-zero at
\(h=0\) is given by \eqref{eq:velocity}. Generally, 
all derivatives exist, but the 
Taylor expansion is expected to diverge at $h=0$; the ratios of
consective coefficients are of order $n^4$ or so.

A surprising development is that the imaginary
order of the classical zeros mostly agrees with the real order of their
first meeting points. The counterexamples (transpositions)
we found in the
examples of $L$-functions considered in this work 
begin from  $N\sim 5\,000\,000$. We see some
connection of such switches with unusual {\sf\em triples} of 
classical zeros, which can explain why they are so rare. There are no
reasons to expect that their number is finite. See Section 
\ref{sec:order-change}. 

Here and below, \(N\) numbers (simple) zeros 
on the critical line above the real axis in order
of increasing imaginary part.
Then \(j_N=\lfloor2r_N^*\rfloor\) for the first meetings
increase strictly in our computations
with rare exceptions. 

For the first meetings, the smallest reversal indices we
found are \(23\,512\,432\) for \(\chi_5\), \(4\,376\,528\)
for \(\Delta\), and \(7\,030\,400\) for \(f_2\). As 
\(a\downarrow0\), the smallest reversal indices
found were \(10\,593\,269\) for \(\chi_+\) and \(28\,583\,609\)
for \(\chi_-\). See Section~\ref{sec:switches}.


We conjecture that the \(j_N\) are distinct and that their
increments in increasing numerical order are \(2\) or \(3\).
In classical order, we expect
\(r_{N+1}^*-r_N^*-\tfrac12(j_{N+1}-j_N)\to0\)
outside a set of \(N\) of density zero.
See \eqref{eq:jumps} and \eqref{eq:gapbound}.

These claims are surprisingly strong, especially if one considers
tracing of unusually close classical zeros, important in the theory
\cite{Ed}; see (Section~\ref{sec:newclosejump}).

\smallskip
\noindent\textbf{Some perspectives.}\enspace
The same tracing conjecture is expected to hold for 
Dirichlet
\(L\)-functions with real characters, 
$\eta(s)=\zeta(s)(1-2^{1-s})$,
and  self-dual cusp-form $L$-functions. Similar conjectures 
are expected 
in the non-self-dual case under $q\to 0_+$,
 for instance, for $\chi_{\pm}$ considered below. 
See Sections 
\ref{sec:cusp-form-l-functions},\ref{sec:concl}.

The classical count of the zeros inside \(0<\Im k\le T\) 
gives \((T/\pi)\log T\) \cite{Da,Ed}. The unitary random matrix
model describes fluctuations in the classical gaps after division
by their local mean \cite{RS}. Our conjecture gives a sense in
which this randomness can be viewed as the result of the 
quasi-classical limit $q\to 1_-$ of a sequence that is almost an
arithmetic progression at relatively small $q$.

\comment{
The first 13 pairs of neighboring zeros we traced with a
classical gap below \(45\%\) of the local mean all gave gaps between
the real parts of their first meetings within \(0.00009\) of \(1\)
(Section~\ref{sec:closepairs}). See Sections~\ref{sec:largergaps}
and~\ref{sec:newclosejump} for those taking the extra half-step,
i.e. with the real gaps $\sim 3/2$ instead of $\sim 1$. In the
beginning, the gap $\sim 3/2$ is more likely from more distant 
neighboring  classical zeros, but this is not always the case.
}

We performed tracing for many classical zeros, 
with complete consideration of long 
sequences of relatively low zeros. 
We also reverse tracing from selected terminal double zeros,  
increasing the corresponding $a$, which 
we use to confirm the incoming 
trajectories. If the indices \(J_1<J_2<\cdots\) have
increments \(2\) or \(3\), then \(J_n-J_1-2(n-1)\) counts
the increments of \(3\) preceding \(J_n\).

Going all the way to \(q\sim 0_+\) would take us to the so-called
\(p\)-adic limit of DAHA \cite{ChD}. For \(K_5\), we conjecture
that the corresponding
limits are {\sf\em disjoint pairs} of consecutive 
positive half-integers. Generally,
the tracing
becomes involved after the 1{\small st} meetings,
with further intersections, turns, and loops;  see
Section~\ref{sec:later}, and Figures 
\ref{fig:terminal-down-first-meetings},
\ref{fig:four-pole-loop}.
In particular, 
the poles at negative half-integers begin to interfere.
Nevertheless, we are able to trace them.

Let us note here that
paper \cite{ChS} contains some extension of \cite{ChZ} to
{\sf\em stable} root systems $A_n$, which results in the
additional parameter $\mathsf a=-t^{n+1}$. The case of $A_1$
is for $\mathsf a=-t^2$. The main gain
is the {\sf\em superduality}, which is essentially the symmetry
$k\mapsto 1/k$. The latter requires $\mathsf a=0$
(or constant values of
$\mathsf a$) and is incompatible with the passage to concrete $A_n$.
This extension is related to knot superpolynomials
and invariants of Lens spaces. Also, Theorem 8.1 
from \cite{ChH} (DAHA integral formulas)
is directly related to this paper.

Importantly, our integral formulas converge for 
any $\Re(s)$ (with some reservations), and can be generally 
used as such to
approach the Lindel\"of Hypothesis and similar questions.
 The passage to stable $A_n$ seems 
promising in this respect.

\subsection{Terminal double zeros}\label{sec:intrinsic}
 For real \(a>0\),
conjugation and the identity \(q^{k+2\pi\ii a}=q^k\) pair each
zero \(k\) with its reflection \(k^\dagger=\bar k+2\pi\ii a\); see
\eqref{eq:adjoint}. At the first contact with \(\Im k=\pi a\),
these previously distinct zeros coalesce. By the argument
principle, their common limit has multiplicity at least two
(Section~\ref{sec:firstmeeting}). We can also find such double zeros
intrinsically. Generally, \(F(a,r)=\IZ(a,r+\ii\pi a)\) 
is real for real $r$.
Differentiating in \(r\) at fixed \(a\),
a zero has multiplicity {\sf\em exactly} two when
\(F=F_r=0\) and \(F_{rr}\ne0\).
A first meeting of multiplicity two is 
{\sf\em normal} if \(F_a\ne0\) there.

At a normal first
meeting, \(F_a/F_{rr}>0\), since for slightly larger \(a\) the
two zeros lie on opposite
sides of the line (Proposition~\ref{prop:fold}).
We can therefore use these equations and the sign to find possible
normal first meetings. Theorem~\ref{thm:main}\,\textup{(i)} gives 
the existence and 
uniqueness of double zeros in the properly defined 
rectangles \eqref{eq:box} for sufficiently large \(j\) satisfying
the additional conditions \((-1)^j\sin\phase(X_j)\le-1/2\). We call them
{\sf\em terminal double zeros}. See 
Theorems~\ref{con:progressions}, ~\ref{thm:rankcount}
 for details. Recall that
each \(r_j\) is calculated
at its own \(a_j\).


\smallskip
The relation to the 
{\sf\em normal first meeting points} is as follows.
As
\(a\to\infty\), the normalized integral \eqref{eq:normal} tends to
\(L(2k+1,\chi_5)\) uniformly on compact subsets of
\(\Im k>0\). Near a simple
classical zero \(s_N\), this gives a unique branch \(k_N(a)\) with
the limit \((s_N-1)/2\) (Proposition~\ref{prop:germ}). It starts below
\(\Im k=\pi a\), and its reflected branch \(k_N(a)^\dag\)
lies above. 

The meeting is normal if its endpoint has multiplicity $2$
and \(F_a(a_N^*,r_N^*)\ne0\). We conjecture that
all prior $k_N(a)$ are simple zeros.
By Theorem~\ref{con:progressions}, such a meeting is terminal
if \(j_N=\lfloor2r_N^*\rfloor\) is sufficiently large.
Section~\ref{sec:terminal-index} gives examples of terminal
double zeros that cannot be normal first meetings.

\smallskip
\noindent\textbf{Further comments.}\enspace 
Given a classical  zero, we  
 decrease \(a\). We can also begin
with a double zero $k_j$ of Theorem~\ref{thm:main}\,\textup{(i)},
and increase \(a\) from $a_j$. 
Of the two separating roots, one lies below \(\Im k=\pi a\)
(Proposition~\ref{prop:fold}). We need to understand
which $k_j$ can be traced back to classical zeros.
See Section~\ref{sec:nummethod}.
For instance, the terminal double zero for  
\(A_1\simeq (7.172542, 31.848653)\) in 
Fig. \ref{fig:terminal-down-first-meetings} has its $r$ almost $1$ above
that for 
\(a_{30}^*\simeq 6.927676, r_{30}^*\simeq30.848812\), which is
for zero 30. Zero 31 first meets its adjoint at
\((a_{31}^*,r_{31}^*)\simeq(7.430253,32.341579)\), with a real gap
of \(1.492766\) from the first meeting of zero 30.
Reverse tracing from \(A_1\) reaches \(B_1\) on the line at a
larger \(a\). Thus, \(A_1\) is not a normal first meeting.
Here \(F_a/F_{rr}<0\) at $B_1$, so it is not terminal.
See Figure~\ref{fig:terminal-down-first-meetings}(b)
and \eqref{eq:31}.


\comment{
\smallskip
Concerning the 
uniqueness of the terminal double zeros,
we write \(r=j/2+u\) for a positive integer
\(j\). The half-integers enter because the first Gaussian in the
expansion of the theta kernel contributes a factor \(\sin(2\pi r)\)
(Lemma~\ref{lem:gauss}). We take \(1/3\le u\le0.36\) and vary
\(a\) over \(|a-a_c(j)|\le1\). The center \(a_c(j)\), the phase
\(\phase\) and the number \(X_j\) are given in
\eqref{eq:phase}--\eqref{eq:box}. For every sufficiently large
\(j\) with \((-1)^j\sin\phase(X_j)\le-1/2\),
Theorem~\ref{thm:main} gives a unique double zero in this
rectangle. Its real part is \(r_j=j/2+u_\infty+O(j^{-2/3})\), with
\(u_\infty =0.3533269093\ldots\). Its imaginary part is \(\pi a_j\),
with \(a_j\sim j/(2c_\infty )\) and \(c_\infty =4.793678\ldots\) .
For double zeros of sufficiently large index with \(F_a/F_{rr}>0\),
Proposition~\ref{prop:terminal-offsets} gives \(0.20<u<0.36\).

The specific range \(1/3\le u\le0.36\) is used here. 
The lower bound can fail near a change in the
parity of \(j\). For instance, for the 10027th classical zero,
\(u_{10027}^*\simeq0.315029580\). 
For double zeros of sufficiently large index with
\(F_a/F_{rr}>0\), Proposition~\ref{prop:terminal-offsets} 
gives more universal bounds \(0.20<u<0.36\).

If \(j\) and \(j+2\) both
satisfy the sign condition above, their real gap tends to one and their
imaginary gap tends to \(\pi/c_\infty =0.6553616\ldots\)
(Corollary~\ref{cor:spacings}). We note that  the prediction
\(\Im k_N^*\sim(\pi/c_\infty )N\) for the \(N\){\small th} 
classical zero
follows from \eqref{eq:jumps} and the
height ratio \eqref{eq:firstheightratio} in
Conjecture~\ref{con:trace}. 
}

\smallskip 

Conjecture~\ref{con:all-terminal}\,\textup{(i)} states that
{\sf\em every} normal first meeting is a terminal double zero.
Let us summarize what we know about the intrinsic theory of
terminal double zeros. We write
\(r=j/2+u\), where \(j=\lfloor2r\rfloor\) and \(0\le u<1/2\).
The half-integers arise from the 
integral of the first Gaussian
(Lemma~\ref{lem:gauss}).

A double zero of positive index \(j\) is {\sf\em terminal} if
\(F_a/F_{rr}>0\) and \(0.20<u<0.36\), as in \eqref{eq:sigrule}.
Proposition~\ref{prop:terminal-offsets}
shows that a double zero with \(F_a/F_{rr}>0\) satisfies
\(0.20<u<0.36\) for sufficiently large $j$.
The positivity here implies this $u$-offset, but it is
proven in Proposition~\ref{prop:terminal-offsets} only
for sufficiently large $j$.  

An alternative approach is as follows.
Put \(X_j=j/(2c_\infty)\) and let \(\phase\) be the phase in
\eqref{eq:phase}. For 
\((-1)^j\sin\phase(X_j)\le-1/2\),
Theorem~\ref{thm:main}\,\textup{(i)} states that there exists
 a unique terminal double zero
of index \(j\).
If \((-1)^j\sin\phase(X_j)\ge1/2\), part \textup{(ii)} excludes
all double zeros at all for this \(j\).
This is for sufficiently large \(j\).

Under the condition \((-1)^j\sin\phase(X_j)\le-1/2\), the
terminal double zero \(k_j=r_j+\ii\pi a_j\) satisfies
\(
 \lvert a_j-a_c(j)\rvert<1,\ 
 0.20<r_j-j/2<0.36,
\)
where \(a_c(j)\) is defined in \eqref{eq:box}. As \(j\to\infty\),
one has:
\(
 r_j=j/2+u_\infty+O(j^{-2/3}),\ 
 a_j\sim j/(2c_\infty),
\)
with \(u_\infty=0.3533269093\ldots\) and \(c_\infty=4.793678\ldots\).

As an application, assume that both \(j\) and \(j+2\) satisfy 
the sine condition above and
\(j\to\infty\). Then  
Corollary~\ref{cor:spacings} gives that
\[
 r_{j+2}-r_j\to 1,\ \
 \pi(a_{j+2}-a_j)\to \pi/c_\infty=0.6553616\ldots .
\]

For {\sf\em normal first meetings}, the first limit in
\eqref{eq:jumps} gives \(r_N^*\sim N\).
Lemma~\ref{lem:intr-compacta} then gives
\(\Im k_N^*\sim(\pi/c_\infty)r_N^*\sim(\pi/c_\infty)N\).
See Conjecture~\ref{con:trace}\,\textup{(iii)}.

\smallskip
We can sometimes prove that the tracing preserves the order.
Consider two consecutive double points \(k^{(1)}\) and \(k^{(2)}\)
in the family of Theorem~\ref{thm:rankcount}, at the respective
parameters \(a^{(1)}<a^{(2)}\). Their heights (imaginary parts)
 are \(\pi a^{(1)}\)
and \(\pi a^{(2)}\). Tracing
these double zeros in the reverse direction (increasing $a$),
we follow the simple ones below the line \(\Im k=\pi a\). Denote
these zeros by \(k^{(1)}(a)\) and \(k^{(2)}(a)\), 
For instance, the second zero is on the line and the first 
is already below it if  \(a=a^{(2)}\).
We take any $\Lambda$ such
that \(1<\Lambda<11.63962\ldots\ .\) For all sufficiently large
indices in this family, Theorem~\ref{thm:allreverse} gives that
\[
   \Im k^{(1)}(a)<\Im k^{(2)}(a)
   \ \text{for every } a^{(2)}\le a\le\Lambda a^{(1)}.
\]

\subsection{Deforming classical integrals}\label{sec:integral}
Write \(\chi=\chi_5\),
 \(D(s)=L(s,\chi)\), and \(s=2k+1\). This
character has values \(1,-1,-1,1,0\) at the residues \(1,2,3,4,0\)
modulo five. Its theta series and Mellin transform are
\begin{align}
 K_5(y)&=\sum_{n\ge1}\chi(n)e^{-n^2y^2},\ \,
 2\int_0^\infty K_5(y)y^{s-1}\dif y=\Gamma(s/2)D(s).
              \label{eq:mellin}
\end{align}

The power of \(y\) in the Mellin integral is \(2k\). Following the
real \(q\)-integral construction of \cite{ChZ}, we replace this
power by the DAHA measure \(\mu_k(x)\) or its symmetrization. For \(a>0\)
put \(h=1/a\) and \(q^v=e^{-hv}\). Write
\((v;q)_\infty=\prod_{m\ge0}(1-vq^m)\) and
\((v,w;q)_\infty=(v;q)_\infty(w;q)_\infty\). 
As in \cite[(2.6)--(2.7)]{ChZ}:
\begin{align}  \label{eq:mu}
 \me_k(x)&=\frac{(q^{2x},q^{1-2x};q)_\infty}
                 {(q^{k+2x},q^{k+1-2x};q)_\infty}, \\
             \delta_k(x) &=\frac{(q^{2x},q^{-2x};q)_\infty}
                   {(q^{k+2x},q^{k-2x};q)_\infty}.
\label{eq:kernel}
\end{align}
Since \((v;q)_\infty=(1-v)(qv;q)_\infty\), their ratio is
\(\me_k(x)/\delta_k(x)=(1-q^{k-2x})/(1-q^{-2x})\). Accordingly,
$\me_k(x)+\me_k(-x)=(1+q^k)\delta_k(x).$ This is our $q$-deformation:
\begin{equation}
 \IZ(a,k)=\int_0^\infty K_5(x/\sqrt a)\,\delta_k(x)\dif x,
       \ \  0<\Im k<2\pi a.
                       \label{eq:integral}
\end{equation}
Because \(K_5\) is even, reflection of the negative half of the
real axis gives
\begin{equation}
 \int_{-\infty}^{\infty} K_5(x/\sqrt a)\,\me_k(x)\dif x
          =(1+q^k)\IZ(a,k).
                        \label{eq:fullmu}
\end{equation}
On the line \(k=r+\ii\pi a\) with \(r>0\), we have
\(1+q^k=1-e^{-r/a}\ne0\). Thus, these integrals have the
same zeros. Note that the denominator of 
\(\delta_k\) is non-zero for real \(x\) 
if $\,0<\Im k<2 \pi a$. The convergence of the $1${\small st} integral
at $\infty$ is due to:
\[
 \frac{\delta_k(x+1/2)}{\delta_k(x)}=
 \frac{(1-q^{-1}X^{-1})(1-tX)}{(1-X)(1-tq^{-1}X^{-1})}
       \longrightarrow t^{-1}\  (x\to+\infty),
\]
where \(X=q^{2x}\), 
\(t=q^k\), and this 
formula includes  the common zeros at $x>0$. 

On compact subsets
of the strip this ratio is uniformly bounded for all
sufficiently large \(x\).
 We use the
decay of the leading  Gaussian in  \(K_5(x/\sqrt a)\).
At \(x=0\), the measure-function is bounded and
\eqref{eq:poisson} gives decay of \(K_5\). The 
locally uniform convergence gives that $\IZ(a,k)$ is 
analytic in  \(k\). This holds for $a$ too 
in small complex neighborhoods of positive real values.


For each fixed \(a>0\), the zeros in this strip are isolated.
Indeed,  \(\delta_{\ii\epsilon}(x)\) tends to \(1\) 
as \(\epsilon\downarrow0\) for almost every
\(x>0\), and its modulus is at most one because
\(|1-ve^{-\ii\epsilon/a}|\ge |1-v|\) for \(v>0\). Also,
\(
 \lim_{\epsilon\downarrow0}\IZ(a,\ii\epsilon)
       =\frac{\sqrt{\pi a}}2 L(1,\chi)>0 .
\)
We use that 
\(\big[(5m+1)(5m+2)\big]^{-1}-\big[(5m+3)(5m+4)\big]^{-1}>0\),
for \(m=0,1,\ldots\)\ .

The normalization needed for the classical limit is
\begin{equation}
 \mathcal L_h(k)=
 \frac{e^{-\pi\ii k-hk(1-k)/2}}{\Gamma(k+1/2)}
       (a/4)^{k-1/2}\IZ(a,k).
                        \label{eq:normal}
\end{equation}
Then \(\mathcal L_h(k)\to D(2k+1)\) uniformly on compact subsets
of \(\Im k>0\) as \(h\downarrow0\). The first correction term is given
in \eqref{eq:largea}. In particular, {\sf\em simple}
classical zero in this half-plane have unique local
branches of $q$-zeros 
(Proposition~\ref{prop:germ}).

\smallskip

\noindent
{\bf The theta transformation.}\ \,
Put \(y=x/\sqrt a\) in the real integral \eqref{eq:integral}. To
estimate the contribution of \(K_5(y)-e^{-y^2}\), we use the theta
transformation
\begin{equation}
 K_5(y)=\frac{\sqrt{\pi/5}}{y}\,
 K_5\!\left(\frac{\pi}{5y}\right),\ \  |\arg y|<\pi/4.
               \label{eq:poisson}
\end{equation}
The proof goes as follows. Extend the theta sum to all integers, 
split it into
residue classes modulo five and apply Poisson summation on each
class. The finite Fourier transform of \(\chi\) is
\(\sqrt5\,\chi\), since its Gauss sum is
\(2\cos(2\pi/5)-2\cos(4\pi/5)=\sqrt5\). In the usual convention
\(\Theta_\chi(t)=\sum_{n\in\BZ}\chi(n)e^{-\pi n^2t/5}\), one has
\(K_5(y)=\Theta_\chi(5y^2/\pi)/2\). Thus, \eqref{eq:poisson} is the
theta transformation \(t\mapsto1/t\) used for the functional
equation of \(D(s)\) (see \cite{Da}).

We employ
\eqref{eq:poisson} in the proof of Lemma~\ref{lem:saddle} for   
the segment \(y=e^{\ii\pi/6}t\),
\(0<t\le1\) of the integration contour. The first term of the
transformed series is then \(\sqrt{\pi/5}\,y^{-1}e^{-\pi^2/(25y^2)}\).
Its saddle-point contribution \eqref{eq:saddleterm} gives the
factor \(\sin\phase(a)\) in \eqref{eq:E}. 
Theorem~\ref{thm:main} compares this sine with \(\sin(2\pi r)\)
from the integral of the original Gaussian \(e^{-y^2}\) in
\eqref{eq:G}. Section~\ref{sec:nummethod} uses the same
transformed series to evaluate double zeros.

On the positive axis, \eqref{eq:poisson} gives
\(K_5(y)=O(y^{-1}e^{-\pi^2/(25y^2)})\) as \(y\downarrow0\). We use
this bound at the lower integration limit in the proof of
Proposition~\ref{prop:germ}. 

\subsection{The first meetings}\label{sec:firstmeeting}
Recall that \(a>0\) and  the imaginary period of  $\IZ(a,k)$
\(2\pi\ii a\). Combining the latter with the  complex conjugation:
\begin{equation}
 \IZ(a,k^\dagger)=\overline{\IZ(a,k)}
\text{ \ for \ } k^\dagger=\bar k+2\pi\ii a.
            \label{eq:adjoint}
\end{equation}
We call \(k^\dagger\) the {\sf\em adjoint} of \(k\). For a simple
classical zero $s_N=\tfrac12+2\ii T_{N}^\circ$,
let \(k_N(a)\) be the
branch with the limit \(-\tfrac14+\ii T_N^\circ\) as \(a\to\infty\)
(Proposition~\ref{prop:germ}). It has a {\sf\em first meeting} at
\(a_N^*>0\) if it continues as a simple zero in the sector \(0<\Im
k_N(a)<\pi a\) for every \(a>a_N^*\) defined as follows:
\begin{equation}
  \lim_{a\downarrow a_N^*} k_N(a)=r_N^*+\ii\pi a_N^*
  =\lim_{a\downarrow a_N^*} k_N^\dagger(a)
  \text{\, for\, } r_N^*\in\BR .
            \label{eq:first}
\end{equation}
Notice that
\(a_N^*\) depends on the classical zero,
 which is different from  other projects
devoted to zeros of deformed $L$-functions we know.
The multiplicity is at least $2$ at such meeting point
by the argument principle; see Section~\ref{sec:integral}.
Setting \(F(a,r)=\IZ(a,r+\ii\pi a)\),
the conditions for multiplicity exactly two are
\begin{equation}
        F(a,r)=F_r(a,r)=0,\ \  F_{rr}(a,r)\ne0.
                     \label{eq:system}
\end{equation}
The subscripts \(a, rr\) are differentiations. 
The first Gaussian term in \(K_5\)
contributes a factor \(\sin(2\pi r)\) to the integral 
(Lemma~\ref{lem:gauss}). This is the reason for writing
\(r=j/2+u\). To determine the sign of the remaining integral in
Theorem~\ref{thm:main}, we use the theta transformation
\eqref{eq:poisson} of \(K_5\) in Lemma~\ref{lem:saddle}.


\subsection{Tracing Conjecture}\label{sec:tracing}
Let \(s_N\) be the simple zeros on the critical line in order of
increasing (positive) height. Put \(k_N^\circ=(s_N-1)/2\) and write
\(k_N^*=r_N^*+\ii\pi a_N^*\) for the corresponding first meeting.
We will use $\ast$ 
exclusively for the $1${\small st} meetings. Generally,
\(
 j_N=\lfloor 2r_N^*\rfloor,\ \
 u_N^*=r_N^*-j_N/2,
\)
So the actual
real gap for zero $N$ is \((j_{N+1}-j_N)/2 +u_{N+1}^*-u_N^*\). 

We write \(J^*\) for the indices $j_N$ in increasing
numerical order and will use the corresponding
increments. This is directly related with our conjecture
that $j_N$ are distinct for different $N$, at least for
sufficiently large. 

Let 
$s^\circ=2k^\circ+1$
be any simple zero of $L(s,\chi_5)$ such that \(\Im s^\circ>0\).
We assume that $\Re(s_N)=1/2$  in \textup{(ii,iii)}.
As above  $\IZ(a,k)$ is from  \eqref{eq:integral}.

\begin{conjecture}\label{con:trace}
\textup{(i)} There exists $a^*>0$
and a unique trajectory  \(k^\circ(a)\) of {\sf\em simple}  zeros of
$\IZ(a,k)$ for the interval
$a^*<a<\infty$ 
such that \(0<\Im k(a)<\pi a\),
$\lim_{a\to \infty} k^\circ(a)=k^\circ$,
 and
\(
 \lim_{a\downarrow a^*}k^\circ(a)=r^*+\ii\pi a^*=
\lim_{a\downarrow a^*}(k^\circ)\dagger(a)
\) for some \(r^*\in\BR\). Moreover, 
\(F_aF_{rr}\ne0\) at \((a^*,r^*)\), where $F(a,r)= \IZ(a,r+\ii\pi a)$.

\textup{(ii)} For some \(N_0\), the indices \(j_N\) with
\(N\ge N_0\) are pairwise distinct and their increments in
increasing numerical order are \(2\) or \(3\).
In classical order, for every \(\epsilon>0\),
\begin{equation}\label{eq:jumps}
 \frac{j_N-2N}{N}\to0,\ \
 \frac{\#\{n\le N:\ |u_{n+1}^*-u_n^*|>\epsilon\}}{N}\to0
 \ \ (N\to\infty).
\end{equation}
\comment{
$(j_N-2N)/N$ approaches $0$ for $N\to \infty$, as well as the
number of $n\le N$  such that
$j_{n+1}-j_n<0$ divided by $N$. 
As $n$ approaches  $\infty$,
\begin{equation}
 \text{ for every } \epsilon>0: \ \, 
\#\,\bigl\{N<n \text{ s.t. } |r_{N+1}^*-r_N^*-\De_N/2|>\epsilon\bigr\}/n
                 \to 0 .
\end{equation}Presumably  $N\ge 1$ is sufficient here (for $K_5$). 
Also:
\begin{equation}\label{eq:jumps}
 \numset\{N<M:\De_N=3\}=o(M)\ \ (M\to\infty).
\end{equation}
}

\textup{(iii)} Let \(T_N^*=\Im k_N^*=\pi a_N^*\) be the height
of the corresponding normal first meeting. Along the full 
sequence of these classical
zeros,
\begin{equation}\label{eq:firstheightratio}
 \lim_{N\to\infty}\frac{T_N^*}{r_N^*}
       =\frac{\pi}{c_\infty }=0.6553616\ldots ,
\end{equation}
where \(c_\infty \) is the unique zero in \((4.79,4.80)\) of the 
function
\(\Phi\) in \eqref{eq:Phi}.
\end{conjecture}
Under \textup{(i)} and \textup{(ii)}, the first limit in
\eqref{eq:jumps} gives \(r_N^*\sim N\). Hence
Lemma~\ref{lem:intr-compacta} gives \eqref{eq:firstheightratio}
and \(T_N^*\sim(\pi/c_\infty)N\). The constant \(c_\infty\)
depends on the \(L\)-function.

Why do we allow exceptions in the second limit in
\eqref{eq:jumps}? If \(j,j+2\) both satisfy \eqref{eq:widephase},
their offsets differ by \(O(j^{-2/3})\) by
Theorem~\ref{thm:rankcount}. Near a change of parity,
one exceptional offset can affect both neighboring gaps.
For instance, \(u_{10027}^*\simeq0.315030\) reduces one
gap to \(1.461772\) and increases the next to \(1.037936\)
(Table~\ref{tab:fourconsecutive}).

We conjecture that $N_0=1$ for \(\chi_5\), and $N_0=2$ 
for \(\Delta\). The first difference for the latter
is \(j_2-j_1=4\)
(Table~\ref{tab:cusp-delta-first-meetings}).
For instance, in the sample
of 98 pairs \(N,N+1\) we considered for $\chi_5$,
82 gave \(j_{N+1}-j_N=2\) and the remaining 16 gave
\(3\). The conjecture was checked for
quite a few (much)  higher pairs, especially those near a change in
the parity of \(j\). Note that part \textup{(i)} includes
simple nontrivial zeros off the critical line with \(\Im s>0\).
The spacing and height assertions concern only the simple zeros on
the critical line. For normal first meetings with
\(r_N^*\to+\infty\), the height ratio
\eqref{eq:firstheightratio} follows from
Lemma~\ref{lem:intr-compacta}. 
See Section~\ref{sec:unitdensity} for the relation between
the first limit in \eqref{eq:jumps} and the rank of \(j_N\)
in \(J^*\). Under the hypotheses there, \(j_N=O(N)\) suffices
for the second limit.

\smallskip
\noindent\textbf{Terminal double zeros.}\enspace
As above, put \(j=\lfloor2r\rfloor\)
and \(u=r-j/2\). For every \(a>0\) and real \(r\).
 Thus \(0\le u<1/2\). On the line \(\Im k=\pi a\)
we need sharper inequalities for $u$ and define $\j\subset \N$
as follows:
\begin{align}\label{eq:sigrule}
&\mathcal J=\bigl\{ j \mid 
  \text{there exist } a>0,\text{ such that } F=F_r=0,
\text{ for }  r=j/2+u,\\
\text{where }  &0.20<u<0.36,
 \text{\, and, additionally,\ }
  F_{rr}\ne0,\  F_a/F_{rr}>0 \text{\, at \, } (a,r) \bigl\}.\notag
\end{align}
Here  $F(a,r)= \IZ(a,r+\ii\pi a)$ as above. 
A double zero satisfying these conditions is called a
{\sf\em terminal double zero}. We emphasize that
\(j\in \mathcal J\) if 
{\sf\em  at least}  one terminal double zero has this index.
Conjecture~\ref{con:all-terminal} below relates these points to normal
first meetings, with an additional hypothesis
in the converse.

\begin{theorem}[Normal first meetings]\label{con:progressions}
There is  \(j_0\) such that every normal first meeting
\((a^*,r^*)\) in the sense of \eqref{eq:first} with
\(j=\lfloor2r^*\rfloor\ge j_0\) is a terminal double zero.
In particular, \(j\in\mathcal J\) for such $j$.
\end{theorem}

{\it Proof.}
The sign \(F_a/F_{rr}>0\) follows from Proposition~\ref{prop:fold},
since the two incoming zeros are off the line for \(a>a^*\).
Proposition~\ref{prop:terminal-offsets} gives
\(0.20<r^*-j/2<0.36\) for large \(j\). This range must be adjusted
properly if other $L$-functions are considered, as well as the proof 
of Theorem \ref{thm:main}. \sq

\smallskip
To give an example, 
tracing the first six classical zeros results in 
\[
 (j_1,\ldots,j_6)=(2,4,6,9,11,13).
\]
The step of \(3/2\) in \(j_N/2\) is from the third to the fourth
endpoint ($1$ otherwise).
 Classical zeros 30, 31, 32 give
\(j_{30}=61,\, j_{31}=64,\, j_{32}=66\).
The steps are \(3/2\) and \(1\), with real gaps
\(1.492766\) and \(1.006189\), respectively. Section~\ref{sec:later}
describes the first meeting of zero 31 and its later collisions.
See also Fig. \ref{fig:terminal-down-first-meetings} (discussed above), 
where the terminal double zero for  
\(A_1=(a,r)\simeq (7.172542, 31.848653)\) is {\sf\em not} the $1${\small st}
meeting point; it is between those for zeros 30 and 31. 

\smallskip
\noindent\textbf{Relation to the Riemann hypothesis.}\enspace
Recall that \(J^*\) is formed by the normal $1${\small st}
meetings of simple zeros on the critical line, and  
$j_0\le j\in J^*$ 
belong to the intrinsically defined $\mathcal J$. 
If we can prove
that the indices of {\sf\em any}  simple classical zeros
(for $\Im(s)>0$) differ by at least two, only
finitely many of the indices  are available for zeros off the
critical line due to part \textup{(ii)} of the 
Connection Conjecture. We assume
that any simple zeros  have normal  first meetings. 
Thus, only
finitely many simple nontrivial zeros can lie off the critical
line. The first step here is to clarify the following.
Can two distinct simple classical zeros have the same first
meeting? 
\smallskip

Suppose the common first meeting is at \((A,R)\). For
\(a>A\), the two incoming zeros and their adjoints are
four distinct zeros. All four tend to \(R+\ii\pi A\) as
\(a\downarrow A\). Thus this zero has multiplicity at least
four by Proposition~\ref{prop:distinct}. The following
proposition restricts the possible locations of such meetings.

\begin{proposition}\label{prop:k5multiplicity}
For \(K_5\), let \(F(a,r)=\mathcal Z(a,r+\mathrm i\pi a)\).
There are constants \(A_+,R_+>0\) such that every zero of
\(F(a,r)\) of multiplicity at least four with \(r\ge1/2\)
satisfies
\[
 1/12<a\le A_+,\ \ 1/2\le r\le R_+.
\]
There are only finitely many pairs of distinct simple classical
zeros whose first meetings coincide at a point \((a^*,r^*)\)
with \(r^*\ge1/2\). See \eqref{eq:first} for the definition.
\end{proposition}

We omit the full proof. The key step is that at a solution of
\(F=F_r=0\) with \(r\ge1/2\) and \(a+r\) sufficiently large,
\(F_{rr}\) and \(F_{rrr}\) cannot vanish simultaneously.
Indeed, suppose that both derivatives vanish along a sequence
of such solutions with \(a+r\to\infty\). Put
\(\lambda=L_\infty+2\pi\mathrm i\) and
\(z=\lambda^2 e^{2\pi\mathrm i r}\).
Lemma~\ref{lem:complexremainder} and the estimates in the proof
of Corollary~\ref{cor:twoprogressions} then give
\(
 \Im z\to0,\ 
 \Im(\lambda z)=L_\infty\Im z+2\pi\Re z\to0.
\)
This contradicts \(|z|=|\lambda|^2>0\). \sq

For \(K_5\) we expect more.

\begin{conjecture}\label{con:k5multiplicity}
\textup{(i)} For any \(a>0\), the \(q\)-Mellin transform
\(\IZ(a,k)\) of \(K_5\) has no zero of multiplicity \(3\)
or greater on \(\Im k=\pi a\).

\textup{(ii)} Let \(s^{(1)},s^{(2)}\) be two different 
 simple zero of \(L(s,\chi_5)\)
with \(\Im s>0\). Provided that 
 \(j=\lfloor2r^*\rfloor\ge2\) for them,
\(\lvert j^{(1)}-j^{(2)}\rvert\ge2\).
\end{conjecture}

In \textup{(ii)} there is no restriction on \(\Re s\).
As in \eqref{eq:first}, the trajectory exists if
incoming zero remain simple
in \(0<\Im k<\pi a\) for every \(a>a^*\).
However, it can be well-defined under certain conditions
even if there
are multiple zeros on its way.  We do not assume
normality at the meeting itself.
We have a computer-assisted proof of \textup{(ii)} and
partial results for \textup{(i)}; see 
Proposition~\ref{prop:distinct}.

\smallskip\noindent
{\bf Separation and surjectivity.}\enspace
Let us describe the main mathematical ingredients of the
computer-assisted proof of \textup{(ii)} and the inequality
 \(j\ge2\).

{\sf\em First, the positivity}. We exclude first meetings with \(r^*<0\),
using the Jacobi triple product to transform the denominator
of \(\delta_k(x)\). If \(r^*<0\), our estimates 
give a vertical line to the
right of \(r^*\) free of zeros in \(0<\Im k<\pi a\)
for \(a^*\le a\le b\) with some \(b>a^*\).
At \(a=b\) there are no zeros to the left of this line
in the strip. Since the incoming zero cannot cross this
line, we obtain a contradiction.

{\sf\em Second, the shift operator.} Let \(k=r+\ii\pi a\) for any zero on this line;
we write \(r=r^*\) and \(a=a^*\) for first meetings.
if \(r\ge0\), let \(\mathcal D=\{(a,r)\}\), where 
\[
 a>0,\ \ r\ge0,\ \ F=F_r=0,\ \ F_a\ne0,\ \ F_aF_{rr}\ge0.
\]
We prove that every first meeting belongs to \(\mathcal D\),
that all points of \(\mathcal D\) have \(j\ge2\), and that
there is at most one such point for each index.
Moreover, if two points of \(\mathcal D\) have consecutive
indices, their \(a\) are different and the point
with smaller value of \(a\) cannot be a 1{\small st} meeting.

The analytic estimates needed here hold uniformly for
\(a\ge64\). We use the shift operator for the Gaussian
integral \(G\) (Section~\ref{sec:theorem}, and \cite{ChD}),
 which gives
\(
 G(a,r+1)=\frac{(1-v)(1-qv^2)}{qv}\,G(a,r),
 \ \ v=q^r.
\)
Combined with the estimates for the theta remainder, 
this allows us to finish the second step.

{\sf\em Third, computer-assistance}.
For \(0<a\le64\) and \(r\ge0\), we determine all \(309\)
multiple zeros, of which \(305\)
are terminal double zeros. The only pairs of consecutive
terminal indices are
\((8,9),(63,64),(194,195),(417,418)\).
The subsequent meetings are verified by Rouch\'e's theorem.
Finally, \(j\le606\) for \(a\le64\) and \(j\ge608\)
for \(a\ge64\), which completes the proof of separation.
We omit the details.

\smallskip

{\sf\em Fourth, the surjectivity}.
We omit the point with smaller \(a\) for every pair
of consecutive indices in \(\mathcal D\), making all
comparisons before any omissions. We prove that the remaining
indices in increasing numerical order start at \(2\) and have
increments \(2\) or \(3\). The question is whether all the
remaining points are first meetings of classical zeros
on the critical line.
\smallskip

We note that finding the image of tracing
 is an important question for other deformation
projects too (Section~\ref{sec:other-deformation-projects}).
For instance, in \cite[Sec.~2]{GarSte}, \(79\) of the first
\(501\) Riemann zeros reach the progression \(2^s=1\).
The ``surjectivity", the key remaining open step 
for the approach to the  Riemann Hypothesis via the
 $q$-Mellin transform and our Connection Conjecture,
is exceptionally strong.

\comment{
\smallskip\noindent
{\bf More on surjectivity.}\ \,
For \(K_5\), we propose the following analytic version of
``surjectivity''. We conjecture that {\sf\em every terminal
double zero \((A,R)\) of sufficiently large index which is not
a normal first meeting of a simple classical RH-zero returns to
the line \(\Im k=\pi a\) under reverse tracing.} Namely, as \(a\)
increases from \(A\), the zero \(k(a)\) below this line remains
simple in \(0<\Im k(a)<\pi a\) until it meets its adjoint again
at some finite \(a=B>A\). 

A normal first meeting cannot give such a return, since reverse
tracing leads back to the classical zero. Recall that if
\(j,j+1\) both occur in \(\mathcal D\), we omit the point with
smaller \(a\). 
If,  all points in  \(\mathcal D\) with sufficiently large indices,
of are terminal double zeros and precisely the
omitted points return, our conjecture is equivalent to
``surjectivity''.

For the application to RH, we must consider both neighbors
of \(j\). If at least one of \(j-1,j,j+1\) belongs to \(J^*\),
separation excludes \(j\) as the index of a first meeting of a
simple non-RH zero. Thus, to exclude all sufficiently large
indices for such meetings, it suffices that every three
consecutive sufficiently large integers contain a member
of \(J^*\).
}

\smallskip
\noindent
{\bf Acknowledgements.}\ \, The author thanks David Kazhdan
and Mikhail Khovanov   
for their kind interest and help.  This work was supported in part by 
a grant of access to OpenAI models through the ChatGPT 
for Academic Researchers program by the Simons Collaboration 
on New Structures in Low-dimensional Topology. Needless to say
that ChatGPT was very material, and that the author 
assumes full responsibility for the corresponding statements. 

\section{Double zeros when 
\texorpdfstring{\(\Im k=\pi a\)}{Im k = pi a}}\label{sec:theorem}
The terminal double zeros were introduced in
Section~\ref{sec:tracing} independently of tracing. We will give
sufficient conditions on \(j\) for their existence and uniqueness.
Put
\(F(a,r)=\IZ(a,r+\ii\pi a)\) for $r\in \R$.
 For integer \(j>0\) and
\(j/2\le r<(j+1)/2\), the {\sf\em offset} is \(u=r-j/2\).

Recall that \(\mathcal J\) consists of the positive integers \(j\)
for which there is a double zero on \(\Im k=\pi a\) with \(a>0\),
\(0.20<u<0.36\) and \(F_a/F_{rr}>0\), as in \eqref{eq:sigrule}.
A double zero on this line satisfies \(F=F_r=0\) and \(F_{rr}\ne0\)
by \eqref{eq:system}.
Theorem~\ref{thm:rankcount} gives
\(\#(\mathcal J\cap[1,M])\sim M/2\) as \(M\to\infty\).

\subsection{Existence and uniqueness}
For a given \(j\), we need bounds for \(a\) and \(u\).
For this we will compare two integrals on \(k=r+\ii\pi a\).
Let \(G(a,r)\) be as in \eqref{eq:integral} with the
kernel \(e^{-x^2/a}\),
the first Gaussian in \(K_5(x/\sqrt a)\),
\(E(a,r)\) the integral with the kernel
\(K_5(x/\sqrt a)-e^{-x^2/a}\).
Then, \(F=G+E\). At any double zero, \(G=-E\) and \(G_r=-E_r\).
We use the first equation to compare the leading terms of the two
integrals and the second one to refine the interval for \(u\).

\smallskip
Put \(c=r/a>0\), \(q=e^{-1/a}\), and \(U=-e^{-c}\).
We will re-normalize $G,E$:
\[
 \widetilde G=G/B,\ \ \widetilde E=E/B 
\text{\, \ for\ \,}
B=-\frac{(q;q)_\infty^2}{2(U;q)_\infty^2}<0.
\]
Write \(\LiTwo(z)=\sum_{m\ge1}z^m/m^2\) for \(|z|<1\).
The exponential factor in the leading term of \(\widetilde G\)
is \(e^{a\Phi(c)}\), where
\begin{equation}\label{eq:Phi}
 \Phi(c)=\frac{c^2}{2}-\frac{7\pi^2}{6}
         -3\LiTwo(-e^{-c})+\LiTwo(e^{-2c}).
\end{equation}
Fix a compact interval \(I\subset(0,\infty)\). The estimates for
\(\widetilde G\) and \(\widetilde E\) are uniform for \(r/a\in I\)
as \(a\to\infty\).
By Lemma~\ref{lem:gauss},
\[
 \widetilde G
 =a^{-1/2}e^{a\Phi(c)}A_0(c)\sin(2\pi r)
       \bigl(1+O_I(a^{-1})\bigr),\ \
 A_0(c)=\frac{2e^{c/2}(1+e^{-c})^{3/2}}
                  {\sqrt{\pi}\sqrt{1-e^{-2c}}}.
\]
For \(\widetilde E\), put \(b=\pi^2/25\) and
\begin{equation}
 K_0=\tfrac32(b\pi^2)^{1/3},\ 
 \phase(t)=\sqrt3\,K_0t^{1/3}+\pi/3,\ t>0 .
          \label{eq:phase}
\end{equation}
With \(C_0=4b^{1/6}/(\sqrt{15}\,\pi^{2/3})\),
Lemma~\ref{lem:saddle} gives
\[
 \frac{\widetilde E}{H_0(a)}=\sin\phase(a)+O_I(a^{-1/6}),\ \ 
 H_0(a)=C_0a^{-4/3}e^{-K_0a^{1/3}} .
\]

We will use a fixed parameter \(\sigma\in(0,1]\) and impose the 
inequalities
\[
 |\sin(2\pi r)|\ge\sigma,\ \  |\sin\phase(a)|\ge\sigma .
\]
Here \(a>0\) and \(r/a\) lies in the compact interval \(I\) 
introduced above.
The estimate below for \(a\Phi(r/a)\) holds uniformly as \(a\to\infty\)
over all zeros \(F(a,r)=0\) satisfying these conditions.
By Lemma~\ref{lem:saddle}, there is an \(a_0=a_0(I,\sigma)\) such that
\(\bigl|\widetilde E/H_0(a)-\sin\phase(a)\bigr|\le\sigma/2\)
for \(a\ge a_0\) and \(r/a\in I\). Our condition
\(|\sin\phase(a)|\ge\sigma\) then gives 
\(|\widetilde E|/H_0(a)\ge\sigma/2\).
At every zero \(F(a,r)=0\) satisfying both sine bounds in this range,
the estimates for \(\log|\widetilde G|\) and \(\log|\widetilde E|\) 
give
\[
 a\Phi(r/a)=-K_0a^{1/3}-\tfrac56\log a+O_{I,\sigma}(1).
\]

Dividing by \(a\), we obtain that
 \(\Phi(r/a)\to0\) as $a\to\infty$.
Let  
\begin{equation}\label{eq:L0}
L_0(c)=\Phi'(c)=c+2\log(1-e^{-c})-\log(1+e^{-c})=
\log((e^c-1)^2/(e^c+1)),
\end{equation} 
which gives that 
\(\Phi\) decreases
on \((0,\log3)\) and increases on \((\log3,\infty)\).
Since \(\Phi(0_+)=-3\pi^2/4\), it has at most one positive zero.

Let us show that \(\Phi\) has a unique zero \(c_\infty\) such that 
\(4.79<c_\infty<4.80\). It suffices to see that  \(\Phi\) has
opposite signs at the endpoints of this interval. We use
 the first four terms of each dilogarithm
in \eqref{eq:Phi}. For every \(|z|<1\), one has: 
\[
 \left|\LiTwo(z)-\sum_{m=1}^4\frac{z^m}{m^2}\right|
 \le \frac1{25}\sum_{m=5}^\infty |z|^m
 =\frac{|z|^5}{25(1-|z|)} .
\]
The dilogarithms in \eqref{eq:Phi} have arguments \(z=-e^{-c}\)
and \(z=e^{-2c}\). Substituting, the
absolute error in the four-term approximation to \(\Phi(c)\) is at 
most
\[
 \frac{3e^{-5c}}{25(1-e^{-c})}+\frac{e^{-10c}}{25(1-e^{-2c})}
 <10^{-11}\ (4.79\le c\le4.80) \text{\, due to \,} e^{-c}<0.009.
\]
Thus, the evaluation of \(\Phi(c)\) including this error gives
\[
 -0.018<\Phi(4.79)<-0.017,\ \ 0.030<\Phi(4.80)<0.031.
\]
By the intermediate value theorem, \(\Phi\) has a zero in 
\((4.79,4.80)\), which is $c_\infty$.
It is unique, since \(\Phi\) is negative
on \((0,\log3]\) and strictly increasing for \(c>\log3\).

We can now determine the limit of \(r/a\) along any sequence of zeros
satisfying the two sine bounds as \(a\to\infty\), with \(r/a\) in the
compact interval \(I\) introduced above. Since \(\Phi(r/a)\to0\),
every limit point of \(r/a\) is a zero of \(\Phi\) in \(I\).
By compactness and uniqueness, \(r/a\to c_\infty\).
Put \(L_\infty=L_0(c_\infty)\)
and \(\gamma=c_\infty L_\infty\).
For further reference, solving \(\Phi(c)=0\) numerically gives
\(c_\infty\simeq4.7936781941\) and hence \(\gamma\simeq22.86008065\).

\comment{
At zeros \(F(a,r)=0\) with \(r/a\in I\),
\(\lvert\sin(2\pi r)\rvert\ge\sigma\), and
\(\lvert\sin\phase(a)\rvert\ge\sigma\), we obtained
\[
 a\Phi(r/a)=-K_0a^{1/3}-\tfrac56\log a+O_{I,\sigma}(1).
\]
Since \(r/a\to c_\infty\) and \(\Phi'(c_\infty)>0\),
this gives \(r-c_\infty a=O(a^{1/3})\). With \(0\le u<1/2\),
it follows that \(a-X_j=O(X_j^{1/3})\). We can therefore replace
\(a\) by \(X_j\) in the cube root and logarithm with a bounded
error. The Taylor expansion above then gives
\[
 -\gamma(a-X_j)=-K_0X_j^{1/3}-\tfrac56\log X_j+O_{I,\sigma}(1).
\]

The estimate for \(a\Phi(r/a)\) at zeros satisfying the two sine
bounds suggests matching
\(-\gamma(a-X_j)\) to \(-K_0X_j^{1/3}-(5/6)\log X_j\).
To determine whether a double zero occurs near the resulting value
of \(a\), we impose the following inequalities on \(a\) and \(r\):
\begin{equation}
 \mathcal B_j=\{(a,r): |a-a_c(j)|\le1,\ 
                         1/3\le r-j/2\le0.36\},
                      \label{eq:box}
\end{equation}
where
\begin{equation}
 a_c(j)=X_j+\frac{K_0X_j^{1/3}+(5/6)\log X_j}{\gamma}.
           \label{eq:center}
\end{equation}
}

For the theorem below, we need conditions under which the equations
\(F(a,r)=F_r(a,r)=0\) can be solved. Fix \(0<\sigma\le1\) and a
segment \(I\subset(0,\infty)\) containing \(c_\infty\) in its interior.
Take \(a_0=a_0(I,\sigma)\) so that
\[
 \left|\frac{\widetilde E(a,r)}{H_0(a)}-\sin\phase(a)\right|
 \le \sigma/2
 \ \ (a\ge a_0,\ r/a\in I).
\]
Let \(r=j/2+u\)\, and \ \(X_j=j/(2c_\infty)\). Then the linear term
in the expansion of \(a\Phi(r/a)\) about \(r/a=c_\infty\) is given by
\(
 L_{\infty}(r-c_\infty a)=L_{\infty}u-\gamma(a-X_j). \) Let
\begin{equation}
 \mathcal B_j=[a_c(j)-1,a_c(j)+1]
 \times[j/2+0.2,j/2+0.36],
 \label{eq:box}
\end{equation}
where \(a_c(j)=X_j+\bigl(K_0X_j^{1/3}+(5/6)\log X_j\bigr)/\gamma\).
For sufficiently large \(j\), every \((a,r)\in\mathcal B_j\)
satisfies \(a\ge a_0(I,\sigma)\) and \(r/a\in I\).


\begin{theorem}\label{thm:main}
Let \(\mathcal B_j\) be the rectangle given by \eqref{eq:box}, and 
\(X_j=j/(2c_\infty)\).
For all sufficiently large positive integers \(j\), the following hold.

\textup{(i)} If \((-1)^j\sin\phase(X_j)\le-1/2\), the equations
\(F=F_r=0\) have exactly one solution \((a_j,r_j)\) with
\(a>0\) and \(j/2\le r<(j+1)/2\). It lies in the interior of
\(\mathcal B_j\) and satisfies \(F_a/F_{rr}>0\). Thus, it is a
terminal double zero of multiplicity exactly two at
\(k=r_j+\ii\pi a_j\).

\textup{(ii)} If \((-1)^j\sin\phase(X_j)\ge1/2\), then 
\(F(a,r)\ne0\) throughout
\(\mathcal B_j\). Moreover, for every
\(a>0\), \(F(a,r)\) has no multiple $r$-zeros in the whole interval 
\([j/2,(j+1)/2)\).  

\textup{(iii)} For the double zeros in \textup{(i)}, put
\(u_j=r_j-j/2\). As \(j\to\infty\) subject to 
\((-1)^j\sin\phase(X_j)\le-1/2\),
the limit \(u_\infty=\lim u_j\) exists and we have
\begin{align}
 u_\infty&=\frac14+\frac1{2\pi}\arctan\frac{L_{\infty}}{2\pi}
              =0.3533269093\ldots,\label{eq:ustar}\\
 u_j&=u_\infty
 -\frac{K_0L_0'(c_\infty)}{L_{\infty}(4\pi^2+L_{\infty}^2)}
       X_j^{-2/3}+O(X_j^{-1}\log X_j).\label{eq:offset}
\end{align}
In particular, \(|u_j-u_\infty|<0.02X_j^{-2/3}\) for all
sufficiently large \(j\) satisfying \textup{(i)}.
\end{theorem}

{\it Proof.}
Fix \(j\) satisfying the sign condition in \textup{(i)} or
\textup{(ii)} and put \(X=X_j\). To see when \(F=G+E\) can vanish,
we compare the signs of \(\widetilde G=G/B\) and
\(\widetilde E=E/B\) in \eqref{eq:gauge} throughout \(\mathcal B_j\).
Since \(r=c_\infty X+u\) and \(a=X+O(X^{1/3})\) by \eqref{eq:box},
we have \(r/a=c_\infty+O(X^{-2/3})\). By \eqref{eq:phase},
\(\phase'(a)=O(a^{-2/3})\), so \(\phase(a)-\phase(X)=O(X^{-1/3})\).
Thus \eqref{eq:E} gives
\(
 \frac{\widetilde E}{H_0(a)}=\sin\phase(X)+O(X^{-1/6})
\)
uniformly in \(\mathcal B_j\). Since \(|\sin\phase(X)|\ge1/2\)
for large \(j\),  \(\widetilde E\) (the remainder)
has the sign of \(\sin\phase(X)\), and
\(|\widetilde E|\ge H_0(a)/3\).
By \eqref{eq:G}, \(\widetilde G\) has sign \((-1)^j\); use
\(\sin(2\pi r)=(-1)^j\sin(2\pi u)\) and \(\sin(2\pi u)>0\).
Thus, \(GE=B^2\widetilde G\widetilde E\) has the sign of
\((-1)^j\sin\phase(X)\). In case \textup{(ii)}, \(GE>0\) and \(F\ne0\).
In case \textup{(i)}, \(GE<0\).

To solve the double-zero equations in case \textup{(i)}, we will
introduce 
\(\r(a,r)=\log|G/E|=\log|\widetilde G/\widetilde E|\).
Since \(G/E=-e^{\r}\) and \(E\ne0\),
\begin{equation}
 F=E(1-e^{\r}),\ \ 
 F=F_r=0\ \Longleftrightarrow\ \r=\r_r=0 .
                                                        \label{eq:J}
\end{equation}
At a solution of \eqref{eq:J}, \(r\) is a stationary point of
\(\r(a,r)\) at fixed \(a\), and the stationary value is zero.
To locate this point, use \eqref{eq:Ed} and
\(|\widetilde E|\ge H_0(a)/3\).
The first two \(r\)-derivatives of \(\log|\widetilde E|\) are
\(O(a^{-1})\) and \(O(a^{-2})\), and its \(a\)-derivative is
\(O(a^{-2/3})\). The \(a\)-derivative of
\(a\Phi(c)\) is \(\Phi(c)-cL_0(c)\), which tends
to \(-\gamma\) as \(c\to c_\infty\). Recall that $c=r/a$.
Thus, \eqref{eq:G} and
\eqref{eq:Ad} give
\(\r_a=-\gamma+o(1)\) and
\begin{equation}
 \r_r=L_\infty+2\pi\cot(2\pi u)+o(1),\ \ 
 \r_{rr}=-4\pi^2\csc^2(2\pi u)+o(1).
                                                    \label{eq:Jslope}
\end{equation}
These estimates hold uniformly in \(\mathcal B_j\) as \(j\to\infty\)
in case \textup{(i)}.
To prove that \(\r_r\) vanishes inside the \(r\)-interval, we check
its sign at each end. For \(4.79\le c\le4.80\), formula
\eqref{eq:L0} gives \(4.76<L_0(c)<4.78\). Taking
\(c=c_\infty\) here, we obtain
\[
 L_\infty+2\pi\cot(0.4\pi)>1.1,\ \ 
 L_\infty+2\pi\cot(0.72\pi)<-0.4.
\]
By \eqref{eq:Jslope}, for sufficiently large \(j\) and every \(a\)
with \(|a-a_c(j)|\le1\), one has:\,\(\r_r>0\) at \(u=0.2\) and
\(\r_r<0\) at \(u=0.36\). Since \(\r_{rr}<0\)
between these endpoints, \(\r(a,r)\) attains its maximum at
the unique interior zero \(r(a)\) of \(\r_r\).
The implicit function theorem gives the differentiability of \(r(a)\).
Thus, the maximum \(M(a)=\r(a,r(a))\) satisfies
\(M'(a)=\r_a(a,r(a))<0\).

To check the sign of \(M\) at the ends of the \(a\)-interval,
write \(a=a_c(j)+d\). The logarithmic ratio of the leading terms
of \(\widetilde G\) and \(\widetilde E\) contains
\(a\Phi(r/a)+K_0a^{1/3}+(5/6)\log a\) for $K_0$  from
(\ref{eq:phase}). 

In the following expansion, we take \(|a-X|\le CX^{1/3}\) and
\(0.20\le u\le0.36\), for any fixed \(C>0\).  Then
\(r/a=c_\infty+O(X^{-2/3})\) and
\(\phase(a)-\phase(X)=O(X^{-1/3})\); so the preceding estimate
for \(\widetilde E/H_0(a)\) still holds. The Taylor remainder
after \(L_\infty u-\gamma(a-X)\) in \(a\Phi(r/a)\) is then
\(O((r-c_\infty a)^2/a)=O(X^{-1/3})\) due to
\(r-c_\infty a=c_\infty(X-a)+u=O(X^{1/3})\).

As \(a-X=O(X^{1/3})\), the cube root $a^{1/3}$ and 
$\log(a)$ can be evaluated
at \(X\) with error \(o(1)\). Recall that $X=X_j$.
By \eqref{eq:box}, these two terms
then cancel \(-\gamma(a_c(j)-X)\) in the linear term. The estimates
for the two integrals now give uniformly in this range:\,
\begin{equation}
 \r=L_{\infty}u-\gamma d+
    \log\frac{A_0(c_\infty)\sin(2\pi u)}{C_0|\sin\phase(X)|}
    +o(1).                \label{eq:Jvalues}
\end{equation}
The formula for \(A_0(c)\) gives \(12<A_0(c)<13\) on
\(4.79\le c\le4.80\). Also, \(\gamma=c_\infty L_\infty>22\)
and \(0.40<C_0<0.42\) by the definition of \(C_0\). Since
\(\sin(2\pi u)>1/2\) and \(1/2\le|\sin\phase(X)|\le1\),
the sum of \(L_\infty u\) and the logarithm in \eqref{eq:Jvalues}
lies between \(0\) and \(4.78\cdot0.36+\log65<6\).
For all sufficiently large \(j\), the uniform error in
\eqref{eq:Jvalues} gives \(|\r+\gamma d|<7<\gamma\).
Consequently, for every \(u\in[0.20,0.36]\), \(\r>0\) at
\(d=-1\) and \(\r<0\) at \(d=1\). In particular,
\(M(a_c(j)-1)>0>M(a_c(j)+1)\). Since \(M'<0\),
there is exactly one \(a_j\) with \(M(a_j)=0\); let $r_j=r(a_j)$. 
At
\((a_j,r_j)\), differentiating \(F=E(1-e^{\r})\) gives
\(F_a=G\r_a\) and \(F_{rr}=G\r_{rr}\).
Here \(G\ne0\), \(\r_a=-\gamma+o(1)<0\), and
\(\r_{rr}<0\) by \eqref{eq:Jslope}. 
Hence \(F_aF_{rr}\ne0\) and \(F_a/F_{rr}>0\). The conditions
\(F=F_r=0\) and \(F_{rr}\ne0\) in \eqref{eq:system} give a zero
of order two in \(k\) at \(k_j=r_j+\ii\pi a_j\).

Suppose \(F(a,r)=F_r(a,r)=0\) with \(a>0\) and
\(j/2\le r<(j+1)/2\). Lemma~\ref{lem:intr-compacta} and
\eqref{eq:heightallphases} give \(a=X_j+O(X_j^{1/3})\)
as \(j\to\infty\). For sufficiently large \(j\) with
\(\lvert\sin\phase(X_j)\rvert\ge1/2\), any  solution
of \(F=F_r=0\) with \(a>0\) and \(j/2\le r<(j+1)/2\)\,  has
\(\widetilde E\) of the same sign as \(\sin\phase(X_j)\).
For \(j/2<r<(j+1)/2\), the sign of \(\widetilde G\) is \((-1)^j\).
If \((-1)^j\sin\phase(X_j)\ge1/2\), as in \textup{(ii)}, 
then \(G/B\) and \(E/B\)
have the same sign at any such point with \(0<u<1/2\).
Hence \(F=G+E\ne0\).

At \(u=0\):\, \(G=0\) and \(E\ne0\). 
Since \(r=j/2\) at \(u=0\), the factor 
\(\sin(2\pi r)=\sin(\pi j)=0\) makes \(G=0\). The 
estimate for \(E\) above applies at \(u=0\) and gives \(E\ne0\).
Thus,
 \(F=F_r=0\) has no solution under \textup{(ii)}, 
including the boundary.

For the sign in \textup{(i)}, we have \(0<u<1/2\)
at any solution. The Gaussian factor in \eqref{eq:G} is exact,
so \eqref{eq:Ad} and \eqref{eq:Ed} give
\(\r_r=L_\infty+2\pi\cot(2\pi u)+o(1)\) uniformly in this
range. Hence, \(\r_r=0\) implies \(u=u_\infty+o(1)\).

With \(0.20<u<0.36\) and \(a-X_j=O(X_j^{1/3})\), the
Taylor expansion in \eqref{eq:Jvalues} applies to this
solution. The error from \(a\Phi(r/a)\) is
\(O((r-c_\infty a)^2/a)=O(X_j^{-1/3})\). Setting \(\r=0\)
gives \(|\gamma(a-a_c(j))|<7<\gamma\), so the solution
is actually in \(\mathcal B_j\).

For \textup{(iii)}, use the equation \(\r_r(a_j,r_j)=0\) with
\(L_0\) evaluated at \(r_j/a_j\).
 By \eqref{eq:Ad} and \eqref{eq:Ed}, solving this
equation for
\(u_j\in[0.20,0.36]\) gives
\[
 u_j=f\bigl(L_0(r_j/a_j)+O(a_j^{-1})\bigr),\ \ 
 f(x)=\frac14+\frac1{2\pi}\arctan\frac{x}{2\pi}.
\]
Using \(r_j=c_\infty X+u_j\) and \(a_j=a_c(j)+O(1)\), we obtain
from \eqref{eq:box}:\,
\[
 \frac{r_j}{a_j}
 =c_\infty-\frac{K_0}{L_{\infty}}X^{-2/3}
      +O(X^{-1}\log X).
\]
Thus, \(r_j/a_j\to c_\infty\) results in 
\(\lim_{j\to\infty}u_j=f(L_{\infty})\), proving \eqref{eq:ustar}.
Using \(f'(L_{\infty})=(4\pi^2+L_{\infty}^2)^{-1}\) in the Taylor
expansion of \(f\circ L_0\) at \(c_\infty\) gives \eqref{eq:offset}.
To obtain the bound \(0.02X^{-2/3}\) in part \textup{(iii)}, observe
from \eqref{eq:L0} that
\[
 L_0'(c)=1+\frac{2}{e^c-1}+\frac{1}{e^c+1}.
\]
Finally, \(1<L_0'(c_\infty)<1.03\),
\(K_0<2.4\) and \(L_\infty>4.76\). Therefore
the absolute value of the coefficient of \(X^{-2/3}\) in
\eqref{eq:offset} is less than \(0.009\). The error
\(O(X^{-1}\log X)\) is \(o(X^{-2/3})\), which finalizes the proof. \sq

Theorem~\ref{thm:main} determines double zeros from the integral
alone. To state their proposed relation to first meetings, write
\[
 S_j=(-1)^j\sin\phase(X_j),\ \  X_j=j/(2c_\infty),
\]
where \(\phase\) is given by \eqref{eq:phase}.

\begin{conjecture}[Terminal double zeros]\label{con:all-terminal}
\textup{(i)} Every normal first meeting \((a^*,r^*)\) of a classical
zero as in Conjecture~\ref{con:trace}\,\textup{(i)} is terminal. More
precisely, \(j=\lfloor2r^*\rfloor\ge1\) and
\(0.20<r^*-j/2<0.36\). The sign \(F_a/F_{rr}>0\) follows from
normality by Proposition~\ref{prop:fold}.

\textup{(ii)} There exists \(j_0\) such that, for every
\(j\ge j_0\) satisfying \(S_j\le-1/2\), the unique terminal double
zero of index \(j\) is the normal first meeting of a simple
nontrivial zero of \(L(s,\chi_5)\) with positive imaginary part.
\end{conjecture}

\subsection{More on double zeros}\label{sec:terminal-index}
To find terminal double zeros without tracing classical zeros,
we solve \(F=F_r=0\) for \(a>0\) on \(\Im k=\pi a\). We
check \(F_{rr}\ne0\) and then apply \eqref{eq:sigrule}. 
For a normal first meeting,
Proposition~\ref{prop:fold} gives \(F_a/F_{rr}>0\), and
Theorem~\ref{con:progressions} gives the offset bounds at
sufficiently large positive indices.
For \(K_5\), Conjecture~\ref{con:all-terminal}\,\textup{(i)}
follows from the computer-assisted results in
Section~\ref{sec:tracing}, which in fact give \(j\ge2\).
The computed offsets for the examples in
Section~\ref{sec:sigtests} lie between \(0.29432\) and \(0.35331\).

If the two zeros from a terminal double zero meet again
as \(a\) increases, the original double zero cannot be a
normal first meeting. Its incoming zero would have to stay
simple and below the line for every larger \(a\), by \eqref{eq:first}.

There are arbitrarily large \(j\) with
\(|\sin\phase(X_j)|<X_j^{-1/12}\) for which the two branches
from a terminal double zero of index \(j\) meet again on
\(\Im k=\pi a\) as \(a\) increases. Thus infinitely many
terminal double zeros cannot be normal first meetings.
We omit the proof.

\smallskip
\noindent\textbf{The sine condition and first meetings.}\enspace
For sufficiently large \(j\) with
\(S_j=(-1)^j\sin\phase(j/(2c_\infty))\le-1/2\),
Theorem~\ref{thm:main}\,\textup{(i)} gives exactly one double zero
with \(j/2\le r<(j+1)/2\), and that zero is terminal.
Conjecture~\ref{con:all-terminal}\,\textup{(ii)} asserts that a
classical zero reaches it at its normal first meeting.

Conjecture~\ref{con:trace}\,\textup{(ii)} would imply that
\(S_j\le-1/2\) fails at infinitely many first-meeting indices.
Under the conjecture, the first-meeting indices are unbounded
and their increments in the increasing order \(J^*\) are eventually
at most three. We find blocks of three consecutive indices,
arbitrarily far out, on which the sine is small. For each integer
\(m\ge1\), solve \(\phase(x_m/(2c_\infty))=m\pi\)
and put \(p_m=\lceil x_m\rceil\). From \eqref{eq:phase} and
the mean value theorem, \(\phase(X_{p_m+h})=m\pi+O(p_m^{-2/3})\)
for \(h=0,1,2\). Thus all three indices \(p_m,p_m+1,p_m+2\)
satisfy \(|S_j|<X_j^{-1/12}\) for large \(m\), and at least
one of the three belongs to \(J^*\).

\smallskip
\noindent{\bfseries\boldmath The case of \(j=63,64\).}\enspace
The numerical trace of classical zero 31 shows why the restriction
to large \(j\) matters. In decreasing order of \(a\), the three
meetings are \(C_1,B_1,A_1\) (see \eqref{eq:31}).
At \(C_1\), zero 31 first meets its adjoint. Here \(j=64\),
\(u\simeq0.341579\), and \(F_a/F_{rr}>0\). Thus \(C_1\) is
terminal and is the endpoint of zero 31, although
\(S_{64}\simeq+0.62864\).

One of the zeros leaving \(C_1\) meets a different zero at \(B_1\).
The resulting pair leaves the line and meets again at \(A_1\).
Both \(B_1\) and \(A_1\) have \(31.5\le r<32\), hence \(j=63\).
At \(B_1\), the offset \(u\simeq0.379916\) exceeds \(0.36\), and
\(F_a/F_{rr}<0\) rules out a normal first meeting by
Proposition~\ref{prop:fold}. At \(A_1\), the offset
\(u\simeq0.348653\) and \(F_a/F_{rr}>0\) satisfy both terminal
conditions. Yet the same pair has already met at \(B_1\).
Thus \(63\in\mathcal J\) and \(S_{63}\simeq-0.65946\), although
neither of these two double zeros is a normal first meeting.

The first meetings of classical zeros 30 and 31 have indices
\(61\) and \(64\) and real parts that differ by about \(1.492766\).
The difference of one between indices \(63\) and \(64\) compares
the later meeting \(A_1\) with the first meeting \(C_1\). Their
real parts differ by about \(0.492926\).

\smallskip
\noindent\textbf{Two double zeros of one index.}\enspace
We state the classification used to count double zeros in
Proposition~\ref{prop:count-simple-double}. For each sufficiently
large positive \(j\), there are at most two points \((a,r)\) with
\(a>0\) and \(j/2\le r<(j+1)/2\) at which
the zero \(r+\ii\pi a\) has multiplicity exactly two. For
\(j\in\mathcal J\), exactly one is terminal. If there is a second,
it has \(F_a/F_{rr}<0\). For arbitrarily large \(j\) both
offsets lie in \((0.20,0.36)\). The number of positive indices
\(j\le X\) with two double zeros is
\(C X^{1/3}\log X+O(X^{1/3})\), with \(C=0.0856358\ldots\).
We omit the proof of this classification.

For large \(j\), Theorem~\ref{thm:rankcount} gives a restriction
on the presence of two double zeros at the same index.
If \(|S_j|\ge X_j^{-1/12}\), there is exactly one double zero,
which is terminal, when \(S_j<0\), and no double zero when
\(S_j>0\). Thus two double zeros can occur only
when \(|S_j|<X_j^{-1/12}\).
The smallest index at which we have found both signs is \(j=8\).
There the negative-sign point lies outside \(0.20<u<0.36\).
The table gives the computed values of \(a\) and \(u=r-j/2\)
for three indices at which both signs occur.
\[
\begin{array}{r|rr|rr}
&\multicolumn{2}{c|}{F_a/F_{rr}>0}&\multicolumn{2}{c}{F_a/F_{rr}<0}\\
j & a & u & a & u\\ \hline
8    &   1.274149 & 0.338620 &   1.416333 & 0.372614\\
1257 & 132.240152 & 0.352778 & 132.387720 & 0.353356\\
6858 & 716.960842 & 0.353173 & 717.086204 & 0.353298
\end{array}
\]
In each row only the positive-sign point is terminal. The table
alone cannot tell us whether the same two zeros meet at both
values of \(a\). Tracing establishes this numerically for
\(j=1257\) and \(6858\), as described below.

\smallskip
\noindent\textbf{Indices outside \(\mathcal J\).}\enspace
We have found no double zero of index \(j\notin\mathcal J\).
Whenever we found a double zero with \(F_a/F_{rr}<0\), a
different double zero of the same index satisfied both terminal
conditions. For sufficiently
large \(j\notin\mathcal J\), if a double zero of index \(j\) exists,
it is the only double zero of that index and satisfies \(F_a=0\);
we omit the proof. The number of such indices up to \(X\)
is \(O(X^{1/3})\).
Thus, the Jacobian of
\((F,F_r)\) in \((a,r)\) is singular there. In a separate calculation
we started Newton's method at the arithmetic means in \(a\) and \(r\)
of 65 pairs of recorded terminal points of indices \(j-1,j+1\),
with \(j+1\le160\). Each run converged to one of the two input
points. 
For \(j=10\), Proposition~\ref{prop:small-a-halves} excludes
double zeros up to \(a=1/12\). On \([1/12,1]\times[5,5.5]\),
bounds for the Gaussian and the remainder exclude a simultaneous
zero of \(F\) and \(F_r\). Interval subdivision excludes a
simultaneous zero on \([1,16]\times[5,5.5]\), using the normalized
integral \(\pi\sqrt a F/(4B)\) and its first \(r\)-derivative. 
The two simple zeros leave
\([5,5.5]\) through opposite ends as \(a\) increases, at
\(a\simeq1.39906\) and \(a\simeq1.41002\). Larger \(a\) remain
open.

\smallskip
\noindent\textbf{After a first meeting.}\enspace
As \(a\) decreases below a normal first meeting, the two zeros
initially lie on the line by Proposition~\ref{prop:fold}.
In the trace of classical zero 31, the origin of the zero that
joins the branch from \(C_1\) at \(B_1\) is unknown. Traced toward
larger \(a\), it reaches \(r\simeq-1681.739\) near \(a=9.1558934\).
Whether it comes from a pole at a negative half-integer remains open.
At \(j=6858\), the numerical trace reaches the terminal point
\(a\simeq716.960842\) after the same pair has already met at
\(a\simeq717.086204\). The classical origin of this pair is
unknown (Section~\ref{sec:later}).

The same return occurs at \(j=1257\), the smallest index at which
we have found both signs with both offsets in \(0.20<u<0.36\).
As \(a\) decreases, the two zeros leave the line at
\((a,r)\simeq(132.387720,628.853356)\) and meet again at
\((132.240152,628.852778)\). This second meeting is terminal.
Tracing from each double point gave the same zero below the line
to within \(6\cdot10^{-14}\) in \(k\) at five intermediate values
of \(a\). The classical origin of this pair is also unknown.

\smallskip
\noindent\textbf{The limit \(a\downarrow0\).}\enspace
For \(0<a\le1/12\), each interval \((j/2,(j+1)/2)\) with even
\(j\ge2\) contains exactly two simple zeros of \(r\mapsto F(a,r)\).
As \(a\downarrow0\), their
real parts approach its left and right endpoints, respectively,
from inside the interval. For odd \(j\ge1\) the closed interval
contains no zero. Proposition~\ref{prop:small-a-halves} proves
these assertions and gives an exponential bound for the distances
to the endpoints. Section~\ref{sec:terminal-continuation-numerics}
studies which of these limits are reached by the branches from
terminal double zeros.

\smallskip
\noindent\textbf{Counting simple and double zeros.}\enspace
Consider the indices \(j_0\le j\le X\), with \(j_0\) fixed and
sufficiently large. At each fixed \(0<a\le1/12\), the even indices
give two simple zeros each and the odd indices give none. This
makes \(X+O(1)\) simple zeros. Now allow \(a\) to vary over all
positive values and count the zeros of multiplicity exactly two
on \(\Im k=\pi a\). There are \(X/2+o(X)\) distinct double zeros,
so counting each twice gives \(X+o(X)\). The two counts agree
to leading order.

Why must the indices with two double points be rare if the counts
agree? There are \(X/2+o(X)\) terminal indices, and each already
contributes two for its terminal point. An index with two double
points contributes four, an extra two. Hence only \(o(X)\) indices
can contribute four. Proposition~\ref{prop:count-simple-double}
gives the error terms in the two counts. 
The agreement concerns the total over the indices. For example,
at \(j=63\) there are no line zeros for \(0<a\le1/12\), while
the computed points \(B_1,A_1\) together contribute four.

\subsection{Bounds for offsets and gaps}
Let us now check that each sign condition in Theorem~\ref{thm:main}
holds for infinitely many even \(j\) and infinitely many odd \(j\).
For either parity of \(j\), \(\phase(X_j)\) increases to infinity and
\(\phase(X_{j+2})-\phase(X_j)\to0\) by \eqref{eq:phase}. For each
large integer \(m\), take the least positive \(j\) of this parity for
which \(\phase(X_j)\ge(m+1/2)\pi\). Then \(j\to\infty\) and
\[
 0\le\phase(X_j)-(m+1/2)\pi
   <\phase(X_j)-\phase(X_{j-2})=o(1)\ \ (m\to\infty).
\]
Consequently, \((-1)^j\sin\phase(X_j)\) tends to \(1\) when \(m\)
has the parity of \(j\), and to \(-1\) when it has the other parity.
Thus, each sign condition holds infinitely often in each parity.

\smallskip
\noindent\textbf{Adjusting the offset interval.}\enspace
Let \(0<\alpha<u_\infty<\beta<1/2\) be fixed. For sufficiently
large \(j\), Theorem~\ref{thm:main} holds with \([\alpha,\beta]\)
in place of \([0.20,0.36]\) in \eqref{eq:box}.
In \textup{(i)}, \eqref{eq:offset} puts the unique double zero in
the new interval. In \textup{(ii)}, equations \eqref{eq:G}
and \eqref{eq:E} give the same sign for \(\widetilde G\) and
\(\widetilde E\) throughout the new rectangle, since
\(\sin(2\pi u)>0\) on \([\alpha,\beta]\).
In particular \(1/3<u<0.36\) holds at both ends of the
asymptotically unit gaps of Corollary~\ref{cor:spacings} for
sufficiently large \(j\).

The first meetings of classical zeros 5516 and 10027 have
indices 11045 and 20070. Their signed sines \(S_j\) are about
\(0.07747\) and \(0.06150\), and their offsets are \(0.294326550\)
and \(0.315029580\), respectively. Both meet the conditions in
\eqref{eq:sigrule}. A lower bound of \(0.31\) would exclude the
first of these meetings. See Tables~\ref{tab:newlargegaps}
and~\ref{tab:fourconsecutive}.

\smallskip
\noindent\textbf{Gaps between double zeros.}\enspace
Let \((a_j,r_j)\) and \((a_{j'},r_{j'})\), \(j<j'\), be the double
zeros from Theorem~\ref{thm:main}\,\textup{(i)}. The gap in the
imaginary parts is \(\pi(a_{j'}-a_j)\). To estimate it, put
\(d_m=a_m-a_c(m)\) for \(m=j,j'\). The formula for \(a_c\) after 
\eqref{eq:box} and the mean value
theorem give, uniformly as \(j\to\infty\)
over these pairs,
\[
 \frac{a_{j'}-a_j}{j'-j}
 =\frac{1}{2c_\infty}+\frac{d_{j'}-d_j}{j'-j}+O(j^{-2/3}).
\]
For \(j'=j+2\), the bounds \(|d_m|\le1\) in \eqref{eq:box} give
\(|d_{j+2}-d_j|\le2\). The gap limit requires
\(d_{j+2}-d_j\to0\). To control this difference, we use
\eqref{eq:Jvalues} at both double zeros.

\begin{corollary}\label{cor:spacings}
Let \((a_j,r_j)\) and \((a_{j'},r_{j'})\), \(j<j'\), be the
double zeros given by Theorem~\ref{thm:main}\,\textup{(i)}.
Uniformly as \(j\to\infty\) over these pairs,
\[
 r_{j'}-r_j=\tfrac12(j'-j)+o(1),\ \ 
 \frac{a_{j'}-a_j}{j'-j}=\frac{1}{2c_\infty}+o(1).
\]
For \(j'=j+2\), as \(j\to\infty\) through such pairs,
\begin{equation}
 r_{j+2}-r_j\to1,\ \ 
 \pi(a_{j+2}-a_j)\to\frac{\pi}{c_\infty}
                         =0.6553616\ldots .          
\label{eq:verticalgap}
\end{equation}
For all sufficiently large \(j\), at least one of the indices
\(j,j+3\) fails the sign condition in
Theorem~\ref{thm:main}\,\textup{(i)}.
\end{corollary}
{\it Proof.}
For the real parts, the difference from \((j'-j)/2\) is
\(u_{j'}-u_j=o(1)\) uniformly for \(j'>j\) by \eqref{eq:offset}.
For the imaginary parts, evaluate \eqref{eq:Jvalues} at a double
zero \((a_j,r_j)\). Using \(\r(a_j,r_j)=0\) by \eqref{eq:J} and
\(u_j\to u_\infty\), we obtain
\[
 \gamma d_j=D_0-\log|\sin\phase(X_j)|+e_j,\ \ 
 D_0=L_{\infty}u_\infty+
       \log\frac{A_0(c_\infty)\sin(2\pi u_\infty)}{C_0},
\]
where \(e_j\to0\) along the indices satisfying \textup{(i)} of
Theorem~\ref{thm:main}. Both \(|\sin\phase(X_j)|\) and
\(|\sin\phase(X_{j'})|\) lie in \([1/2,1]\), where the derivative
of \(\log\) is at most two.
Using \(\big||\sin v|-|\sin w|\big|\le|v-w|\) and \eqref{eq:phase},
we get
\[
 \big|\log|\sin\phase(X_{j'})|-\log|\sin\phase(X_j)|\big|
 \le 2|\phase(X_{j'})-\phase(X_j)|
 \le C(j'-j)j^{-2/3}.
\]
Subtracting the formulas for \(\gamma d_{j'}\) and \(\gamma d_j\)
therefore gives
\[
 \gamma|d_{j'}-d_j|\le C(j'-j)j^{-2/3}+|e_{j'}|+|e_j|.
\]
Since \(e_m\to0\) along the specified indices, the sum of the
two errors is \(o(1)\) uniformly for such \(j'>j\) as
\(j\to\infty\). Dividing by \(j'-j\ge1\) shows that the
correction in the formula for \((a_{j'}-a_j)/(j'-j)\) tends
uniformly to zero. Taking \(j'=j+2\) gives \eqref{eq:verticalgap}.

The indices \(j,j+3\) have opposite parities. If both satisfied
the sign condition, their sines would have opposite signs and
absolute values at least \(1/2\). Thus
\(|\sin\phase(X_{j+3})-\sin\phase(X_j)|\ge1\).
Since \(X_{j+3}-X_j=3/(2c_\infty)\), the mean value theorem
and \eqref{eq:phase} give \(O(j^{-2/3})\) for this difference.
For sufficiently large \(j\), this is less than \(1\), so at
least one of \(j,j+3\) fails the sign condition. \sq

If two normal first meetings have indices \(j,j+2\) satisfying
Theorem~\ref{thm:main}\,\textup{(i)}, their gaps are given by
\eqref{eq:verticalgap}. If their indices are \(j,j+3\), at least
one fails this sign condition for large \(j\), by
Corollary~\ref{cor:spacings}.

The equation for \(a_c(j)\) in \eqref{eq:box} and the bounds
in \eqref{eq:box} give the height \(T=\pi a\) in terms of \(r=\Re k\)
up to a bounded term in each rectangle \(\mathcal B_j\).
For double zeros from Theorem~\ref{thm:main}\,\textup{(i)},
Corollary~\ref{cor:spacings} also gives the limiting ratio of
the differences in their imaginary and real parts.

\begin{corollary}\label{cor:intrinsicheights}
For \((a,r)\in\mathcal B_j\), put \(T=\pi a\) and
\(R=r/c_\infty\). Uniformly in \(\mathcal B_j\) as \(j\to\infty\),
\begin{equation}
 T=\frac{\pi}{c_\infty}r+
   \frac{\pi}{\gamma}\left(K_0R^{1/3}+\frac56\log R\right)+O(1).
                                 \label{eq:intrinsicray}
\end{equation}
In particular, \(T/r\to\pi/c_\infty\) for the double zeros in
these rectangles as \(r\to\infty\).
For the double zeros in Theorem~\ref{thm:main}\,\textup{(i)},
write \(T_j=\pi a_j\). Uniformly over pairs \(j<j'\) of these
indices as \(j\to\infty\),
\begin{equation}
 \frac{T_{j'}-T_j}{r_{j'}-r_j}=\frac{\pi}{c_\infty}+o(1).
                                 \label{eq:heightsecant}
\end{equation}
In particular, \(T_{j'}>T_j\) for all sufficiently large such \(j\).
\end{corollary}
{\it Proof.}
In \(\mathcal B_j\) write \(u=r-j/2\) and \(d=a-a_c(j)\).
Then \(R=X_j+u/c_\infty\) and \eqref{eq:box} gives
\[
 T-\frac{\pi r}{c_\infty}
 =\frac{\pi}{\gamma}\left(K_0X_j^{1/3}+\frac56\log X_j\right)
     +\pi\left(d-\frac{u}{c_\infty}\right).
\]
Since \(|d|\le1\) and \(0.20\le u\le0.36\), the last term lies
between \(-\pi(1+0.36/c_\infty)\) and \(\pi(1-0.20/c_\infty)\).
The mean value theorem with \(R-X_j=u/c_\infty=O(1)\) shows
that replacing \(X_j\) by \(R\) in the cube root and logarithm
changes their sum by \(O(R^{-2/3})\), proving \eqref{eq:intrinsicray}.
To obtain \eqref{eq:heightsecant}, divide
the two differences \(a_{j'}-a_j\) and \(r_{j'}-r_j\) by \(j'-j\).
By Corollary~\ref{cor:spacings}, the quotients tend uniformly to
\(1/(2c_\infty)\) and \(1/2\), respectively. Taking their ratio
and multiplying by \(\pi\) gives \eqref{eq:heightsecant}.
The first quotient is positive for large \(j\), so \(T_{j'}>T_j\). \sq

There is a second way to obtain the height formula 
\eqref{eq:intrinsicray}
at a double zero. Proposition~\ref{prop:forcedheight} uses the two
equations \(F=F_r=0\) directly. Given a compact interval
\(I\subset(0,\infty)\) and \(0<\sigma\le1\), it gives that formula
uniformly as \(a\to\infty\) for every such solution with \(r/a\in I\)
and \(|\sin\phase(a)|\ge\sigma\). Here membership in a rectangle
\(\mathcal B_j\) is unnecessary.

\subsection{Double zeros in rectangles}
\label{sec:rankcount}
To count the indices in \(\mathcal J\),
we allow the leading sine to approach zero.
We keep the sign condition \((-1)^j\sin\phase(X_j)<0\) and allow
the lower bound on \(|\sin\phase(X_j)|\) to decrease from \(1/2\)
to \(X_j^{-1/12}\). The term \(-\log|\sin\phase(X_j)|\) in
\eqref{eq:Jvalues} can then grow with \(j\). To cancel it, we add
\(-\gamma^{-1}\log|\sin\phase(X_j)|\) to \(a_c(j)\) and keep
\(0.20\le u\le0.36\). On this shifted rectangle we will show that
the error in replacing \(\widetilde E/H_0(a)\) by \(\sin\phase(X_j)\)
is \(O(X_j^{-1/6})\). This is smaller than the imposed lower bound,
so the sign of \(\widetilde E\) is still determined.

\smallskip

\begin{theorem}\label{thm:rankcount}
If \(j\) is a sufficiently large positive integer and
\((-1)^j\sin\phase(X_j)\ge X_j^{-1/12}\), there is no solution
of \(F=F_r=0\) with \(a>0\) and \(0\le r-j/2<1/2\).
For indices of the opposite sign with the same lower bound on
\(|\sin\phase(X_j)|\), put
\begin{equation}
 \widehat a_j=a_c(j)-\gamma^{-1}\log|\sin\phase(X_j)|
 \ \text{when}\  (-1)^j\sin\phase(X_j)\le-X_j^{-1/12}.
                         \label{eq:widephase}
\end{equation}
For each sufficiently large \(j\) satisfying \eqref{eq:widephase},
the equations \(F=F_r=0\)
have exactly one solution \((a_j,r_j)\) with \(a>0\) and
\(0\le r-j/2<1/2\). It lies in the rectangle
\[
 |a-\widehat a_j|\le1,\ \  0.20\le r-j/2\le0.36 .
\]
The solution satisfies \(F_a/F_{rr}>0\) and
\(r_j=j/2+u_\infty+O(j^{-2/3})\). It is the terminal double
zero of index \(j\). Uniformly for \(\ell>j\) with both indices
satisfying \eqref{eq:widephase}, as \(j\to\infty\),
\[
 \frac{a_\ell-a_j}{\ell-j}=\frac{1}{2c_\infty}+o(1).
\]

Fix \(j_1\) large enough for the existence and uniqueness
assertion above, and let \(D(A)\) be the number of indices
\(j\ge j_1\) satisfying \eqref{eq:widephase} with \(a_j\le A\).
Their half-unit intervals in \(r\) are disjoint, so \(D(A)\)
counts distinct double zeros. Then
\begin{equation}
 D(A)=c_\infty A+O(A^{11/12})\ \ (A\to\infty).
                          \label{eq:doublecount}
\end{equation}
In the increasing list of all \(j\ge j_1\) satisfying 
\eqref{eq:widephase},
all but \(O(n^{11/12})\) of the first \(n\) gaps between consecutive
indices equal two. As \(X\to\infty\),
\[
 \#(\mathcal J\cap[1,X])=\frac X2+O(X^{11/12}).
\] Along pairs \(j,j+2\) in this list, as \(j\to\infty\),
\(r_{j+2}-r_j\to1\) and \(a_{j+2}-a_j\to1/c_\infty\).
\end{theorem}
{\it Proof.}
For \(j\) satisfying \eqref{eq:widephase}, put \(X=X_j=j/(2c_\infty)\)
and \(\sigma_j=|\sin\phase(X)|\). In the shifted rectangle we write
\(a=\widehat a_j+d\), \(|d|\le1\), and
\(r=j/2+u\), \(0.20\le u\le0.36\).
Since \(\sigma_j\ge X^{-1/12}\), we still have
\(a=X+O(X^{1/3}+\log X)\) and
\(\phase(a)-\phase(X)=O(X^{-1/3})\).
By \eqref{eq:E},
\[
 \widetilde E/H_0(a)
   =\sin\phase(X)+O(X^{-1/6})
   =\sin\phase(X)\bigl(1+O(X^{-1/12})\bigr).
\]
The same estimate holds for either sign with
\(\sigma_j\ge X^{-1/12}\), uniformly for \(|a-X|\le CX^{1/3}\)
and \(0\le u<1/2\), for each fixed \(C>0\), since the phase
difference is \(O(X^{-1/3})\) throughout this range.
The relative error tends to zero since \(\sigma_j\ge X^{-1/12}\).
Thus, for sufficiently large \(j\), \(\widetilde E\) has the sign of
\(\sin\phase(X)\) and \(|\widetilde E|\ge H_0(a)\sigma_j/2\).
By \eqref{eq:G}, \(\widetilde G\) has sign \((-1)^j\), since
\(\sin(2\pi u)>0\). Now \eqref{eq:widephase} gives
\(GE=B^2\widetilde G\widetilde E<0\), so \eqref{eq:J} applies.

Dividing the first derivative bounds in \eqref{eq:Ed} by
\(|\widetilde E|\ge H_0(a)\sigma_j/2\) gives
\((\log|\widetilde E|)_a=O(X^{-7/12})\) and
\((\log|\widetilde E|)_r=O(X^{-11/12})\). For the second
derivative, \eqref{eq:Ed} also gives
\[
 (\log|\widetilde E|)_{rr}
 =\frac{\widetilde E_{rr}}{\widetilde E}
  -\left(\frac{\widetilde E_r}{\widetilde E}\right)^2
 =O(X^{-23/12})+O(X^{-11/6})=O(X^{-11/6}).
\]
Subtracting these logarithmic derivatives from those of
\(\widetilde G\) in \eqref{eq:G} and \eqref{eq:Ad} gives
\(\r_a=-\gamma+o(1)\) and the two \(r\)-derivative
estimates in \eqref{eq:Jslope}, uniformly on the shifted rectangle
as \(j\to\infty\) subject to \eqref{eq:widephase}.
Using the relative error \(O(X^{-1/12})\) in \(\widetilde E\) and
the Gaussian estimate \eqref{eq:A}, we obtain
\[
 \r=a\Phi(r/a)+K_0a^{1/3}+\tfrac56\log a
   +\log\frac{A_0(r/a)\sin(2\pi u)}{C_0\sigma_j}+O(X^{-1/12}).
\]
Here \(r-c_\infty a=O(X^{1/3})\), so the linear term
\(L_\infty u-\gamma(a-X)\) in \(a\Phi(r/a)\) has remainder
\(O(X^{-1/3})\). As in \eqref{eq:Jvalues}, evaluating the cube
root and logarithm at \(X\) cancels \(-\gamma(a_c(j)-X)\) up to
\(o(1)\). The shift contributes
\(-\gamma(\widehat a_j-a_c(j))=\log\sigma_j\) by
\eqref{eq:widephase}, canceling \(-\log\sigma_j\) in the
logarithmic ratio. For each fixed \(C>0\), the phase difference 
and the Taylor
remainder are \(O(X^{-1/3})\) on \(|a-X|\le CX^{1/3}\). Thus
with \(d=a-\widehat a_j\), the following expansion is uniform
for \(|a-X|\le CX^{1/3}\) and \(0.20\le u\le0.36\).
\[
 \r=L_{\infty}u-\gamma d+
      \log\frac{A_0(c_\infty)\sin(2\pi u)}{C_0}+o(1).
\]
For each \(a\) with \(|a-\widehat a_j|\le1\), \eqref{eq:Jslope}
and the endpoint signs used in the proof of Theorem~\ref{thm:main}
give a unique interior maximum at \(r=r(a)\). Since
\(\r_{rr}<0\) there, \(r(a)\) is differentiable by the implicit
function theorem. The value \(\r(a,r(a))\) has derivative
\(\r_a(a,r(a))<0\). The bounds on
\(A_0,C_0,L_\infty\) used after \eqref{eq:Jvalues} again give
\(|\r+\gamma d|<7<\gamma\) for all sufficiently large \(j\).
The maximum is positive at \(d=-1\) and negative at \(d=1\),
so it vanishes at exactly one \(a_j\). By \eqref{eq:J}, the
unique solution in the shifted rectangle is \((a_j,r_j)\),
with \(r_j=r(a_j)\). To prove uniqueness in the full \(r\)-interval,
take any solution with \(a>0\) and \(0\le r-j/2<1/2\).
Lemma~\ref{lem:intr-compacta} forces \(a\to\infty\) at such
solutions as \(j\to\infty\). Proposition~\ref{prop:unrestrictedray}
and \eqref{eq:heightallphases} give \(a=X_j+O(X_j^{1/3})\), so
the relative estimate for \(\widetilde E/H_0\) applies. 

At \(u=0\), the sine factor makes \(G=0\), while \(E\ne0\).
For \(0<u<1/2\), the sign of \(G/B\) is \((-1)^j\).
If \(S_j\ge X_j^{-1/12}\), then \(G/B\) and \(E/B\)
have the same sign, so \(F\ne0\) at any candidate solution.

If \(S_j\le-X_j^{-1/12}\), the signs of \(G/B\) and \(E/B\)
are opposite on this range and \eqref{eq:J} applies.
The exact sine factor in \(\widetilde G\) and the derivative
estimates give \(\r_r=L_\infty+2\pi\cot(2\pi u)+o(1)\),
uniformly for \(0<u<1/2\). Thus \(\r_r=0\) gives
\(u=u_\infty+o(1)\), in particular \(0.20<u<0.36\) for large
\(j\). The expansion of \(\r\) then gives
\(|a-\widehat a_j|<1\) at \(\r=0\).
At \((a_j,r_j)\), the identities in the proof of
Theorem~\ref{thm:main} give \(F_{rr}=G\r_{rr}\ne0\)
and \(F_a/F_{rr}=\r_a/\r_{rr}>0\).
More precisely, \(\r_r=0\) gives
\[
 2\pi\cot(2\pi u_j)=-L_0(r_j/a_j)+O(X^{-11/12}).
\]
Since \(r_j/a_j=c_\infty+O(X^{-2/3})\), inverting the cotangent
as in part \textup{(iii)} of Theorem~\ref{thm:main} gives
\(u_j=u_\infty+O(X^{-2/3})\). Using this offset and
\(\r(a_j,r_j)=0\) by \eqref{eq:J} in the expansion for \(\r\),
we obtain \(a_j=\widehat a_j+D_0/\gamma+o(1)\), with \(D_0\)
from the proof of Corollary~\ref{cor:spacings}.

To compare \(a_j\) and \(a_\ell\), we estimate the difference of
the two shifts \(-\gamma^{-1}\log\sigma_j\) and
\(-\gamma^{-1}\log\sigma_\ell\). For \(j<\ell\le2j\) satisfying
\eqref{eq:widephase}, each of \(\sigma_j,\sigma_\ell\) is at least
\(X_{2j}^{-1/12}\). Consequently,
\[
 |\log\sigma_\ell-\log\sigma_j|
 \le\frac{|\sigma_\ell-\sigma_j|}{\min(\sigma_\ell,\sigma_j)}
 \le C(\ell-j)j^{-7/12},
\]
where the last inequality uses \eqref{eq:phase}. For \(\ell>2j\),
the left side is \(O(\log\ell)\), so after division by
\(\ell-j>\ell/2\) the bound is \(O(\log\ell/\ell)=o(1)\)
uniformly for \(\ell>2j\) as \(j\to\infty\). Thus the
difference of the shifts divided by \(\ell-j\) is \(o(1)\)
uniformly in both ranges. By \eqref{eq:widephase} and \eqref{eq:box},
\((\widehat a_\ell-\widehat a_j)/(\ell-j)=1/(2c_\infty)+o(1)\).
In \(a_\ell-a_j\) the constants \(D_0/\gamma\) cancel, and the
two remainders are \(o(1)\) uniformly for \(\ell>j\) as
\(j\to\infty\). Since \(\ell-j\ge1\), this proves the asserted
limit for \((a_\ell-a_j)/(\ell-j)\).

To prove \eqref{eq:doublecount}, we first count the indices up to \(M\)
and then pass to the restriction \(a_j\le A\). Consider all
positive integers \(j\le M\) satisfying
\((-1)^j\sin\phase(X_j)<0\). By \eqref{eq:phase}, the function
\(x\mapsto\phase(x/(2c_\infty))\) takes a value in \(\pi\BZ\)
at \(O(M^{1/3})\) points of \(0<x\le M\). Between successive
such points, exactly one parity of \(j\) gives the required sign.
On each interval, the number of integers of this parity differs
from half its length by \(O(1)\). The total count is therefore
\(M/2+O(M^{1/3})\), including the error at the ends of the intervals.

We must discard the indices for which the sine is too small.
For large \(Y\) and \(Y\le j\le2Y\), the inequality
\(|\sin\phase(X_j)|<X_j^{-1/12}\) puts \(\phase(X_j)\) within
\(O(Y^{-1/12})\) of a multiple of \(\pi\). The derivative of
\(x\mapsto\phase(x/(2c_\infty))\) on \([Y,2Y]\) is bounded
below by a positive constant times \(Y^{-2/3}\).
For each such multiple, the interval of \(x\) in \([Y,2Y]\) whose phase
is within this distance has length \(O(Y^{2/3-1/12})=O(Y^{7/12})\).
Only \(O(Y^{1/3})\) multiples have such an interval. Hence, at most
\(O(Y^{11/12})\) indices are discarded on \([Y,2Y]\).
Summing over dyadic intervals up to \(M\)
leaves \(M/2+O(M^{11/12})\) indices satisfying
\eqref{eq:widephase}. All sufficiently large indices satisfying
this inequality belong to \(\mathcal J\). The sign comparison
above excludes the opposite sign when the absolute sine has
the same lower bound. The remaining \(O(M^{11/12})\) indices 
contribute at most
\(O(M^{11/12})\) to the count of \(\mathcal J\).

The fixed lower cutoff \(j_1\) changes the count by \(O(1)\).
Replacing \(X_j\le A\) by \(a_j\le A\) can change the count
only for indices with \(A\) between \(X_j\) and \(a_j\).
For such indices, \(|X_j-A|\le|a_j-X_j|=O(j^{1/3}+\log j)\) by
\eqref{eq:box} and \eqref{eq:widephase}.
Since \(X_j=j/(2c_\infty)\), this first gives \(j\asymp A\) and then
\(|j-2c_\infty A|=O(A^{1/3}+\log A)\).
The number of indices in this window is absorbed by the error
in the count up to \(M=2c_\infty A\), proving \eqref{eq:doublecount}.

While \(\sin\phase(x/(2c_\infty))\) has constant sign, consecutive
indices of the required parity differ by two before the small sine
values are discarded. Let \(j<\ell\) be consecutive indices satisfying
\eqref{eq:widephase}, with \(\ell-j\ne2\). If the sine keeps its sign
on \([j,\ell]\), then \(j\) and \(\ell\) have the same parity, and
\(j+2\) lies strictly between them. The index \(j+2\) has the required
sign. Since \(j\) and \(\ell\) are consecutive in the list, \(j+2\)
fails \eqref{eq:widephase} and hence
\(|\sin\phase(X_{j+2})|<X_{j+2}^{-1/12}\).
Thus a gap of a different size contains either a change of sign
or an index discarded because the magnitude of the sine is too small.

There are
\(O(M^{1/3})\) sign changes and \(O(M^{11/12})\) discarded indices.
The open intervals between successive indices in this list are disjoint.
Hence, at most \(O(M^{11/12})\) of their gaps below \(M\) 
differ from two.
The count \(M/2+O(M^{11/12})\) shows that the \((n+1)\)st such
index is asymptotic to \(2n\). The bound for the first \(n\) gaps
follows by taking \(M\) equal to that index. The two limits for
\(\ell=j+2\) follow from the estimates for \(r_j\) and \(a_j\).

\subsection{Applications to first meetings}\label{sec:unitdensity}
We apply the intrinsic estimates to the first meetings of
simple classical zeros on the critical line. Assume that the
meetings are normal and that the indices \(j_N\) are positive
and distinct for all sufficiently large \(N\).
As in Conjecture~\ref{con:trace}\,\textup{(ii)}, order the
indices numerically to obtain \(J^*\). Write \(J_1<J_2<\cdots\)
for the tail of this sequence above the indices of the finitely
many excluded meetings. At index \(J_n\), write the real part of
the meeting as \(\widehat r_n=J_n/2+v_n\), with \(0\le v_n<1/2\).
Assume that the increments \(J_{n+1}-J_n\) are two or three, as
in Conjecture~\ref{con:trace}\,\textup{(ii)}.

Let \(e_n\) count the increments of three before \(J_n\). Then
\(J_n=J_1+2(n-1)+e_n=O(n)\). If \(J_{m+1}-J_m=3\), the two
indices have opposite parity. If
\(|\sin\phase(X_j)|\ge X_j^{-1/12}\) at both indices,
Theorem~\ref{thm:rankcount} forces \(S_j<0\) at both. Their
sines would then have opposite signs and differ by at least
a constant times \(J_m^{-1/12}\). By \eqref{eq:phase} their
difference is \(O(J_m^{-2/3})\). Thus, apart from finitely many
initial cases, any increment of three has an endpoint index
with \(|\sin\phase(X_j)|<X_j^{-1/12}\).
The proof of Theorem~\ref{thm:rankcount} bounds the number of
such indices up to \(X\) by \(O(X^{11/12})\). Since each index
occurs in at most two successive pairs, \(e_n=O(n^{11/12})\).

For the indices satisfying \eqref{eq:widephase}, the offsets
satisfy \(v_n=u_\infty+O(J_n^{-2/3})\). Hence
\(v_{n+1}-v_n\to0\) outside the pairs containing an index with
\(|\sin\phase(X_j)|<X_j^{-1/12}\), which have density zero.
In classical order the same argument gives
\(u_{N+1}^*-u_N^*\to0\) outside a set of density zero provided
\(j_N=O(N)\). Indeed, among the first \(N\) pairs all indices
then lie below \(CN\) for some fixed \(C\), and eventual
distinctness bounds the number of occurrences of each large
index by two.

Since \(e_n=O(n^{11/12})\), we have
\(J_n=2n+O(n^{11/12})\) and \(\widehat r_n=n+O(n^{11/12})\).
This gives natural density \(1/2\) for \(J^*\) among the
positive integers. For comparison in classical order, let \(m(N)\) 
be the rank
of \(j_N\) in this tail for all sufficiently large \(N\). Thus
\(j_N=J_{m(N)}\), and \(j_N\sim2N\) is equivalent to
\(m(N)\sim N\).

By Theorem~\ref{con:progressions}, all sufficiently large
first-meeting indices belong to \(\mathcal J\). Comparing
their count with Theorem~\ref{thm:rankcount} shows that
\(O(X^{11/12})\) indices of \(\mathcal J\) up to \(X\) can be
missed. Inverting the estimate for \(\widehat r_n\) gives
\begin{equation}\label{eq:unitdensity}
 M(R):=\numset\{n:\widehat r_n\le R\}
       =R+O(R^{11/12})\ \ (R\to\infty).
\end{equation}

For an individual pair the exact gap is
\begin{equation}\label{eq:gapbound}
 r_{N+1}^*-r_N^*=\tfrac12(j_{N+1}-j_N)+u_{N+1}^*-u_N^* .
\end{equation}
The difference of the offsets has absolute value less than
\(0.16\) if both lie in \((0.20,0.36)\).
\smallskip

\noindent
{\bf The meeting height.}\ \,
To pass from the real-part count to heights, we first express
the height of a terminal double zero in terms of its real part.
For sufficiently large \(j\) satisfying the sign condition in
Theorem~\ref{thm:main}\,\textup{(i)}, the definition of \(a_c(j)\)
and \eqref{eq:box} give \(a_j=X_j+O(j^{1/3})\). Since
\(r_j=c_\infty X_j+O(1)\), we obtain
\begin{equation}
 \pi a_j=\frac{\pi}{c_\infty }r_j+O(j^{1/3}),\ \ 
 \frac{\pi a_j}{r_j}\to\frac{\pi}{c_\infty }.
    \label{eq:ray}
\end{equation}
Since \(X_j=j/(2c_\infty)\), the height divided by \(j\)
tends to \(\pi/(2c_\infty)=0.3276808\ldots\).
Corollary~\ref{cor:intrinsicheights} gives the lower-order terms.

For any sequence of normal first meetings with \(r_N^*\to+\infty\),
Lemma~\ref{lem:intr-compacta} gives \(a_N^*\to\infty\) and
\(T_N^*/r_N^*\to\pi/c_\infty\), where \(T_N^*=\pi a_N^*\).
This is the height ratio in Conjecture~\ref{con:trace}\,\textup{(iii)}.
If in addition \(r_N^*/N\to1\), multiplication by \(r_N^*/N\)
gives the limits per classical index,
\begin{equation}\label{eq:heightN}
 \frac{\Im k_N^*}{N}\to\frac{\pi}{c_\infty }
    =0.6553616\ldots,\ \ 
 \frac{k_N^*}{N}\to1+\ii\,\frac{\pi}{c_\infty }.
\end{equation}

The starting height \(T_N^\circ=\Im s_N/2\) grows on a different
scale. Let \(N_5(T)\) count all nontrivial zeros with
\(0<\Im s\le2T\), with multiplicity. For the primitive character
\(\chi_5\) the classical zero-counting formula of \cite{Da} gives
\begin{equation}
 N_5(T)
      =\frac{T}{\pi}\log\frac{5T}{\pi e}+O(\log T).
          \label{eq:classcount}
\end{equation}
If every nontrivial zero of \(L(s,\chi_5)\) with positive
imaginary part is simple and lies on the critical line, then 
\(N_5(T_N^\circ)=N\) and
\(T_N^\circ\sim\pi N/\log N\). Also assume that 
all of them have normal first meetings and 
\(r_N^*/N\to1\). Then the multiplication of \(\pi a_N^*/N\) from
\eqref{eq:heightN} by \(N/T_N^\circ\) from \eqref{eq:classcount}
gives the relation
\begin{equation}
       \frac{\pi a_N^*}{T^\circ_{N}}\sim
               \frac1{c_\infty }\log\frac{5T^\circ_{N}}{\pi e}.
               \label{eq:heightgrowth}
\end{equation}

The table compares the starting and meeting heights of seven 
traced zeros.

\begin{table}[htbp]\centering\small
\begin{tabular}{@{}rrrrr@{}}\toprule 
\(N\)&\(T^\circ_{N}\)&\(a_N^*\)&\(r_N^*\)&\(T_N^*=\pi a_N^*\)\\
\midrule
 30&31.854772& 6.927676& 30.848812& 21.763936\\
 31&32.318680& 7.430253& 32.341579& 23.342828\\
 32&33.373821& 7.528590& 33.347767& 23.651763\\ \addlinespace
276&185.226200&58.756786&278.352528&184.589886\\
277&185.327323&58.965845&279.352531&185.246666\\ \addlinespace
373&237.370412&79.138169&375.352591&248.619890\\
374&237.469510&79.353589&376.352587&249.296651\\ \bottomrule   \\
\end{tabular}   
\caption{Numerically traced first meetings. The initial point is
\(k^\circ_N=-1/4+\ii T^\circ_{N}\) and the endpoint is 
\(r_N^*+\ii T_N^*\)
calculated at  \(a_N^*\).}
\end{table}
\FloatBarrier

For \(N=276\), dividing the starting height by \(\pi\) gives
\(58.95933\); compare with \(a_N^*\simeq58.75679\).
For \(N=373\), we obtain  \(75.55735\)
and \(79.13817\).

\section{The Gaussian and the Theta}\label{sec:est}
We estimate the Gaussian integral \(G\) and the theta remainder
\(E\) in the decomposition \(F=G+E\) of Section~\ref{sec:theorem}.
Their sizes, signs, and derivatives give the estimates used in
Theorem~\ref{thm:main}. We then locate the multiple zeros on
\(\Im k=\pi a\), given by \(F=F_r=0\), for \(r\ge1/2\) and
sufficiently large \(a\).
\smallskip

For \(c=r/a\) and \(U=-e^{-c}\), the normalization is
\begin{equation}
 B=-\frac{(q;q)_\infty^2}{2(U;q)_\infty^2},\ \ 
 \widetilde G=G/B,\ \  \widetilde E=E/B .
                    \label{eq:gauge}
\end{equation}

\subsection{Gaussian factorization}
For large \(a\), a sine factor determines the sign of \(\widetilde G\)
between consecutive half-integers. The other factors give the size
and the logarithmic derivatives used in \eqref{eq:Jslope}.

\begin{lemma}\label{lem:gauss}
For \(a>0\), \(r>0\), and \(c=r/a\), the integral \(\widetilde G\) of
\eqref{eq:gauge} has the factorization \eqref{eq:G} with positive 
amplitude
\(\ampl(a,r)\) and a factor \(P(a,r)\) of period one in \(r\).
\begin{align}
 \widetilde G&=\ampl(a,r)\sin(2\pi r)P(a,r),
                \label{eq:G}\\
 \ampl(a,r)&=\frac{4\sqrt{\pi a}(U;q)_\infty^3}
{(U^2;q)_\infty(q;q)_\infty^2}
              \exp\!\left(\frac{r(r+1)}{2a}-\frac{3\pi^2a}{2}\right),
     \label{eq:Aexact}\\
 \ampl(a,r)&=a^{-1/2}A_0(c)e^{a\Phi(c)}(1+O(a^{-1})),\ 
 A_0(c)=\frac{2e^{c/2}(1+e^{-c})^{3/2}}{\sqrt{\pi}\sqrt{1-e^{-2c}}}.
   \label{eq:A}
\end{align}
At \(2r\in\BZ\), extend \(\widetilde G/(\ampl\sin(2\pi r))\)
by continuity. As \(a\to\infty\), \(P-1\) and its derivatives
\(\partial_r(P-1),\ \partial_r^2(P-1),\ \partial_a(P-1)\) are
\(O(e^{-\eta a})\) for some \(\eta>0\), uniformly in \(r\).
The estimates \eqref{eq:A} and \eqref{eq:Ad} hold uniformly for \(c\)
in compact subintervals of \((0,\infty)\), with the other variable
held fixed in each partial derivative.
\begin{align}
 (\log\ampl)_r&=L_0(c)+O(a^{-1}),&(\log\ampl)_{rr}&=O(a^{-1}),
\nonumber\\
 (\log\ampl)_a&=\Phi(c)-cL_0(c)+O(a^{-1}).
              \label{eq:Ad}
\end{align}
\end{lemma}
{\it Proof.}
For \(\Re k>0\), \(0<\Im k<2\pi a\), let \(I(k)\) be the
integral \eqref{eq:integral} with \(K_5(x/\sqrt a)\) replaced by
\(e^{-x^2/a}\). Put
\[
 g_k=\frac{(q^k;q)_\infty}{(q^{2k};q)_\infty},\ \ 
 D_k=g_k\sqrt{\pi a}\,q^{-k(k+1)/2},\ \  H(k)=I(k)/D_k .
\]
We determine \(H\) from the sum and the difference of the two Gaussian
contour integrals for positive real \(k\). Denote by \(I_-\) and \(I_+\)
the integrals from \(0\) over the half-lines shifted by \(-\ii\epsilon\)
and \(\ii\epsilon\), with short segments joining them to \(0\).
Here \(0<\epsilon<\pi a\). As \(\Im k\downarrow0\), the poles
\(x=(k+m)/2\), \(m\ge0\), approach from above. Thus \(I_-\) gives
the continuation from the upper strip across the positive real axis.
By evenness in \(x\), \(I_-+I_+\) is the full integral over
\(\BR+\ii\epsilon\). In Etingof's formula
\cite[Section~2.3.5, Theorem~2.3.10]{ChD}, write
\[
 \Psi_k=\frac{1}{g_k}\int_{\BR+\ii\epsilon}q^{x^2}\delta_k(x)\dif x,
 \ \ 
 H_{\rm av}(k)=\frac{I_-+I_+}{2D_k}
             =\frac{q^{k(k+1)/2}}{2\sqrt{\pi a}}\Psi_k .
\]
That formula and \cite[Lemmas~2.3.13, 2.3.17]{ChD} give an entire
continuation of \(\Psi_k\), with \(\Psi_k=-q^{k+1}\Psi_{k+1}\)
and \(\Psi_{1/2}=0\). Hence \(H_{\rm av}(k+1)=-H_{\rm av}(k)\)
and \(H_{\rm av}(1/2)=0\). The sharp Gaussian formula
\cite[(2.9), Theorem~2.3 and (2.16)]{ChZ} gives an entire
continuation of \(\phi(k)=(I_--I_+)/(2\ii D_k)\), with
\(\phi(k+1)=-\phi(k)\). Therefore \(H=H_{\rm av}+\ii\phi\) extends
to an entire function satisfying \(H(k+1)=-H(k)\).

The function \(e^{-\pi\ii k}H(k)\) is entire and \(1\)-periodic.
Its Laurent series in \(Y=e^{2\pi\ii k}\) gives the normally convergent
expansion \(H(k)=\sum_{m\in\BZ}c_m e^{\pi\ii(2m+1)k}\) on compact
sets. Set \(p=e^{-4\pi^2a}\). On \(k=r+\ii\pi a\) with \(r>0\),
both \(I(k)\) and \(g_k\) are real, and \(q^{-k(k+1)/2}\) has
phase \(e^{\pi\ii(r+1/2)}\). Thus \(e^{\pi\ii r}H(r+\ii\pi a)\)
is purely imaginary. Comparing its coefficients at \(m+1\) and
\(-m-1\) gives \(\overline{c_{-m-2}}=-p^{m+1}c_m\).

For real \(k>0\), \(I_+=\overline{I_-}\), so
\(H-\overline H=2\ii\phi\). This identity extends along the real
axis by antiperiodicity. In \cite[(2.11)]{ChZ}, set the nome equal
to \(p^2\). The Jacobi triple product expands
\((p;p)_\infty(Y,p/Y;p)_\infty\) and
\((p^2;p^2)_\infty(-pY,-p/Y;p^2)_\infty\) into the two sums in
\eqref{eq:jump}. The coefficient of \(e^{\pi\ii(2m+1)k}\) in
\(H-\overline H\) is \(c_m-\overline{c_{-m-1}}=c_m+p^m c_{m-1}\).
We obtain
\begin{align}
 2\ii\phi(k)&=-\frac{e^{-\pi\ii k}}{(p;p)_\infty^3}
 \left(\sum_{\ell\in\BZ}(-1)^\ell p^{\ell(\ell-1)/2}Y^\ell\right)
 \left(\sum_{n\in\BZ}p^{n^2}Y^n\right),
                    \label{eq:jump}\\
 c_m+p^mc_{m-1}&=b_m,\ \ 
 b_m=-\frac{\sum_{\ell\in\BZ}(-1)^\ell
 p^{\ell(\ell-1)/2+(m+1-\ell)^2}}{(p;p)_\infty^3}.
              \label{eq:fourier}
\end{align}
The recurrence gives \(\Im c_m=(-1)^m p^{m(m+1)/2}\Im c_0\).
Since \(\Re H(1/2)=0\), evaluation at \(1/2\) gives
\(\Im c_0\sum_m p^{m(m+1)/2}=0\). Hence all \(c_m\) are real.
The relation \(\overline{c_{-m-2}}=-p^{m+1}c_m\) gives \(c_{-1}=0\),
and \(c_0=b_0=1+O(p)\). Pairing \(m\) with \(-m-2\) on
\(k=r+\ii\pi a\) and multiplying by \(D_k\) yields
\[
 G(a,r)=-2g_k\sqrt{\pi a}\,
 e^{r(r+1)/(2a)-3\pi^2a/2}
 \sum_{m\ge0}c_m p^{m/2}\sin(2\pi(m+1)r).
\]
Dividing by \(B\) from \eqref{eq:gauge} gives the amplitude
\eqref{eq:Aexact}, with \(P\) determined by
\begin{equation}
 \sin(2\pi r)P(a,r)=\sum_{m\ge0}c_m p^{m/2}\sin(2\pi(m+1)r).
         \label{eq:sine}
\end{equation}
The sums for \(b_m\) are holomorphic for \(|p|<1\). For \(m\ge1\)
the terms \(\ell=0,1\) are \(O(|p|)\), and the remaining absolute sum
is \(O(|p|)\) from the factor \(|p|^{\ell(\ell-1)/2}\).
The recurrence therefore gives \(c_m=O(|p|)\) uniformly in \(m\ge1\)
on a fixed small disk. Each sine quotient in \eqref{eq:sine} is a
sum of \(m+1\) exponentials with frequencies of absolute value at
most \(m\). This gives normal convergence, with two \(r\)-derivatives,
of the series in \(\rho=\sqrt p\), uniformly for real \(r\), including
half-integers. Since \(P-1=O(|\rho|^2)\) near zero, Cauchy's estimate
gives \(\partial_\rho P=O(|\rho|)\). Now \(\partial_a\rho=-2\pi^2\rho\)
gives the \(a\)-derivative bound.

To estimate \(\ampl\), use the logarithmic product expansion
\[
 \log(z;e^{-1/a})_\infty=-a\LiTwo(z)+\tfrac12\log(1-z)+O(a^{-1})
\]
uniformly on compact subdisks of \(|z|<1\). In the logarithmic series,
the difference \((1-e^{-t})^{-1}-t^{-1}-1/2\), \(t=m/a>0\),
is \(O(t)\) with bounded derivative. Thus the error in the product
expansion is \(O(a^{-1})\) with two \(z\)-derivatives, and its
\(a\)-derivative at fixed \(z\) is \(O(a^{-2})\). Substituting this and
\((q;q)_\infty=\sqrt{2\pi a}\exp(-\pi^2a/6+1/(24a))(p;p)_\infty\)
in \eqref{eq:Aexact} gives \eqref{eq:A}. Differentiation, using
\(c_r=1/a\) and \(c_a=-c/a\), gives \eqref{eq:Ad}. \sq

\subsection{Estimate for the remainder}
After the subtraction of \(e^{-y^2}\), the theta kernel
\(K_5(y)-e^{-y^2}\) decays as \(O(e^{-4y^2})\) at infinity.
Near zero we use \eqref{eq:poisson}. The saddle of its first
Gaussian gives the phase in the estimate for \(\widetilde E\).

\begin{lemma}\label{lem:saddle}
Put
\begin{equation}
 H_0(a)=C_0a^{-4/3}e^{-K_0a^{1/3}},\ \ 
 C_0=\frac{4b^{1/6}}{\sqrt{15}\,\pi^{2/3}} .
            \label{eq:H}
\end{equation}
The normalized remainder \(\widetilde E\) extends smoothly to \(c=0\). 
As \(a\to\infty\),
uniformly for real \(c=r/a\ge0\),
\begin{align}
 \widetilde E/H_0&=\sin\phase(a)+O(a^{-1/6}),
                 \label{eq:E}\\
 |\partial_r^m\widetilde E|/H_0&=O(a^{-m})\ (m=1,2),&
 |\partial_a\widetilde E|/H_0&=O(a^{-2/3}).
             \label{eq:Ed}
\end{align}
\end{lemma}

{\it Proof.}
We first express the normalized weight on \(k=r+\ii\pi a\).
In \eqref{eq:kernel} put \(z=2x\), \(y=x/\sqrt a\), and
\(v_m=e^{-c-m/a}\) for \(m\ge0\). Write \(d_m=2v_m/(1+v_m)^2\).
Since \(q^k=U=-e^{-c}\), the two denominator factors at index \(m\)
have product
\begin{equation}
 (1-q^{m+k+z})(1-q^{m+k-z})
 =(1+v_m)^2\left[1+d_m\{\cosh(z/a)-1\}\right].
                                       \label{eq:denfactor}
\end{equation}
Multiplying these identities over \(m\ge0\) gives
\begin{equation}
 (q^{k+z},q^{k-z};q)_\infty=\frac{(U;q)_\infty^2}{Q(y)},\ \ 
 Q(y)=\prod_{m\ge0}\left[1+d_m\{\cosh(2y/\sqrt a)-1\}\right]^{-1}.
    \label{eq:Q}
\end{equation}

For the numerator, put \(p=e^{-4\pi^2a}\) and
\[
 J_p(z)=\prod_{n\ge1}\frac{1-2p^n\cos(2\pi z)+p^{2n}}{(1-p^n)^2}.
\]
Jacobi's imaginary transformation gives
\begin{equation}
 \frac{(q^z,q^{-z};q)_\infty}{(q;q)_\infty^2}
 =-\frac{2}{\pi a}\sinh\frac{z}{2a}\,e^{z^2/(2a)}\sin(\pi z)J_p(z).
    \label{eq:jacobi}
\end{equation}
To see the normalization, let \(P_a(z)=(q^z,q^{1-z};q)_\infty\).
The triple product and completion of the square give
\[
 (q;q)_\infty P_a(z)=e^{(z-1/2)^2/(2a)}
    \sum_{\ell\in\BZ}(-1)^\ell e^{-(\ell+z-1/2)^2/(2a)} .
\]
Poisson summation, pairing the dual frequencies \(\pm(m+1/2)\),
changes the sum on the right into
\[
 2\sqrt{2\pi a}\,e^{-\pi^2a/2}
     \sum_{m\ge0}(-1)^m p^{m(m+1)/2}\sin((2m+1)\pi z).
\]
The triple product at nome \(p\) expresses this sine series as a
constant times \(\sin(\pi z)J_p(z)\). Since \(J_p(0)=1\) and
\(P_a'(0)=(q;q)_\infty^2/a\), differentiation at zero gives
\begin{equation}
 \frac{P_a(z)}{(q;q)_\infty^2}
   =\frac{e^{(z^2-z)/(2a)}}{\pi a}\sin(\pi z)J_p(z). \label{eq:pa}
\end{equation}
Multiplication by \(1-q^{-z}=-2e^{z/(2a)}\sinh(z/(2a))\) gives
\eqref{eq:jacobi}.

By \eqref{eq:Q} and \eqref{eq:jacobi}, with \(\lambda=2\pi\sqrt a\)
and \(V_a(y)=\sqrt a\,\sinh(y/\sqrt a)e^{2y^2}Q(y)\), the normalized
weight is
\begin{equation}
 \frac{\sqrt a\,\delta_k(\sqrt a\,y)}{B}
   =\frac{4}{\pi a}\,V_a(y)\sin(\lambda y)J_p(2\sqrt a\,y).
                                              \label{eq:fullweight}
\end{equation}
We need bounds for \(V_a\) on the real axis and on the deformed
contours. On \(|\Im y|\le1\), for large \(a\),
\(\Re\cosh(2y/\sqrt a)\ge1-2/a\), so each denominator in
\eqref{eq:Q} has real part at least \(1-2d_m/a\).
Since \(\sum_m d_m=O(a)\), there are no poles in this strip
and \(Q\) is uniformly bounded there. Also,
\(\sum_m|\partial_r^j d_m|=O(a^{1-j})\) for \(j=1,2\), and
\(\sum_m|\partial_a d_m|=O(1)\) at fixed \(r\). Indeed
\(d_m\) is the value at \(c+m/a\) of \(2e^{-t}/(1+e^{-t})^2\),
whose first two derivatives are \(O(e^{-t})\) on \(t\ge0\).
For the \(a\)-derivative the additional factor is \((c+m/a)/a\),
and the sum of \((c+m/a)e^{-c-m/a}\) is \(O(a)\).

In \eqref{eq:Q}, \(\cosh(2y/\sqrt a)-1\) and \(a\) times its
\(a\)-derivative are \(O((|y|^2/a)e^{2|y|/\sqrt a})\).
Logarithmic differentiation, using the lower bound on the
denominators, bounds \(V_a/e^{2y^2}\) and its indicated derivatives
by a polynomial in \(1+|y|\) times \(e^{C|y|/\sqrt a}\).
On \(|y|\le1\), the same product bounds give
\begin{gather*}
 V_a/y=1+O(|y|^2),\\
 \partial_r^j(V_a/y)=O(|y|^2a^{-j})\ (j=1,2),\ \ 
 \partial_a(V_a/y)=O(|y|^2/a).
\end{gather*}
All these bounds are uniform for \(c\ge0\). On the real axis
\(J_p(z)=1+O(p)\), and differentiating \(J_p(2\sqrt a\,y)\) in \(a\)
gives \(O(p(1+|y|))\) by its product. The residual Gaussian
decay absorbs the growth in \(y\), so \eqref{eq:fullweight} gives
\begin{equation}
 \widetilde E=\frac{4}{\pi a}\Im\int_0^\infty e^{\ii\lambda y}V_a(y)
 \{K_5(y)-e^{-y^2}\}\dif y+O(e^{-\eta a}) .
               \label{eq:bent}
\end{equation}
The error and its derivatives in \eqref{eq:Ed} are exponentially
small in \(a\).

On the ray \(y=e^{\ii\pi/6}t\), the two terms in the exponent
\(-b/y^2+\ii\lambda y\) of the first dual Gaussian have the same
phase. This reduces the saddle calculation to a real minimum.
We move the integral in \eqref{eq:bent} to this ray for \(0\le t\le1\)
and then along the horizontal ray from \(e^{\ii\pi/6}\). The deformation
is within the sector of \eqref{eq:poisson}, where the bound
\(K_5(y)=O(|y|^{-1}e^{-b/(2|y|^2)})\) for \(0\le\arg y\le\pi/6\)
makes the small arc about zero negligible. For \(\Re y\ge2\) and
\(|\Im y|\le1\), the residual kernel is \(O(e^{-4(\Re y)^2})\).
Together with the bounds for \(V_a\), this makes the closing segment
at infinity tend to zero and gives \(O(e^{-\lambda/2})\) on the
horizontal ray, where \(\Im y=1/2\).

To bound the imaginary part of the contribution of \(-e^{-y^2}\),
which is regular at zero, we move its integral on the tilted
segment to the imaginary radius followed by the unit arc
from \(\ii\) to \(e^{\ii\pi/6}\). On the radius
the integral is real, since \(V_a\) is odd with real Taylor
coefficients and \(e^{\ii\lambda y-y^2}\) is real there.
The unit arc contributes \(O(e^{-\lambda/2})\).
The horizontal ray and the unit arc still give exponentially small
contributions after the differentiations in \eqref{eq:Ed}. 
In particular, the derivatives admit the Gaussian
majorant on the horizontal ray, since the \(a\)-derivative of
the Fourier exponential inserts only \(\ii\pi y/\sqrt a\).
The integral on the radius stays real after differentiation.

On the tilted segment we now apply \eqref{eq:poisson} to \(K_5\).
For the first dual Gaussian put
\begin{equation}
 t_0=(2b/\lambda)^{1/3},\  v=b/t_0^2=(b\pi^2a)^{1/3},
\  t=t_0 s .
    \label{eq:saddle}
\end{equation}
The exponent \(-b/y^2+\ii\lambda y\) becomes
\(-ve^{-\ii\pi/3}f(s)\), where \(f(s)=s^{-2}+2s\) has its unique
minimum \(3\) at \(s=1\) and \(f''(1)=6\). The segment integral
of this term, with amplitude \(\sqrt{\pi/5}\,V_a(y)/y\), is
\begin{equation}
 \sqrt{\pi/5}\,t_0\sqrt{\frac{\pi}{3v}}\,e^{\ii\pi/3}
 e^{-3ve^{-\ii\pi/3}}+O(t_0v^{-1}e^{-3v/2}).
            \label{eq:saddleterm}
\end{equation}
Indeed the ranges \(s\le1/2\) and \(s\ge2\) are exponentially
smaller, since \(f(s)-3\) is bounded below there and \(f(s)\)
grows linearly at infinity. On \(1/2\le s\le2\), both \(f(s)-3\)
and \(3(s-1)^2\) are bounded below by a positive constant times
\((s-1)^2\), and they differ by \(O(|s-1|^3)\).
Interpolate between these exponents and put \(w=\sqrt v(s-1)\).
After removing the factor \(e^{-3ve^{-\ii\pi/3}}\), the error in
replacing the exponential by \(e^{-3e^{-\ii\pi/3}w^2}\) is bounded
by \(Cv^{-1/2}|w|^3e^{-c_1w^2}\), for some \(c_1>0\).
The amplitude error \(V_a/y-1\) is \(O(t_0^2)=O(v^{-1})\)
on this range. The Gaussian integral and the ray direction each
supply a phase \(\pi/6\), giving \eqref{eq:saddleterm}.

Since \(\Re(b/y^2)=b/(2t^2)\ge b/2\), the sum of the terms \(n\ge2\)
is bounded by a constant times the absolute majorant
\(\exp(-2b/t^2-\lambda t/2)\) for \(n=2\). The maximum of this
majorant for \(t>0\) is \(e^{-3\cdot 2^{2/3}v/2}\).
Thus only \eqref{eq:saddleterm} contributes at scale \(H_0(a)\).
Multiplication by \(4/(\pi a)\) turns its leading term into
\(H_0(a)e^{\ii\phase(a)}\), proving \eqref{eq:E}.

For the derivatives, inserting \(|y|^d\) for fixed \(d\ge0\)
multiplies the absolute saddle bound by \(O(t_0^d)\).
This follows from the Gaussian bound for \(s\) near \(1\) and the
exponential tails. After division by \(H_0(a)\), the contributions
of the \(r\)-derivatives of \(V_a/y\) are \(O(t_0^2a^{-j})\) for
\(j=1,2\). On this scale, \(\partial_a(V_a/y)\) contributes
\(O(t_0^2/a)\), and differentiation of the Fourier exponential
contributes \(O(t_0/\sqrt a)=O(a^{-2/3})\).
The prefactor \(1/a\) in \eqref{eq:bent} contributes \(O(a^{-1})\).
Together with the differentiated bounds away from the saddle
this proves \eqref{eq:Ed}. \sq

\subsection{Real parts of multiple zeros}
The two equations \(F=F_r=0\) bound the Gaussian amplitude and hence
give an upper bound for \(r\). We first take \(r/a\) in a compact
subinterval of \((0,\infty)\). A lower bound on the phase sine of the
theta remainder then gives a two-sided estimate.

\begin{proposition}\label{prop:forcedheight}
Fix a compact interval \(I\subset(0,\infty)\). Uniformly over solutions
of \(F=F_r=0\) with \(c=r/a\in I\), as \(a\to\infty\),
\begin{equation}
 r\le c_\infty a-\frac{K_0}{L_{\infty}}a^{1/3}
                  -\frac{5}{6L_{\infty}}\log a+O_I(1).
                         \label{eq:heightoneside}
\end{equation}
If \(|\sin\phase(a)|\ge\sigma\) for some fixed \(0<\sigma\le1\), then
\begin{equation}
 r=c_\infty a-\frac{K_0}{L_{\infty}}a^{1/3}
                   -\frac{5}{6L_{\infty}}\log a+O_{I,\sigma}(1).
                          \label{eq:forcedheight}
\end{equation}
In this case \(T=\pi a\) satisfies \eqref{eq:intrinsicray} with
\(R=r/c_\infty\). If \(\sigma>1/2\), then for all sufficiently
large \(a\) every such solution is the double zero of
Theorem~\ref{thm:main}\,\textup{(i)} in the rectangle
\(\mathcal B_j\) with \(j=\lfloor2r\rfloor\).
\end{proposition}

{\it Proof.}
Put \(D=\ampl P\) in \eqref{eq:G}. At a solution of \(F=F_r=0\),
\(F/B\) and its \(r\)-derivative vanish. Substituting the first equation
into the second gives
\begin{align*}
 D\sin(2\pi r)&=-\widetilde E,\\
 2\pi D\cos(2\pi r)&=-\partial_r\widetilde E+
                              (\partial_r\log D)\widetilde E .
\end{align*}
Lemma~\ref{lem:gauss} gives \(D>0\) and bounded
\(\partial_r\log D\) for large \(a\) and \(c\in I\).
By Lemma~\ref{lem:saddle} the right sides are \(O_I(H_0)\).
Squaring and adding, after dividing the second equation by \(2\pi\),
gives \(D\le C_I H_0\). If \(|\sin\phase(a)|\ge\sigma\), then
\eqref{eq:E} gives \(D\ge|\widetilde E|\ge\sigma H_0/2\) for large
\(a\). In this case the first equation also implies
\(|\sin(2\pi r)|\ge\sigma/(2C_I)\). Taking logarithms with
\eqref{eq:A} and \eqref{eq:H} gives
\[
 a\Phi(c)\le -K_0 a^{1/3}-\tfrac56\log a+O_I(1),
\]
with equality up to \(O_{I,\sigma}(1)\) under the additional
hypothesis.

The unique positive root of \(\Phi\) is \(c_\infty\), with
\(L_\infty=\Phi'(c_\infty)>0\) by Section~\ref{sec:theorem}.
The inverse near this root is \(c_\infty+x/L_\infty+O(x^2)\).
The upper bound for \(\Phi(c)\) excludes \(c\) a fixed distance
above \(c_\infty\) in \(I\), and \(c\) a fixed distance below
already satisfies \eqref{eq:heightoneside}. Near the root apply
the increasing inverse to the upper bound for \(\Phi(c)\).
The quadratic error is \(O(a^{-1/3})\) after multiplication by \(a\),
giving \eqref{eq:heightoneside}.
The two-sided bound forces \(c\to c_\infty\) and gives
\eqref{eq:forcedheight} by the same inverse. Since \(R=a+O(a^{1/3})\)
in this case, replacing \(a\) by \(R\) in the cube root and logarithm
changes their sum by \(O(a^{-1/3})\). Solving for \(\pi a\) gives
\eqref{eq:intrinsicray}.

Under the phase-sine bound, we can divide the two identities to get
\[
 2\pi\cot(2\pi r)=\frac{\partial_r\widetilde E}{\widetilde E}
                      -\partial_r\log D
                  =-L_0(c)+O_{I,\sigma}(a^{-1}).
\]
Write \(j=\lfloor2r\rfloor\) and \(u=r-j/2\), so \(0<u<1/2\).
Since \(c=c_\infty+O(a^{-2/3})\) by \eqref{eq:forcedheight},
\eqref{eq:ustar} gives \(u=u_\infty+O(a^{-2/3})\). In particular,
\(0.20<u<0.36\) and \(X_j=j/(2c_\infty)=a+O(a^{1/3})\).

To locate the solution in \(\mathcal B_j\) when \(\sigma\ge1/2\),
take logarithms in \(D\sin(2\pi u)=|\widetilde E|\).
By \eqref{eq:A}, \eqref{eq:H}, and \eqref{eq:E}, using
\(a\Phi(c)=L_\infty(r-c_\infty a)+O(a^{-1/3})\), this gives
\[
 \gamma\bigl(a-a_c(j)\bigr)
   =L_{\infty}u+\log\frac{A_0(c_\infty)\sin(2\pi u)}
                    {C_0|\sin\phase(a)|}+o(1).
\]
Here \(a^{1/3}-X_j^{1/3}=O(a^{-1/3})\) and
\(\log a-\log X_j=O(a^{-2/3})\), which allows us to use \(a_c(j)\)
from \eqref{eq:box}. The bounds following \eqref{eq:Jvalues}
give absolute value less than \(7\) on the right, while \(\gamma>22\).
Thus \(|a-a_c(j)|<1\). Since \(\widetilde E\) has the sign of
\(\sin\phase(a)\) for large \(a\), the first equation gives
\((-1)^j\sin\phase(a)\le-\sigma\). For \(\sigma>1/2\), the
strict margin \(\sigma-1/2\) absorbs the phase change
\(\phase(a)-\phase(X_j)=O(a^{-1/3})\). Hence \(j\) satisfies
the sign condition in Theorem~\ref{thm:main}\,\textup{(i)}, and
uniqueness in \(\mathcal B_j\) gives the identification. \sq

\smallskip\noindent\textbf{Offsets and parity.}\enspace
Near a zero of \(\sin\phase(a)\), the leading estimate for the
remainder may give no sign. We use its \(r\)-derivative to bound
the Gaussian amplitude from below and determine when the offset
tends to \(u_\infty\). Put
\begin{align}
 r_0(a)&=c_\infty a-\frac{K_0}{L_{\infty}}a^{1/3}
                 -\frac{13}{6L_{\infty}}\log a,\nonumber\\
 S(a,r)&=\widetilde E(a,r)/H_0(a),\ \ 
 S_0(a)=S(a,r_0(a)). \label{eq:referencesign}
\end{align}
Write \(M=\ampl P/H_0\) for the Gaussian amplitude in \(F/(BH_0)\).
The curve \(r=r_0(a)\) makes \(M\) of order \(a^{-4/3}\) by
\eqref{eq:A} and \eqref{eq:H}. By \eqref{eq:realremder}, this is
the size of \(|S_r|\) on that curve when \(|\sin\phase(a)|<1/4\).

\begin{corollary}\label{cor:twoprogressions}
Let \(a\to\infty\) along a sequence of solutions of \(F=F_r=0\)
with \(r/a\) in a fixed compact interval \(I\subset(0,\infty)\).
Then
\begin{equation}\label{eq:heightallphases}
 r=c_\infty a-\frac{K_0}{L_{\infty}}a^{1/3}+O_I(\log a),\ \ 
 \frac{\pi a}{r}\to\frac{\pi}{c_\infty}.
\end{equation}
The following three assertions are equivalent along the same sequence.
\begin{enumerate}
\item The distance of \(r\) from \(u_\infty+\tfrac12\BZ\) tends to zero.
\item \(r-r_0(a)\to+\infty\).
\item \(a^{4/3}|S_0(a)|\to\infty\).
\end{enumerate}
When these hold, \(j=\lfloor 2r\rfloor\) satisfies, eventually,
\begin{equation}\label{eq:parityfroma}
       (-1)^j=-\operatorname{sgn} S_0(a).
\end{equation}
In particular, with \(m=\lfloor j/2\rfloor\), along any infinite
subsequence with \(S_0(a)<0\) we have \(j=2m\) eventually and
\(r-m\to u_\infty\). Along any infinite subsequence with \(S_0(a)>0\)
we have \(j=2m+1\) eventually and \(r-m-\tfrac12\to u_\infty\).
\end{corollary}

{\it Proof.}
Put \(l=\partial_r\log M\) for large \(a\), when \(M>0\).
For \(c\in I\), \eqref{eq:G}--\eqref{eq:Ad} give
\(l=L_0(c)+O_I(a^{-1})\). At a solution of \(F=F_r=0\),
\begin{align}
 M\sin(2\pi r)&=-S(a,r),\nonumber\\
 M\{l\sin(2\pi r)+2\pi\cos(2\pi r)\}
       &=-\partial_r S(a,r). \label{eq:bothremainder}
\end{align}
To compute \(S_r\) uniformly for real \(c\ge0\), write
\(d(t)=2e^{-t}/(1+e^{-t})^2\) in \eqref{eq:Q}, so \(d_m=d(c+m/a)\).
The sum of the derivatives satisfies
\[
 \sum_{m\ge0}\partial_r d_m
 =\frac1a\sum_{m\ge0}d'(c+m/a)=-d(c)+O(a^{-1}).
\]
The integral comparison has error at most
\(a^{-1}\int_0^\infty |d''(t)|\dif t\), uniformly in \(c\ge0\).
Put \(\sigma(c)=2\tanh(c/2)\), so that \(\sigma'(c)=2d(c)\).
Expanding the logarithmic derivative of \(Q\) on \(|y|\le1\),
using \(\cosh(2y/\sqrt a)-1=2y^2/a+O(|y|^4/a^2)\), gives
\[
 \partial_r(V_a/y)
 =\frac{\sigma'(c)}{a}y^2+O(a^{-1}|y|^4+a^{-2}|y|^2).
\]
In the differentiated saddle integral, \(y^2\) supplies
\(e^{\ii\pi/3}t_0^2\) at \(s=1\). Replacing \(s^2\) by \(1\) in
the central range incurs \(O(v^{-1/2})\) relative to the absolute
saddle bound, since \(|s^2-1|\le C|s-1|\) there. The two amplitude
errors contribute \(O(a^{-1}t_0^4+a^{-2}t_0^2)\) after division by
\(H_0\), by the same Gaussian bounds as in \eqref{eq:saddleterm}.
Thus for \(\kappa=(b/\pi)^{2/3}\),
\begin{equation}\label{eq:realremder}
 \partial_r S=\kappa a^{-4/3}\sigma'(c)
       \sin(\phase(a)+\pi/3)+O(a^{-3/2}),\ \  c\ge0.
\end{equation}
For \(|\sin\phase(a)|\ge1/4\), \eqref{eq:E} gives \(|S|\ge1/8\)
for large \(a\). Otherwise the angle-addition formula gives
\(|\sin(\phase(a)+\pi/3)|>1/2\). Since
\(\sigma'(c)=1/\cosh^2(c/2)\) has a positive minimum on \(I\),
\eqref{eq:realremder} gives \(|S_r|\ge d_Ia^{-4/3}\) for some
\(d_I>0\). The respective equations in \eqref{eq:bothremainder}
give a lower bound for \(M\), and the proof of
Proposition~\ref{prop:forcedheight} gives the upper bound. Thus
for some \(C_I>0\),
\[
       C_I^{-1}a^{-4/3}\le M\le C_I .
\]
Equations \eqref{eq:A} and \eqref{eq:H} give
\[
 \log M=a\Phi(c)+K_0a^{1/3}+\tfrac56\log a+
                   \log(A_0(c)/C_0)+O_I(a^{-1}).
\]
It follows that \(\Phi(c)=-K_0a^{-2/3}+O_I(a^{-1}\log a)\).
By compactness, \(c\) tends to the unique positive root \(c_\infty\).
Inversion at that root proves \eqref{eq:heightallphases}.
In particular \(a(c-c_\infty)^2=O_I(a^{-1/3})\). With
\(v=r-r_0(a)\), the expansion of \(a\Phi(c)\) therefore gives
\begin{equation}\label{eq:deepheight}
 \log(a^{4/3}M)=L_{\infty}v+\log(A_0(c_\infty)/C_0)+o_I(1).
\end{equation}
Hence \(v\) is bounded below. Also \eqref{eq:realremder} gives
\[
       |S(a,r)-S_0(a)|\le C_I a^{-4/3}|v|.
\]

If \(v\to+\infty\), then \(a^{4/3}M\to\infty\).
By the second equation of \eqref{eq:bothremainder} and \(l\to L_\infty\),
\(L_{\infty}\sin(2\pi r)+2\pi\cos(2\pi r)\to0\).
The zeros of this sinusoid are \(u_\infty+\tfrac12\BZ\) by
\eqref{eq:ustar}, proving (1). Since \(0<u_\infty<1/2\),
\(|\sin(2\pi r)|\) is bounded below and the first equation of
\eqref{eq:bothremainder} gives \(|S(a,r)|\ge C^{-1}M\) for
some \(C>0\). By \eqref{eq:deepheight}, \(a^{-4/3}|v|=o(M)\).
Thus \(S_0(a)\) has the sign of \(S(a,r)\) eventually and
\(a^{4/3}|S_0(a)|\to\infty\). The first equation of
\eqref{eq:bothremainder} now gives \eqref{eq:parityfroma}.

If \(v\) fails to tend to \(+\infty\), it is bounded on a subsequence.
There \(M=O(a^{-4/3})\) by \eqref{eq:deepheight}, so the first
equation of \eqref{eq:bothremainder} gives \(S(a,r)=O(a^{-4/3})\).
The bound on \(S(a,r)-S_0(a)\) gives \(S_0(a)=O(a^{-4/3})\), which
rules out (3). By \eqref{eq:E}, \(\sin\phase(a)=o(1)\), and therefore
\(|S_r|\ge d_Ia^{-4/3}\) by \eqref{eq:realremder}. The second
equation of \eqref{eq:bothremainder} and \(l\to L_\infty\) bound
the absolute value of the sinusoid away from zero on the same
subsequence. Hence (1) fails as well. \sq

\smallskip
\noindent\textbf{The derivative of the remainder in \(a\).}\enspace
To determine its sign near a zero of the leading sine, we
differentiate the saddle integral with \(r\) fixed. Uniformly
for \(r/a\) in any fixed compact subinterval of \((0,\infty)\),
\begin{equation}\label{eq:referencephasederivative}
 S_a(a,r)=\phase'(a)\{\cos\phase(a)+O(a^{-1/6})\}.
\end{equation}
Let \(I_1(a,r)\) be the complex integral of the first dual
Gaussian on the tilted segment with the normalized prefactor
\(4/(\pi aH_0(a))\). By \eqref{eq:saddleterm},
\(I_1(a,r)=e^{\ii\phase(a)}+O(a^{-1/6})\).
The other terms in the imaginary part are exponentially small
on this scale, also after one \(a\)-derivative.
The product estimates in the proof of Lemma~\ref{lem:saddle}
give \(\partial_a(V_a(y)/y)=O(|y|^2/a)\) on \(|y|\le1\)
with \(r\) fixed. After normalization, this term and the derivative
of \(1/a\) contribute \(O(a^{-1})\).

Differentiation of the Fourier factor on the fixed segment
inserts \(\ii\pi y/\sqrt a\). With \(y=e^{\ii\pi/6}t_0s\), replacing
this factor by its value at \(s=1\) incurs an error
\(O(a^{-1/2}t_0v^{-1/2})=O(a^{-5/6})\) after normalization.
Indeed \(|s-1|\) gives the extra factor \(O(v^{-1/2})\) upon
integration against the Gaussian bound in \eqref{eq:saddleterm}.
The remaining factors from the Fourier exponential and \(H_0\)
are
\[
 \frac{\ii\pi e^{\ii\pi/6}t_0}{\sqrt a}
       =-\frac{K_0}{3}a^{-2/3}+\ii\phase'(a),\ \ 
 \frac{H_0'(a)}{H_0(a)}=-\frac{K_0}{3}a^{-2/3}-\frac4{3a}.
\]
The real terms of order \(a^{-2/3}\) cancel upon differentiating
the quotient by \(H_0\). Taking the imaginary part of
\(\ii\phase'(a) I_1(a,r)+O(a^{-5/6})\) gives
\eqref{eq:referencephasederivative}.

\smallskip\noindent\textbf{Bounds for \(r/a\).}\enspace
To apply \eqref{eq:heightallphases} to all multiple zeros with \(r\ge1/2\)
as \(a\to\infty\), we exclude the ranges \(r/a\le1\) and \(r/a\ge6\).

\begin{proposition}\label{prop:unrestrictedray}
There is an \(a_0>0\) such that every solution of \(F=F_r=0\)
with \(a\ge a_0\) and \(r\ge1/2\) satisfies \(1<r/a<6\).
Consequently \eqref{eq:heightallphases} holds at all these
solutions as \(a\to\infty\), with an absolute constant in its
error. In particular every fixed interval containing \(c_\infty\)
in its interior contains \(r/a\) eventually.
\end{proposition}

{\it Proof.}
Write \(\omega=2\pi\). Eliminating the sine and cosine from
\eqref{eq:bothremainder} gives the exact identity
\begin{equation}\label{eq:sigamplitudebound}
 M^2=S^2+(S_r-lS)^2/\omega^2
\end{equation}
at every solution of \(F=F_r=0\).
For sufficiently large \(a\) and \(r\ge1/2\), the product formula
\eqref{eq:Aexact} gives the following uniform bounds:
\begin{align}
 \log M={}&a\Phi(c)+K_0a^{1/3}+\tfrac56\log a+c/2
        +O(1+|\log(1-e^{-2c})|),\notag\\
 |l|\le{}&C(1+c+|\log(1-e^{-2c})|) .             
\label{eq:sigendproduct}
\end{align}
For the first bound, compare the logarithmic sum of each product
with \(a\) times its integral. Monotonicity bounds the error for
\(\log(1-e^{-2c-n/a})\) by \(|\log(1-e^{-2c})|\), and the error
for \(\log(1+e^{-c-n/a})\) by \(\log 2\). The integrals give the
dilogarithms in \(\Phi\), and Lemma~\ref{lem:gauss} gives the
estimate for \((q;q)_\infty\) and the uniform bounds for \(P-1\)
and \(P_r\). For the second bound the derivative of
\(-\log(U^2;q)_\infty\) is bounded in absolute value by
\[
 \frac{2}{a}\sum_{n\ge0}\frac{1}{e^{2c+n/a}-1}
 \le \frac{2}{a(e^{2c}-1)}-2\log(1-e^{-2c}).
\]
The first term is at most \(1/r\). The other logarithmic derivatives
in \eqref{eq:Aexact} contribute \(O(1+c)\) by the geometric sum
for the product with \(U=-e^{-c}\) and the explicit exponential.
This proves \eqref{eq:sigendproduct}.

For \(1/(2a)\le c\le1\), \(|\log(1-e^{-2c})|=O(\log a)\).
Since the continuous extension of \(\Phi\) is negative on \([0,1]\), 
\eqref{eq:sigendproduct} gives
\(M(1+|l|)\le e^{-\eta_1 a}\) for some \(\eta_1>0\) and large \(a\).
By \eqref{eq:bothremainder}, both \(|S|\) and \(|S_r|\) would
then be exponentially small at a solution of \(F=F_r=0\). The alternatives
following \eqref{eq:realremder} give \(|S|\ge1/8\) or
\(|S_r|\ge d\,a^{-4/3}\) with \(d>0\) uniform on \([0,1]\).
This excludes \(c\le1\) when \(r\ge1/2\).

For \(c\ge6\), \(\Phi(c)>0\) and \(\Phi(c)/c^2\to1/2\), so
\(\Phi(c)\ge\eta_2(1+c^2)\) for some \(\eta_2>0\).
By \eqref{eq:sigendproduct}, \(M\) grows exponentially in
\(a(1+c^2)\) on this range. The bound for \(|S|+|S_r|\) from
Lemma~\ref{lem:saddle} and the estimate \(|l|\le C(1+c)\) give
\(M\le C(1+c)\) by \eqref{eq:sigamplitudebound}. Thus \(c<6\)
for large \(a\). Apply Corollary~\ref{cor:twoprogressions} with
\(I=[1,6]\). \sq

\subsection{Large real parts and bounded \texorpdfstring{\(a\)}
{a}}
\label{sec:intr-positive}

To apply the large-\(a\) estimates to multiple zeros of large
index, we first rule out \(r\to\infty\) with \(a\) bounded. We
use the Gaussian factorization to compare the normalized integral
and its \(r\)-derivative with those of \(\sin(2\pi r)\). The same
comparison locates the simple zeros for small \(a\).

\begin{lemma}\label{lem:intr-compacta}
For every \(A_1>0\) there is \(R_1(A_1)<\infty\) such that
\(F=F_r=0\) has no solution with \(r\ge R_1(A_1)\) and
\(0<a\le A_1\). Along any sequence of solutions of \(F=F_r=0\)
with \(r\to+\infty\), we have \(a\to\infty\) and
\(\pi a/r\to\pi/c_\infty\).

For all sufficiently small \(a>0\) the zeros of \(F(a,r)\) on
\(r\ge7/8\) consist of one simple zero for each half-integer
\(j/2\), \(j\ge2\), at distance \(O(e^{-1/(8a)})\) from \(j/2\).
The constant is uniform in \(j\).
\end{lemma}

{\it Proof.}
Put \(p=e^{-4\pi^2a}\), \(Q_0=\sqrt p\), and \(t=\pi a\).
Write \(I(a,k)\) for the Gaussian integral \(I(k)\) of
Lemma~\ref{lem:gauss}, with its dependence on \(a\) explicit. 
By the proof of Lemma~\ref{lem:gauss}, for every
\(a>0\) the function
\[
 h_a(k)=\frac{I(a,k)}
 {\sqrt{\pi a}\,q^{-k(k+1)/2}
 (q^k;q)_\infty/(q^{2k};q)_\infty}
\]
extends to an entire, antiperiodic function of \(k\) with real
coefficients in its series in \(e^{\pi\ii(2n+1)k}\).
On the line \(k=r+\ii\pi a\), the same Fourier expansion gives
\begin{equation}\label{eq:intr-Xi}
 h_a(r+\ii t)=2\ii e^{-\pi^2a-\pi\ii r}\Xi_p(r),\ \ 
 \Xi_p(r)=\sum_{n\ge0}c_n p^{n/2}\sin(2\pi(n+1)r).
\end{equation}
On the real axis, \eqref{eq:jump} and the triple product give
\begin{equation}\label{eq:intr-boundary}
 \Im h_a(x)=\sin(\pi x) J_p(x)\vartheta_3(x;p),\ \ 
 J_p(x)=\prod_{n\ge1}\frac{|1-p^n e^{2\pi\ii x}|^2}{(1-p^n)^2}
 \ge1 .
\end{equation}
Our period-one convention is
\(\vartheta_3(z;v)=\sum_{n\in\mathbb Z}v^{n^2}e^{2\pi\ii nz}\).
For \(\vartheta_2\), replace \(n\) by \(n+1/2\) in this sum.

\smallskip\noindent{\bf The lower bound for 
\mathversion{bold}{\(P\)}.}\enspace
We obtain a lower bound for \(P\) on \(\Im k=t\) from the
known imaginary part of \(h_a\) on the real axis. The theta
factor cancels the varying phase on \(\Im k=t\) and lets us use
the minimum principle. Let \(V(x,y)\) be the imaginary part of
\[
            h_a(x+\ii y)/\vartheta_3(x+\ii y;Q_0)
\]
on \(0\le x\le1,\ 0\le y\le t\).
By the triple product, \(\vartheta_3(z;Q_0)\) has just one zero on
this rectangle, a simple zero at \(1/2+\ii t\).
The numerator vanishes there by \eqref{eq:intr-Xi}, so the quotient
extends holomorphically across it. On \(x=0,1\) the quotient is
real because the Fourier coefficients are real. On \(y=t\) it
is purely imaginary by \eqref{eq:intr-Xi} and the identity
\[
 \vartheta_3(x+\ii t;Q_0)
   =Q_0^{-1/4}e^{-\pi\ii x}\vartheta_2(x;Q_0).
\]
Thus \(V=0\) on the vertical sides. The real part of the quotient
vanishes along the top, so the Cauchy--Riemann equations give
\(V_y=0\) there. On the bottom edge \eqref{eq:intr-boundary} gives
\(V(x,0)\ge\sin(\pi x)/\sqrt2\). Indeed, in the Poisson sums for
\(\vartheta_3(x;p)\) and \(\vartheta_3(x;Q_0)\) the exponents are
\(-(x-n)^2/(4a)\) and \(-(x-n)^2/(2a)\). Their prefactors have
ratio \(1/\sqrt2\).

Compare \(V\) with the harmonic function
\(\sin(\pi x)\cosh(\pi(t-y))/(\sqrt2\cosh(\pi t))\).
Even reflection of their difference across the top and the minimum
principle give \(V(x,t)\ge\sin(\pi x)/(\sqrt2\cosh(\pi^2a))\).
By the product for \(\vartheta_2\),
\[
 \frac{\vartheta_2(x;Q_0)}{\cos(\pi x)}
   =2Q_0^{1/4}(p;p)_\infty
       \prod_{n\ge1}|1+p^n e^{2\pi\ii x}|^2
   \ge 2Q_0^{1/4}(p;p)_\infty^3 .
\]
By \eqref{eq:sine}, \(\Xi_p(r)=\sin(2\pi r)P(a,r)\).
Using \eqref{eq:intr-Xi} and the top-edge theta identity gives
\[
 P(a,r)=\frac{e^{\pi^2a}Q_0^{-1/4}}4
       \frac{V(r,t)}{\sin(\pi r)}
       \frac{\vartheta_2(r;Q_0)}{\cos(\pi r)} .
\]
For \(0<r<1\) both quotients are positive, with the continuous
extension at \(r=1/2\). Substituting the lower bounds and
using periodicity gives the first inequality below for every
real \(r\).
\begin{equation}\label{eq:intr-positiveP}
 P(a,r)=\frac{\Xi_p(r)}{\sin(2\pi r)}
 \ \ge\ \frac{e^{\pi^2a}(p;p)_\infty^3}
                {2\sqrt2\cosh(\pi^2a)}
 \ \ge\ \frac1{2\sqrt2}e^{-1/(8a)} .
\end{equation}
At a half-integer the quotient denotes its continuous extension.
For the last inequality, the decreasing function
\(-\log(1-e^{-4\pi^2 a t})\) has integral \(1/(24a)\) on
\(0<t<\infty\), which bounds its sum at the positive integers.
In particular, the real zeros of \(\Xi_p\) are the half-integers,
each simple.

\smallskip\noindent{\bf The derivative of 
\mathversion{bold}{\(P\)}.}\enspace
To bound \(P_r\), write the recurrence \eqref{eq:fourier} using
\(\Theta(z;v)=\sum_{l\in\mathbb Z}(-1)^lv^{l(l-1)/2}z^l\),
\[
 c_n+p^nc_{n-1}=b_n,\ \  c_{-1}=0,\ \ 
 b_n=-p^{(n+1)^2}\Theta(p^{-(2n+1)};p^3)/(p;p)_\infty^3 .
\]
The triple product gives \(\Theta(p;p^3)=(p;p)_\infty\).
Using \(\Theta(v^{-1}z;v)=-zv^{-1}\Theta(z;v)\) and
\(\Theta(z^{-1};v)=-z^{-1}\Theta(z;v)\), we obtain
\[
 b_0=c_0=(p;p)_\infty^{-2},\  b_1=0,\ 
 b_2=-p^2c_0,\  b_{n+3}=p^{2n+4}b_n .
\]
Thus \(|b_n|\le c_0\) and \(|c_n|\le(n+1)c_0\). The quotient
\(\sin((n+1)v)/\sin v\) is a sum of \(n+1\) exponentials with
frequencies of absolute value at most \(n\). We may therefore
differentiate the quotient series for \(P(a,r)\) term by term.
Summing the bounds with weights \(p^{n/2}\) gives, for \(0<a\le A_1\),
\begin{equation}\label{eq:intr-upperP}
 |P(a,r)|+|\partial_r P(a,r)|
 \ll_{A_1}(1+a^{-4}) e^{1/(12a)} .
\end{equation}

For \(r\ge7/8\), the Gaussian amplitude in \eqref{eq:Aexact}
satisfies
\[
 \mathcal A(a,r)\gg_{A_1}\sqrt a\,e^{r(r+1)/(2a)},\ \ 
 |(\log\mathcal A)_r|\ll_{A_1}(1+r)/a.
\]
Indeed \(U=-e^{-r/a}\) stays in \([-e^{-7/(8A_1)},0)\), so
the numerator product \((U;q)_\infty\) is at least one and the
denominator products are at most one. The logarithmic derivative
bounds follow by summing the corresponding geometric series.

In the integral for \(\widetilde E\), the normalized weight
in \eqref{eq:fullweight} depends on \(r\) only through
\[
 Q(y)=\prod_{n\ge0}
 \{1+d_n(\cosh(2y/\sqrt a)-1)\}^{-1},
\]
where \(v_n=e^{-(r+n)/a}\) and \(d_n=2v_n/(1+v_n)^2\).
Here \(0<Q\le1\), \(\sum d_n\ll_{A_1}e^{-r/a}\), and
\(|\partial_r d_n|\le d_n/a\).
Hence \(|Q_r|\ll_{A_1}a^{-1}e^{-r/a+2y/\sqrt a}\).
The periodic factor \(J_p(2\sqrt a\,y)\) is bounded by
\((p;p)_\infty^{-4}\le e^{1/(6a)}\), since \(1+p^n\le(1-p^n)^{-1}\).
The theta difference \(K_5(y)-e^{-y^2}\) is bounded by
\(C e^{-4y^2}\) for \(y\ge0\), by the defining series for 
large \(y\) and \eqref{eq:poisson} for small \(y\). 
The remaining elementary factors
are bounded by \(C a^{-1/2}\exp(2y^2+y/\sqrt a)\).
Completing the square with
\(-2y^2+y/\sqrt a\) and \(-2y^2+3y/\sqrt a\), respectively, gives
\[
 |\widetilde E|\ll_{A_1}a^{-1/2}e^{7/(24a)},\ \ 
 |\widetilde E_r|\ll_{A_1}a^{-3/2}e^{(31/24-r)/a}.
\]

Put \(D(a,r)=\ampl(a,r)P(a,r)>0\), \(W=\widetilde E/D\),
and \(\omega=2\pi\), so \(F/(BD)=\sin(\omega r)+W\).
Write \(b_r=r(r+1)/2\).
The bounds for \(P\) and \(P_r\), applied to
\(W_r=\widetilde E_r/D-W(\log D)_r\), give
\[
 |W|+|W_r|\ll_{A_1}(1+r)(1+a^{-8})
 \left(e^{(5/8-b_r)/a}+e^{(17/12-r-b_r)/a}\right).
\]
In the term containing \((\partial_r P)/P^2\), the exponents
add to \(7/24+1/12+2/8=5/8\). In the bound for
\(\widetilde E_r/D\) they give \(31/24+1/8=17/12\).
The right side tends to zero as \(r\to+\infty\), uniformly for
\(0<a\le A_1\).
At a solution of \(F=F_r=0\), \(\sin(\omega r)=-W\) and
\(\cos(\omega r)=-W_r/\omega\), so \(W^2+(W_r/\omega)^2=1\).
The uniform limit excludes this equality for large \(r\).
Along any sequence of such points with \(r\to\infty\) we thus
have \(a\to\infty\). Proposition~\ref{prop:unrestrictedray}
puts \(r/a\) in \([1,6]\), and \eqref{eq:heightallphases}
gives the asserted limit.

For \(r\ge7/8\), both \(b_r-5/8\) and \(b_r+r-17/12\)
are strictly larger than \(1/8\), uniformly. Thus the same bound
gives \(|W|+|W_r|\ll e^{-1/(8a)}\) as \(a\downarrow0\), uniformly
on this half-line. The extra positive margin absorbs the polynomial
in \(1/a\), and the quadratic in \(r\) absorbs \(1+r\).
On \([j/2-1/8,j/2+1/8]\) the sine derivative has one sign and
absolute value at least \(\omega/\sqrt2\). The full normalized
integral therefore has one simple zero there, by monotonicity and
the opposite signs at the two ends. The mean value theorem gives
the displacement \(O(e^{-1/(8a)})\). On the complementary intervals 
the sine has
absolute value at least \(1/\sqrt2\), giving the exclusion there. \sq

\subsection{Offsets of terminal double zeros}
\label{sec:terminal-offsets}
The bounds in \eqref{eq:box} concern the double zeros for which
the leading sine is bounded away from zero. To treat a normal
first meeting at an arbitrary sufficiently large index, we use
the sign \(F_a/F_{rr}>0\) together with the differentiated
estimates for \(S\).

\begin{proposition}\label{prop:terminal-offsets}
Along any sequence of double zeros with \(r\to+\infty\) and
\(F_a/F_{rr}>0\), every limit of \(u=r-\lfloor2r\rfloor/2\)
belongs to \([u_c,u_\infty]\), where
\[
 u_c=\frac1\pi\arctan\frac{L_\infty}{2\pi}
       =0.2066538\ldots
\]
and \(u_\infty\) is given by \eqref{eq:ustar}. In particular, every
such zero of sufficiently large index has \(0.20<u<0.36\).
\end{proposition}

{\it Proof.}
By Lemma~\ref{lem:intr-compacta}, \(a\to\infty\) and
\(r/a\to c_\infty\). Write \(j=\lfloor2r\rfloor\),
\(\omega=2\pi\), and \(\varepsilon=(-1)^j\). Put
\[
 f=\frac{F}{BH_0}=S+\varepsilon M\sin(\omega u),\ \ 
 Q_1(u)=L_\infty\sin(\omega u)+\omega\cos(\omega u).
\]
At a double zero the ratio \(f_a/f_{rr}\) equals \(F_a/F_{rr}\),
since the terms obtained by differentiating the normalizing
factor multiply \(F\) or \(F_r\). Take a subsequence on which
\(u\to u_0\). If \(a^{4/3}M\) is unbounded there, pass to a
subsequence where it tends to infinity. By \eqref{eq:bothremainder},
\eqref{eq:realremder}, and \(M_r/M=L_\infty+o(1)\), division of
\(f_r=0\) by \(\varepsilon M\) gives \(Q_1(u_0)=0\).
The only such zero in \([0,1/2]\) is \(u_\infty\).

Otherwise take a subsequence with \(a^{4/3}M\to b_1\) finite.
The lower bound in the proof of Corollary~\ref{cor:twoprogressions}
gives \(b_1>0\). Now \(f=0\) yields \(S=O(a^{-4/3})\), so
\eqref{eq:E} gives \(\sin\phase(a)=o(1)\).
After taking a further subsequence we may fix
\(s=\operatorname{sgn}\cos\phase(a)\) and \(\varepsilon\).
By \eqref{eq:referencephasederivative},
\(sS_a=(\sqrt3K_0/3+o(1))a^{-2/3}\). Also, \eqref{eq:realremder}
gives
\[
 sS_r=(d+o(1))a^{-4/3},\ \ 
 d=(b/\pi)^{2/3}\sigma'(c_\infty)\sin(\pi/3)>0.
\]
Here \(M_a=O(M)\) by \eqref{eq:Ad} and \eqref{eq:H}, so
\(s f_a>0\) for large \(a\). The equation \(f_r=0\) therefore
gives \(d+s\varepsilon b_1 Q_1(u_0)=0\). The bound
\(S_{rr}=O(a^{-2})\) from \eqref{eq:Ed} and the Gaussian
derivative estimates give
\[
 \lim a^{4/3}s f_{rr}=s\varepsilon b_1 Q_2(u_0),\ \ 
 Q_2(u)=(L_\infty^2-\omega^2)\sin(\omega u)
                          +2L_\infty\omega\cos(\omega u).
\]
Since \(s f_a>0\) and \(f_a/f_{rr}>0\), the limit is nonnegative.
Substituting \(s\varepsilon b_1=-d/Q_1(u_0)\) gives
\(Q_1(u_0)Q_2(u_0)\le0\).
On \([0,1/2]\), \(Q_1\) changes from positive to negative
at \(u_\infty\) and \(Q_2\) does so at \(u_c\).
Thus \(u_c\le u_0\le u_\infty\). Both bounds are strictly
inside \((0.20,0.36)\), which proves the assertion. \sq

\section{From classical zeros to double zeros}
To initialize continuation from either end, we construct the local
branches near a simple classical zero and a double zero. 
At the classical end
we compute the first displacement as \(1/a\) increases from zero.
At a double zero with \(F_aF_{rr}\ne0\), we determine whether the
two nearby zeros leave the line as \(a\) increases or decreases.

\smallskip
\subsection{Expansion at classical zeros}
Put \(h=1/a\) and \(D(s)=L(s,\chi_5)\). The expansion of
\(\mathcal L_h(k)\) in \eqref{eq:normal} as \(h\downarrow0\)
gives the starting position and derivative of the zero issuing
from a simple classical zero.

\begin{proposition}\label{prop:germ}
Let \(D(s^\circ)=0\), \(D'(s^\circ)\ne0\), \(\Im s^\circ>0\), and
\(k^\circ=(s^\circ-1)/2\). There exist a disk about \(k^\circ\) and
\(h^\circ>0\) such that, for each \(0<h<h^\circ\), the function
\(\IZ(1/h,\cdot)\) has exactly one zero \(k(h)\) in the disk.
This zero is simple and depends real-analytically on \(h\)
for \(0<h<h^\circ\). As \(h\downarrow0\),
\begin{align}
 k(h)&=k^\circ+v(k^\circ)h+O(h^2),\nonumber\\
 v(k^\circ)&=\frac{1}{2D'(s^\circ)}
 \left\{\frac{k^\circ(k^\circ-1)}{12}D(s^\circ-2)
       -\frac{k^\circ s^\circ}{6}D(s^\circ+2)\right\}.
                    \label{eq:velocity}
\end{align}
\end{proposition}

{\it Proof.}
With the normalization \eqref{eq:normal} and \(s=2k+1\), the
expansion needed to count zeros near \(k^\circ\) and find their
displacement is
\begin{equation}
 \mathcal L_h(k)=D(s)+h\left\{\frac{ks}{6}D(s+2)
                  -\frac{k(k-1)}{12}D(s-2)\right\}+O(h^2).
             \label{eq:largea}
\end{equation}
We prove it uniformly for \(k\) in any compact set
\(K\subset\{\Im k>0\}\). Set \(x=y/\sqrt h\), \(z=2\sqrt h\,y\),
\(X=e^{-z}=q^{2x}\), and \(p=e^{-4\pi^2/h}\). To separate the
oscillating factor of the weight from the factor we expand,
use \(P_a\) and \(J_p\) from the proof of Lemma~\ref{lem:saddle}.
The definition of \(P_a\) gives
\begin{equation}
 \delta_k(x)=\frac{P_a(-2x)}{P_a(k-2x)}
          \frac{(X,q^{1-k}X;q)_\infty}{(q^kX,qX;q)_\infty}.
         \label{eq:reflectweight}
\end{equation}
Indeed, the factors \((qX;q)_\infty\) and
\((q^{1-k}X;q)_\infty\) cancel on expanding \(P_a\). The Jacobi
formula \eqref{eq:pa} gives
\[
 \frac{P_a(-2x)}{P_a(k-2x)}=
 e^{kz+hk(1-k)/2} S_k(x)\frac{J_p(-2x)}{J_p(k-2x)},\ \ 
 S_k(x)=e^{\pi\ii k}\frac{1-e^{-4\pi\ii x}}
                       {1-e^{2\pi\ii k}e^{-4\pi\ii x}} .
\]
The product for \(J_p\) gives \(J_p(-2x)/J_p(k-2x)=1+O_K(p)\)
uniformly for real \(x\), since the imaginary parts of its
arguments stay bounded.

Consider first \(h^{1/16}\le y\le h^{-1/16}\). Here \(z/h\)
tends uniformly to infinity, so each factor in the product
quotient in \eqref{eq:reflectweight} can be expanded by the
logarithm series. The coefficient of \(e^{-mz}/m\) is \(C_k(mh)\),
where
\[
\begin{aligned}
 C_k(t)&=\frac{e^{-kt}+e^{-t}-1-e^{-(1-k)t}}{1-e^{-t}}\\
       &=-2k-\tfrac13B_3(k)t^2+O_K(t^4e^{C_Kt}).
\end{aligned}
\]
Here \(B_3(k)=k(k-1)(k-\tfrac12)\). The quotient is
\(-1-\sinh((k-\tfrac12)t)/\sinh(t/2)\), which is even in \(t\).
Taylor's formula near zero and the exponential bound for
\(t\ge1\) give the stated remainder for a constant \(C_K\).
Summing the constant and quadratic terms, and using
\(\sum_{m\ge1}m^3e^{-mz/2}=O(z^{-4})\) for the remainder,
gives the logarithm of the quotient as
\[
 2k\log(1-e^{-z})-\tfrac13 h^2B_3(k)\frac{e^{-z}}{(1-e^{-z})^2}
                   +O_K(h^4/z^4).
\]
The factor \(e^{kz}\) changes the leading logarithm to
\(2k\log(2\sinh(z/2))\). Now
\(\log(2\sinh(z/2))=\log z+z^2/24+O(z^4)\) and
\(e^{-z}/(1-e^{-z})^2=z^{-2}+O(1)\). Substituting
\(z=2\sqrt h\,y\) and exponentiating gives
\begin{multline}
 \frac{e^{kz}}{(4h)^ky^{2k}}\,
 \frac{(X,q^{1-k}X;q)_\infty}{(q^kX,qX;q)_\infty}\\
 =1+h\!\left(\frac{k}{3}y^2-
        \frac{k(k-1)(2k-1)}{24y^2}\right)
    +O_K\!\left(h^2(1+y^4+y^{-4})\right).
\label{eq:smallh}
\end{multline}

To use this expansion in the integral, we bound the tails
\(y<h^{1/16}\) and \(y>h^{-1/16}\) by the exact weight.
Choose an integer \(M>2+\max_{k\in K}|\Re k|\) and separate
the first \(M\) factors of each of the four infinite products
in \eqref{eq:smallh}. The finite numerator factors are bounded.
Each finite denominator factor has modulus at least \(c_Kh\)
for small \(h\). Indeed, \(q^{m+k}X\) has argument \(-h\Im k\)
and distance at least \(\sin(h\Im k)\) from \(1\), with
\(\inf_{k\in K}\Im k>0\). Also, \(1-q^{m+1}X\ge1-q\).
The logarithm of the remaining quotient has coefficients
\(e^{-Mmh}C_k(mh)\) of \(e^{-mz}/m\), so it is bounded in
modulus by \(C_K\sum_{m\ge1}e^{-c_Kmh}/m=O_K(1+|\log h|)\).
Thus the product quotient times \(e^{kz}\) is bounded by a
power of \(h^{-1}\) times \(e^{C_K\sqrt h\,y}\) for all \(y>0\).
The factors \(S_k\) and \(J_p(-2x)/J_p(k-2x)\) are bounded.
The Gaussian decay of \(K_5(y)\) at infinity and
\(K_5(y)=O(y^{-1}e^{-b/y^2})\) at zero by \eqref{eq:poisson}
then make the two tails smaller than every power of \(h\)
even after normalization. The same kernel bounds allow us to
extend the moments in \eqref{eq:smallh} to \(0<y<\infty\)
and bound the integrated remainder by \(O_K(h^2)\).

It remains to average the factor \(S_k(y/\sqrt h)\).
Since \(|e^{2\pi\ii k}|<1\) uniformly on \(K\), its geometric
series has absolutely summable coefficients and constant term
\(e^{\pi\ii k}\). For a nonconstant mode of index \(m\ge1\),
integrating by parts \(l\) times against \(K_5(y)y^{2k+2d}\),
\(d=-1,0,1\), gives \(O_{K,l}(h^{l/2}m^{-l})\).
All boundary terms vanish, and the derivatives are integrable,
by the Gaussian bounds and \eqref{eq:poisson}. Taking \(l=4\)
makes the nonconstant modes contribute \(O_K(h^2)\).

For the constant mode the exponential factor in \eqref{eq:normal}
cancels \(e^{\pi\ii k+hk(1-k)/2}\), and
\((a/4)^{k-1/2}\sqrt a(4h)^k=2\). The three moments in
\eqref{eq:mellin} have indices \(s,s+2,s-2\). Using
\(\Gamma((s+2)/2)/\Gamma(s/2)=s/2\) and
\(\Gamma((s-2)/2)/\Gamma(s/2)=2/(s-2)\) in the coefficients
of \eqref{eq:smallh} proves \eqref{eq:largea}.

Choose a closed disk \(B\subset\{\Im k>0\}\) about \(k^\circ\) 
so small
that \(D(2k+1)/(k-k^\circ)\) extends without zeros to \(B\).
Since \(D(2k+1)\) is bounded away from zero on \(\partial B\),
\eqref{eq:largea} and Rouch\'e's theorem give one zero of
\(\mathcal L_h\) in \(B\), counted with multiplicity. The
normalizing factors in \eqref{eq:normal} are nonzero there,
so this is a simple zero of \(\IZ(1/h,\cdot)\).
The analyticity of the integral for positive \(h\), proved in
Section~\ref{sec:integral}, gives the real-analytic branch by
the implicit function theorem. Substitution of \(k(h)\) into
\eqref{eq:largea} yields \(k(h)-k^\circ=O(h)\), since
\(|D(2k+1)|\ge c|k-k^\circ|\) on \(B\) for some \(c>0\).
Taylor expansion at \(k^\circ\), with derivative \(2D'(s^\circ)\) in
\(k\), now gives \eqref{eq:velocity}. Thus \(v(k^\circ)\) is the
right derivative at \(h=0\). \sq

\subsection{After double zeros}
At a normal first meeting \((A,R)\), the incoming zero lies
below \(\Im k=\pi a\) for every \(a>A\) by \eqref{eq:first}.
The derivatives of \(F\) at the double zero determine which
side of \(A\) has an off-line pair and how far the zeros lie
from the line.

\begin{proposition}\label{prop:fold}
Suppose \(A>0\) and that \(F=F_r=0\) and \(F_aF_{rr}\ne0\)
at \((A,R)\). In the moving coordinate
\(w=k-\ii\pi a\),
the two nearby roots, taken as an unordered pair, satisfy
\begin{align}
 w_\pm&=R\ \pm\sqrt{-C\,(a-A)}+\beta(a-A)+O(|a-A|^{3/2}),
            \label{eq:fold}\\
 C&=\frac{2F_a}{F_{rr}},\ \ 
 \beta=-\frac{F_{ra}}{F_{rr}}+\frac{F_{rrr}F_a}{3F_{rr}^2}.
          \label{eq:foldcoeff}
\end{align}
Here the derivatives are evaluated at \((A,R)\), with \(a\)
varying at fixed \(w\). For \(0<|a-A|<\epsilon\) with
\(\epsilon>0\) sufficiently small, the roots are simple.
If \(C(a-A)>0\), the zeros are adjoint to one another and
lie on opposite sides of \(\Im k=\pi a\). If \(C(a-A)<0\), 
they lie on the line.
The points of Theorem~\ref{thm:main}\,\textup{(i)} have \(C>0\).
\end{proposition}

{\it Proof.}
Extend \(F\) to \(F(a,w)=\IZ(a,w+\ii\pi a)\) near \((A,R)\).
It is holomorphic in \(w\), smooth in real \(a\), and real for
real \(w\) by \eqref{eq:integral} and \eqref{eq:adjoint}.
Choose a disk centered at \(R\) whose closure contains only
the double zero at \(a=A\). On its boundary \(|F(A,w)|\) has
a positive minimum. For \(a\) sufficiently close to \(A\),
uniform convergence on this circle gives
\(|F(a,w)-F(A,w)|<|F(A,w)|\), so the disk contains two zeros
counted with multiplicity by Rouch\'e's theorem.

To resolve the two roots, set \(a=A+\sigma t^2\) and \(w=R+tv\)
for \(\sigma=\pm1\) and \(t\ge0\). Since \(F=F_r=0\) at
\((A,R)\), Taylor's formula gives
\[
 t^{-2}F(A+\sigma t^2,R+tv)
 =\sigma F_a+\tfrac12 F_{rr}v^2+
    t\bigl(\sigma F_{ra}v+\tfrac16F_{rrr}v^3\bigr)+O(t^2).
\]
The left side extends smoothly to \(t=0\), holomorphically
in \(v\). Its two zeros at \(t=0\) are
\(v_0=\pm\sqrt{-\sigma C}\), both simple. The implicit function
theorem gives a smooth solution \(v(t)\) near each. The coefficient
of \(t\) in the equation for \(v(t)\) gives
\[
 v'(0)=-\sigma\,\frac{F_{ra}}{F_{rr}}
          -\frac{F_{rrr}}{6F_{rr}}v_0^2=\sigma\beta .
\]
Returning to \(w\) proves \eqref{eq:fold}. The two roots are
distinct for small \(t>0\) and account for the two zeros in the
disk, so both are simple. If \(v_0\) is real, uniqueness gives
\(v(t)=\overline{v(t)}\). If \(v_0\) is nonreal, conjugation
exchanges the two solutions, which remain off the real axis in
\(w\). The sign \(C>0\) at the stated terminal double zeros
follows from Theorem~\ref{thm:main}\,\textup{(i)}. \sq

At a normal first meeting the incoming zero is off the line
for \(a>A\) by \eqref{eq:first}, so \(C>0\).
For \(a>A\) close to \(A\), denote the height of the lower zero
by \(T(a)\). From \eqref{eq:fold},
\(T(a)=\pi a-\sqrt{C(a-A)}+O((a-A)^{3/2})\).
The smooth function \(t\mapsto T(A+t^2)\) has derivative
\(-\sqrt C\) at \(t=0\), so \(T(a)\) decreases strictly on a
sufficiently small interval to the right of \(A\).
There \(\pi A-T=\sqrt C\,t+O(t^2)\). Solving for \(t\) and
using \(a=A+t^2\) gives, as \(T\uparrow\pi A\),
\begin{equation}
 a=A+\frac{(\pi A-T)^2}{C}+O(|\pi A-T|^3).
           \label{eq:meetinginverse}
\end{equation}

\smallskip
\noindent\textbf{Change in height along the trajectory.}\enspace
While \(k_N(a)\) is a simple zero, implicit differentiation of
\(\IZ(a,k_N(a))=0\) gives
\begin{equation}
       \frac{\dif k}{\dif a}=-\frac{\partial_a\IZ(a,k)}
                                    {\partial_k\IZ(a,k)}.
           \label{eq:ode}
\end{equation}
Here \(\partial_a\IZ\) is taken at fixed \(k\), whereas \(F_a\)
in \eqref{eq:foldcoeff} is taken at fixed \(w=k-\ii\pi a\).
At a normal first meeting, \(\partial_k\IZ=0\) and
\(\partial_a\IZ=F_a\ne0\), so \eqref{eq:ode} is singular there.
Suppose \(k_N(a)\) has a normal first meeting at \(a_N^*\)
in the sense of \eqref{eq:first}. Integrate the imaginary part
of \eqref{eq:ode} on a compact subinterval of \((a_N^*,\infty)\)
and let its ends tend to \(a_N^*\) and \(\infty\). This gives
\begin{equation}
 \pi a_N^*-T^\circ_{N}=\int_{a_N^*}^{\infty}
         \Im\left(\frac{\partial_a\IZ}
{\partial_k\IZ}(a,k_N(a))\right)\dif a .
    \label{eq:drift}
\end{equation}
At the meeting the derivative in \eqref{eq:ode} is
\(O((a-a_N^*)^{-1/2})\) by the smooth dependence on
\(\sqrt{a-a_N^*}\) in the proof of Proposition~\ref{prop:fold}.
The improper integral converges at infinity because
\(\Im k_N(a)\to T_N^\circ\).

\subsection{Shared first meetings}\label{sec:distinct}
The simplicity and strict separation in \eqref{eq:first} bound
how many classical trajectories can reach the same point.

\begin{proposition}\label{prop:distinct}
Suppose \(p\) distinct simple classical zeros have first meetings
at the same \((A,R)\) in the sense of \eqref{eq:first}. Then
\(R+\ii\pi A\) is a zero of \(\IZ(A,\cdot)\) of multiplicity
at least \(2p\). In particular, a first meeting of multiplicity
two or three has at most one classical zero as its preimage.
\end{proposition}

{\it Proof.}
Two incoming trajectories that agree at one \(a>A\) agree in a
neighborhood of that value by uniqueness at a simple zero. The
set of agreement is also closed in \((A,\infty)\) by continuity.
Agreement anywhere would therefore force the two classical limits
to coincide. Thus at each \(a>A\) the \(p\) incoming zeros are
distinct. They lie below the line, while their \(p\) distinct
adjoints lie above it.

Choose a disk about \(R+\ii\pi A\) whose closure lies in
\(0<\Im k<2\pi A\) and isolates the common limit at \(A\).
All \(2p\) zeros lie in this disk for \(a>A\) sufficiently close
to \(A\). The integral is nonzero on the boundary at \(A\)
and varies uniformly there with \(a\), so the argument principle
gives the same count, with multiplicity, at \(A\). Hence the
common limit has multiplicity at least \(2p\). \sq

\comment{
Let us now complete the proof of Proposition~\ref{prop:k5multiplicity}
outlined in Section~1. Suppose there are infinitely many pairs of
distinct simple classical zeros that share a first meeting with
\(r^*\ge1/2\). Take a sequence of distinct pairs and denote their
shared first meetings by \((a_n^*,r_n^*)\). By
Proposition~\ref{prop:distinct}, each shared meeting gives a zero
of order at least four. The first assertion of
Proposition~\ref{prop:k5multiplicity} therefore puts the meeting
points in the rectangle
\(\mathcal B(A_+,R_+)=[1/12,A_+]\times[1/2,R_+]\).
Passing to a subsequence, we may assume that
\((a_n^*,r_n^*)\to(A,R)\).

We compare the incoming zeros of these pairs at a single parameter
above their meeting parameters. Choose a closed rectangle \(Q\)
inside the strip \(0<\Im k<2\pi A\) with \(R+\ii\pi A\) in its
interior. Since the zeros of \(\IZ(A,k)\) are isolated, we can
choose the sides of \(Q\) to avoid them. For sufficiently small
\(\epsilon>0\) and \(|a-A|\le\epsilon\), the rectangle \(Q\)
stays inside the strip \(0<\Im k<2\pi a\), and its boundary
remains free of zeros by continuity.

For all sufficiently large \(n\), we have
\(|a_n^*-A|<\epsilon\) and \(r_n^*+\ii\pi a_n^*\) lies in the
interior of \(Q\). Both incoming zeros are therefore inside \(Q\)
for \(a\) just above \(a_n^*\). They stay there up to
\(a=A+\epsilon\) because the boundary is free of zeros throughout
this interval.

There are finitely many zeros in \(Q\) at \(A+\epsilon\).
Each zero reached by an incoming trajectory is simple. If two
trajectories reached the same zero at that parameter, the
uniqueness argument in the proof of Proposition~\ref{prop:distinct}
would make them agree for all larger \(a\) and hence have the
same classical limit. Thus the pairs for all sufficiently large
\(n\) can involve only finitely many classical starting zeros.
This contradicts the choice of infinitely many distinct pairs
and proves the finiteness assertion.
}

\subsection{Unusually close classical pairs}\label{sec:closepairs}
We compare the classical height gaps of unusually close neighbors
with the real gaps at their first meetings. In these computations
\(N\) numbers the nontrivial zeros of positive height in order of
height, counting multiplicity. The zeros traced here are simple and
on the critical line. We use \(\rho_N\) for the classical height gap
divided by the local mean spacing and \(g_N=r_{N+1}^*-r_N^*\) for
the signed real gap, as in \eqref{eq:gaps}. For zeros 2909 and
2910 we also compare heights at the common parameter \(a=a_{2910}^*\).
The classical height gap is \(0.040724897\), or \(9.96246\%\) of the local
mean in \eqref{eq:gaps}. The table gives the computed first meetings.
\begin{center}\small
\begin{tabular}{@{}rrrrr@{}}\toprule
Classical zero & \(T^\circ_{N}\)& \(a_N^*\)& \(r_N^*\)& \(\pi a_N^*\)\\
\midrule
2909&1367.176632847&609.208780536&2914.353177451&1913.885829436\\
2910&1367.217357743&609.417435964&2915.353177497&1914.541339794\\
\bottomrule
\end{tabular}
\end{center}
Using the unrounded coordinates, the meetings differ by
\(1.000000045\) in real part and by \(0.655510359\) in height.
For \(a=a_{2910}^*\), zero 2910 is on the line at height
\(1914.541339794\). Zero 2909 is still below it at
\(1913.963168001\), giving a height difference of \(0.578171793\).

Interval evaluation of the initial velocity in \(h=1/a\) by
\eqref{eq:velocity} gives negative real and imaginary parts for
zero 2909 and positive real and imaginary parts for zero 2910. 
At \(a=10^{13}\) their
real parts are \(-0.254708\) and \(-0.234612\), on opposite sides of
the classical line \(\Re k=-1/4\). At \(a=10^4\) their heights are
\(3790.299411\) and \(3791.594893\), above both meeting heights.
Zero 2910 has the larger computed height at every sampled
value of \(a\) common to the two traces.
\smallskip

The initial sample consists of the 64 consecutive pairs among
the first 65 zeros and 28 further pairs, selected mostly for
small classical gaps. Of these 92 pairs, thirteen have
\(\rho_N<0.45\). Their computed
first meetings give \(|g_N-1|<0.000088\)
(Table~\ref{tab:initialclose}). For example, zeros 276 and 277
start \(0.101123011\) apart in \(\Im k\), about \(18\%\) of the local
mean. Their first meetings have real parts \(278.352528476\) and
\(279.352530723\), giving \(g_{276}\simeq1.000002247\).

\begin{table}[htbp]\centering\small
\begin{tabular}{@{}rrrr@{}}\toprule
Classical zeros & \(T^\circ_{N+1}-T^\circ_{N}\)
&\(\rho_N\)&\(g_N\)\\\midrule
47, 48&0.169476&0.2307&1.000052925\\
84, 85&0.289136&0.4352&1.000003090\\
99, 100&0.260723&0.4030&1.000087689\\
117, 118&0.282529&0.4485&1.000014769\\
130, 131&0.254310&0.4106&1.000009368\\
134, 135&0.207617&0.3370&1.000008330\\
138, 139&0.187788&0.3061&1.000007447\\
173, 174&0.217851&0.3678&1.000002554\\
211, 212&0.140859&0.2451&1.000030201\\
276, 277&0.101123&0.1830&1.000002247\\
373, 374&0.099099&0.1872&0.999995691\\
639, 640&0.054830&0.1114&1.000002655\\
2909, 2910&0.040725&0.0996&1.000000045\\\bottomrule  \\
\end{tabular}   
\caption{The thirteen selected pairs with \(\rho_N<0.45\).}
\label{tab:initialclose}
\end{table}

\subsection{Real gaps near \texorpdfstring{\(3/2\)}{3/2}}
\label{sec:largergaps}
Table~\ref{tab:initialthree} lists the four pairs in the initial
92-pair sample with \(j_{N+1}-j_N=3\). The step in \(j/2\) is
\(3/2\), giving the real gap \(g_N=3/2+u_{N+1}^*-u_N^*\). For zeros 30
and 31 the classical gap is \(0.5808\) of its local mean. The offsets
at their first meetings reduce the step of \(3/2\) to
\(g_{30}\simeq1.492766\).

\begin{table}[htbp]
\centering\small 
\setlength{\tabcolsep}{3.5pt}\begin{tabular}{@{}rrrrrrr@{}}\toprule
\(N,N+1\)&\(\rho_N\)&\(a_N^*\)
&\(a_{N+1}^*\)&\(r_N^*\)&\(r_{N+1}^*\)&\(g_N\)\\\midrule
3, 4     &1.5632&0.979033&1.460324&3.339147&4.815712&1.476565\\
30, 31   &0.5808&6.927676&7.430253&30.848812&32.341579&1.492766\\
95, 96   &0.9649&20.742449&21.281542&96.351259&97.846227&1.494968\\
206, 207 &0.8198&44.125996&44.696603&207.852139&209.346800
&1.494660\\\bottomrule \\
\end{tabular}
\caption{The four pairs in the initial sample with
\(j_{N+1}-j_N=3\). The coordinates and gaps are rounded separately.}
\label{tab:initialthree}
\end{table}
\FloatBarrier
For the other 88 pairs in the initial sample we found
\(|g_N-1|<0.020591\). The search near changes of parity in
Section~\ref{sec:newclosejump} gives four further pairs with 
\(j_{N+1}-j_N=3\).

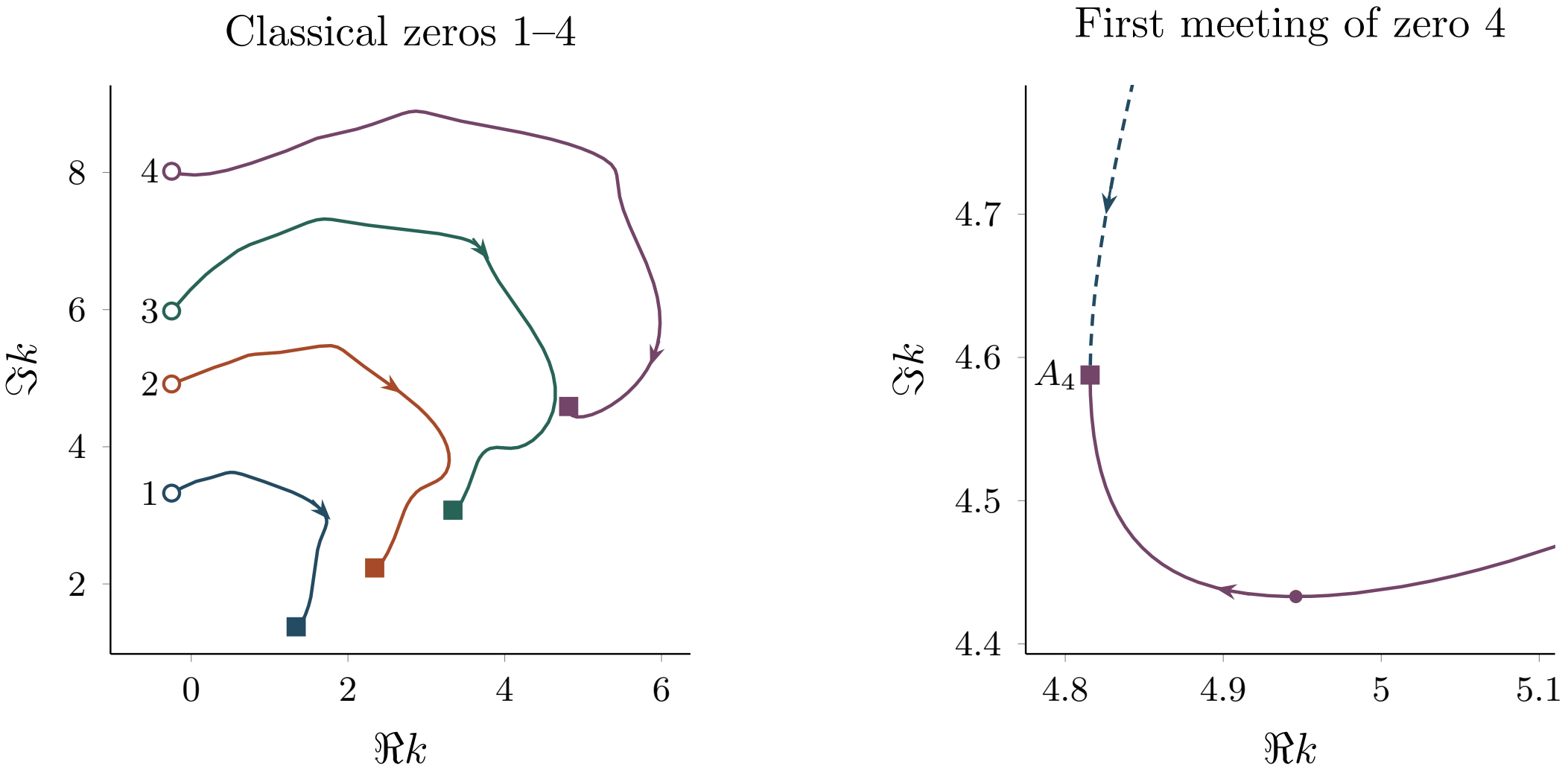
\begin{figure}[htbp]\centering
\begin{tikzpicture}
\begin{axis}[zeroplane,
width=5.15cm,height=5.05cm,
xmin=-1.03,xmax=6.37,ymin=0.98,ymax=9.27,
xtick={0,2,4,6},ytick={2,4,6,8},
title={Classical zeros 1--4},
xlabel={$\Re k$},ylabel={$\Im k$}]
\addplot[forget plot,no marks,slateBlue] coordinates {
(-0.25,3.324226672) (-0.103265933,3.410939325)
(0.0624211,3.494784853) (0.248651968,3.548527306)
(0.441344605,3.615924715)
(0.495394035,3.62639142) (0.553990259,3.624837595)
(0.652026848,3.598296785) (0.930192272,3.4917979)
(1.286394731,3.341134124)
(1.420268403,3.269568658) (1.520267176,3.204739115)
(1.605502875,3.135715641) (1.660312555,3.077947113)
(1.714788252,2.987377932)
(1.727068665,2.939700511) (1.727737156,2.888965769)
(1.709559542,2.811914289) (1.64459212,2.628232122)
(1.61252948,2.498377704)
(1.526227618,1.810013725) (1.497534269,1.68143416)
(1.456213202,1.548958322) (1.39590591,1.403929764)
(1.351947832,1.329717256)
(1.340759117,1.343711843) (1.339044097,1.375312124)
};
\addplot[forget plot,only marks,mark=*,mark size=2.0pt,slateBlue,
mark options={fill=white,line width=.8pt}]
coordinates {(-0.25,3.324226672)};
\addplot[forget plot,only marks,mark=square*,
mark size=2.0pt,slateBlue] coordinates {(1.339044097,1.375312124)};
\node[font=\scriptsize,inner sep=1pt,anchor=east,xshift=-2pt]
at (axis cs:-0.25,3.324226672){1};
\draw[-{Stealth[length=1.85mm,width=1.4mm]},slateBlue,
line width=.62pt] (axis cs:1.542932966,3.221688057) --
(axis cs:1.777692145,2.934206169);
\addplot[forget plot,no marks,burntRed] coordinates {
(-0.25,4.915722216) (0.289500378,5.155290717)
(0.476062583,5.224873538) (0.726933867,5.333616522)
(0.811665911,5.348740087)
(1.133747454,5.375554936) (1.636876655,5.466068)
(1.784906745,5.474526665) (1.867421506,5.452142379)
(1.937851748,5.406821135)
(2.204026138,5.172959535) (2.663957461,4.797065389)
(2.896904055,4.579256206) (3.003780313,4.460485231)
(3.095241104,4.341515241)
(3.160443037,4.240151147) (3.220407888,4.123647013)
(3.262557672,4.010230575) (3.286578881,3.901196685)
(3.292151164,3.797885881)
(3.281745829,3.714993807) (3.25038969,3.626411488)
(3.193910238,3.548517847) (3.131309418,3.49987102)
(2.930905748,3.389105471)
(2.875832108,3.34080861) (2.80694244,3.252200776)
(2.757008916,3.15881478) (2.72038055,3.069282832)
(2.591348761,2.667963958)
(2.507207651,2.457164734) (2.410388614,2.268503094)
(2.35663409,2.189235336) (2.344874302,2.193931677)
(2.340753394,2.23363192)
};
\addplot[forget plot,only marks,mark=*,mark size=2.0pt,
burntRed,mark options={fill=white,line width=.8pt}]
coordinates {(-0.25,4.915722216)};
\addplot[forget plot,only marks,mark=square*,mark size=2.0pt,
burntRed] coordinates {(2.340753394,2.23363192)};
\node[font=\scriptsize,inner sep=1pt,anchor=east,xshift=-2pt]
at (axis cs:-0.25,4.915722216){2};
\draw[-{Stealth[length=1.85mm,width=1.4mm]},burntRed,
line width=.62pt] (axis cs:2.404845859,5.010909523) --
(axis cs:2.685880146,4.781364614);
\addplot[forget plot,no marks,deepGreen] coordinates {
(-0.25,5.979422813) (-0.011365234,6.288145008) 
(0.183108273,6.505367184)
(0.284055341,6.600514677) (0.595283196,6.860381234)
(0.748047536,6.947111924) (1.10158431,7.093164023) 
(1.483489692,7.268281342)
(1.602515099,7.308675846) (1.694918491,7.320769507)
(1.789837571,7.314730592) (2.260952261,7.230357416) 
(3.158411193,7.107694342)
(3.450950011,7.040006154) (3.551260684,7.001911315)
(3.634137259,6.952707543) (3.68684662,6.900128471) 
(3.71974262,6.849448267)
(3.843128328,6.569452561) (3.921523921,6.414726783)
(4.329108519,5.743250896) (4.490252251,5.431114867) 
(4.566977438,5.235063228)
(4.618254328,5.048588592) (4.64432637,4.872080351)
(4.64444827,4.686058553) (4.615020451,4.514068323) 
(4.557528937,4.357015312)
(4.472993945,4.216379688) (4.36069542,4.09550788)
(4.267455325,4.030114178) (4.172598758,3.990756958) 
(4.073689125,3.977476856)
(3.896165718,3.99101007) (3.811310299,3.974666454)
(3.768965109,3.950205914) (3.721802809,3.90382912) 
(3.679489615,3.838005649)
(3.652131735,3.77841402) (3.533822411,3.403557803)
(3.4558742,3.211995576) (3.387534364,3.078628733) 
(3.352484855,3.031419473)
(3.344483445,3.034167345) (3.339146884,3.075721977)
};
\addplot[forget plot,only marks,mark=*,mark size=2.0pt,deepGreen,
mark options={fill=white,line width=.8pt}]
coordinates {(-0.25,5.979422813)};
\addplot[forget plot,only marks,mark=square*,mark size=2.0pt,deepGreen]
coordinates {(3.339146884,3.075721977)};
\node[font=\scriptsize,inner sep=1pt,anchor=east,xshift=-2pt]
at (axis cs:-0.25,5.979422813){3};
\draw[-{Stealth[length=1.85mm,width=1.4mm]},deepGreen,line width=.62pt]
(axis cs:3.592125583,7.038716585) -- (axis cs:3.804520478,6.730177702);
\addplot[forget plot,no marks,plum] coordinates {
(-0.25,8.016910564) (-0.125169443,7.97678641) 
(0.046275942,7.962630152)
(0.242218473,7.981756713) (0.462902931,8.032826296)
(0.764857496,8.13419599) (1.211037262,8.312920441) 
(1.604347355,8.497792773)
(2.107475287,8.630118367) (2.308691553,8.700703862)
(2.695760014,8.857100253) (2.782395246,8.88282219) 
(2.867214752,8.892944569)
(2.98190131,8.877794323) (3.442735969,8.748421599)
(4.225557537,8.579405954) (4.583447029,8.487504132) 
(4.805356896,8.416675702)
(4.975708255,8.351433706) (5.128705054,8.280631883)
(5.258934836,8.203928008) (5.35844392,8.118487698) 
(5.409304022,8.036774272)
(5.429570688,7.959323675) (5.466789715,7.64569427)
(5.513538902,7.45421274) (5.594041185,7.219976241) 
(5.805885038,6.678727158)
(5.899977583,6.384550986) (5.947258761,6.178785475)
(5.974431556,5.984448712) (5.982071164,5.800922822) 
(5.971057187,5.627822261)
(5.948373576,5.491320691) (5.914093145,5.361693484)
(5.868867549,5.238782309) (5.81334221,5.122433525) 
(5.748138457,5.012512775)
(5.673832428,4.908931583) (5.573348264,4.793014791)
(5.480603838,4.703626992) (5.358653499,4.605868299) 
(5.235546519,4.527073508)
(5.113697493,4.469282178) (5.00708799,4.438878981)
(4.91998203,4.434472806) (4.861523122,4.455536214) 
(4.827344537,4.504533766)
(4.815711912,4.587742652)
};
\addplot[forget plot,only marks,mark=*,mark size=2.0pt,plum,
mark options={fill=white,line width=.8pt}] coordinates 
{(-0.25,8.016910564)};
\addplot[forget plot,only marks,mark=square*,mark size=2.0pt,plum]
coordinates {(4.815711912,4.587742652)};
\node[font=\scriptsize,inner sep=1pt,anchor=east,xshift=-2pt]
at (axis cs:-0.25,8.016910564){4};
\draw[-{Stealth[length=1.85mm,width=1.4mm]},plum,line width=.62pt]
(axis cs:5.972079444,5.54535905) -- (axis cs:5.856106845,5.178027918);
\end{axis}
\end{tikzpicture}
\hfill
\begin{tikzpicture}
\begin{axis}[zeroplane,
width=4.7cm,height=5.05cm,
xmin=4.775,xmax=5.11,ymin=4.393,ymax=4.79,
xtick={4.8,4.9,5.0,5.1},ytick={4.4,4.5,4.6,4.7},
title={First meeting of zero 4},
xlabel={$\Re k$},ylabel={$\Im k$}]
\addplot[forget plot,no marks,plum] coordinates {
(5.113697493,4.469282178) (5.081274323,4.457782201) 
(5.062207673,4.45188814)
(5.046766523,4.447616851) (5.031166018,4.443782423)
(5.013038568,4.439970899) (4.983792879,4.435423019) 
(4.966911371,4.433814504)
(4.955971818,4.433228787) (4.940084019,4.43311309)
(4.928313633,4.433678882) (4.91516696,4.435100211) 
(4.905807042,4.436720846)
(4.895981909,4.439083613) (4.884094158,4.443065167)
(4.876129884,4.446597065) (4.868601426,4.450743513) 
(4.861523122,4.455536214)
(4.854908326,4.461006767) (4.848769571,4.4671862)
(4.843118749,4.47410453) (4.837967262,4.481790362) 
(4.833326124,4.490270536)
(4.829205996,4.499569828) (4.825617137,4.50971073)
(4.822569252,4.520713319) (4.820071285,4.532595231) 
(4.81813113,4.545371773)
(4.816755319,4.559056172) (4.815948719,4.573659956)
(4.815711912,4.587742652)
};
\addplot[forget plot,no marks,slateBlue,densely dashed] coordinates {
(4.843118749,4.793541915) (4.835582225,4.75592674) 
(4.831200283,4.732193032)
(4.825617137,4.698547978) (4.822569252,4.677391452)
(4.819031038,4.64752281) (4.817372335,4.628832934) 
(4.816162705,4.608450392)
(4.815711912,4.587742652)
};
\draw[-{Stealth[length=1.85mm,width=1.4mm]},plum,line width=.62pt]
(axis cs:4.916536624,4.434531271) -- (axis cs:4.89507746,4.43891042);
\draw[-{Stealth[length=1.85mm,width=1.4mm]},slateBlue,line width=.62pt]
(axis cs:4.82992929,4.725130926) -- (axis cs:4.825726415,4.699811162);
\addplot[forget plot,only marks,mark=square*,mark size=2.0pt,plum]
coordinates {(4.815711912,4.587742652)};
\node[font=\scriptsize,inner sep=1pt,anchor=east,xshift=-2pt]
at (axis cs:4.815711912,4.587742652){$A_4$};
\addplot[forget plot,only marks,mark=*,mark size=2.0pt,plum,
mark size=1.25pt]
coordinates {(4.94595383,4.433046577)};
\end{axis}
\end{tikzpicture}
\caption{Computed trajectories in the \(k\)-plane for the first four
classical zeros. The open circles mark their classical positions
and the squares their first meetings. The arrows point toward
decreasing \(a\). In the enlargement, zero 4 (solid) and its adjoint
(dashed) meet at \(A_4=k_4^*\). The dot marks the computed local 
minimum of the height of the incoming zero.}\label{fig:four}
\end{figure}

Figure~\ref{fig:four} shows how the first four trajectories reach
the line as \(a\) decreases. In the enlargement for zero 4, the
incoming zero rises from a local minimum in height before reaching
its adjoint at \(a_4^*\simeq1.460324\).

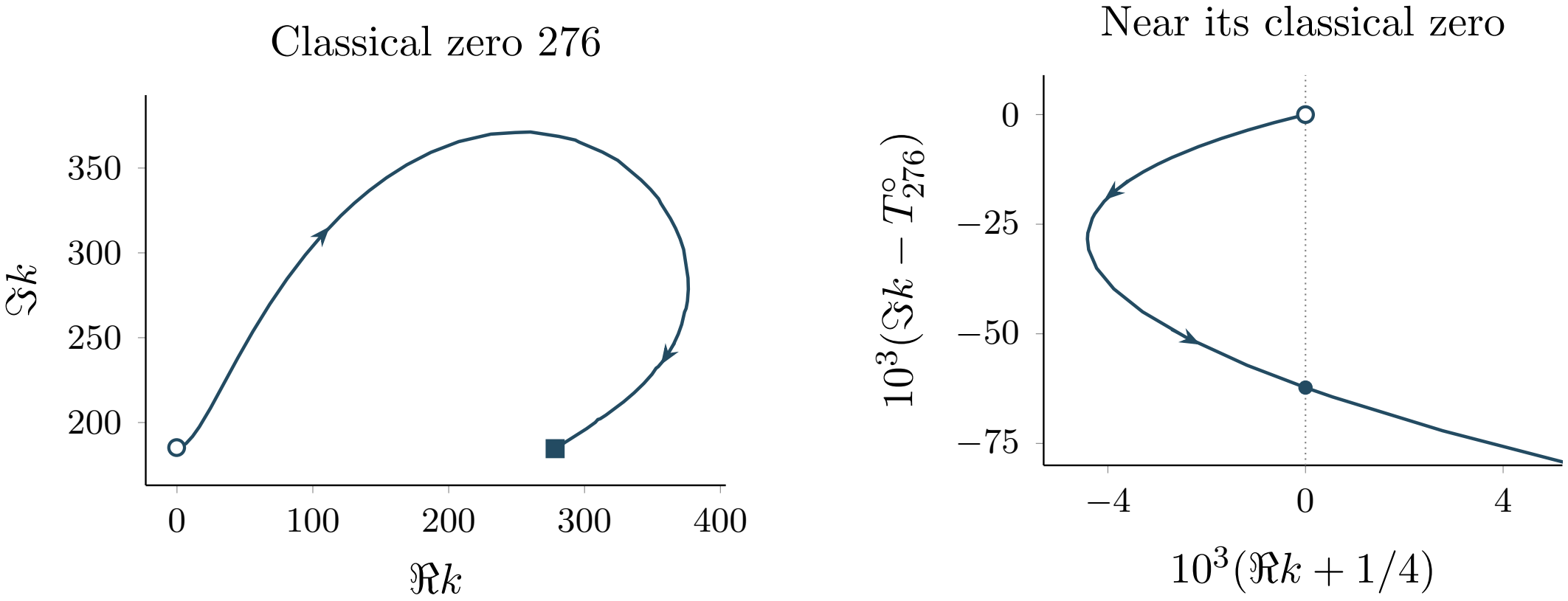
\begin{figure}[htbp]\centering
\begin{tikzpicture}
\begin{axis}[zeroplane,
width=5.2cm,height=3.5cm,
xmin=-23,xmax=404,ymin=163,ymax=393,
xtick={0,100,200,300,400},ytick={200,250,300,350},
title={Classical zero 276},
xlabel={$\Re k$},ylabel={$\Im k$}]
\addplot[forget plot,no marks,slateBlue] coordinates {
(-0.25,185.226199841) (0.476375998,184.928414719) 
(2.434951627,185.341579128)
(6.759049335,187.695606705) (11.477583569,191.841252327)
(16.417524701,197.421861738) (24.662908533,208.492775953)
(44.650618009,237.918572113) (55.785265415,253.555012759)
(68.269160706,269.726961557)
(81.059406247,284.722637832) (94.392100757,298.729799753)
(105.816788469,309.503081437) (120.675706415,321.9480535)
(130.545962756,329.318690987)
(141.513355621,336.70397067) (154.265218796,344.299909987)
(169.122209638,351.887541467) (186.910517002,359.261122129)
(207.421286945,365.589330743)
(231.097431242,369.998848431) (248.916775313,370.922502526)
(260.191191584,371.24137491) (281.177635596,368.637268586)
(293.170041274,366.506255072)
(295.987754978,365.306459546) (313.121106881,359.437054794)
(324.472279638,354.528963498) (341.578061951,343.003316133)
(348.463316169,337.528531659)
(354.501408397,331.896014573) (356.186001744,329.189682405)
(363.258253731,320.194947464) (367.014520696,314.461195485)
(370.396355173,308.178989234)
(372.950096009,301.966177928) (376.159964011,285.169247228)
(376.398079061,278.544195846) (375.751943406,271.553770151)
(374.768824085,267.229168951)
(373.621286215,265.13155091) (371.520320252,257.831088697)
(368.976911789,252.109932123) (365.668842058,246.387356107)
(361.714325296,240.884473877)
(356.935922936,235.441173851) (354.190861738,232.884883407)
(352.689293202,232.024391384) (349.676414873,228.452134072)
(343.66388935,223.047498009)
(336.465285364,217.478014208) (328.765329678,212.19829135)
(315.718204079,204.368023742) (311.511624223,202.207884186)
(309.786986191,201.770664604)
(307.951575438,200.099219185) (301.474652898,196.357000048)
(278.352528476,184.589886251)
};
\addplot[forget plot,only marks,mark=*,mark size=2.0pt,slateBlue,mark
options={fill=white,line width=.8pt}] coordinates {(-0.25,185.226199841)};
\addplot[forget plot,only marks,mark=square*,mark size=2.0pt,slateBlue]
coordinates {(278.352528476,184.589886251)};
\draw[-{Stealth[length=1.85mm,width=1.4mm]},slateBlue,line width=.62pt] 
(axis
cs:99.179183699,303.467559757) -- (axis cs:112.454393239,315.538603116);
\draw[-{Stealth[length=1.85mm,width=1.4mm]},slateBlue,line width=.62pt] 
(axis
cs:366.548681321,246.876839244) -- (axis cs:356.173472652,234.007909785);
\end{axis}
\end{tikzpicture}
\hfill
\begin{tikzpicture}
\begin{axis}[zeroplane,
width=4.65cm,height=3.5cm,
xmin=-5.3,xmax=5.2,ymin=-80,ymax=9,
xtick={-4,0,4},ytick={-75,-50,-25,0},
title={Near its classical zero},
xlabel={$10^3(\Re k+1/4)$},ylabel={$10^3(\Im k-T^\circ_{276})$}]
\draw[gray,densely dotted] (axis cs:0,-80) -- (axis cs:0,9);
\addplot[forget plot,no marks,slateBlue] coordinates {
(0,0) (-0.639301165,-1.845233715) (-1.158603933,-3.508303777)
(-1.705261021,-5.459917331) (-2.166691369,-7.313113874)
(-2.705609297,-9.802731194) (-2.990164572,-11.310860188)
(-3.279364974,-13.035703598) (-3.564636446,-15.003585309)
(-3.834597548,-17.242748798)
(-4.074591042,-19.783245267) (-4.266185992,-22.656793751)
(-4.314246099,-23.665000858) (-4.40596975,-27.030891978)
(-4.414045016,-28.387055813)
(-4.388790052,-30.809091435) (-4.227522675,-35.035653586)
(-3.88035199,-39.747504669) (-3.297866605,-44.98216648)
(-2.421924128,-50.777383161)
(-1.184327846,-57.170599247) (0,-62.265021333) 
(0.545983528,-64.393302834)
(2.775029081,-72.107867511) (5.649834834,-80.522941627)
};
\addplot[forget plot,only marks,mark=*,mark size=2.0pt,slateBlue,mark
options={fill=white,line width=.8pt}] coordinates {(0,0)};
\addplot[forget plot,only marks,mark=*,mark size=2.0pt,slateBlue,mark
size=1.4pt] coordinates {(0,-62.265021333)};
\draw[-{Stealth[length=1.85mm,width=1.4mm]},slateBlue,line width=.62pt] 
(axis
cs:-3.595141872,-14.998398582) -- (axis cs:-4.074053224,-19.487099014);
\draw[-{Stealth[length=1.85mm,width=1.4mm]},slateBlue,line width=.62pt] 
(axis
cs:-2.717087865,-49.075222107) -- (axis cs:-2.126760391,-52.479544215);
\end{axis}
\end{tikzpicture}
\caption{The computed trace of zero 276 from its classical position
(open circle) to its first meeting (square). The right panel shows the
displacement from the classical position, with each coordinate scaled
by \(10^3\). The dotted line is \(\Re k=-1/4\), and the filled dot
marks the return to that line. The arrows point toward decreasing
\(a\).}\label{fig:paths}
\end{figure}

To resolve the initial motion of zero 276, we enlarge the trace
near its classical position in Figure~\ref{fig:paths}. 
It first moves to smaller real parts and then crosses
\(\Re k=-1/4\) below the classical height.

\section{First meetings numerically}
We compare classical height gaps with real gaps at the computed
first meetings and evaluate the terminal conditions
\eqref{eq:sigrule} there. 
For consecutive
classical zeros in Conjecture~\ref{con:trace}\,\textup{(ii)}, put
\(\bar T_N=(T_N^\circ+T_{N+1}^\circ)/2\) and define
\begin{equation}
 \rho_N=\frac{T^\circ_{N+1}-T^\circ_{N}}{\pi/\log(5\bar T_N/\pi)},\ \ 
 g_N=r_{N+1}^*-r_N^* .
                            \label{eq:gaps}
\end{equation}
The denominator in \(\rho_N\) is the local mean spacing in the
\(k\)-variable, the reciprocal of the derivative of the main term in
the classical zero count. In \(g_N\), the real parts are taken at
their respective meeting parameters \(a_{N+1}^*\) and \(a_N^*\).
We check selected continuations by comparing the zeros computed
in both directions at common values of \(a\)
(Section~\ref{sec:nummethod}).

\subsection{Continuation and quadrature}\label{sec:nummethod}
To check a proposed first meeting \((A,R)\), we approach the same
values of \(a\) from two starting points. In the forward trace we
start at large finite \(a\) near the simple classical zero, using
Proposition~\ref{prop:germ}. We decrease \(a\), predict the next
position by \eqref{eq:ode}, and correct it by Newton's method in
\(k\). For the reverse trace we solve \eqref{eq:system} on the line
and check \(F_a/F_{rr}>0\). We start just above \(A\) with the lower
branch of \eqref{eq:fold} and increase \(a\). At each chosen value
of \(a\) we correct both traces using the integral
\eqref{eq:integral} and compare the resulting values of \(k\).

At \(a=1040\), the forward and reverse traces agree at the digits
shown for each zero. They give \(k_{276}\simeq245.539971+370.752886\ii\)
and \(k_{277}\simeq246.882988+372.079384\ii\). For zeros 373 and 374,
we compared the two directions at eight values of \(a\) between
\(12000\) and \(15000\), using two integration meshes. At
\(a=12800\) the computed zeros were \(1.205953\) apart.
On each mesh, summing phase increments between 12 or 24 equally
spaced samples on a circle of radius \(0.13\) about either zero
gave a winding number of one to numerical precision. Both incoming 
zeros were
below \(\Im k=\pi a\) at all eight values of \(a\). A certificate
of first meeting requires validated continuation as a simple zero
in \(0<\Im k<\pi a\) for every \(a>A\), from the classical limit
to the lower branch at the double point.

\subsection{Small classical gaps and 3/2}
\label{sec:newclosejump}
We traced selected classical neighbors to test whether an unusually
small gap can give \(j_{N+1}-j_N=3\). Four of the five pairs in
Table~\ref{tab:newlargegaps} have this difference. For zeros
10026 and 10027, the classical gap is \(0.22271\) times the
local mean and the real gap is \(1.461772134\).

\begin{table}[htbp]\centering\small
\setlength{\tabcolsep}{3.5pt}
\begin{tabular}{@{}rrrrrrr@{}}\toprule
\(N\)&\(\rho_N\)&\(a_N^*\)&\(a_{N+1}^*\)&\(r_N^*\)&\(r_{N+1}^*\)
&\(g_N\)\\\midrule
378   &0.80895&80.233595&80.763751&380.352556&381.850956&1.498400\\
624   &1.16087&131.759471&132.393701&626.852795&628.343769&1.490974\\
626   &0.42894&132.420483&132.551872&629.352572&630.352732&1.000160\\
5515  &0.53998&1153.481245&1154.260891&5521.353219&5522.794327
&1.441107\\
10026 &0.22271&2095.102406&2095.885841&10033.853257&10035.315030
&1.461772\\\bottomrule    \\
\end{tabular}   
\caption{Classical neighbors selected near changes in the parity of 
\(j_N\).}
\label{tab:newlargegaps}
\end{table}

\begin{table}[htbp]\centering\small
\setlength{\tabcolsep}{3.5pt}
\begin{tabular}{@{}rrrrrr@{}}\toprule
\(N\)&\(T^\circ_{N}\)&\(\rho_{N-1}\)&\(a_N^*\)&\(r_N^*\)&\(g_{N-1}\)
\\\midrule
10025 & 4052.214487 & --- & 2094.882932 & 10032.853257700 & --- \\
10026 & 4052.689317 & 1.32580 & 2095.102406 & 10033.853257447
& 0.999999747 \\
10027 & 4052.769080 & 0.22271 & 2095.885841 & 10035.315029580
& 1.461772134 \\
10028 & 4053.172681 & 1.12693 & 2095.887694 & 10036.352965740
& 1.037936160 \\
\bottomrule \\
\end{tabular} 
\caption{Computed first meetings of zeros 10025--10028.
The middle pair has \(j_{10027}-j_{10026}=3\).}
\label{tab:fourconsecutive}
\end{table}
\FloatBarrier

Table~\ref{tab:fourconsecutive} gives the real gaps on either
side of the first meeting of zero 10027. Here \(T_N^\circ=\Im s_N/2\).
The columns \(\rho_{N-1}\) and \(g_{N-1}\) give the normalized
classical gap and the real gap for the preceding pair. The entries
are rounded independently. The offset \(u_{10027}^*\simeq
0.315030\) reduces the first real gap below \(3/2\) and increases
the next above \(1\). This offset cancels in the sum of the two gaps,
which is \(r_{10028}^*-r_{10026}^*\simeq2.499708294\).

\smallskip
{\bf The 639th and 640th classical zeros.}\ \,
The classical gap for zeros 639 and 640 is \(0.054829792\), or
\(0.11144\) of the local mean. We check which first meeting belongs
to each zero. The forward traces gave \(r_{639}^*=642.352833631\)
and \(r_{640}^*=643.352836286\). Following the lower branch from each
double zero agreed with the corresponding forward trace to within
\(10^{-12}\) in \(k\) at \(a=5000,6000,7500,10000,12000,15000\).


\subsection{More on tracing}
\label{sec:sigtests}
We compared the first meetings of 128 classical zeros with the
sign and offset conditions \eqref{eq:sigrule}. The sample includes
all of the first 65 zeros and selected zeros up to the 45000th.
Their recorded offsets lie between \(0.29432\) and \(0.35331\).
At a normal first meeting the positive sign of \(F_a/F_{rr}\)
is due to Proposition~\ref{prop:fold}.

Among the 98 pairs of consecutive classical zeros in this
sample, \(j_{N+1}-j_N\) equals two in 82 cases and three in 16.
We chose several pairs expecting a difference of three, so these
counts do not estimate its frequency.

\smallskip\noindent\textbf{Reverse tracing.}\enspace
We used reverse tracing to check which classical zeros reach
the double zeros found on \(\Im k=\pi a\). We chose six pairs of 
consecutive zeros at which we expected
a change of parity in the first-meeting index \(j_N\).
\[
\begin{gathered}
 (957,958),\  (1391,1392),\  (1937,1938),\\
 (2610,2611),\  (3422,3423),\  (4386,4387).
\end{gathered}
\]
We included zero \(959\) to check the next step after the
change at zero \(958\).

We first isolated the classical starting zeros. Write
\(D(s)=L(s,\chi_5)\). Around each approximate zero \(c\) on the
critical line we took a disk of radius \(10^{-13}\) in the
\(s\)-plane. We evaluated \(D\) by Euler--Maclaurin summation
with interval bounds that include the truncation and rounding
errors. Using a lower bound for \(|D'(c)|\) and upper bounds
for \(|D(c)|\) and the Taylor remainder, we verified
\[
 |D(s)-D'(c)(s-c)|<|D'(c)(s-c)|
 \ \  (|s-c|=10^{-13}).
\]
By Rouch\'e's theorem, each disk contains one zero counted with
multiplicity. The functional equation and conjugation reflect zeros
across the critical line. This reflection preserves each disk, so
its unique zero is simple and lies on the line.

To determine the index \(N\), we used the argument principle
for the completed \(L\)-function to count the nontrivial zeros
with \(0<\Im s<t\) at heights \(t\) bracketing the disks. On the
horizontal segment from \(2+\ii t\) to \(1/2+\ii t\), interval
bounds exclude zero from the values of \(D\) on each subinterval
and give its change of argument along the segment. For instance,
the counts at \(t=1049.10089\) and \(t=1051.03636\) are \(956\)
and \(958\), respectively. The two disks between these heights
therefore contain classical zeros \(957\) and \(958\), in that
order.

For each of the thirteen classical zeros \(s_N\), we started
near \((s_N-1)/2\) at \(a\ge10^{15}\) and decreased \(a\) until
\(a-a_N^*\simeq10^{-9}\), where \(a_N^*\) is the proposed meeting
parameter. For the reverse tracing, we started just above
\(a_N^*\) with the zero below \(\Im k=\pi a\) given by
Proposition~\ref{prop:fold} and increased \(a\) to the comparison
values. At the values of \(a\) used in both directions, the two
computed values of \(k\) agreed within \(5\cdot10^{-13}\).
Each of the six pairs gave \(j_{N+1}-j_N=3\).
For zeros \(957,958,959\) the computed indices are
\(1920,1923,1925\), giving successive steps \(3/2\) and \(1\)
in \(j_N/2\).

\smallskip\noindent\textbf{Two further pairs.}\enspace
We chose zeros \(6823,6824\) and \(8323,8324\) at two further
predicted changes of parity. We verified their classical
indices and simplicity by the same counts and disk tests.
Starting near the classical positions at \(a=10^{16}\) and
decreasing \(a\) gave the following meeting coordinates.
\[
\begin{array}{r|r|r|r}
 N&j_N&a_N^*&r_N^*\\ \hline
 6823&13659&1426.539575193&6829.853234905\\
 6824&13662&1427.296708788&6831.326767991\\
 8323&16660&1739.658229163&8330.353247076\\
 8324&16663&1740.264823820&8331.852413367
\end{array}
\]
Reverse tracing from the listed double zeros gave agreement
within \(10^{-12}\) in \(k\) at \(a=1500,1800\) for the first
pair and at \(a=1800,2000,2100\) for the second. Both pairs give
the predicted step \(3/2\) in \(j_N/2\).

At the last values used in decreasing \(a\), where
\(a-a_N^*\simeq10^{-9}\), the largest difference between the
values of \(k\) obtained with two quadratures was less than
\(7.4\cdot10^{-7}\). At each recorded double zero we also
evaluated the Newton correction for \(F=F_r=0\) from the same
coordinates \((a,r)\) with two settings. We used \(60\) decimal
digits and \(44\) Gauss nodes in each subinterval of integration
in one calculation, and \(70\) digits and \(60\) nodes in the
other. The Newton corrections differed by less than
\(4\cdot10^{-16}\) in each coordinate.

The agreement at the common values of \(a\) supports the
proposed first meetings. A proof would require verifying that
each incoming zero remains simple in \(0<\Im k<\pi a\) for
every \(a>a_N^*\), as in \eqref{eq:first}.

\smallskip\noindent\textbf{Three high classical zeros.}\enspace
We computed the first meetings of three higher zeros to measure
how far \(j_N=\lfloor2r_N^*\rfloor\) lies above \(2N\).
\[
\begin{array}{r|r|r|r|r}
 N&a_N^*&r_N^*&j_N&j_N-2N\\ \hline
 20002&4176.853725&20012.353289&40024&20\\
 30000&6263.082822&30011.853298&60023&23\\
 45000&9392.823320&45013.353305&90026&26
\end{array}
\]
Assume that all the \(j_N\) are distinct, as conjectured for
large \(N\), and that \(J^*\) begins at \(2\). Let \(m(N)\)
be the position of \(j_N\) in the numerical order \(J^*\).
If every increment of \(J^*\) is two or three, then
\(j_N-2N=e_{m(N)}+2(m(N)-N)\), where \(e_{m(N)}\) counts the
increments of three before position \(m(N)\). The last column
therefore counts those increments when \(m(N)=N\).

\subsection{Later meetings and returns}\label{sec:later}
We compare the real gaps from \(r_{30}^*\) to two double zeros
reached from classical zero 31. The first meeting is \(C_1\).
Continuing one of its outgoing zeros through \(B_1\) gives the
later meeting \(A_1\), whose real part is close to \(r_{30}^*+1\).
See Figure~\ref{fig:terminal-down-first-meetings}(b) and
Table~\ref{tab:initialthree}. At each double zero below put
\(C=2F_a/F_{rr}\). The two nearby zeros lie off the line on
the side of larger \(a\) for \(C>0\) and smaller \(a\) for
\(C<0\), by Proposition~\ref{prop:fold}.
\begin{equation}
\begin{array}{c|rrr}
 & a&r&C\\ \hline
 C_1&7.430252773&32.341578651& \phantom{-}4.16339\\
 B_1&7.419867619&31.879916374&-17.35453\\
 A_1&7.172541822&31.848652549& \phantom{-}0.57414
\end{array}
                  \label{eq:31}
\end{equation}
At \(C_1\), zero 31 meets its adjoint for the first time. 
For \(a\) just below the
meeting value, two zeros lie on the line. The one whose real part
initially decreases meets a different zero at \(B_1\). The two
zeros leave the line as \(a\) decreases, are adjoint to one
another, and meet again at \(A_1\). The first
meeting \(C_1\) gives \(g_{30}\simeq1.492766\). The later point
\(A_1\) is approximately \(0.99984\) to the right of \(r_{30}^*\).
Following the other line zero from \(B_1\) toward larger \(a\), we find
that its real part crosses zero near \(a=8.297789\) and reaches about
\(-1681.739\) near \(a=9.1558934\). Whether this branch ends at a pole
remains open.

For the two double zeros of index \(6858\) in
Section~\ref{sec:terminal-index}, we checked that the same branches
meet at \(a_2\simeq717.086204\) and again at \(a_1\simeq716.960842\)
as \(a\) decreases. At \(a=717.023523\), the two zeros have
heights \(\pi a\pm0.170761\). 

A similar return to the line $\Im k=\pi a$ occurs after
the first meeting of classical zero
$207$ at \((a_{207}^*,r_{207}^*)\simeq(44.696602634,209.346799640)\). 
For \(a<a_{207}^*\) close to \(a_{207}^*\), both zeros from
this meeting lie on \(\Im k=\pi a\). The zero with smaller real
part meets another zero on the line whose classical origin is
unknown. At \(a=44.696602629826\), the respective real parts of
these two incoming zeros are approximately \(209.346522\) and
\(206.045713\). They meet at
\((a,r)\simeq(44.694831450,\allowbreak 208.891482844)\).

As \(a\) decreases further, the two zeros leave the line along
trajectories adjoint to one another. They meet again on the line
at \((a,r)\simeq(44.358930035,\allowbreak 208.852112072)\).
The real part at this meeting is approximately
\(r_{206}^*+0.999973\).


\section{Order under reverse tracing}\label{sec:reverseheights}
We start at the terminal double zeros of Theorem~\ref{thm:rankcount}
and follow the lower branches as \(a\) increases. At a fixed
\(a\) in the range below, the lower branch from the larger index
has greater imaginary part. We compare the terminal double zeros
selected by \eqref{eq:widephase}.

\smallskip
\subsection{When the order is preserved}
For an index \(j\) satisfying \eqref{eq:widephase}, put
\(A_j=a_j\) and \(R_j=r_j\). Since \(F_a/F_{rr}>0\) at
\((A_j,R_j)\), Proposition~\ref{prop:fold} gives a simple
zero near \(R_j+\ii\pi A_j\) below \(\Im k=\pi a\) for
\(a>A_j\) close to \(A_j\). Denote it by \(k_j^-(a)\).
Set \(k_j^-(A_j)=R_j+\ii\pi A_j\).

Away from the line, \(\widetilde G\) has leading exponential
\(e^{aH(p)}\), where \(p=k/a\). We use \(\Re H=0\) to locate the
limiting curve of zeros and \(\Im H\) on this curve to compare
their heights. For \(\Re p>0\), put
\begin{align}
 H(p)&=\tfrac12 p^2+\ii\pi p+\pi^2/3
           -\LiTwo(e^{-p})+2\LiTwo(-e^{-p}),\nonumber\\
 H'(p)&=p+\ii\pi+2\log(1+e^{-p})-\log(1-e^{-p}).
    \label{eq:reverseH}
\end{align}
We use the power series for the logarithms and dilogarithms in
\(e^{-p}\). For \(\pi/6\le v\le\pi\), the equation
\(\Re H(x+\ii v)=0\) has a unique solution \(x=X(v)>0\). Put
\[
 B(v)=\Im H(X(v)+\ii v),\ \ 
 \Lambda_0=\frac{B(\pi)}{B(\pi/6)}=11.63962\ldots .
\]
Section~\ref{sec:heights-comparison} proves uniqueness of
\(X(v)\) and shows that \(B\) is strictly increasing, with
\(B(\pi)=2\pi c_\infty\) and \(B(\pi/6)>0\). The remainder
estimate below requires \(v>\pi/6\). The limiting phase equation
for \(\lambda=\lim a/A_j\) is \(B(v)=B(\pi)/\lambda\).
For \(1\le\lambda<\Lambda_0\), the unique solution
\(v\in(\pi/6,\pi]\) defines
\begin{equation}
 p_\lambda=X(v)+\ii v,\ \  B(v)=2\pi c_\infty/\lambda .
                         \label{eq:reversep}
\end{equation}
In particular, \(p_1=c_\infty+\ii\pi\).

\begin{theorem}\label{thm:reverseheights}
Fix \(1<\Lambda<\Lambda_0\). For every sufficiently large \(j\)
satisfying \eqref{eq:widephase}, \(k_j^-(a)\) continues as a
simple zero in \(0<\Im k<\pi a\) throughout
\(A_j<a\le\Lambda A_j\). If \(j+2\) also satisfies
\eqref{eq:widephase}, then
\begin{equation}
 \Im k_{j+2}^-(a)>\Im k_j^-(a)
       \ \ (A_{j+2}\le a\le\Lambda A_j).
      \label{eq:reverseorder}
\end{equation}
At \(a=A_{j+2}\) the zero from \(j+2\) is still on the line.
Let \(j\to\infty\) through these pairs and choose \(a=a(j)\)
in the interval in \eqref{eq:reverseorder}. If
\(a/A_j\to\lambda\in[1,\Lambda]\) and \(a-A_{j+2}\to\infty\), then
\begin{equation}
 \frac{k_j^-(a)}a\to p_\lambda,\ \ 
 \Im\bigl(k_{j+2}^-(a)-k_j^-(a)\bigr)
       \to
       \frac{2\pi\Re H'(p_\lambda)}{|H'(p_\lambda)|^2}>0 .
   \label{eq:reverselimit}
\end{equation}
\end{theorem}

For example, with \(\Lambda=11\), the lower zero from index
\(j\) stays below the zero from \(j+2\) for every \(a\) from
\(A_{j+2}\) to \(11A_j\). Among the first \(n\) gaps in the
increasing list of indices in Theorem~\ref{thm:rankcount},
all but \(O(n^{11/12})\) have the required increment two.

The heights of the double points differ by
\(\pi(A_{j+2}-A_j)\to\pi/c_\infty=0.6553616\ldots\).
For the moving zeros at the same \(a=a(j)\), the height difference
tends to \(0.4815704\ldots\) if \(a/A_j\to1\) and
\(a-A_{j+2}\to\infty\), by \eqref{eq:reverselimit}. For bounded
\(a-A_{j+2}\), its asymptotic form is given by \eqref{eq:innergap}.

\subsection{Near a double zero}
We first approximate the lower zero near its double zero. This
gives the height comparison for \(a\) near \(A_j\) and the
starting point for continuation farther from the line.
Take \(a=A_j+t\), with \(t\ge0\) and \(t=o(\sqrt{A_j})\) as
\(j\to\infty\), and measure the displacement from \(R_j+\ii\pi a\).
Put
\(\ell=L_\infty=\Phi'(c_\infty)\), \(\beta=\ell/(2\pi)\), and
\(\gamma=c_\infty\ell\). The comparison function is
\begin{align}
 P(w)&=e^{\ell w}\{\cos(2\pi w)-\beta\sin(2\pi w)\},\nonumber\\
 P(w(t))&=e^{\gamma t},\ \  w(0)=0,\ \Im w(t)<0\ (t>0).
                          \label{eq:reversemodel}
\end{align}
Here \(w(t)\) is the branch continued from the lower solution
near zero. Write \(y(t)=-\Im w(t)\) and
\(m=\gamma/[2\pi(1+\beta^2)]\).

\begin{lemma}\label{lem:reversemodel}
The branch \(w(t)\) of \eqref{eq:reversemodel} exists for all
\(t>0\). Its depth \(y(t)\) increases strictly, with
\(y'(t)\to m\) and \(w(t)=m(\beta-\ii)t+O(1)\) as
\(t\to\infty\). As \(j\to\infty\) through the indices of
Theorem~\ref{thm:rankcount}, for any \(b_j\ge0\) with
\(b_j=o(\sqrt{A_j})\), the lower zero continues as a simple zero
for \(0<t\le b_j\) and satisfies
\begin{equation}
 k_j^-(A_j+t)=R_j+\ii\pi(A_j+t)+w(t)+o(1)
           \ \ (0\le t\le b_j) .
             \label{eq:reverseuniform}
\end{equation}
The error is uniform in \(t\).
\end{lemma}

{\it Proof.}
We have \(P'(w)=-2\pi(1+\beta^2)e^{\ell w}\sin(2\pi w)\) and
\(P''(0)=-(4\pi^2+\ell^2)\). The lower local solution starts
with \(-\ii\sqrt{2\gamma t/(4\pi^2+\ell^2)}+O(t)\). For \(t>0\)
on this branch,
\[
 w'=m\{\beta-\cot(2\pi w)\},\ \ 
 y'=m\,\frac{\sinh(4\pi y)}
               {\cosh(4\pi y)-\cos(4\pi\Re w)}>0 .
\]
For \(t\ge t_1>0\) the derivative \(y'\) is at least
\(m\tanh(2\pi y(t_1))>0\), and the right hand side for \(w'\)
is bounded on \(\Im w\le-y(t_1)\). This continues the solution
for all \(t\). Moreover \(\cot(2\pi w)-\ii=O(e^{-4\pi y})\)
as \(y\to\infty\). This tends to zero and is integrable in
\(t\), giving the derivative limit and the stated asymptotic
for \(w(t)\).

To compare with the integral, put \(A=A_j\), \(R=R_j\), and
extend \(r\) in \eqref{eq:gauge}--\eqref{eq:G} to
\(\zeta=k-\ii\pi a=R+w\). For \(|w|+t=o(\sqrt A)\),
\[
 a\Phi((R+w)/a)-A\Phi(R/A)
  =\ell w-\gamma t
     +O\big((|w|+t)A^{-2/3}+(|w|+t)^2/A\big).
\]
Indeed, \(R/A=c_\infty+O(A^{-2/3})\) by
Theorem~\ref{thm:rankcount} and \eqref{eq:box}.
The derivatives of \(a\Phi((R+w)/a)\) at \((A,0)\) in
\(w,a\) are \(\Phi'(R/A)\) and \(\Phi(R/A)-(R/A)\Phi'(R/A)\),
and its second derivatives are \(O(A^{-1})\) in this range.
The ratio of the prefactors \(a^{-1/2}A_0((R+w)/a)\) and
\(A^{-1/2}A_0(R/A)\) in \eqref{eq:A} is \(1+o(1)\), and
the periodic factor \(P(a,\zeta)\) is \(1+O(e^{-\eta A})\)
by Lemma~\ref{lem:complexremainder} below.

The same lemma gives
\[
 \frac{\widetilde E(A+t,R+w)}{\widetilde E(A,R)}=1+o(1)
\]
uniformly in the range of the Taylor estimate. In fact,
\eqref{eq:widephase} and \eqref{eq:phase} give
\(|\sin\phase(A)|\ge X_j^{-1/12}/2\), since
\(A-X_j=O(X_j^{1/3})\). The phase changes by \(O(tA^{-2/3})\)
and the error in \(\widetilde E/H_0\) is \(O(A^{-1/6})\).
Their sum is \(o(X_j^{-1/12})\) for \(t=o(\sqrt A)\).
By \eqref{eq:H}, \(H_0(A+t)/H_0(A)=1+o(1)\).

At the double zero \(\widetilde G(A,R)=-\widetilde E(A,R)\).
In the sine ratio
\[
 \frac{\sin(2\pi(R+w))}{\sin(2\pi R)}
    =\cos(2\pi w)+\cot(2\pi R)\sin(2\pi w),
\]
we have \(\cot(2\pi R)=-\beta+O(A^{-2/3})\) by the
estimate for \(R-j/2\) in Theorem~\ref{thm:rankcount} and
\eqref{eq:ustar}. Consequently,
\[
 \frac{\IZ(a,R+w+\ii\pi a)}{B(a,R+w)\widetilde E(A,R)}
   =1-e^{-\gamma t}P(w)+o(1).
\]
The error is uniform on disks of any fixed radius about
\(w(t)\) and \(\overline{w(t)}\), for \(0\le t\le b_j\).
On these disks \(w=O(1+b_j)\), so \(k\) stays in the strip
of analyticity and \(B(a,R+w)\ne0\). The sine and cosine
terms multiplied by \(e^{-\gamma t+\ell w}\) have moduli
bounded by a constant times
\(e^{-\gamma t+\ell\Re w+2\pi|\Im w|}\).
At the centers the exponent is \(O(1)\), since
\(m(\ell\beta+2\pi)=\gamma\). A bounded shift in \(w\)
preserves this estimate.

We first count the two roots together near \(t=0\).
Choose a disk of radius \(\rho\) about zero in which
\(1-P(w)\) has only its double zero, with a positive
boundary minimum. Choose \(\epsilon>0\) so that, for
\(0\le t\le2\epsilon\), both model roots lie within
\(\rho/2\) of zero and the change from \(1-P(w)\) to
\(1-e^{-\gamma t}P(w)\) on the boundary is less than half
this minimum. The uniform approximation holds on this
fixed disk for these bounded values of \(t\). By Rouch\'e's
theorem, for large \(j\) the integral has two zeros in the
disk, counted with multiplicity. At \(t=0\) both are at
\(w=0\). For \(t>0\), take \(r=R+w\) on the real diameter.
We can choose \(\rho,\epsilon\) so that the diameter stays
in the shifted rectangle of Theorem~\ref{thm:rankcount}
for all \(0\le t\le2\epsilon\). Indeed \(R-j/2\to u_\infty\)
in its interior, and the bound \(|\r+\gamma(a-\widehat a_j)|<7\)
in that proof gives \(|A-\widehat a_j|<7/\gamma<1\).
On the rectangle \(\r(A,r)\le\r(A,R)=0\) and
\(\r_a<-\gamma/2\) for large \(j\). Integrating in \(a\)
at fixed \(r\) gives \(\r(A+t,r)<0\) for \(t>0\).
Thus \eqref{eq:J} excludes a real zero, and conjugation
gives one simple zero in each half of the disk.

For \(t\ge\epsilon\) use two disjoint disks centered at
\(w(t)\) and \(\overline{w(t)}\), of fixed radius \(d\)
smaller than \(y(\epsilon)/2\) and \(\rho/2\). At the lower
center \(P'(w(t))/P(w(t))\) is bounded away from zero.
The numerator is nonzero for \(t>0\), and the ratio tends
to \(\ell+2\pi\ii\) as \(t\to\infty\). The exponential formula
for \(P\) bounds \(e^{-\gamma t}P''\) uniformly on disks of
fixed radius about the centers. For \(d\) sufficiently small, the
linear term at either center therefore dominates the
Taylor remainder on its circle, giving one model zero
and a boundary minimum at least \(c_\epsilon d\) there.
Rouch\'e's theorem gives one simple integral zero in each
disk, uniformly for \(\epsilon\le t\le b_j\). For
\(\epsilon\le t\le2\epsilon\) the two disks lie inside the
disk of radius \(\rho\), so the zeros agree with the ones
just counted there. Uniqueness in the corresponding disk
continues the lower zero as \(t\) varies. We may take
\(\rho\) arbitrarily small and then \(d\) arbitrarily small,
which proves the uniform error in \eqref{eq:reverseuniform}. \sq

At \(a=A_{j+2}+t\), the distances in \(a\) from the two
double points are \(t\) and \(t+A_{j+2}-A_j\). Subtracting the
heights in \eqref{eq:reverseuniform} gives
\begin{equation}
 \Im k_{j+2}^-(a)-\Im k_j^-(a)
    =y(t+A_{j+2}-A_j)-y(t)+o(1).
                \label{eq:innergap}
\end{equation}
This holds uniformly for \(0\le t\le b_j\) whenever
\(b_j=o(\sqrt{A_j})\).
By Theorem~\ref{thm:rankcount}, \(A_{j+2}-A_j\to1/c_\infty\).
On each fixed bounded interval of \(t\), strict increase and
continuity of \(y\) bound \(y(t+A_{j+2}-A_j)-y(t)\) away
from zero for all sufficiently large \(j\). For large \(t\)
the same follows from \(y'(t)\to m>0\). At \(a=A_{j+2}\) the height
difference tends to \(y(1/c_\infty)\simeq0.5783429\).
For \(t\to\infty\) in this range it tends to
\(m/c_\infty=2\pi\ell/(\ell^2+4\pi^2)\).

\subsection{The remainder off the line}
To continue the lower zero beyond the range of
\eqref{eq:reverseuniform}, we use \(-\widetilde G/\widetilde E=1\).
The denominator must be controlled even when \(\sin\phase(a)=0\).
Put \(\zeta=k-\ii\pi a\), \(c=\zeta/a\), and
\(E_a(c)=\widetilde E(a,ac)/H_0(a)\). The first term of
\(E_a(c)\) that depends on \(c\) gives the required bound.

\begin{lemma}\label{lem:complexremainder}
Let \(c\) range over a compact rectangle in
\(\Re c>0,\ |\Im c|<5\pi/6\) whose real projection contains
\(c_\infty\). Equations \eqref{eq:A} and \eqref{eq:G} hold with
\(\zeta=ac\) in place of \(r\) and \(P(a,\zeta)=1+O(e^{-\eta a})\)
for some \(\eta>0\). Uniformly on the rectangle as \(a\to\infty\),
\begin{align}
 E_a(c_\infty)&=\sin\phase(a)+O(a^{-1/6}),\nonumber\\
 E_a(c)-E_a(c_\infty)&=\kappa a^{-1/3}
  \bigl(\sigma(c)-\sigma(c_\infty)\bigr)\sin(\phase(a)+\pi/3)
                    +O(a^{-1/2}),
     \label{eq:complexE}\\
 \sigma(c)&=2\tanh(c/2),\ \  \kappa=(b/\pi)^{2/3},
       \ \  b=(\pi/5)^2 .\nonumber
\end{align}
The error in the second line is holomorphic in \(c\) and real on
the real axis. If \(\Im c<0\), then for all sufficiently large
\(a\) and some \(C>0\) we have
\begin{equation}
 |E_a(c)|\ \ge\ C^{-1}a^{-1/3}|\Im c|,\ \ 
 |\partial_\zeta\log\widetilde E(a,\zeta)|\ \le\
             \frac C{|\Im\zeta|},\ \  \zeta=ac .
       \label{eq:complexElower}
\end{equation}
\end{lemma}

\par\smallskip\noindent\proof
We work on a slightly larger rectangle in the same strip,
enlarging it to contain the relevant real segment if necessary.
The products in \eqref{eq:gauge} and \eqref{eq:Aexact} are
holomorphic and nonzero there. The logarithmic expansion
in Lemma~\ref{lem:gauss} is uniform on this rectangle.
In \eqref{eq:sine}, the factor \(e^{-2\pi^2 a l}\) at order
\(l\) absorbs the bound
\[
 \left|\frac{\sin((l+1)z)}{\sin z}\right|
   \le(l+1)e^{l|\Im z|},\ \  z=2\pi\zeta .
\]
This gives the Gaussian estimates. Cauchy's estimate also
bounds the first \(\zeta\)-derivatives of the errors.

\smallskip
\noindent\textbf{Fourier contours.}\enspace
Put \(p=c+\ii\pi\) and \(z=2y/\sqrt a\) in \eqref{eq:Q}.
There is a \(\delta>0\) such that
\(\pi/6+\delta\le\Im p\le11\pi/6-\delta\) on the enlarged
rectangle. On \(0<\Im u<2\pi\) let
\(g_a(u)=\sum_{m\ge0}\log(1-e^{-u-m/a})\), with the branches
continued from \(\Re u>0\). The second difference is
\[
 \log Q(y)=2g_a(p)-g_a(p+z)-g_a(p-z)
          =-z^2\int_{-1}^1(1-|s|)\,g_a''(p+sz)\dif s .
\]
For \(\Im u\) in a closed subinterval of \((0,2\pi)\) and
all \(\Re u\), one has
\[
       -g_a''(u)=\frac{a}{e^u-1}+O(1).
\]
Indeed, for \(f(u)=\log(1-e^{-u})\),
\(\int_0^\infty f''(u+t)\dif t=-f'(u)=-1/(e^u-1)\).
The error in replacing the sum by \(a\) times this
integral is bounded by
\(\int_{\mathbb R}|f'''(t+\ii\Im u)|\dif t\). This is
uniformly finite since \(f'''\) decays exponentially at both
ends and the imaginary parts stay away from its poles.

The real part of \(1/(e^{t+\ii\phi}-1)\) is
\[
 \frac12\left(\frac{\sinh t}{\cosh t-\cos\phi}-1\right).
\]
Its supremum over \(t\in\BR\) is zero if \(\cos\phi\le0\),
and \((1/|\sin\phi|-1)/2\) otherwise. In the latter case
the maximum occurs at the positive \(t\) where
\(\cosh t=1/\cos\phi\). Thus the supremum \(b_0\) over
\(\pi/6+\delta/2\le\phi\le11\pi/6-\delta/2\) satisfies
\(2+4b_0<4\). The reciprocal itself is bounded on the same
strip. For \(|\Im y|\le1\) and large \(a\), each \(p+sz\)
lies in this strip. The real part of the second-difference
formula then gives
\[
 \log|Q(y)|\le (4b_0+O(a^{-1}))(\Re y)^2+C(1+|\Re y|).
\]
Here the bounded imaginary part of \(y\) gives the linear
term through \(\Im(z^2)\). By the definition of \(V_a\) in
the proof of Lemma~\ref{lem:saddle}, the positive difference
\(4-(2+4b_0)\) absorbs this linear term and the factor
\(\sqrt a\sinh(y/\sqrt a)\). Hence for some \(\epsilon>0\),
\[
 |V_a(y)|\le C\exp\{(4-\epsilon)(\Re y)^2\},
            \ \  |\Im y|\le1 .
\]

In the real-axis formula \eqref{eq:fullweight} we may
replace \(J_{e^{-4\pi^2a}}\) by 1 with error
\(O(e^{-\eta a})\) in \(\widetilde E\). The bound just proved
makes \(V_a(y)\{K_5(y)-e^{-y^2}\}\) integrable there with
a bounded absolute integral, and the Jacobi product gives
\(J_{e^{-4\pi^2a}}-1=O(e^{-4\pi^2 a})\) on the real axis.
Use the difference of \(e^{\ii\lambda y}\) and
\(e^{-\ii\lambda y}\), divided by \(2\ii\), for the sine in
\eqref{eq:fullweight}, where \(\lambda=2\pi\sqrt a\).
For the positive exponential deform to the segment from
zero to \(e^{\ii\pi/6}\) followed by the horizontal ray from
that point. For the negative exponential use the reflected
contour. The intervening regions satisfy \(|\Im y|\le1\)
and \(|\arg y|\le\pi/6\). There are no denominator poles
because \(0<\Im(p\pm z)<2\pi\). By \eqref{eq:poisson},
the arcs around zero tend to zero. On the horizontal rays
and on the far vertical segments used in the deformation,
\[
 K_5(y)-e^{-y^2}=O(e^{-4(\Re y)^2}).
\]
Indeed, on the two rays \(\Re(y^2)\ge1/2\) and
\(|\Im y|=1/2\), and on the far vertical segments
\(|\Im y|\le1/2\) and \(\Re y\to\infty\).
The far vertical integrals tend to zero, and the
horizontal-ray contributions are \(O(e^{-\lambda/2})\)
because the Fourier exponentials have this modulus there.

On the two initial segments, move the term
\(-e^{-y^2}V_a(y)\) to the imaginary radii and the unit arcs
from \(\pm\ii\) to \(e^{\pm\ii\pi/6}\). The arc contributions
are \(O(e^{-\lambda/2})\). The integrals on the radii cancel
in the difference of the two Fourier integrals. Substitution
\(y=\pm\ii u\) gives the same expression on both since \(V_a\)
is odd and the Fourier exponentials both become \(e^{-\lambda u}\).

\smallskip
\noindent\textbf{The first correction.}\enspace
For \(|y|\le1\), use \(d_m=2e^{-c-m/a}/(1+e^{-c-m/a})^2\)
as in \eqref{eq:Q}. The bound \(|d_m|\le Ce^{-m/a}\) gives
\(\sum_m(|d_m|+|d_m|^2)=O(a)\), so
\[
 \log Q(y)=-\frac{2y^2}{a}\sum_{m\ge0}d_m+O(|y|^4/a).
\]
Consequently
\[
 V_a(y)/y=1+
 \left(2+\frac1{6a}-\frac2a\sum_{m\ge0}d_m\right)y^2+O(|y|^4).
\]
The sum divided by \(a\) is \(2/(1+e^c)+O(a^{-1})\).
The main term is the integral of
\(2e^{-c-u}/(1+e^{-c-u})^2\) on \(u\ge0\), and the
absolute derivative has a uniformly bounded integral.
The coefficient of \(y^2\) is therefore \(\sigma(c)+O(a^{-1})\).

Subtract the integrals for \(c\) and \(c_\infty\).
On the two segments the constant terms of the amplitude
\(V_a(y)/y\) cancel. In the first dual Gaussian of
\eqref{eq:poisson} use the saddle variables of
\eqref{eq:saddle}, writing
\(t_s=(2b/\lambda)^{1/3}\) and \(\nu=b/t_s^2\).
On \(y=e^{\pm\ii\pi/6}t_s s\), the factor \(y^2\)
is \(e^{\pm\ii\pi/3}t_s^2 s^2\). Replacing \(s^2\) by 1
in the saddle integral costs \(O(\nu^{-1/2})\) times its
absolute leading scale before the factor \(t_s^2\).
Indeed, on \(1/2\le s\le2\) we have
\(|s^2-1|\le C|w|/\sqrt\nu\) with \(w=\sqrt\nu(s-1)\),
and outside this interval the same exponential tail
bounds as in \eqref{eq:saddleterm} apply. For the higher
dual Gaussians the sum of absolute values is bounded by a
constant times the modulus of the \(n=2\) term, since
\(e^{-b(n^2-4)/(2t^2)}\le e^{-b(n^2-4)/2}\) on
\(0<t\le1\), where \(y=e^{\pm\ii\pi/6}t\). The largest
exponent of that term is at most \(-3\cdot2^{2/3}\nu/2\).
The local amplitude error
\(O(|y|^4+a^{-1}|y|^2)\) contributes \(O(a^{-2/3})\)
after division by \(H_0(a)\), by the same saddle bounds with
these powers of \(y\).

After multiplication by \(4/(\pi aH_0(a))\), the leading
terms of the two Fourier integrals in \eqref{eq:saddleterm}
are \(e^{\pm\ii\phase(a)}\). The factor \(y^2\) adds the
phases \(\pm\pi/3\) and the multiplier
\(t_s^2=\kappa a^{-1/3}\). Taking their difference divided
by \(2\ii\) gives the second line of \eqref{eq:complexE}.
The leading saddle error with the \(y^2\) factor is
\(O(t_s^2\nu^{-1/2})=O(a^{-1/2})\), since \(\nu\asymp a^{1/3}\).
The first line is \eqref{eq:E}. The integral is
holomorphic in \(c\) and real for real \(c\), as is the
error in the second line.

Cauchy's estimate on the larger rectangle gives
\(\partial_c E_a=O(a^{-1/3})\). For the error in the second
line of \eqref{eq:complexE}, integrate its derivative from
\(\Re c\) to \(c\). Since the error is real at \(\Re c\),
its imaginary part is \(O(a^{-1/2}|\Im c|)\). When
\(|\sin\phase(a)|\ge1/4\), the real part of \(E_a(c)\)
has the sign of this sine and modulus at least \(1/8\).
When \(|\sin\phase(a)|\le1/4\), we have
\(|\sin(\phase(a)+\pi/3)|>1/2\), and
\[
 \Im\sigma(c)=\frac{2\sin(\Im c)}{\cosh(\Re c)+\cos(\Im c)}
\]
has the sign of \(\Im c\) and modulus at least a fixed
positive multiple of \(|\Im c|\). For \(\Im c<0\) the
imaginary part of \(E_a(c)\) thus has the sign of
\(\Im c\sin(\phase(a)+\pi/3)\) and gives the lower bound in
\eqref{eq:complexElower}.
Finally \(\partial_\zeta=a^{-1}\partial_c\) at fixed \(a\),
so dividing the derivative estimate by the lower bound gives
the last inequality of \eqref{eq:complexElower}. \sq

\subsection{Comparing the heights of zeros}
\label{sec:heights-comparison}
For each \(a\) in the range of Theorem~\ref{thm:reverseheights}
away from the double point, we solve
\(|\widetilde G/\widetilde E|=1\) for the real coordinate as a
function of height. The zeros on this curve occur where 
a continuous argument of
\(-\widetilde G/\widetilde E\) is an integer multiple of \(2\pi\).

\smallskip
\noindent\textbf{The limiting curve.}\enspace
At \(x=0\) the dilogarithm series converge absolutely, and
we use the Fourier identity
\[
 \Re\LiTwo(e^{\ii v})=\pi^2/6-\pi v/2+v^2/4,
                 \ \  0\le v\le2\pi ,
\]
obtained by integrating the sawtooth series. By
\eqref{eq:reverseH}, for \(\pi/6\le v\le\pi\) this gives
\(\Re H(\ii v)=-\pi v/2-v^2/4<0\).
Also \(\Re H(x+\ii v)\to+\infty\) as \(x\to\infty\), and
\[
 \Re H'(x+\ii v)=
 \log\left|\frac{(e^{x+\ii v}+1)^2}{e^{x+\ii v}-1}\right|.
\]
Put \(t=e^x>1\), \(d=-\cos v\). The modulus in the
logarithm is
\((t^2-2dt+1)/\sqrt{t^2+2dt+1}\). For \(d\le0\) it is
at least \(\sqrt{t^2+1}>1\). For \(0\le d\le1\) its
derivative in \(t\) has the sign of
\(t^3+(1-2d^2)t+3d(t^2-1)>0\). Thus in this case
\(\Re H'\) is strictly increasing in \(x\) and is
eventually positive. Since \(\Re H\) starts negative in
both cases, it vanishes at just one \(x=X(v)>0\), with
\(\Re H'(X(v)+\ii v)>0\). The implicit function theorem
and the Cauchy--Riemann equations give
\begin{equation}
 B'(v)=\frac{|H'(X(v)+\ii v)|^2}{\Re H'(X(v)+\ii v)}>0 .
                   \label{eq:phaseorder}
\end{equation}

By \(\LiTwo(z^2)=2\LiTwo(z)+2\LiTwo(-z)\) we have
\(H(c+\ii\pi)=\Phi(c)+2\pi\ii c\) on \(\Re c>0\).
In particular \(X(\pi)=c_\infty\), \(B(\pi)=2\pi c_\infty\),
and \(B'(\pi)=(\ell^2+4\pi^2)/\ell\). Positivity of
\(B(\pi/6)\) and the numerical bound for \(\Lambda_0\) follow
by summing each dilogarithm through degree 96, with tail
at most \(|z|^{97}/(97^2(1-|z|))\). The real part in
\eqref{eq:reverseH} at \(v=\pi/6\) is negative at
\(x=0.44532970490\) and positive at \(x=0.44532970492\).
The tail bound for either series there is less than
\(6\cdot10^{-23}\). At \(v=\pi\), the same series gives
\(4.7936781941478776<c_\infty<4.7936781941478777\).
Substitution of these enclosures in \eqref{eq:reverseH} gives
\(2.58767532<B(\pi/6)<2.58767533\) and
\(11.63962<B(\pi)/B(\pi/6)<11.63963\).

\smallskip
\noindent\textbf{The exact curve.}\enspace
Fix \(\Lambda\) as in Theorem~\ref{thm:reverseheights}
and choose \(\pi/6<v_0<\Im p_\Lambda\). Write
\(k=ap\), \(p=x+\ii v\), \(\zeta=k-\ii\pi a\), and
\(Y=-\Im\zeta=a(\pi-v)\). For every sufficiently large \(a\)
we work in the range
\begin{equation}
 v_0\le v\le\pi-(\log a)^2/a,\ \  |x-X(v)|\le\epsilon ,
  \label{eq:reversetube}
\end{equation}
with \(\epsilon>0\) fixed and small. On this set
\(\Re H'(p)\) has a positive lower bound and \(c=p-\ii\pi\)
lies in a compact rectangle covered by
Lemma~\ref{lem:complexremainder}. The gauge factor
\(B(a,\zeta)\) is nonzero there.

At fixed \(a\), let \(D(a,\zeta)\) be the logarithmic
derivative \(\partial_\zeta(-\widetilde G/\widetilde E)/
(-\widetilde G/\widetilde E)\).
We use
\(\sin(2\pi\zeta)=e^{2\pi\ii\zeta}(1-e^{-4\pi\ii\zeta})/(2\ii)\).
The factor \(1-e^{-4\pi\ii\zeta}\) differs from 1 by
\(O(e^{-4\pi Y})\), so the Gaussian has no zeros in
\eqref{eq:reversetube}. Equations \eqref{eq:A},
\eqref{eq:G} and \eqref{eq:complexElower} give, uniformly there,
\begin{align}
 \log|\widetilde G/\widetilde E|&=a\Re H(p)+O(a^{1/3}),\nonumber\\
 D&=H'(p)+O(a^{-1}+Y^{-1}).
          \label{eq:reverseD}
\end{align}
The Gaussian exponent is \(a\Phi(c)+2\pi\ii ac=aH(p)\).
By \eqref{eq:complexE} and \eqref{eq:complexElower},
\(\log|E_a(c)|=O(\log a)\), since \(Y\ge(\log a)^2\).
The contribution from \(-\log H_0(a)\) is \(O(a^{1/3})\).
In the derivative estimate the logarithmic derivative of
\(1-e^{-4\pi\ii\zeta}\) is \(O(e^{-4\pi Y})\), and the
derivatives of the Gaussian prefactor and of the remainder
are bounded by \(O(a^{-1})\) and \(O(Y^{-1})\), respectively.

The modulus equation has exactly one solution \(x=x_a(v)\)
in \eqref{eq:reversetube}. Indeed \(\log|\widetilde G/\widetilde E|\)
has opposite signs at \(x=X(v)\pm\epsilon\) and its derivative
in \(x\) is \(a\Re D>0\). The mean value theorem and
\eqref{eq:reverseD} give \(x_a(v)=X(v)+O(a^{-2/3})\)
uniformly in \(v\). The solution is continuous in \((a,v)\).

Choose a continuous argument \(\psi_a(v)\) of
\(-\widetilde G/\widetilde E\) on this curve for all large
\(a\) and \(v\) in \eqref{eq:reversetube}. The domain in \((a,v)\)
is simply connected, since the two bounds on \(v\) are
continuous and strictly separated. With a fixed choice of
the lift we have
\begin{equation}
 \frac{\partial\psi_a}{\partial v}
       =a\,\frac{|D|^2}{\Re D}>0,\ \ \psi_a(v)=aB(v)+O(a^{1/3}).
             \label{eq:exactphase}
\end{equation}
For the derivative, the vanishing of the real part of the
logarithm along the curve gives
\(x_a'(v)=\Im D/\Re D\). The imaginary part of
\(aD(x_a'(v)+\ii)\) gives the formula.

To estimate the argument, use the logarithms of the
Gaussian factors in \eqref{eq:reverseD}. Their imaginary
part, with a fixed determination, is \(a\Im H(p)+O(1)\).
For the remainder, on each interval of \(a\) where
\(|\sin\phase(a)|\ge1/4\), the sign of \(\Re E_a(c)\)
is fixed, by the proof of Lemma~\ref{lem:complexremainder}.
On each complementary interval the sign of \(\Im E_a(c)\)
is fixed.
The argument varies by at most \(\pi\) on each of these
connected portions of the curve domain. By \eqref{eq:phase}
there are \(O(a^{1/3})\) such intervals up to \(a\), counting
from a fixed sufficiently large starting value. Thus the
remainder contributes \(O(a^{1/3})\) to the continuous
argument. Finally \(x_a(v)-X(v)=O(a^{-2/3})\), so
\(a\Im H(x_a(v)+\ii v)=aB(v)+O(a^{1/3})\).

\par\smallskip\noindent
\textbf{Proof of Theorem~\ref{thm:reverseheights}.}\enspace
Write \(A=A_j\). We join the two descriptions on
\(b_j\le a-A\le2b_j\), with \(b_j=A^{5/12}\). Here
\(b_j=o(\sqrt A)\) allows the use of \eqref{eq:reverseuniform},
and \(A^{1/3}=o(b_j)\) lets us separate the phase of the zero
from the phase on the upper boundary of \eqref{eq:reversetube}.
By
Lemma~\ref{lem:reversemodel}, the lower zero is simple and
below the line for \(0<a-A\le2b_j\). Its depth is \(O(1+b_j)\),
so it also lies above the real axis. At \(a=A+b_j\) its
depth is \(Y=mb_j+O(1)\), its real coordinate divided by
\(a\) tends to \(c_\infty\), and \(v\to\pi\). Thus it lies
in \eqref{eq:reversetube} and determines an integer \(n_j\)
by \(\psi_a(v)=2\pi n_j\). Since \(B'(\pi)m=B(\pi)\),
Taylor expansion gives
\[
 aB(v)=aB(\pi)-B'(\pi)Y+O(Y^2/a)=A B(\pi)+O(1).
\]
Consequently \(2\pi n_j=A B(\pi)+O(A^{1/3})\).

For every \(a\in[A+b_j,\Lambda A]\) the upper boundary of
\eqref{eq:reversetube} has phase
\(aB(\pi)+O(A^{1/3}+(\log a)^2)>2\pi n_j\), since
\(a-A\ge b_j\) and \(A^{1/3}+(\log a)^2=o(b_j)\).
At the lower boundary
\(B(v_0)<B(\pi)/\Lambda\) and \(a\le\Lambda A\), so
\(\psi_a(v_0)<2\pi n_j\). The phase is strictly increasing
in \(v\), giving a unique solution to \(\psi_a(v)=2\pi n_j\)
in the tube. It is a simple zero of \(\IZ\), since
\(D\ne0\) and \(\widetilde E\ne0\) there. The same depth
and real-coordinate estimates place the local branch in
the tube throughout \(A+b_j\le a\le A+2b_j\). Its phase
remains \(2\pi n_j\) by continuity, so the solutions agree
on the overlap.

For indices \(j,j+2\), \eqref{eq:innergap} compares the
heights for \(A_{j+2}\le a\le a_*\), where \(a_*=A+2b_j\).
At \(a_*\) both zeros also lie on the exact curve. Indeed,
\(A_{j+2}-A_j\to1/c_\infty\) and \(b_{j+2}\sim b_j\), so
\(a_*-A_{j+2}\ge b_{j+2}\) for large \(j\). Their depths tend to
infinity, and their height difference tends to \(m/c_\infty\).
All intermediate heights on the curve have \(Y\to\infty\)
and \(p\to c_\infty+\ii\pi\). Hence by
\eqref{eq:reverseD}--\eqref{eq:exactphase} the phase
difference tends to
\((m/c_\infty)(\ell^2+4\pi^2)/\ell=2\pi\).
At the two zeros the phases are integral multiples of
\(2\pi\), so the difference equals \(2\pi\) for all
sufficiently large \(j\). It is constant on
\([a_*,\Lambda A]\), where both zeros continue on the same
curve. Strict increase of the phase gives
\eqref{eq:reverseorder} on this interval.

If \(a/A\to\lambda\) along the part of the interval with
\(a\ge a_*\), then \eqref{eq:exactphase} and the bound on
\(2\pi n_j\) give \(B(v)\to B(\pi)/\lambda\).
Both zeros tend to \(p_\lambda\) after division by \(a\),
since the other phase differs by \(2\pi\) and
\(x_a(v)-X(v)\to0\). By the mean value theorem applied to
\eqref{eq:exactphase}, the height difference equals
\(2\pi\Re D/|D|^2\) at an intermediate height.
Equation~\eqref{eq:reverseD} there gives
\eqref{eq:reverselimit}. For \(a\le a_*\) we have
\(\lambda=1\), and when \(a-A_{j+2}\to\infty\) the same
limits follow from \eqref{eq:reverseuniform} and
\eqref{eq:innergap}, since
\(H'(p_1)=\ell+2\pi\ii\). \sq

For fixed \(a\), write \(T=av\) and
\(k=ax_a(v)+\ii T\) on the exact curve. At the heights
\(T_1<T_2\) of two zeros with consecutive phase values
\(2\pi n\) and \(2\pi(n+1)\), integrating
\eqref{eq:exactphase} gives
\begin{equation}
     \int_{T_1}^{T_2}
       \frac{|D(a,k-\ii\pi a)|^2}{\Re D(a,k-\ii\pi a)}
       \dif T=2\pi .
                 \label{eq:phasecorr}
\end{equation}
More generally, suppose two zeros \(k_1,k_2\) have the same
\(a,T\) and \(\Re k_1<\Re k_2\). If neither summand vanishes
on the intervening horizontal segment, then 
\(\log|\widetilde G/\widetilde E|\) is zero at
both ends. Its change along the segment is
\(\int_{\Re k_1}^{\Re k_2}\Re D(a,r+\ii(T-\pi a))\dif r=0\).
A strict sign for \(\Re D\) throughout this segment
precludes such a pair.

At the lower scaled height \(v=\pi/7\), the Fourier amplitude
on the real axis has no integrable bound uniform in \(a\).
The limiting curve extends to this height by the same uniqueness
argument. At
\(p=X(\pi/7)+\ii\pi/7\), the same dilogarithm truncation
gives
\[
 0.35055610170<X(\pi/7)<0.35055610172,\ \ 
 4.44<\Re\{2\coth(p/2)\}<4.45 .
\]
The limiting phase equation gives
\(13.7484<B(\pi)/B(\pi/7)<13.7486\) for the corresponding
parameter ratio. For
\(c=p-\ii\pi\) and each fixed \(y>0\), the expansion
of \(\log Q(y)\) in \eqref{eq:Q} gives
\(\log Q(y)=-2y^2a^{-1}\sum_m d_m+O_y(a^{-1})\).
The Riemann sum tends to \(2/(1+e^c)\), so
\[
 V_a(y)/y\ \to\
       \exp\{2\tanh(c/2)y^2\}=\exp\{2\coth(p/2)y^2\}.
\]
Since \(K_5(y)-e^{-y^2}=-e^{-4y^2}+O(e^{-9y^2})\),
the limiting modulus of the Fourier amplitude grows
exponentially in \(y^2\). Thus
\(|V_a(y)\{K_5(y)-e^{-y^2}\}|\) has no integrable majorant
independent of \(a\) on the positive real axis.
The real-axis Fourier estimate therefore does not apply at
this scaled height. At a much larger parameter ratio,
Section~\ref{sec:order-change} gives a numerical example of a
height reversal.

\subsection{Order for two indices}
\label{sec:alladmissible}
For the sign of the height difference we can compare any
two indices satisfying \eqref{eq:widephase}. By
Theorem~\ref{thm:rankcount}, \(A_j<A_l\) for sufficiently
large \(j<l\). We compare the heights at each \(a\) from
\(A_l\) to \(\Lambda A_j\) when \(A_l\le\Lambda A_j\).

\begin{theorem}\label{thm:allreverse}
Fix \(1<\Lambda<\Lambda_0\). For every sufficiently large
\(j\) satisfying \eqref{eq:widephase} and every \(l>j\)
satisfying the same condition, if \(A_l\le\Lambda A_j\), then
\begin{equation}
       \Im k_l^-(a)>\Im k_j^-(a)
       \ \ \bigl(A_l\le a\le\Lambda A_j\bigr).
       \label{eq:allreverse}
\end{equation}
In particular this applies to every pair of consecutive double
points in the family of Theorem~\ref{thm:rankcount} once \(j\) is
sufficiently large.
\end{theorem}

\par\smallskip\noindent\proof
Put \(A=A_j\), \(s=A_l-A\), \(b_j=A^{5/12}\), and
\(b_l=A_l^{5/12}\). By the uniform spacing estimate of
Theorem~\ref{thm:rankcount},
\(s\ge(l-j)/(4c_\infty)\) for all sufficiently large \(j\).
Write \(a=A_l+t\) and \(Y_i(a)=\pi a-\Im k_i^-(a)\).
We first prove \(Y_j(a)>Y_l(a)\) for
\(0\le t\le\min\{2b_l,\Lambda A-A_l\}\).

If \(s\le4b_j\), then \(s+t=O(b_j)=o(\sqrt A)\), since
\(A_l\le\Lambda A\). Equation~\eqref{eq:reverseuniform}
gives \(Y_j-Y_l=y(t+s)-y(t)+o(1)\) uniformly in the
stated range. This is bounded below by
\(y(t+1/(4c_\infty))-y(t)+o(1)\). The difference of the
two model depths has a positive minimum on each compact
\(t\)-interval and a positive limit at infinity, since
\(y'(t)\to m>0\).

Suppose \(s>4b_j\). The zero from index \(j\) already lies
on the exact curve. Its phase equation and
\eqref{eq:exactphase} give, for \(v=\Im k_j^-(a)/a\),
\[
 a\{B(\pi)-B(v)\}=B(\pi)(s+t)+O(A^{1/3}).
\]
Along a sequence with \(s/A\to0\) we have
\(\pi-v=O((s+t)/A)\), since \(B'\) has a positive lower
bound and \(A^{1/3}=o(s)\). Taylor expansion at \(\pi\)
then gives
\[
 Y_j(a)=m(s+t)+O\bigl(A^{1/3}+(s+t)^2/A\bigr),
 \ \  m=B(\pi)/B'(\pi).
\]
Since \(t=O(b_l)=O(s)\), both errors are \(o(s)\).
By Lemma~\ref{lem:reversemodel} the other zero has
\(Y_l(a)=mt+O(1)\) throughout this interval. Thus
\(Y_j-Y_l=ms+o(s)>0\).

On any subsequence with \(s/A\ge\epsilon>0\), the phase
equation gives
\(B(v)\le B(\pi)/(1+\epsilon)+o(1)\).
By continuity at \(\pi\), \(\pi-v\) is then bounded below
by a positive constant depending on \(\epsilon\). Hence
\(Y_j\) is at least a positive multiple of \(a\), while
\(Y_l=O(1+b_l)=o(a)\). These alternatives exhaust any
sequence of failures with \(j\to\infty\), so the order
holds uniformly over the indicated indices and values of \(t\).

If \(A_l+2b_l<\Lambda A\), both zeros lie on the exact
curve for \(A_l+2b_l\le a\le\Lambda A\). At \(a=A_l+2b_l\)
their phases are ordered by \eqref{eq:exactphase} and
differ by a positive integral multiple of \(2\pi\).
That integer is constant along the two branches, giving
\eqref{eq:allreverse} on the rest of the interval.
Finally, for each fixed \(\eta>0\) the count
\eqref{eq:doublecount} gives
\(D((1+\eta)A_j)-D(A_j)>0\) for all sufficiently large \(j\).
Thus \(A_l/A_j\to1\) for consecutive members, proving the
last assertion. \sq

\section{Toward cusp-form \texorpdfstring{\(L\)}{L}-functions}
\label{sec:extensions}
We test whether first-meeting gaps near \(1\) and \(3/2\)
also occur for the odd primitive character of conductor \(3\),
the eta-function \(\eta(s)\), and the \(L\)-function of
Ramanujan's \(\Delta\). The kernels are real on the integration
contour, so conjugation and the imaginary period \(2\pi\ii a\)
give the adjoint symmetry \eqref{eq:adjoint} in each case.
The terminal offset bounds for \(K_5\) depend on the kernel.

\smallskip
\subsection{Odd character of conductor 3}
Let \(D(s)=L(s,\chi_{-3})\), where the odd primitive character
\(\chi_{-3}\) takes the values \(1,-1,0\) at \(1,2,0\bmod 3\),
respectively. See here and below \cite{SteinModForms}.
Its theta kernel and Mellin transform are
\begin{equation}
 \begin{aligned}
 K_3(y)&=y\sum_{n\ge1}n\chi_{-3}(n)e^{-n^2y^2},\\
 2\int_0^\infty K_3(y)y^{s-1}\dd y
   &=\Gamma\!\left(\frac{s+1}{2}\right)D(s).
 \end{aligned}
 \label{chi3:eq:mellin}
\end{equation}
Termwise integration gives the Mellin identity for \(\Re s>1\).
Poisson summation on the three residue classes, with the Gauss
sum \(\ii\sqrt3\) of \(\chi_{-3}\), gives
\(K_3(y)=(\sqrt c/y)K_3(c/y)\) for \(c=\pi/3\).
Thus the series at infinity and its transform at zero give
Gaussian decay in \(y\) and \(1/y\), respectively. This
extends the Mellin identity to every \(s\), with removable
singularities on the right. For \(a>0\) put \(q=e^{-1/a}\).
The integral over the positive real axis is
\begin{equation}
 I(a,k)=\int_0^\infty K_3(x/\sqrt a)\,
   \frac{(q^{2x};q)_\infty(q^{-2x};q)_\infty}
        {(q^{k+2x};q)_\infty(q^{k-2x};q)_\infty}\dd x ,
 \ \ 0<\Im k<2\pi a.
   \label{chi3:eq:real}
\end{equation}

In \eqref{eq:normal}, replace \(\IZ\) by \(I\) and
\(\Gamma(k+1/2)\) by \(\Gamma(k+1)\). With this normalization,
the proof of Proposition~\ref{prop:germ} gives the limit
\(D(2k+1)\) locally uniformly for \(\Im k>0\).

We continued the first nine positive-height zeros
\(s_N=1/2+2\ii T_N^\circ\) from near their classical positions
\(-1/4+\ii T_N^\circ\). The table lists the computed first meetings
and the indices \(j_N=\lfloor2r_N^*\rfloor\). The first seven
real gaps decrease from \(1.082153\) to \(1.001151\), and the
eighth is \(1.404822\).

\begin{center}
\small
\renewcommand{\arraystretch}{1.12}
\begin{tabular}{@{}r r r r r r r@{}}\toprule
$N$&$T_N^\circ$&$a_N^*$&$\pi a_N^*$&$r_N^*$&$j_N$&$r_N^*-r_{N-1}^*$
\\\midrule
1 & 4.019869 & 0.6991213 & 2.196354 & 1.6214647 & 3 &
\multicolumn{1}{c}{---} \\
2 & 5.624603 & 0.8749403 & 2.748706 & 2.7036174 & 5 & 1.082153 \\
3 & 7.852310 & 1.1059411 & 3.474416 & 3.7174981 & 7 & 1.013881 \\
4 & 9.130999 & 1.3422456 & 4.216789 & 4.7230589 & 9 & 1.005561 \\
5 & 10.227885 & 1.5780567 & 4.957611 & 5.7263705 & 11 & 1.003312 \\
6 & 12.029707 & 1.8132558 & 5.696511 & 6.7287146 & 13 & 1.002344 \\
7 & 13.288934 & 2.0492163 & 6.437803 & 7.7304279 & 15 & 1.001713 \\
8 & 14.109082 & 2.2886425 & 7.189983 & 8.7315787 & 17 & 1.001151 \\
9 & 15.372520 & 2.8786758 & 9.043627 & 10.1364005 & 20 & 1.404822 \\
\bottomrule\end{tabular}    
\end{center}
\noindent
For zeros 8 and 9 the values of \(j_N/2\) are \(8.5\) and \(10\).
Their difference is \(3/2\). The offset
\(u_N^*=r_N^*-j_N/2\) changes by \(0.1364005-0.2315787\),
giving the real gap \(1.4048218\) by \eqref{eq:gapbound}.

\subsection{Tracing the conductor 3 zeros}
\begin{figure}[ht!]
\begin{center}\setlength{\unitlength}{1pt}\begin{picture}(364,196)%
\small\linethickness{0.4pt}%
\put(35,21){\line(1,0){302}}\put(35,21){\line(0,1){160}}%
\put(340,18){\makebox(0,0)[l]{$\Re k$}}%
\put(34,188){\makebox(0,0)[l]{$\Im k$}}%
\put(48.26,21){\line(0,-1){3}}%
\put(48.26,15){\makebox(0,0)[t]{0}}%
\put(89.06,21){\line(0,-1){3}}%
\put(89.06,15){\makebox(0,0)[t]{2}}%
\put(129.86,21){\line(0,-1){3}}%
\put(129.86,15){\makebox(0,0)[t]{4}}%
\put(170.66,21){\line(0,-1){3}}%
\put(170.66,15){\makebox(0,0)[t]{6}}%
\put(211.46,21){\line(0,-1){3}}%
\put(211.46,15){\makebox(0,0)[t]{8}}%
\put(252.26,21){\line(0,-1){3}}%
\put(252.26,15){\makebox(0,0)[t]{10}}%
\put(293.06,21){\line(0,-1){3}}%
\put(293.06,15){\makebox(0,0)[t]{12}}%
\put(333.86,21){\line(0,-1){3}}%
\put(333.86,15){\makebox(0,0)[t]{14}}%
\put(35,27.50){\line(-1,0){3}}%
\put(29,27.50){\makebox(0,0)[r]{7}}%
\put(35,53.50){\line(-1,0){3}}%
\put(29,53.50){\makebox(0,0)[r]{9}}%
\put(35,79.50){\line(-1,0){3}}%
\put(29,79.50){\makebox(0,0)[r]{11}}%
\put(35,105.50){\line(-1,0){3}}%
\put(29,105.50){\makebox(0,0)[r]{13}}%
\put(35,131.50){\line(-1,0){3}}%
\put(29,131.50){\makebox(0,0)[r]{15}}%
\put(35,157.50){\line(-1,0){3}}%
\put(29,157.50){\makebox(0,0)[r]{17}}%
{\color{trackone}\linethickness{0.9pt}%
\polyline(43.16,119.92)(45.02,120.76)(45.47,120.95)(45.79,121.08)
(46.14,121.23)(46.54,121.39)(47.00,121.57)(47.51,121.77)
(48.09,121.99)(48.69,122.22)(49.42,122.49)(50.23,122.79)
(51.15,123.12)(52.18,123.49)(53.32,123.90)(53.89,124.10)
(55.22,124.57)(56.70,125.10)(58.34,125.67)(60.14,126.31)
(62.13,127.01)(63.10,127.35)(65.37,128.15)(67.86,129.03)
(69.33,129.55)(71.83,130.43)(73.49,131.01)(75.02,131.54)
(76.42,132.03)(78.38,132.70)(80.36,133.38)(82.19,134.00)
(83.86,134.56)(85.39,135.07)(87.93,135.90)(90.05,136.58)
(91.83,137.15)(93.44,137.66)(94.90,138.11)%
\polyline(94.90,138.11)(97.31,138.84)(99.23,139.41)
(100.73,139.84)(103.02,140.50)(104.96,141.05)(106.54,141.50)
(109.09,142.20)(110.90,142.67)(113.34,143.27)(114.94,143.64)
(117.14,144.15)(118.70,144.51)(120.98,145.04)(122.60,145.42)
(124.94,145.95)(126.53,146.31)(128.74,146.78)(131.48,147.30)
(133.07,147.56)(135.05,147.86)(137.54,148.21)(139.10,148.41)
(141.18,148.69)(142.78,148.91)(144.94,149.21)(146.52,149.43)
(148.86,149.77)(150.51,150.02)(152.84,150.35)(154.41,150.57)
(156.58,150.84)(159.22,151.09)(162.00,151.25)(164.65,151.30)
(167.16,151.27)(169.61,151.22)(172.14,151.15)(174.81,151.09)%
\polyline(174.81,151.09)(176.37,151.06)(178.51,151.03)
(180.13,151.01)(182.68,151.00)(184.57,150.99)(187.34,151.00)
(189.27,151.00)(191.99,151.00)(193.85,150.99)(196.39,150.94)
(198.05,150.89)(200.23,150.76)(202.74,150.51)(202.90,150.49)
(205.08,150.14)(207.68,149.55)(210.15,148.87)(212.28,148.22)
(214.27,147.61)(216.32,146.99)(218.57,146.33)(221.06,145.62)
(222.56,145.21)(224.63,144.65)(226.23,144.23)(228.78,143.56)
(230.71,143.06)(231.56,142.85)(234.13,142.19)(236.36,141.62)
(238.29,141.12)(239.96,140.68)(242.57,139.97)(244.79,139.35)
(246.68,138.81)(248.28,138.32)(250.70,137.53)(252.43,136.90)%
\polyline(252.43,136.90)(254.53,136.03)(256.51,134.98)
(258.02,133.89)(259.10,132.85)(259.93,131.87)(260.68,130.91)
(261.43,129.95)(262.25,128.93)(263.16,127.86)(263.44,127.55)
(264.36,126.55)(265.70,125.20)(267.25,123.73)(268.81,122.32)
(270.41,120.93)(271.34,120.12)(272.69,118.97)(273.74,118.08)
(275.39,116.66)(276.63,115.59)(277.66,114.68)(279.24,113.26)
(280.52,112.07)(281.58,111.04)(282.48,110.15)(283.14,109.48)
(284.29,108.25)(285.24,107.18)(286.02,106.25)(287.16,104.80)
(288.04,103.54)(288.72,102.46)(289.62,100.77)(290.19,99.34)
(290.49,98.12)(290.51,96.50)(289.94,94.99)(288.97,93.81)%
\polyline(288.97,93.81)(288.01,92.89)(287.21,92.11)
(286.55,91.39)(285.98,90.66)(285.47,89.89)(285.03,89.05)
(284.66,88.17)(284.54,87.82)(284.17,86.37)(283.95,84.99)
(283.84,83.81)(283.78,82.75)(283.74,81.65)(283.71,80.43)
(283.67,79.10)(283.61,77.67)(283.51,76.18)(283.36,74.63)
(283.12,73.01)(282.78,71.33)(282.32,69.59)(281.85,68.16)
(281.43,67.05)(280.77,65.59)(280.26,64.58)(279.44,63.13)
(278.80,62.12)(277.77,60.66)(276.98,59.65)(275.76,58.22)
(274.83,57.23)(273.40,55.83)(272.33,54.86)(270.68,53.48)
(269.44,52.53)(267.55,51.17)(266.55,50.51)(265.28,49.70)%
\polyline(265.28,49.70)(264.12,49.01)(262.20,47.94)
(260.45,47.03)(258.85,46.28)(257.40,45.64)(254.97,44.70)
(253.15,44.11)(250.91,43.54)(248.64,43.19)(247.06,43.13)
(246.23,43.17)(245.38,43.25)(244.44,43.40)(243.38,43.62)
(242.25,43.85)(241.10,44.01)(240.02,44.04)(239.17,43.92)
(238.55,43.74)(238.10,43.53)(237.73,43.31)(237.42,43.07)
(237.13,42.79)(236.88,42.49)(236.67,42.18)(236.48,41.85)
(236.33,41.50)(236.19,41.15)(236.07,40.79)(235.96,40.42)
(235.86,40.04)(235.75,39.65)(235.64,39.25)(235.52,38.84)
(235.38,38.41)(235.22,37.96)(235.02,37.50)(234.78,37.01)%
\polyline(234.78,37.01)(234.49,36.49)(234.14,35.95)
(233.73,35.36)(233.23,34.75)(232.63,34.08)(231.93,33.37)
(231.11,32.61)(230.16,31.79)(229.09,30.93)(227.97,30.05)
(226.99,29.38)(226.96,29.37)(226.93,29.35)(226.90,29.34)
(226.87,29.33)(226.84,29.32)(226.81,29.31)(226.78,29.31)
(226.76,29.30)(226.73,29.30)(226.71,29.29)(226.68,29.29)
(226.66,29.30)(226.64,29.30)(226.62,29.30)(226.60,29.31)
(226.58,29.32)(226.56,29.33)(226.54,29.34)(226.52,29.36)
(226.51,29.38)(226.49,29.40)(226.48,29.42)(226.47,29.44)
(226.45,29.47)(226.44,29.50)(226.43,29.53)(226.42,29.56)%
\polyline(226.42,29.56)(226.42,29.60)(226.41,29.63)
(226.40,29.67)(226.40,29.72)(226.39,29.76)(226.39,29.81)
(226.39,29.86)(226.38,29.91)(226.38,29.97)%
\put(43.16,119.92){\color{white}\circle*{4.4}}
\put(43.16,119.92){\circle{4.4}}%
\put(45.16,126.92){\makebox(0,0)[l]{\scriptsize 8}}%
\put(226.38,29.97){\circle*{4.4}}%
}%
{\color{trackthree}\linethickness{0.9pt}%
\polyline(43.16,136.34)(45.34,137.03)(45.88,137.21)(46.26,137.33)
(46.68,137.47)(47.17,137.63)(47.72,137.81)(48.35,138.02)
(49.07,138.27)(49.80,138.52)(50.71,138.83)(51.74,139.19)
(52.89,139.59)(54.19,140.05)(55.65,140.56)(56.37,140.82)
(58.08,141.42)(59.98,142.10)(62.09,142.84)(64.41,143.66)
(65.79,144.14)(68.14,144.95)(68.21,144.98)(69.78,145.52)
(71.22,146.01)(73.66,146.84)(75.48,147.46)(77.16,148.03)
(78.69,148.54)(80.08,149.01)(82.39,149.78)(84.51,150.48)
(86.45,151.12)(87.41,151.43)(89.85,152.22)(92.08,152.95)
(94.12,153.60)(95.96,154.19)(97.64,154.71)%
\polyline(97.64,154.71)(99.15,155.18)(101.65,155.95)
(103.75,156.59)(105.65,157.17)(107.37,157.69)(108.91,158.14)
(111.45,158.86)(113.31,159.38)(115.93,160.10)(117.12,160.43)
(118.73,160.87)(120.17,161.26)(122.50,161.90)(124.27,162.36)
(126.77,162.98)(128.42,163.36)(130.66,163.85)(132.21,164.19)
(134.47,164.67)(136.09,165.01)(138.45,165.52)(140.13,165.89)
(142.51,166.41)(144.14,166.76)(146.42,167.23)(147.96,167.52)
(150.10,167.89)(152.79,168.29)(154.39,168.49)(156.41,168.72)
(158.98,169.00)(160.61,169.17)(162.81,169.40)(164.38,169.57)
(166.75,169.84)(168.48,170.05)(171.02,170.36)(172.79,170.58)%
\polyline(172.79,170.58)(175.30,170.89)(177.01,171.09)
(179.36,171.35)(180.93,171.49)(183.07,171.64)(185.67,171.74)
(188.41,171.73)(191.04,171.63)(193.56,171.48)(196.06,171.31)
(198.66,171.13)(201.45,170.95)(203.08,170.86)(205.34,170.74)
(207.06,170.65)(209.79,170.54)(211.82,170.46)(213.48,170.39)
(216.11,170.30)(218.23,170.22)(219.99,170.16)(222.75,170.04)
(224.80,169.94)(227.61,169.77)(229.37,169.62)(231.57,169.37)
(233.86,169.01)(236.32,168.46)(238.51,167.81)(240.45,167.14)
(242.27,166.45)(244.10,165.75)(246.06,165.01)(248.18,164.22)
(250.48,163.39)(251.85,162.91)(253.75,162.26)(255.22,161.77)%
\polyline(255.22,161.77)(257.58,161.00)(259.38,160.42)
(260.90,159.94)(263.31,159.17)(265.01,158.63)(266.80,158.06)
(268.37,157.57)(270.83,156.77)(272.94,156.08)(274.77,155.47)
(276.34,154.94)(278.77,154.08)(280.82,153.33)(282.56,152.67)
(284.02,152.08)(286.21,151.13)(287.75,150.39)(289.59,149.36)
(291.22,148.19)(292.38,147.01)(293.15,145.91)(293.73,144.88)
(294.25,143.90)(294.79,142.90)(295.40,141.86)(296.10,140.75)
(296.87,139.65)(297.81,138.41)(298.88,137.11)(300.05,135.76)
(301.34,134.35)(302.76,132.86)(303.61,131.97)(304.81,130.74)
(305.73,129.78)(307.16,128.28)(308.24,127.15)(309.11,126.20)%
\polyline(309.11,126.20)(310.46,124.72)(311.54,123.47)
(312.44,122.40)(313.20,121.48)(314.33,120.01)(314.94,119.18)
(315.71,118.07)(316.34,117.11)(317.26,115.60)(317.96,114.30)
(318.51,113.18)(319.22,111.42)(319.65,110.01)(319.91,108.81)
(320.03,107.78)(319.98,106.20)(319.73,105.10)(319.14,103.90)
(318.20,102.81)(317.07,101.91)(315.98,101.13)(315.03,100.42)
(314.22,99.75)(313.52,99.06)(312.91,98.33)(312.36,97.56)
(311.89,96.74)(311.49,95.88)(311.40,95.65)(310.93,94.23)
(310.60,92.85)(310.38,91.68)(310.21,90.64)(310.05,89.56)
(309.87,88.37)(309.65,87.05)(309.39,85.65)(309.08,84.17)%
\polyline(309.08,84.17)(308.68,82.63)(308.18,81.02)
(307.56,79.34)(306.81,77.61)(306.32,76.62)(305.61,75.31)
(305.03,74.34)(304.05,72.85)(303.28,71.79)(302.08,70.27)
(301.19,69.22)(299.81,67.74)(298.77,66.72)(297.18,65.25)
(295.99,64.23)(295.01,63.43)(293.38,62.18)(291.99,61.17)
(290.78,60.34)(288.78,59.04)(287.14,58.04)(285.61,57.15)
(284.34,56.46)(282.27,55.37)(280.39,54.44)(278.70,53.66)
(277.18,52.99)(275.81,52.42)(273.56,51.56)(271.52,50.85)
(269.92,50.36)(267.72,49.80)(265.25,49.37)(263.57,49.24)
(262.63,49.26)(261.70,49.34)(260.72,49.52)(259.70,49.81)%
\polyline(259.70,49.81)(258.72,50.22)(258.30,50.43)
(257.87,50.68)(257.38,50.99)(256.81,51.42)(256.73,51.48)
(256.66,51.54)(256.58,51.61)(256.50,51.68)(256.43,51.74)
(256.35,51.81)(256.28,51.88)(256.21,51.95)(256.14,52.02)
(256.07,52.09)(256.00,52.16)(255.94,52.23)(255.87,52.30)
(255.81,52.38)(255.75,52.45)(255.69,52.52)(255.63,52.60)
(255.57,52.67)(255.52,52.75)(255.47,52.82)(255.42,52.90)
(255.37,52.97)(255.33,53.05)(255.29,53.13)(255.25,53.20)
(255.22,53.28)(255.18,53.36)(255.16,53.44)(255.13,53.52)
(255.11,53.59)(255.09,53.67)(255.07,53.75)(255.06,53.83)%
\polyline(255.06,53.83)(255.05,53.91)(255.04,53.99)(255.04,54.07)%
\put(43.16,136.34){\color{white}\circle*{4.4}}
\put(43.16,136.34){\circle{4.4}}%
\put(45.16,143.34){\makebox(0,0)[l]{\scriptsize 9}}%
\put(255.04,54.07){\circle*{4.4}}%
} 
\end{picture}\end{center}
\caption{Numerical trajectories for the eighth and ninth zeros
of \(L(s,\chi_{-3})\) and their proposed first meetings.
The numbered open circles give the classical positions in the
$k$-plane.
As $a$ decreases, each curve ends at the filled circle of the
same color.
The computed meeting parameters with the adjoint are
\(a\simeq2.288643\) for zero 8 and \(a\simeq2.878676\) for zero 9.}
\label{chi3:fig:curves}
\end{figure}
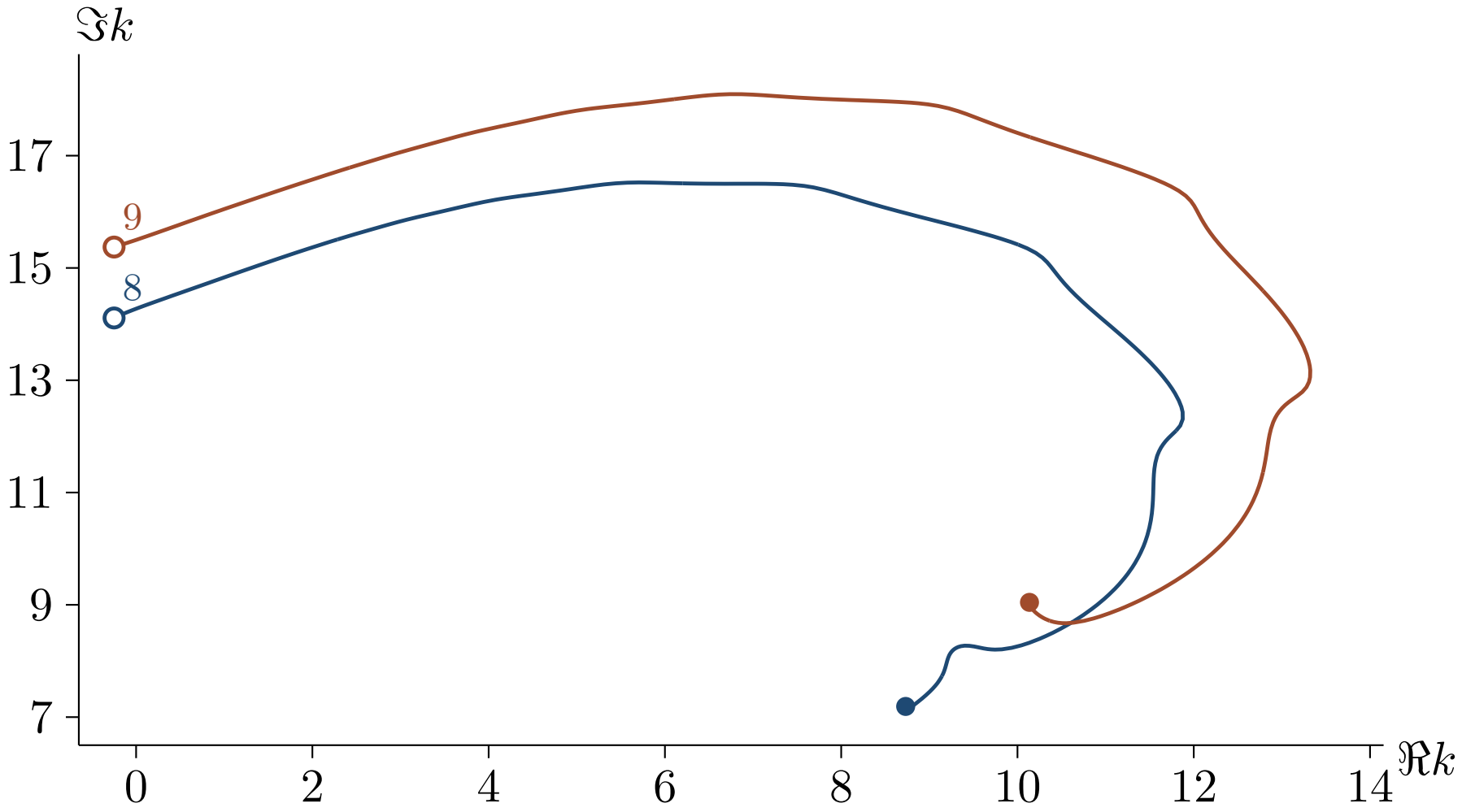

To start the traces at finite \(a\), we use the first correction
in \(h=1/a\). The two Gaussian bounds for \(K_3\) allow the
argument of Proposition~\ref{prop:germ} with
\(\Gamma((s+1)/2)\) in place of \(\Gamma(s/2)\).
For the \(y^2\) and \(y^{-2}\) terms of \eqref{eq:smallh},
the ratios of the corresponding gamma factors in \eqref{chi3:eq:mellin} 
are \(k+1\)
and \(1/k\), respectively. At a simple classical zero
\(s_0=2k_0+1\) of \(D\), the calculation giving
\eqref{eq:velocity} therefore gives the right derivative at \(h=0\)
\begin{equation*}
 k'(0)=\frac{1}{2D'(s_0)}
 \left\{\frac{(k_0-1)(2k_0-1)}{24}D(s_0-2)
            -\frac{k_0(k_0+1)}3 D(s_0+2)\right\}.
\end{equation*}
We used \(k_0+k'(0)/a\) to start the continuation, once at
\(a=4096\) and once at \(a=6144\) for each classical zero.
Figure~\ref{chi3:fig:curves} shows the trajectories for
zeros 8 and 9. On both curves, \(\Re k\) exceeds \(r_N^*\)
before returning to it.

\smallskip

\subsection{Numerical confirmations}
Near each proposed meeting, we used \(d=\pi a-\Im k\) as a
parameter to follow the incoming zero to \(d=0\). Independently,
we put \(F(a,r)=I(a,r+\ii\pi a)\) and solved \(F=F_r=0\)
numerically using \eqref{chi3:eq:real}. At the computed meeting 
parameter, the sampled image of a
circle enclosing the point gave winding number two about zero.
At \(a=a_N^*+0.002\), a circle about each of the two zeros
gave winding number one. From there we increased
\(a\) along the lower branch up to \(64\). At each value of
\(a\) used in this trace and a forward trace, the two values
of \(k\) differed by less than \(2\cdot10^{-10}\).

\smallskip
At the classical end, the interval count gives nine zeros in
\(0<\Im s<31.25\), counted with multiplicity. Each of the nine
isolating disks of radius \(10^{-12}\) contains one zero counted
with multiplicity. Reflection \(s\mapsto1-\bar s\) preserves
each disk because its center is on the critical line. It therefore
fixes the unique zero in the disk. The disjoint height ranges
put these simple zeros in order.
At the other end, an interval calculation encloses a unique
solution of \(F=F_r=0\) for each row in a box in \((1/a,r)\).
It verifies \(F_{rr}\ne0\) and \(2F_a/F_{rr}>0\) there.
The box radii are \(2^{-29}\) for rows 1--3 and \(10^{-22}\)
for rows 4--9. Thus each box contains a double zero
with a lower branch for \(a\) just above the enclosed meeting
parameter, by Proposition~\ref{prop:fold}. Subtracting the
real-coordinate enclosures in rows 8 and 9 gives
\[
          1.40482175120<\Delta r<1.40482175121 .
\]
The numerical continuation links the enclosed double zeros to
their proposed classical zeros. A first meeting in the sense of
\eqref{eq:first} requires a simple incoming zero in
\(0<\Im k(a)<\pi a\) for every \(a>a^*\). Among these nine
computed meetings, the only step of \(3/2\) in \(j_N/2\) is
\((j_9-j_8)/2\). The frequency of such steps for this character
remains open.

\subsection{Gaps for the eta-function}
For \(\eta(s)=(1-2^{1-s})\zeta(s)\), both factors contribute
positive-height classical zeros. The theta kernel for the
alternating Dirichlet series satisfies
\[
 K_\eta(y)=\sum_{n\ge1}(-1)^{n-1}e^{-n^2y^2},\ \ 
 2\int_0^\infty K_\eta(y)y^{s-1}\dif y=\Gamma(s/2)\eta(s).
\]
Termwise integration gives the Mellin identity for \(\Re s>1\).
The Jacobi transformation gives \(K_\eta(0+)=1/2\), so the
Mellin integral also converges for \(\Re s>0\) and gives the
identity there. For \(a>0\) and \(q=e^{-1/a}\) the deformation is
\[
 I_\eta(a,k)=\int_0^\infty K_\eta(x/\sqrt a)
 \frac{(q^{2x},q^{-2x};q)_\infty}
      {(q^{k+2x},q^{k-2x};q)_\infty}\dif x,\ \  0<\Im k<2\pi a.
\]
With \(I_\eta\) in place of \(\IZ\), the normalization
\eqref{eq:normal} tends to \(\eta(2k+1)\) on compact sets
\(K\subset\{\Re k>-1/2,\ \Im k>0\}\) as \(h=1/a\downarrow0\).
At zero the kernel is bounded, so we bound the lower tail
directly. Put \(z=2\sqrt h\,y\) as in \eqref{eq:reflectweight}
and choose an integer \(M\) sufficiently large depending on \(K\).
For \(z\ge Mh\), the logarithm of the product quotient in
\eqref{eq:reflectweight} is \(2k\log(1-e^{-z})+O_K(h^2/z^2)\),
by summing \(C_k(mh)=-2k+O_K((mh)^2e^{C_Kmh})\) from the proof
of Proposition~\ref{prop:germ}. 

Including the bounded oscillatory factor in \eqref{eq:reflectweight}
and the factor \((4h)^{-k}\) from the normalization after
\(x=y/\sqrt h\), the weight is \(O_K(y^{2\Re k}e^{C_K\sqrt h\,y})\)
on \(z\ge Mh\).
For \(z<Mh\), separate the first \(M\) factors of each product.
Their quotient is bounded, since each numerator factor is
\(O_K(h)\) and each denominator factor has modulus at least
\(c_Kh\). The remaining quotient uses \(z+Mh\) instead of \(z\),
so its modulus is \(O_K(h^{2\Re k})\). 
The interval \(z<Mh\) has length \(O(\sqrt h)\) in \(y\).
After normalization its contribution is
\(O_K(h^{1/2+\inf_{k\in K}\Re k})\), which tends to zero.
On \(z\ge Mh\) the weight bound gives an integrable majorant
after multiplication by \(K_\eta\), since \(K_\eta\) is bounded at
zero and has Gaussian decay at infinity.
On a fixed interval away from zero and infinity,
\eqref{eq:smallh} and the averaging of \(S_k\) as in the proof of
Proposition~\ref{prop:germ} give the Mellin limit. Rouch\'e's
theorem then gives one simple local branch at each simple
classical zero in this region.
\smallskip

\noindent
{\bf Numerical tests.}\ \,
We traced 45 zeros \(s_N\) in \(0<\Im s\le24\pi/\log 2\),
in order of increasing height. This range contains 33 zeros
of \(\zeta(s)\) and the twelve zeros
\(1+2\pi\ii m/\log 2\), \(1\le m\le12\), of the elementary
factor. For each \(s_N\) we continued the zero numerically from
near \(k=(s_N-1)/2\), of height \(T_N^\circ=\Im s_N/2\), to
the proposed first meeting
\(r_N^*+\ii\pi a_N^*\). All 44 measured real gaps
\(r_{N+1}^*-r_N^*\) were positive.
For \(j_N=\lfloor2r_N^*\rfloor\), the difference \(j_{N+1}-j_N\)
was \(2\) in 41 cases and \(3\) for \(N=1,7,23\), corresponding to
\((j_N,j_{N+1})=(2,5),(15,18),(48,51)\). The
corresponding real gaps were \(1.486967722\), \(1.435187209\),
and \(1.491747406\).

The table compares the gap from zero \(23\) to zero \(24\)
with the two gaps on each side. Each \(r_N^*\) is evaluated
at the meeting parameter \(a_N^*\) in its row.
\begin{center}
\small
\begin{tabular}{@{}rrrrrr@{}}
\toprule
$N$ & $T_N^\circ$ & $a_N^*$ & $r_N^*$ & $j_N$ & $r_N^*-r_{N-1}^*$ \\
\midrule
21 & 31.726521 & 5.162565 & 22.347006959 & 44 & \multicolumn{1}{c}{---} \\
22 & 32.556272 & 5.389891 & 23.347034211 & 46 & 1.000027252 \\
23 & 33.539905 & 5.623765 & 24.347008242 & 48 & 0.999974031 \\
24 & 34.773201 & 6.104369 & 25.838755648 & 51 & 1.491747406 \\
25 & 36.033579 & 6.218863 & 26.845700770 & 53 & 1.006945122 \\
26 & 36.258881 & 6.392740 & 27.846796476 & 55 & 1.001095706 \\
\bottomrule  \\
\end{tabular}
\end{center}
\noindent
The gaps in \(T_N^\circ\) from zero 23 to 24 and from zero 24
to 25 were \(1.233296\) and \(1.260378\), respectively. The pair
with the smaller classical height gap had the larger real gap at
the computed meetings.

For each of the 45 zeros, we took the smallest \(a>a_N^*+0.15\)
sampled in both forward continuations. We followed the lower zero from
the computed double point up to this same value of \(a\).
At this common parameter the forward and reverse values of
\(\Re k\) and \(\Im k\) agreed when rounded to double precision.
In a separate numerical check, for
\(F(a,r)=I_\eta(a,r+\ii\pi a)\), the Newton correction for
\(F=F_r=0\) was less than \(6\cdot10^{-14}\) in each coordinate.

Whether every subsequent classical zero has a first meeting
and whether \(j_{N+1}-j_N\ge4\) ever occurs for \(N\ge45\)
remain open. The first two positive-height zeros of \(\zeta(s)\)
illustrate the effect of including the elementary factor.
Their computed meeting real parts in the eta-deformation
were \(2.820779338\) and \(4.839143268\), with gap
\(2.018363930\) and index difference four. The elementary
zero \(1+4\pi\ii/\log 2\) lies between them in the height
ordering for \(\eta\) and splits this into two successive gaps.

\subsection{Cusp-form \texorpdfstring{\(L\)}{L}-functions}
\label{sec:cusp-form-l-functions}
The \(q\)-deformation replaces \(y^{2k}\) in the classical
Mellin integral by \(\delta_k(x)\) from \eqref{eq:kernel},
with \(y=x/\sqrt a\). For a cusp form \(f\) of weight \(w\),
substituting \(t=y^2/(2\pi)\) in the Mellin integral of
\(f(\ii t)\) gives the kernel
\[
 K_f(y)=y^{w-1/2}f\!\left(\frac{\mathrm i y^2}{2\pi}\right);
\]
see e.g. \cite[Sec.~8.5]{SteinModForms}.
Here we consider only Ramanujan's weight-twelve form \(\Delta\);
see e.g. \cite{SteinModForms}.
Write \(\Delta(z)=\sum_{n\ge1}\tau(n)e^{2\pi\mathrm i nz}\)
and put
\[
 K_\Delta(y)=y^{23/2}\sum_{n\ge1}\tau(n)e^{-ny^2},\ \ 
 L_\Delta(s)=\sum_{n\ge1}\frac{\tau(n)}{n^{s+11/2}} .
\]
We use the normalization of \(L_\Delta\) with the critical
line \(\Re s=1/2\). Letting \(s=k+3/4\), the classical Mellin
identity is
\[
 2\int_0^\infty K_\Delta(y)y^{2k}\,\mathrm dy
   =\Gamma(s+11/2)L_\Delta(s).
\]
It follows by termwise integration for large \(\Re s\).
The modular identity for \(\Delta\) gives
\(K_\Delta(y)=\sqrt{2\pi}\,K_\Delta(2\pi/y)/y\).
Together with the Fourier expansion, this gives Gaussian decay
in \(y\) at infinity and in \(1/y\) at zero. The Mellin
identity extends to all \(k\).

For \(a>0\), let \(h=1/a\) and \(q=e^{-h}\). Define
\begin{equation}\label{eq:cusp-q-mellin}
 \begin{aligned}
 I_\Delta(a,k)&=\int_0^\infty
       K_\Delta(x/\sqrt a)\delta_k(x)\,\mathrm dx,\\
 \mathfrak L_{\Delta,h}(k)
   &=\frac{2\sqrt h\,(4h)^{-k}
       e^{-\pi\mathrm i k-hk(1-k)/2}}{\Gamma(k+25/4)}
       I_\Delta(1/h,k).
 \end{aligned}
\end{equation}
Table~\ref{tab:cusp-delta-first-meetings} gives the computed
meetings for the first 30 positive-height classical zeros
\(s_N=1/2+\ii\gamma_N\) in order of increasing \(\gamma_N\).
Here \(j_N=\lfloor2r_N^*\rfloor\).

\begin{table}[!t]
\centering
\small
\renewcommand{\arraystretch}{0.95}
\begin{tabular}{@{}rrrrrrr@{}}
\toprule
\(N\)&\(\gamma_N\)&\(a_N^*\)&\(r_N^*\)&\(j_N\)&
 \(j_N-j_{N-1}\)&\(r_N^*-r_{N-1}^*\)\\
\midrule
1 & 9.222379 & 1.053885 & 1.667075 & 3 & \multicolumn{1}{c}{---} & 
\multicolumn{1}{c}{---} \\
2 & 13.907550 & 1.796059 & 3.568784 & 7 & 4 & 1.901709 \\
3 & 17.442777 & 2.075734 & 4.764643 & 9 & 2 & 1.195859 \\
4 & 19.656513 & 2.537974 & 6.222654 & 12 & 3 & 1.458011 \\
5 & 22.336104 & 2.744963 & 7.347832 & 14 & 2 & 1.125178 \\
6 & 25.274637 & 3.030481 & 8.359641 & 16 & 2 & 1.011809 \\
7 & 26.804391 & 3.483572 & 9.850154 & 19 & 3 & 1.490513 \\
8 & 28.831683 & 3.672146 & 10.903294 & 21 & 2 & 1.053140 \\
9 & 31.178209 & 3.900333 & 11.928204 & 23 & 2 & 1.024910 \\
10 & 32.774875 & 4.150893 & 12.943180 & 25 & 2 & 1.014976 \\
11 & 35.196996 & 4.730442 & 14.282719 & 28 & 3 & 1.339539 \\
12 & 36.741463 & 4.823799 & 15.451099 & 30 & 2 & 1.168380 \\
13 & 37.753916 & 5.011198 & 16.477917 & 32 & 2 & 1.026818 \\
14 & 40.219034 & 5.225573 & 17.493828 & 34 & 2 & 1.015911 \\
15 & 41.730492 & 5.453271 & 18.505071 & 37 & 3 & 1.011244 \\
16 & 43.591741 & 5.691425 & 19.513206 & 39 & 2 & 1.008135 \\
17 & 45.040079 & 5.943054 & 20.518392 & 41 & 2 & 1.005186 \\
18 & 46.197319 & 6.416980 & 21.994249 & 43 & 2 & 1.475857 \\
19 & 48.359052 & 6.558988 & 23.026591 & 46 & 3 & 1.032342 \\
20 & 49.276054 & 6.750890 & 24.040501 & 48 & 2 & 1.013910 \\
21 & 51.156560 & 6.960116 & 25.050010 & 50 & 2 & 1.009508 \\
22 & 53.066714 & 7.178604 & 26.057305 & 52 & 2 & 1.007295 \\
23 & 54.099953 & 7.403827 & 27.063092 & 54 & 2 & 1.005787 \\
24 & 55.217787 & 7.635481 & 28.067620 & 56 & 2 & 1.004528 \\
25 & 56.715294 & 7.875490 & 29.070831 & 58 & 2 & 1.003211 \\
26 & 58.580161 & 8.437669 & 30.501298 & 61 & 3 & 1.430467 \\
27 & 59.785938 & 8.522824 & 31.568129 & 63 & 2 & 1.066831 \\
28 & 61.136723 & 8.693802 & 32.580796 & 65 & 2 & 1.012667 \\
29 & 62.664992 & 8.890769 & 33.588400 & 67 & 2 & 1.007604 \\
30 & 64.086646 & 9.098785 & 34.594110 & 69 & 2 & 1.005710 \\
\bottomrule
\end{tabular} 
\caption{Computed first meetings \(k_N^*=r_N^*+\ii\pi a_N^*\)
for \(\Delta\), with index differences and real gaps.}
\label{tab:cusp-delta-first-meetings}
\end{table}

On the strip \(0<\Im k<2\pi a\), no denominator factor of
\(\delta_k(x)\) vanishes for real \(x\). As in
Section~\ref{sec:integral}, the weight has at most exponential
growth in \(x\) on compact subsets of this strip. The Gaussian
bound for \(K_\Delta\) gives locally uniform absolute convergence,
so \(I_\Delta(a,k)\) and \(\mathfrak L_{\Delta,h}(k)\) are
holomorphic there for each \(a>0\). The same bounds give smooth
dependence on real \(a\) near any point of the strip. The integral 
over the full
real axis with \(K_\Delta(|x|/\sqrt a)\) and \(\mu_k(x)\)
equals \((1+q^k)I_\Delta(a,k)\).

The weight expansion in the proof of Proposition~\ref{prop:germ}
applies after the change \(y=\sqrt h\,x\). The two Gaussian
bounds control the tails and justify integration by parts for
the nonconstant Fourier terms. The constant term gives the
classical Mellin integral. Thus
\(\mathfrak L_{\Delta,h}(k)\to L_\Delta(k+3/4)\) as
\(h\downarrow0\), locally uniformly for \(\Im k>0\).
By Rouch\'e's theorem, each simple classical zero \(s^\circ\)
of positive height gives a unique nearby zero \(k^\circ(a)\) for large
\(a\), tending to \(s^\circ-3/4\).

We follow \(k^\circ(a)\) numerically as \(a\) decreases toward
a first meeting with \(\overline{k^\circ(a)}+2\pi\ii a\).
At a normal first meeting in the sense of \eqref{eq:first},
\(F_\Delta=\partial_rF_\Delta=0\) and
\(\partial_aF_\Delta\,\partial_r^2F_\Delta\ne0\), where
\(F_\Delta(a,r)=I_\Delta(a,r+\ii\pi a)\) is real by the
adjoint symmetry. The proof of Proposition~\ref{prop:fold} gives
\(\partial_aF_\Delta/\partial_r^2F_\Delta>0\) because the incoming
zeros are off the line for larger \(a\). The analogous Tracing
Conjecture for \(\Delta\) uses \(s=k+3/4\). Its terminal offset
bounds and the constant in the conjectured height ratio depend
on this kernel.

We compared continuation from each classical zero with reverse
tracing from the computed double zero at common values of \(a\).

The real gaps include values near \(1\) and \(3/2\). In this
sample, several of the gaps with \(j_N-j_{N-1}=2\) deviate
appreciably from \(1\).

The first difference \(j_2-j_1\) is \(4\), with real gap
\(1.901709\). All subsequent differences in this table are
\(2\) or \(3\). From zero 18 through zero 30, ten of the twelve
differences equal \(2\). The two differences of \(3\) occur at
\(j_{19}-j_{18}\) and \(j_{26}-j_{25}\), with real gaps
\(1.032342\) and \(1.430467\), respectively. The gap from zero 17
to 18 is \(1.475857\) with \(j_{18}-j_{17}=2\), since the
offset rises from \(0.018392\) to \(0.494249\). The four real
gaps from zero 26 through zero 30 decrease from \(1.066831\)
to \(1.005710\).

\FloatBarrier
\section{Limits as \texorpdfstring{\(a\to 0\)}{a tends to 0}}
\label{sec:terminal-continuation-numerics}

We return to the conductor-five integral \eqref{eq:integral}
to study continuation from terminal double zeros toward \(a=0\).

\subsection{Simple zeros near half-integers}
\label{sec:small-a-zeros}

On \(\Im k=\pi a\), write \(F(a,r)=\IZ(a,r+\ii\pi a)\) as in
\eqref{eq:system}.

\begin{proposition}\label{prop:small-a-halves}
Let \(0<a\le1/12\) and let \(j\ge1\) be an integer. If \(j\) is odd,
\(F(a,r)>0\) on \([j/2,(j+1)/2]\). If \(j\) is even, \(F(a,\cdot)\)
has exactly two zeros on this interval, one simple zero in each open
half. The distance \(d\) of either zero from the nearer 
endpoint satisfies
\[
 0<d\le1.6\exp\!\bigl\{\bigl(
 -(j/2)(j/2+1)/2-3/8\bigr)/a\bigr\}.
\]
\end{proposition}

{\it Proof.}
Write \(F=G+E\) as in Section~\ref{sec:est}. To show \(E>0\) for
\(r\ge1/2\), put \(y=x/\sqrt a\), \(b_h=e^{-h^2y^2}\), and
\(W=\delta_{r+\ii\pi a}(x)\) from \eqref{eq:kernel}. The integrand
of \(E\) is \((K_5(y)-b_1)W\). Grouping the character sum modulo
five gives
\[
 b_1-K_5(y)=\sum_{m\ge0}
 \bigl(b_{5m+2}-b_{5m+4}+b_{5m+3}-b_{5m+6}\bigr).
\]
For \(x>0\) each difference is positive, so the sum is at least
\(b_2-b_4\). It is at most \(b_2+b_3\), since
\(b_{5m+4}\ge b_{5m+7}\) and \(b_{5m+6}\ge b_{5m+8}\).

For \(0<x<1/2\), the numerator of \(W\) has one negative factor,
\(1-e^{2x/a}\), and its denominator is positive because
\(q^{r+\ii\pi a}=-q^r\). Thus \(W<0\) and the integrand of \(E\)
is positive there. On \(3/16\le x\le1/4\), we have
\[
 -e^{-2x/a}W=
 \frac{(1-e^{-2x/a})^2
       \prod_{m\ge1}(1-e^{-(m+2x)/a})(1-e^{-(m-2x)/a})}
      {\prod_{m\ge0}(1+e^{-(m+r+2x)/a})(1+e^{-(m+r-2x)/a})}.
\]
One minus the sum of the exponentials in the numerator gives the
lower bound
\(1-2e^{-4.5}-(e^{-6}+e^{-16.5})/(1-e^{-12})>0.975\)
for that product. In the denominator, the factor with
\(m=0\) and \(r-2x\) is at most \(2\). Using \(1+u\le e^u\)
for the remaining factors gives the upper bound
\(2\exp((e^{-10.5}+e^{-12})/(1-e^{-12}))<2.001\).
Together with \(b_4/b_2\le e^{-81/16}\), these inequalities give
\[
 (K_5(y)-b_1)W\ge0.45\,e^{(2x-4x^2)/a}
 \ \  (3/16\le x\le1/4).
\]

For \(x\ge1/2\), the product for \(W\) gives
\begin{align*}
 |W|&\le\exp\!\left\{a^{-1}\sum_{m\ge0}(2x-m)_+\right\}
       \le\exp((2x^2+x+1/8)/a),\\
 b_2+b_3&\le(1+e^{-15})e^{-4x^2/a}.
\end{align*}
With \(\theta=2x-\lfloor2x\rfloor\), the sum in the exponent is
\(2x^2+x+\theta(1-\theta)/2\). At \(x=1/2+t\), the exponent in
the product of the two bounds is \((1/8-t-2t^2)/a\).
Integrating the lower bound on \([3/16,1/4]\) and subtracting
the integrated bound on the absolute integrand for \(x\ge1/2\)
gives
\[
 E\ge\frac{0.45}{16}e^{15/(64a)}
             -(1+e^{-15})a e^{1/(8a)}>0 .
\]
The positive term is more than \(1.25\) times the term subtracted
at \(a=1/12\), where their ratio is smallest.

To bound \(E_r\), differentiate the denominator of \(W\).
Where \(W\ne0\), the ratio \(aW_r/W\) is a sum of terms of the
form \(v/(1+v)\), where \(v=\exp((\pm2x-r-m)/a)\) and \(m\ge0\).
Only the plus sign can give \(v\ge1\), and there are at most
\(2x+1\) such terms. For the remaining plus terms the sum
is bounded by \(1/(1-e^{-1/a})\). The minus terms sum to at
most \(e^{-r/a}/(1-e^{-1/a})\). It follows that
\(|aW_r|\le(2x+3)|W|\), including at zeros of \(W\).

On \(0<x<1/2\) use \(|W|\le e^{2x/a}\) and
\(b_2+b_3\le2b_2\), then complete the square in \(2x-4x^2\).
For \(x=1/2+t\) use the preceding exponential bound and
\(2x+3=4+2t\). The integrals over the two pieces give
\begin{align*}
 |E|&\le\sqrt{\pi a}\,e^{1/(4a)}
        +(1+e^{-15})a e^{1/(8a)},\\
 a|E_r|&\le4\sqrt{\pi a}\,e^{1/(4a)}
        +(1+e^{-15})(4a+2a^2)e^{1/(8a)} .
\end{align*}
Since \(a\le1/12\), we obtain
\[
 |E|\le 2.3\sqrt a\,e^{1/(4a)},\ \ 
 |E_r|\le10a^{-1/2}e^{1/(4a)} .
\]

By \eqref{eq:gauge}--\eqref{eq:Aexact}, write
\(G=-A P\sin(2\pi r)\), where \(P>0\) and, with \(V=r(r+1)/2\),
\[
 A=2\sqrt{\pi a}\frac{(-q^r;q)_\infty}{(q^{2r};q)_\infty}
            e^{V/a-3\pi^2a/2}.
\]
On the odd-indexed intervals \(\sin(2\pi r)\le0\), so
\(G\ge0\) and \(F>0\). To locate and count the zeros in an
even-indexed interval, we compare \(E\) and \(E_r\) with
the Gaussian coefficient. For \(r\ge1\),
\eqref{eq:intr-positiveP} gives
\(AP>0.36\sqrt a\,e^{(V-1/8)/a}\). Differentiating the product
for \(A\) gives \(0<(\log A)_r<(r+1/2)/a\). Indeed the sum
subtracted from \(r+1/2\) in \(a(\log A)_r\) is bounded by
\(\{q^r+2q^{2r}/(1-q^{2r})\}/(1-q)<1/2\).
For every \(r\ge1\) we have
\begin{equation}\label{eq:small-a-sine}
 \frac{F(a,r)}{-AP}=\sin(2\pi r)-\frac{E}{AP},\ \ 
 \frac{|E|}{AP}\le6.4 e^{-(V-3/8)/a}.
\end{equation}
At any zero in an even-indexed interval set \(s=|\sin(2\pi r)|\).
The preceding estimates imply
\[
 s\le6.4 e^{-(V-3/8)/a}<0.004,\ \ 
 |E_r|/(AP)<0.19,\ \  s|(\log A)_r|<0.065 .
\]
For the last two bounds the upper estimates are largest at
\(r=1,\ a=1/12\).

It remains to control \(P_r\). Set \(\rho=e^{-2\pi^2a}\).
In \eqref{eq:sine}, the \(m\)th sine quotient has derivative
of absolute value at most \(2\pi m(m+1)\).
The coefficient bound \(|c_m|\le(m+1)e^{1/(12a)}\) in the proof
of Lemma~\ref{lem:intr-compacta} therefore gives
\[
 |P_r|\le 2\pi e^{1/(12a)}
             (4\rho+2\rho^2)/(1-\rho)^4 .
\]
By concavity \(1-\rho\ge0.8(12a)\). Using
\(1/P\le2\sqrt2 e^{1/(8a)}\) and \(V\ge1\), we obtain
\[
 s|P_r/P|<1667(12a)^{-4}e^{-5/(12a)}\rho<2.6 .
\]
For the last inequality use \(\rho\le1/(2\pi^2 e a)\)
and \(t^5e^{-5t}\le e^{-5}\) for \(t=1/(12a)\ge1\).
At a zero, differentiation of \(F=E-AP\sin(2\pi r)\) gives
\[
 \frac{F_r}{AP}=-2\pi\cos(2\pi r)+\frac{E_r}{AP}
             -\sin(2\pi r)\left(\frac{A_r}{A}+\frac{P_r}{P}\right).
\]
The last two terms have absolute sum less than
\(0.19+0.065+2.6<2.86\). Since \(s<0.004\), the first term
has absolute value greater than \(6.28\). Thus \(F_r\) has
the sign of \(-\cos(2\pi r)\) at every zero.

At the ends of an even-indexed interval \(F=E>0\). At its
midpoint \(F=E-AP<0\), by the bound on \(|E|/(AP)\) above.
Every zero in the first half crosses from positive to negative,
and every zero in the second half crosses from negative to
positive. A second zero in either half would require a
crossing in the opposite direction. Finally,
\(4d\le\sin(2\pi d)=s\) for \(0\le d\le1/4\), which gives
the asserted estimate since \(r\ge j/2\). \sq

For even \(j\ge2\), denote the smaller and larger roots in
\((j/2,(j+1)/2)\) by \(r_1(a)\) and \(r_2(a)\), respectively.
Simplicity and uniqueness in each half of the interval give a
branch for \(0<a\le1/12\). The distance bound gives
\[
 \lim_{a\downarrow0}r_1(a)=\frac j2,\ \ 
 \lim_{a\downarrow0}r_2(a)=\frac{j+1}{2}.
\]
Since \((j/2)(j/2+1)/2\ge1\), the distances in real part are
\(O(e^{-5/(8a)})\) uniformly in \(j\). The imaginary part
\(\pi a\) tends to zero. Among the zeros on the line with
\(r\ge1/2\), exactly one simple branch tends to each half-integer
\(n/2\) with \(n\ge2\).

\subsection{Counts and continuation}\label{sec:terminal-down-counts}
To compare simple zeros at fixed \(a\) with double points as \(a\)
varies, restrict both counts to
\(r\in[j_0/2,(X+1)/2)\), or \(j_0\le\lfloor2r\rfloor\le X\). 
Let \(M_1(a,X)\) count the simple zeros
on \(\Im k=\pi a\) at fixed \(a>0\). Let \(M_2(X)\) count points
\((a,r)\) with \(a>0\) for which \(r+\ii\pi a\) is a zero of
multiplicity exactly two, with weight two for each point.

\begin{proposition}\label{prop:count-simple-double}
For every fixed \(A>0\), one can choose \(j_0\) so that, as the
integer \(X\) tends to infinity,
\[
 M_1(a,X)=X+O(1)\ (0<a\le A),\ \ 
 M_2(X)=X+O(X^{11/12}),
\]
with the first estimate uniform in \(a\). More precisely, for
\(0<a\le1/12\) the first count is exactly twice the number of
even integers in \([j_0,X]\). For the second count,
\begin{equation}\label{eq:simple-double-count}
 M_2(X)=2\#(\mathcal J\cap[j_0,X])
          +2C X^{1/3}\log X+O(X^{1/3}),
\end{equation}
where \(C=0.0856358\ldots\) and \(\mathcal J\) is the set of
terminal indices in \eqref{eq:sigrule}.
\end{proposition}

{\it Proof.}
Proposition~\ref{prop:small-a-halves} gives the exact count for
\(0<a\le1/12\). To obtain the estimate uniformly for \(0<a\le A\),
divide the integral by the non-vanishing factor in the proof of
Lemma~\ref{lem:intr-compacta}. The result is \(\sin(2\pi r)\) plus a
remainder. Both the remainder and its \(r\)-derivative tend uniformly
to zero as \(r\to\infty\). For large \(n\), adding the remainder
preserves the opposite endpoint signs and the sign of the
derivative on \(|r-n/2|<1/8\). There is exactly one simple zero
in each such interval. Between intervals the sine is bounded away
from zero, so counting the half-integers gives \(M_1(a,X)=X+O(1)\).

For the second count, we use the classification of indices
with two double zeros and of indices outside \(\mathcal J\),
stated without proof in Section~\ref{sec:terminal-index}. For large \(j\),
exactly one terminal double zero occurs at each \(j\in\mathcal J\), with a
second double zero at \(CX^{1/3}\log X+O(X^{1/3})\) indices up to
\(X\). There are \(O(X^{1/3})\) indices outside \(\mathcal J\)
with a double zero, one per index. Counting each point twice
gives \eqref{eq:simple-double-count}.
Theorem~\ref{thm:rankcount} then gives \(M_2(X)=X+O(X^{11/12})\). \sq

We now prove that for the sufficiently large indices in
\eqref{eq:widephase}, the two outgoing zeros remain simple on
the line for \(0<a<a_j\) and tend to \(j/2\) and \((j+1)/2\).
To connect them to the small-\(a\) zeros, we bound the remainder
\(W=\widetilde E/(\ampl P)\) and its \(r\)-derivative near these two
half-integers, where \(F/(B\ampl P)=\sin(2\pi r)+W\).
For \(a\ge1/12\) and \(r-c_\infty a\ge3\), we use
\begin{equation}\label{eq:entry-bound}
 |W|+|W_r|\le280(520+c)e^{-a\Phi(c)-c/2}<0.02,\ \ c=r/a.
\end{equation}
Indeed, \eqref{eq:fullweight} gives
\(|\widetilde E|\le H=2a^{-1/2}e^{1/(8a)}\) by completing the
square, using \(|K_5(y)-e^{-y^2}|\le2e^{-4y^2}\),
\(0<Q\le1\), and \(J_p<1.2\).
In the product for \(Q\), every factor \((1+t_m)^{-1}\) has
\(t_m\ge0\) and \(|(t_m)_r|\le t_m/a\). Hence
\(|Q_r|\le-Q\log Q/a\le1/(ea)\) and
\(|\widetilde E_r|\le H/(ea)\).
Comparing the product logarithms in \eqref{eq:Aexact} with
their integrals gives
\(\ampl\ge2(\pi a)^{-1/2}e^{a\Phi(c)+c/2-1/(12a)}\).
By \eqref{eq:intr-positiveP} and the bound for \(P_r\) in the
proof of Proposition~\ref{prop:small-a-halves},
\(H/(\ampl P)\le280e^{-a\Phi(c)-c/2}\) and
\(|P_r/P|<500\) for \(a\ge1/12\). Also
\(|(\log\ampl)_r|<c+7\) from \eqref{eq:Aexact}.
Differentiating \(W\) gives the first inequality in
\eqref{eq:entry-bound}. For the second use
\(a\Phi(c)\ge L_\infty(r-c_\infty a)\).

Take a sufficiently large \(j\) satisfying \eqref{eq:widephase}
and recall that \(X_j=j/(2c_\infty)\). Put
\(b=X_j-(1/8+3)/c_\infty\), so that \eqref{eq:entry-bound}
applies within \(1/8\) of both half-integers for \(1/12\le a\le b\).
By Proposition~\ref{prop:fold}, both outgoing zeros are in
\((j/2,(j+1)/2)\) for \(a<a_j\) close to \(a_j\).
On \(b\le a<a_j\), we have \(a-X_j=O(X_j^{1/3})\).
Thus the phase estimate in the proof of Theorem~\ref{thm:rankcount}
gives \(E\ne0\) at both ends of \([j/2,(j+1)/2]\), where \(G=0\).
The two outgoing zeros cannot reach either end or meet in
the interval, since Theorem~\ref{thm:rankcount} excludes
another solution of \(F=F_r=0\) there. Simplicity and compactness
of the interval continue the two branches to \(b\). At \(b\), 
\eqref{eq:entry-bound} excludes zeros between the
two \(1/8\)-neighborhoods of the endpoints and gives at most
one in each neighborhood. Hence each contains one of the two
zeros. For \(1/12\le a\le b\), the same bound preserves the
opposite endpoint signs and the sign of the derivative of
\(\sin(2\pi r)+W(a,r)\) on each neighborhood. This continues
both simple zeros to \(a=1/12\), where
Proposition~\ref{prop:small-a-halves} determines their limits.

Two consecutive indices cannot both satisfy \eqref{eq:widephase}
for large \(j\). Their sines would have opposite signs and
magnitudes at least a constant times \(j^{-1/12}\), although
their difference is \(O(j^{-2/3})\). Thus these pairs of limits
are disjoint. Theorem~\ref{thm:rankcount} gives
\(X/2+O(X^{11/12})\) such indices below \(X\). This accounts
for all but \(O(X^{11/12})\) terminal indices \(j<X\).
The limits miss at most \(O(X^{11/12})\) of the half-integers
\(1,3/2,\ldots,X/2\).

\smallskip
\noindent{\bf Branch continuation.}\, \ 
Let \((A,R)\) be a terminal double zero as in \eqref{eq:sigrule}
and put \(j=\lfloor2R\rfloor\). Just below \(A\), the two zeros
from \((A,R)\) are simple and lie on \(\Im k=\pi a\) by
Proposition~\ref{prop:fold}. The \textsf{\emph{left branch}} has
the smaller real part there, and the \textsf{\emph{right branch}}
has the larger one.

To specify how to continue a branch when it meets another
zero, use the following rule. Write \(z=k-\ii\pi a\) and
extend \(F\) by
\(F(a,z)=\IZ(a,z+\ii\pi a)\). Define \(g(a,z)=F(a,z)/(B\ampl P)\)
where the holomorphic extensions of the factors in
\eqref{eq:gauge}--\eqref{eq:sine} are defined and their
product is nonzero. To continue a selected branch, choose a
simple zero on it just below \(A\). For each sufficiently small
\(\varepsilon>0\), start at the nearby solution of
\(g(a,z)=\ii\varepsilon\) and follow it toward smaller \(a\).
At a fixed target \(a\), take the limit as \(\varepsilon\downarrow0\)
provided that for every sufficiently small \(\varepsilon>0\)
the continued root reaches the target as a simple root and
converges there as \(\varepsilon\downarrow0\) in the domain of
\(g\).

\comment{
To specify continuation when a branch meets another zero, use
\(z=k-\ii\pi a\) and \(g(a,z)=F(a,z)/(B\ampl P)\), the normalized
integral of \cite[Eq.~(1)]{DZlimits}. Here \(F(a,z)=\IZ(a,z+\ii\pi a)\)
and the factors \(B,\ampl,P\) are extended locally in \(z\) as in the
Gaussian factorization. Start at a simple zero just below \(A\).
With \(\varepsilon>0\) fixed and small, follow the nearby simple root
of \(g(a,z)=\ii\varepsilon\) as real \(a\) decreases. If the root
reaches a fixed target \(a\) for all sufficiently small
\(\varepsilon>0\), take its limit there as \(\varepsilon\downarrow0\),
provided the limit exists in the domain of \(g\). This gives the
continued zero \cite[Definition~1]{DZlimits}.
}

\begin{conjecture}[Limits as \(a\downarrow0\)]
\label{con:terminal-down-limits}
Let \((A,R)\) be a terminal double zero of index \(j=\lfloor2R\rfloor\).
Under this rule, both branches can be continued to every sufficiently
small \(a>0\).
As \(a\downarrow0\), the left
branch tends to \(j/2\) and the right branch to \((j+1)/2\).
\end{conjecture}

\smallskip
\noindent{\bf Proved cases.}\ \,
Suppose two real zeros in \(z\) meet, leave the line, and
return as \(a\) decreases, with \(F_aF_{rr}\ne0\) at each meeting.
Assume that the two zeros remain simple and isolated on the
arcs between the meetings and that \(B\ampl P\) is holomorphic
and nonzero near the arcs and the meetings. The rule takes
an incoming real zero to the outgoing real zero with the
same sign of \(g_z\).
Indeed, the nearby solution of \(g=\ii\varepsilon\) at a
simple real zero \(z_0\) is
\(z_0+\ii\varepsilon/g_z(a,z_0)+O(\varepsilon^2)\).
Near either meeting the local square-root coordinate puts
the equation in the form \(g(a,z_c(a))+Cv^2=\ii\varepsilon\),
where \(z_c(a)\) is real and \(C\ne0\) is real. The two
solutions lie on opposite sides of the real axis. Between the two 
meeting neighborhoods the perturbed root
follows the isolated simple zero by the implicit function
theorem. It cannot cross the real axis, since \(g\) is real there. 
The sign of \(g_z\) at the departure and at
the return therefore selects the same side of the line.

There are infinitely many terminal indices for which both
branches leave and return in this way and have the limits
in Conjecture~\ref{con:terminal-down-limits}. We omit the proof
for this family.

\subsection{Numerical evidence}\label{sec:terminal-down-checks}
To check Conjecture~\ref{con:terminal-down-limits}, we traced
both branches from a selected sample of \(1{,}285\) terminal
double zeros, starting with index \(j=2\). The sample included
\(488\) points with \(j\ge10^6\) and all \(46\) we found with
\(F_a/F_{rr}\ge10^3\). 

\smallskip
\noindent{\bf Tracing the two branches.}\ \,
At a terminal double zero \((A,R)\), the two nearby solutions of
\(g(A,z)=\ii\varepsilon\) have the expansions
\[
 z=R\pm\sqrt{\frac{2\ii\varepsilon}{g_{zz}(A,R)}}+O(\varepsilon).
\]
Starting with these approximations, we used Newton correction to
follow both perturbed roots as \(a\) decreased at fixed
\(\varepsilon>0\). At the stopping value of \(a\), we numerically
matched each perturbed root to a nearby zero of \(g=0\) at the same
\(a\). For each branch we compared at least two runs with different
positive values of \(\varepsilon\) and different quadrature
resolutions. The runs agreed for all
\(2{,}570\) branches, giving \(j/2\) on the left and \((j+1)/2\) on
the right.

\smallskip
\noindent{\bf Determining the limit.} \ \,
For each branch we decrease \(a\) to a parameter \(b\), where
we numerically match the perturbed root to a line zero of
\(F(b,r)\) with \(|r-m/2|<1/8\) for an integer \(m\ge2\). We use three
tests to show that the interval contains exactly one simple
zero of \(F(a,\cdot)\) for every \(0<a\le b\) and that the
zero tends to \(m/2\).
If \(b\le1/12\), Proposition~\ref{prop:small-a-halves} gives
the conclusion. For larger \(b\), \eqref{eq:entry-bound}
applies if \(m/2-1/8-c_\infty b\ge3\).
For the third test, put \(r_\pm=m/2\pm1/8\) and
\(a_0=(r_--3)/4.794\). For \(36\le a_0<b\) and
\(4\le r_-/b\le r_+/a_0\le6\), a sufficient bound is
\[
 \frac{2b^{5/6}}{C_0\sqrt\pi}
 \exp\!\left(b\Phi(r_-/b)+\frac{r_-}{2b}-\frac1{12b}
                   +K_0b^{1/3}\right)>10^5 b^{1/3}.
\]
The third test uses a saddle estimate on \(a_0\le a\le b\),
whose proof we omit. Since \(c_\infty<4.794\),
\eqref{eq:entry-bound} applies for \(1/12\le a\le a_0\), and
Proposition~\ref{prop:small-a-halves} covers \(0<a\le1/12\).
We used the three tests for \(110\), \(647\),
and \(1{,}813\) branches, respectively. They determine the limit of 
the simple zero
in the interval. The continuation from \((A,R)\) to that zero
is numerical.


\comment{
Given $a$, 
at the corresponding stopping value \(b\), the unperturbed zero found
numerically was on the line in the region \(|r-h|<1/8\) for a 
half-integer
\(h\ge1\). We check the hypotheses of an estimate that gives a
unique simple zero in this interval for every \(0<a\le b\),
tending to \(h\) as \(a\downarrow0\). 
Proposition~\ref{prop:small-a-halves}
gives this for \(b\le1/12\). The other two estimates allow the
traces to stop at larger \(b\). 
The estimate proves the
limit of the simple zero identified at \(b\). The connection to
the starting terminal double zero comes from the numerical trace.
}

\comment{
\begin{table}[htbp]
\centering
\begin{tabular}{lr}
\toprule
Estimate used at the stopping value of \(a\) & Branches\\
\midrule
Proposition~\ref{prop:small-a-halves} for \(0<A_{stop}\le1/12\) 
& \(110\)\\
Strip estimate as in \cite[Lemma~2]{DZsites} & \(647\)\\
Saddle expansion as in \cite[Lemma~3]{DZlimits} 
& \(1{,}813\)\\
\midrule
Total & \(2{,}570\)\\
\bottomrule  \\
\end{tabular}
\caption{Estimates used at the stopping value of \(a\).}
\label{tab:terminal-down-stopping}
\end{table}
}

\smallskip
\noindent{\bf Returns to the line.}\ \,
Table~\ref{tab:terminal-down-returns} gives two examples in which
both branches leave the line and then return. Both start at \(a=A\).
For each branch, \(a_B\) is the value at the collision where it
leaves the line and \(a_D\) the value at its return. The first
example starts at the computed first meeting of classical zero
\(10027\), of index \(j=20\,070\). The computed outgoing limits
at the left return are \(10034.5\) and \(10035\), and at the right
return they are \(10035.5\) and \(10036\). 
With the continuation described above, the branch starting
on the left of the first meeting follows the zero tending to
\(10035\) after its return. The branch starting on the right
follows the zero tending to \(10035.5\).
Continuing instead around all the later collisions through the
upper half of the complex \(a\)-plane gives \(10034.5\) and
\(10036\).

\begin{table}[htbp]
\centering
\begin{tabular}{rcrrr}
\toprule
Index \(j\) & Branch & \(A-a_B\) & \(A-a_D\) & Limit\\
\midrule
\(20\,070\) & Left  & \(5.94486\cdot10^{-6}\) & \(0.560078\) 
& \(10035\)\\
            & Right & \(2.18653\cdot10^{-4}\) & \(0.327980\) 
& \(10035.5\)\\
\(873\,944\,479\) & Left  & \(8.29068\cdot10^{-14}\) & \(0.925171\)
                  & \(436972239.5\)\\
                  & Right & \(9.17707\cdot10^{-8}\)  & \(0.704653\)
                  & \(436972240\)\\
\bottomrule  \\
\end{tabular}
\caption{Later collisions and limits in two numerical examples.}
\label{tab:terminal-down-returns}
\end{table}

At the largest index, changing from \(24\) to \(36\) quadrature
nodes per considered interval shifted the computed \(a\)-values of 
the starting
point and the left collision by about \(1.1\cdot10^{-13}\), more
than their separation in Table~\ref{tab:terminal-down-returns}.
For this index, the table uses \(36\) nodes. To check
those values we
evaluated the original integral with \(46\) nodes  at
\(57\)-digit precision. At the five computed double points,
the Newton corrections had magnitudes below \(1.4\cdot10^{-19}\)
in \(a\) and \(1.2\cdot10^{-17}\) in \(z\). In each case,
the tracings from the departure and from the return agreed. 

\comment{
\smallskip
\noindent{\bf Two terminal points with a shared limit.}\ \,
For the largest index in Table~\ref{tab:terminal-down-returns},
set \(h=436\,972\,239.5\). The starting terminal point has
\(A\simeq91\,155\,988.2061521350\) and \(R-h\simeq0.210893836\).
Its left branch returns to the line at a double zero \(D\) with
\[
 \begin{gathered}
 a_D\simeq91\,155\,987.2809810513,\ \ 
 r_D-h\simeq-0.146673132,\\
 (F_a/F_{rr})(a_D,r_D)\simeq0.350036.
 \end{gathered}
\]
The computed index at \(D\) is \(\lfloor2r_D\rfloor=873\,944\,478\).
The offset \(r_D-(h-1/2)\simeq0.353327\) and the positive quotient
satisfy the terminal conditions \eqref{eq:sigrule}. The computed
sign of \(g_z\) is negative both on the incoming left branch and
on the right branch from \(D\). These signs are preserved upon the
continuation.


To verify the two line zeros from \(D\) after the return, we
evaluated the integral at \(A-a=1.0042470027073\ldots\).
Their computed offsets were \(r-h\simeq-0.4148897623\) and
\(-0.0118803046\). Direct Newton correction with \(46\) and
\(52\) quadrature nodes per integration subinterval changed both 
archived offsets
by less than \(2\cdot10^{-19}\). The traces from \(D\) 
result in the limits \(h-1/2\) and \(h\). The computed limits from \((A,R)\)
are \(h\) and \(h+1/2\). Both computed continuations therefore
reach the same simple zero near \(h\) for small \(a\), where that
zero is unique.

If the limits in Conjecture~\ref{con:terminal-down-limits} hold
at neighboring indices \(j-1\) and \(j\), both pairs contain
\(j/2\). It is the right limit from the point of index \(j-1\)
and the left limit from the point of index \(j\). In the sample,
\(338\) half-integers were reached by two branches and \(1{,}894\)
by one. Thus \(2{,}570\) branches reached \(2{,}232\) different
half-integers. There are \(338\), or \(13.2\%\), fewer distinct
limits than branches.

If two exact continuations reach the same simple zero at a fixed
small \(a\), the implicit function theorem gives the same
perturbed root there for every sufficiently small
\(\varepsilon>0\). The perturbed traces therefore agree on their
overlap. The local double-zero expansion at the smaller starting
value of \(a\) then identifies that point as a later meeting on
the branch from the larger starting value.

This explains all \(338\) overlaps if the computed traces give
the exact continuations. Because a point can contribute two
shared limits, the pairs have \(213\) distinct smaller-\(a\)
points (\(16.6\%\) of the sampled terminal points).
Subsections~\ref{sec:terminal-index} and~\ref{sec:later} discuss
the relation to normal first meetings.
}

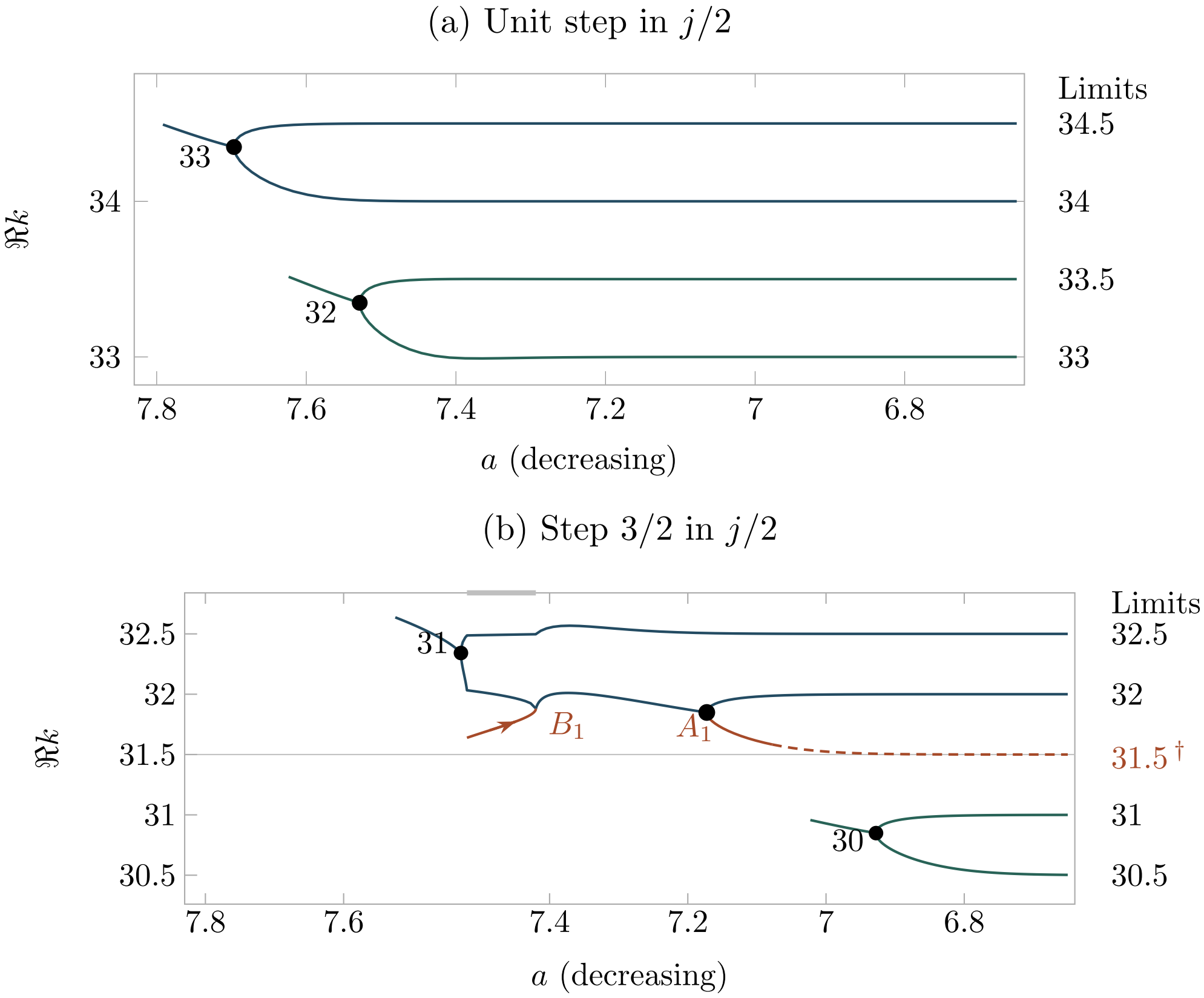
\begin{figure}[!t]\centering
\begin{tikzpicture}
\begin{axis}[
  width=.69\linewidth,height=3.4cm,scale only axis,
  tick label style={font=\footnotesize},
  label style={font=\footnotesize},title style={font=\small},
  axis line style={gray!65},clip=false,ylabel={$\Re k$},
  xmin=6.64,xmax=7.83,x dir=reverse,
  xtick={7.8,7.6,7.4,7.2,7,6.8},xlabel={$a$ (decreasing)},
  title={(a) Unit step in $j/2$},
  ymin=-.18,ymax=1.82,ytick={0,1},yticklabels={
    \makebox[2.1em][r]{33},\makebox[2.1em][r]{34}},
]
\addplot[deepGreen,thick,no marks] coordinates {
(7.6235900,0.5148960) (7.6189040,0.5060840) (7.6143365,0.4975018)
(7.6098875,0.4891546) (7.6055571,0.4810472) (7.6013451,0.4731842)
(7.5972517,0.4655694) (7.5932768,0.4582058) (7.5894204,0.4510962)
(7.5856825,0.4442424) (7.5820631,0.4376454) (7.5785622,0.4313059)
(7.5751799,0.4252237) (7.5719160,0.4193980) (7.5687707,0.4138274)
(7.5657439,0.4085099) (7.5628356,0.4034434) (7.5600458,0.3986248)
(7.5573745,0.3940511) (7.5548217,0.3897189) (7.5523875,0.3856243)
(7.5500717,0.3817636) (7.5478745,0.3781326) (7.5457958,0.3747273)
(7.5438356,0.3715435) (7.5419939,0.3685770) (7.5402707,0.3658238)
(7.5386661,0.3632797) (7.5371799,0.3609410) (7.5358123,0.3588038)
(7.5345631,0.3568647) (7.5334325,0.3551203) (7.5324204,0.3535675)
(7.5315268,0.3522035) (7.5307518,0.3510257) (7.5300952,0.3500320)
(7.5295571,0.3492203) (7.5291376,0.3485890) (7.5288366,0.3481370)
(7.5286541,0.3478634) (7.5285901,0.3477675) (7.5285900,0.3477673)
};
\addplot[deepGreen,thick,no marks] coordinates {
(7.5285900,0.3477673) (7.5279973,0.3223710) (7.5257168,0.2897917)
(7.5217242,0.2553710) (7.5160195,0.2196205) (7.5086028,0.1831602)
(7.4994739,0.1467531) (7.4886330,0.1113539) (7.4760801,0.0781609)
(7.4618150,0.0486328) (7.4458379,0.0243656) (7.4281487,0.0066790)
(7.4087474,-0.0040605) (7.3876341,-0.0088472) (7.3648087,-0.0096048)
(7.3402712,-0.0082806) (7.3140216,-0.0062657) (7.2860600,-0.0043265)
(7.2563863,-0.0027775) (7.2250005,-0.0016738) (7.1919027,-0.0009521)
(7.1570927,-0.0005127) (7.1205707,-0.0002619) (7.0823367,-0.0001270)
(7.0423905,-0.0000586) (7.0007323,-0.0000257) (6.9573620,-0.0000107)
(6.9122797,-0.0000042) (6.8654852,-0.0000016) (6.8169787,-0.0000006)
(6.7667601,-0.0000002) (6.7148295,-0.0000001) (6.6611868,-0.0000000)
(6.6502528,-0.0000000)
};
\addplot[deepGreen,thick,no marks] coordinates {
(7.5285900,0.3477673) (7.5279973,0.3713910) (7.5257168,0.3972055)
(7.5217242,0.4200041) (7.5160195,0.4396579) (7.5086028,0.4561355)
(7.4994739,0.4695106) (7.4886330,0.4799641) (7.4760801,0.4877758)
(7.4618150,0.4933056) (7.4458379,0.4969644) (7.4281487,0.4991779)
(7.4087474,0.5003510) (7.3876341,0.5008368) (7.3648087,0.5009174)
(7.3402712,0.5007967) (7.3140216,0.5006067) (7.2860600,0.5004204)
(7.2563863,0.5002699) (7.2250005,0.5001621) (7.1919027,0.5000916)
(7.1570927,0.5000489) (7.1205707,0.5000247) (7.0823367,0.5000119)
(7.0423905,0.5000054) (7.0007323,0.5000023) (6.9573620,0.5000010)
(6.9122797,0.5000004) (6.8654852,0.5000001) (6.8169787,0.5000000)
(6.7667601,0.5000000) (6.7148295,0.5000000) (6.6611868,0.5000000)
(6.6502528,0.5000000)
};
\node[anchor=east,font=\footnotesize]
  at (axis cs:7.54159,0.28777) {32};
\addplot[slateBlue,thick,no marks] coordinates {
(7.7916740,1.4930847) (7.7869880,1.4851117) (7.7824205,1.4773829)
(7.7779716,1.4699009) (7.7736411,1.4626679) (7.7694292,1.4556853)
(7.7653357,1.4489538) (7.7613608,1.4424735) (7.7575044,1.4362438)
(7.7537665,1.4302635) (7.7501472,1.4245309) (7.7466463,1.4190436)
(7.7432639,1.4137987) (7.7400001,1.4087931) (7.7368548,1.4040231)
(7.7338279,1.3994848) (7.7309196,1.3951738) (7.7281298,1.3910859)
(7.7254586,1.3872163) (7.7229058,1.3835604) (7.7204715,1.3801134)
(7.7181558,1.3768706) (7.7159586,1.3738271) (7.7138799,1.3709783)
(7.7119197,1.3683195) (7.7100780,1.3658463) (7.7083548,1.3635543)
(7.7067501,1.3614394) (7.7052640,1.3594976) (7.7038963,1.3577251)
(7.7026472,1.3561184) (7.7015166,1.3546744) (7.7005045,1.3533900)
(7.6996109,1.3522624) (7.6988358,1.3512895) (7.6981793,1.3504689)
(7.6976412,1.3497989) (7.6972217,1.3492781) (7.6969206,1.3489052)
(7.6967381,1.3486795) (7.6966741,1.3486004) (7.6966740,1.3486003)
};
\addplot[slateBlue,thick,no marks] coordinates {
(7.6966740,1.3486003) (7.6959680,1.3235334) (7.6932510,1.2914515)
(7.6884944,1.2577245) (7.6816980,1.2229681) (7.6728620,1.1879103)
(7.6619862,1.1534044) (7.6490707,1.1204368) (7.6341155,1.0901070)
(7.6171206,1.0635472) (7.5980860,1.0417364) (7.5770117,1.0252189)
(7.5538977,1.0138567) (7.5287440,1.0068307) (7.5015505,1.0029490)
(7.4723174,1.0010486) (7.4410446,1.0002426) (7.4077320,0.9999666)
(7.3723798,0.9999104) (7.3349878,0.9999261) (7.2955562,0.9999538)
(7.2540848,0.9999752) (7.2105737,0.9999881) (7.1650229,0.9999948)
(7.1174325,0.9999979) (7.0678023,0.9999992) (7.0161324,0.9999997)
(6.9624228,0.9999999) (6.9066735,1.0000000) (6.8488844,1.0000000)
(6.7890557,1.0000000) (6.7271873,1.0000000) (6.6632792,1.0000000)
(6.6502528,1.0000000)
};
\addplot[slateBlue,thick,no marks] coordinates {
(7.6966740,1.3486003) (7.6959680,1.3719264) (7.6932510,1.3973829)
(7.6884944,1.4197951) (7.6816980,1.4390270) (7.6728620,1.4550629)
(7.6619862,1.4680098) (7.6490707,1.4780916) (7.6341155,1.4856315)
(7.6171206,1.4910222) (7.5980860,1.4946883) (7.5770117,1.4970466)
(7.5538977,1.4984727) (7.5287440,1.4992769) (7.5015505,1.4996954)
(7.4723174,1.4998929) (7.4410446,1.4999750) (7.4077320,1.5000027)
(7.3723798,1.5000084) (7.3349878,1.5000069) (7.2955562,1.5000043)
(7.2540848,1.5000023) (7.2105737,1.5000011) (7.1650229,1.5000005)
(7.1174325,1.5000002) (7.0678023,1.5000001) (7.0161324,1.5000000)
(6.9624228,1.5000000) (6.9066735,1.5000000) (6.8488844,1.5000000)
(6.7890557,1.5000000) (6.7271873,1.5000000) (6.6632792,1.5000000)
(6.6502528,1.5000000)
};
\node[anchor=east,font=\footnotesize]
  at (axis cs:7.70967,1.28860) {33};
\addplot[black,only marks,mark=*,mark size=2.26pt] coordinates {
(7.5285900,0.3477673) (7.6966740,1.3486003)
};
\node[anchor=west,font=\footnotesize]
  at (axis cs:6.613,1.73) {\makebox[5em][l]{Limits}};
\node[anchor=west,font=\footnotesize]
  at (axis cs:6.613,0) {\makebox[5em][l]{$33$}};
\node[anchor=west,font=\footnotesize]
  at (axis cs:6.613,0.5) {\makebox[5em][l]{$33.5$}};
\node[anchor=west,font=\footnotesize]
  at (axis cs:6.613,1) {\makebox[5em][l]{$34$}};
\node[anchor=west,font=\footnotesize]
  at (axis cs:6.613,1.5) {\makebox[5em][l]{$34.5$}};
\end{axis}
\end{tikzpicture}

\smallskip
\begin{tikzpicture}[x=.69\linewidth,y=3.4cm]
\draw[gray!65] (0,0) rectangle (1,1);
\node[font=\small,anchor=south] at (.5,1.1) {(b) Step $3/2$ in $j/2$};
\node[font=\footnotesize,rotate=90] at (-.155,.5) {$\Re k$};
\draw[gray!50,line width=1.6pt] (0.317106,1.000000) -- (0.394513,1.000000);
\draw[gray!47,thin] (0,0.480620) -- (1,0.480620);
\draw[gray!65] (0.023292,0) -- (0.023292,0.035);
\draw[gray!65] (0.023292,1) -- (0.023292,0.965);
\node[font=\footnotesize,anchor=north,inner sep=2pt]
  at (0.023292,0) {$7.8$};
\draw[gray!65] (0.178571,0) -- (0.178571,0.035);
\draw[gray!65] (0.178571,1) -- (0.178571,0.965);
\node[font=\footnotesize,anchor=north,inner sep=2pt]
  at (0.178571,0) {$7.6$};
\draw[gray!65] (0.409938,0) -- (0.409938,0.035);
\draw[gray!65] (0.409938,1) -- (0.409938,0.965);
\node[font=\footnotesize,anchor=north,inner sep=2pt]
  at (0.409938,0) {$7.4$};
\draw[gray!65] (0.565217,0) -- (0.565217,0.035);
\draw[gray!65] (0.565217,1) -- (0.565217,0.965);
\node[font=\footnotesize,anchor=north,inner sep=2pt]
  at (0.565217,0) {$7.2$};
\draw[gray!65] (0.720497,0) -- (0.720497,0.035);
\draw[gray!65] (0.720497,1) -- (0.720497,0.965);
\node[font=\footnotesize,anchor=north,inner sep=2pt]
  at (0.720497,0) {$7$};
\draw[gray!65] (0.875776,0) -- (0.875776,0.035);
\draw[gray!65] (0.875776,1) -- (0.875776,0.965);
\node[font=\footnotesize,anchor=north,inner sep=2pt]
  at (0.875776,0) {$6.8$};
\node[font=\footnotesize,anchor=north] at (.5,-.14)
  {$a$ (decreasing)};
\draw[gray!65] (0,0.093023) -- (.014,0.093023);
\node[font=\footnotesize,anchor=east,inner sep=2.5pt]
  at (0,0.093023) {$30.5$};
\node[font=\footnotesize,anchor=west,inner sep=0pt]
  at (1.04,0.093023) {$30.5$};
\draw[gray!65] (0,0.286822) -- (.014,0.286822);
\node[font=\footnotesize,anchor=east,inner sep=2.5pt]
  at (0,0.286822) {$31$};
\node[font=\footnotesize,anchor=west,inner sep=0pt]
  at (1.04,0.286822) {$31$};
\draw[gray!65] (0,0.480620) -- (.014,0.480620);
\node[font=\footnotesize,anchor=east,inner sep=2.5pt]
  at (0,0.480620) {$31.5$};
\node[font=\footnotesize,anchor=west,inner sep=0pt]
  at (1.04,0.480620) {\textcolor{burntRed}{$31.5\,{}^\dagger$}};
\draw[gray!65] (0,0.674419) -- (.014,0.674419);
\node[font=\footnotesize,anchor=east,inner sep=2.5pt]
  at (0,0.674419) {$32$};
\node[font=\footnotesize,anchor=west,inner sep=0pt]
  at (1.04,0.674419) {$32$};
\draw[gray!65] (0,0.868217) -- (.014,0.868217);
\node[font=\footnotesize,anchor=east,inner sep=2.5pt]
  at (0,0.868217) {$32.5$};
\node[font=\footnotesize,anchor=west,inner sep=0pt]
  at (1.04,0.868217) {$32.5$};
\node[font=\footnotesize,anchor=west,inner sep=0pt]
  at (1.04,.97) {Limits};
\draw[deepGreen,thick,line join=round]
(0.702891,0.270189) -- (0.706530,0.267881) -- (0.710076,0.265647) --
(0.713530,0.263486) -- (0.716892,0.261399) -- (0.720162,0.259386) --
(0.723340,0.257446) -- (0.726426,0.255579) -- (0.729421,0.253784) --
(0.732323,0.252060) -- (0.735133,0.250407) -- (0.737851,0.248824) --
(0.740477,0.247310) -- (0.743011,0.245863) -- (0.745453,0.244483) --
(0.747803,0.243168) -- (0.750061,0.241917) -- (0.752227,0.240730) --
(0.754301,0.239604) -- (0.756283,0.238538) -- (0.758173,0.237531) --
(0.759971,0.236583) -- (0.761677,0.235691) -- (0.763291,0.234855) --
(0.764813,0.234073) -- (0.766242,0.233344) -- (0.767580,0.232668) --
(0.768826,0.232043) -- (0.769980,0.231468) -- (0.771042,0.230942) --
(0.772012,0.230465) -- (0.772889,0.230035) -- (0.773675,0.229653) --
(0.774369,0.229316) -- (0.774971,0.229026) -- (0.775481,0.228781) --
(0.775898,0.228581) -- (0.776224,0.228425) -- (0.776458,0.228313) --
(0.776599,0.228246) -- (0.776649,0.228222) -- (0.776649,0.228222);
\draw[deepGreen,thick,line join=round]
(0.776649,0.228222) -- (0.776688,0.225995) -- (0.776873,0.222843) --
(0.777208,0.219625) -- (0.777695,0.216343) -- (0.778333,0.213003) --
(0.779122,0.209607) -- (0.780062,0.206160) -- (0.781153,0.202667) --
(0.782396,0.199131) -- (0.783789,0.195558) -- (0.785334,0.191952) --
(0.787030,0.188319) -- (0.788877,0.184665) -- (0.790875,0.180995) --
(0.793024,0.177316) -- (0.795325,0.173632) -- (0.797776,0.169952) --
(0.800379,0.166281) -- (0.803133,0.162627) -- (0.806038,0.158998) --
(0.809094,0.155400) -- (0.812301,0.151842) -- (0.815659,0.148332) --
(0.819169,0.144877) -- (0.822830,0.141488) -- (0.826642,0.138171) --
(0.830605,0.134937) -- (0.834719,0.131793) -- (0.838984,0.128748) --
(0.843400,0.125811) -- (0.847968,0.122989) -- (0.852687,0.120291) --
(0.857557,0.117723) -- (0.862578,0.115291) -- (0.867750,0.113000) --
(0.873073,0.110855) -- (0.878547,0.108857) -- (0.884173,0.107010) --
(0.889950,0.105311) -- (0.895878,0.103759) -- (0.901957,0.102352) --
(0.908187,0.101085) -- (0.914568,0.099951) -- (0.921101,0.098943) --
(0.927784,0.098054) -- (0.934619,0.097276) -- (0.941605,0.096598) --
(0.948742,0.096012) -- (0.956030,0.095509) -- (0.963469,0.095080) --
(0.971060,0.094716) -- (0.978801,0.094410) -- (0.986694,0.094153) --
(0.992040,0.094006);
\draw[deepGreen,thick,line join=round]
(0.776649,0.228222) -- (0.776688,0.230411) -- (0.776873,0.233387) --
(0.777208,0.236287) -- (0.777695,0.239107) -- (0.778333,0.241845) --
(0.779122,0.244499) -- (0.780062,0.247067) -- (0.781153,0.249547) --
(0.782396,0.251938) -- (0.783789,0.254239) -- (0.785334,0.256449) --
(0.787030,0.258567) -- (0.788877,0.260593) -- (0.790875,0.262527) --
(0.793024,0.264368) -- (0.795325,0.266117) -- (0.797776,0.267775) --
(0.800379,0.269343) -- (0.803133,0.270822) -- (0.806038,0.272213) --
(0.809094,0.273518) -- (0.812301,0.274740) -- (0.815659,0.275879) --
(0.819169,0.276939) -- (0.822830,0.277923) -- (0.826642,0.278832) --
(0.830605,0.279670) -- (0.834719,0.280440) -- (0.838984,0.281146) --
(0.843400,0.281790) -- (0.847968,0.282375) -- (0.852687,0.282906) --
(0.857557,0.283386) -- (0.862578,0.283817) -- (0.867750,0.284203) --
(0.873073,0.284549) -- (0.878547,0.284856) -- (0.884173,0.285127) --
(0.889950,0.285367) -- (0.895878,0.285578) -- (0.901957,0.285763) --
(0.908187,0.285923) -- (0.914568,0.286063) -- (0.921101,0.286183) --
(0.927784,0.286287) -- (0.934619,0.286375) -- (0.941605,0.286451) --
(0.948742,0.286515) -- (0.956030,0.286569) -- (0.963469,0.286615) --
(0.971060,0.286653) -- (0.978801,0.286684) -- (0.986694,0.286710) --
(0.992040,0.286725);
\draw[slateBlue,thick,line join=round]
(0.236605,0.921310) -- (0.240243,0.917191) -- (0.243789,0.913113) --
(0.247244,0.909077) -- (0.250606,0.905082) -- (0.253876,0.901128) --
(0.257054,0.897215) -- (0.260140,0.893345) -- (0.263134,0.889516) --
(0.266036,0.885729) -- (0.268846,0.881986) -- (0.271564,0.878287) --
(0.274190,0.874634) -- (0.276725,0.871027) -- (0.279167,0.867468) --
(0.281517,0.863960) -- (0.283775,0.860504) -- (0.285941,0.857101) --
(0.288015,0.853755) -- (0.289996,0.850468) -- (0.291886,0.847243) --
(0.293684,0.844084) -- (0.295390,0.840993) -- (0.297004,0.837975) --
(0.298526,0.835036) -- (0.299956,0.832180) -- (0.301294,0.829414) --
(0.302540,0.826746) -- (0.303694,0.824184) -- (0.304755,0.821740) --
(0.305725,0.819423) -- (0.306603,0.817249) -- (0.307389,0.815232) --
(0.308083,0.813388) -- (0.308684,0.811735) -- (0.309194,0.810292) --
(0.309612,0.809078) -- (0.309938,0.808109) -- (0.310171,0.807401) --
(0.310313,0.806967) -- (0.310363,0.806814) -- (0.310363,0.806813);
\draw[slateBlue,thick,line join=round]
(0.310363,0.806813) -- (0.310368,0.804703) -- (0.310389,0.802121) --
(0.310426,0.799487) -- (0.310478,0.796799) -- (0.310546,0.794055) --
(0.310630,0.791253) -- (0.310730,0.788390) -- (0.310845,0.785463) --
(0.310976,0.782468) -- (0.311122,0.779402) -- (0.311285,0.776260) --
(0.311463,0.773037) -- (0.311657,0.769728) -- (0.311866,0.766325) --
(0.312091,0.762822) -- (0.312332,0.759209) -- (0.312589,0.755477) --
(0.312862,0.751612) -- (0.313150,0.747601) -- (0.313453,0.743426) --
(0.313773,0.739064) -- (0.314108,0.734489) -- (0.314459,0.729666) --
(0.314826,0.724552) -- (0.315208,0.719085) -- (0.315606,0.713184) --
(0.316020,0.706730) -- (0.316450,0.699539) -- (0.316895,0.691305) --
(0.317106,0.686961) -- (0.320860,0.685641) -- (0.326304,0.683590) --
(0.331785,0.681439) -- (0.337302,0.679174) -- (0.342857,0.676777) --
(0.348449,0.674223) -- (0.354077,0.671480) -- (0.359742,0.668505) --
(0.365444,0.665235) -- (0.371183,0.661571) -- (0.376959,0.657348) --
(0.382772,0.652242) -- (0.388622,0.645409) -- (0.394508,0.628384) --
(0.394513,0.627875);
\draw[slateBlue,thick,line join=round]
(0.394513,0.627875) -- (0.394577,0.628492) -- (0.394827,0.630739) --
(0.395263,0.634256) -- (0.395887,0.638554) -- (0.396698,0.643196) --
(0.397695,0.647861) -- (0.398880,0.652343) -- (0.400253,0.656523) --
(0.401812,0.660341) -- (0.403558,0.663771) -- (0.405492,0.666808) --
(0.407613,0.669460) -- (0.409921,0.671739) -- (0.412416,0.673660) --
(0.415098,0.675240) -- (0.417967,0.676493) -- (0.421024,0.677434) --
(0.424267,0.678077) -- (0.427698,0.678434) -- (0.431316,0.678517) --
(0.435121,0.678336) -- (0.439114,0.677901) -- (0.443293,0.677220) --
(0.447659,0.676302) -- (0.452213,0.675154) -- (0.456954,0.673784) --
(0.461882,0.672199) -- (0.466997,0.670406) -- (0.472299,0.668413) --
(0.477789,0.666225) -- (0.483465,0.663851) -- (0.489329,0.661300) --
(0.495260,0.658634) -- (0.501012,0.655983) -- (0.506576,0.653367) --
(0.511953,0.650804) -- (0.517143,0.648305) -- (0.522146,0.645880) --
(0.526962,0.643537) -- (0.531590,0.641283) -- (0.536031,0.639121) --
(0.540286,0.637055) -- (0.544353,0.635088) -- (0.548233,0.633222) --
(0.551926,0.631456) -- (0.555431,0.629791) -- (0.558750,0.628228) --
(0.561881,0.626764) -- (0.564825,0.625399) -- (0.567582,0.624132) --
(0.570152,0.622961) -- (0.572535,0.621884) -- (0.574731,0.620900) --
(0.576739,0.620007) -- (0.578561,0.619204) -- (0.580195,0.618488) --
(0.581642,0.617858) -- (0.582902,0.617312) -- (0.583974,0.616851) --
(0.584860,0.616471) -- (0.585558,0.616173) -- (0.586070,0.615955) --
(0.586394,0.615817) -- (0.586531,0.615759) -- (0.586536,0.615757);
\draw[slateBlue,thick,line join=round]
(0.586536,0.615757) -- (0.586809,0.621151) -- (0.587862,0.627307) --
(0.589706,0.633085) -- (0.592339,0.638466) -- (0.595763,0.643436) --
(0.599978,0.647985) -- (0.604983,0.652108) -- (0.610778,0.655805) --
(0.617364,0.659081) -- (0.624740,0.661946) -- (0.632907,0.664419) --
(0.641864,0.666521) -- (0.651611,0.668279) -- (0.662149,0.669726) --
(0.673477,0.670895) -- (0.685596,0.671821) -- (0.698505,0.672541) --
(0.712205,0.673088) -- (0.726695,0.673495) -- (0.741975,0.673792) --
(0.758046,0.674002) -- (0.774907,0.674148) -- (0.792559,0.674247) --
(0.811001,0.674312) -- (0.830233,0.674354) -- (0.850256,0.674381) --
(0.871069,0.674397) -- (0.892673,0.674406) -- (0.915067,0.674412) --
(0.938252,0.674415) -- (0.962226,0.674417) -- (0.986992,0.674418) --
(0.992040,0.674418);
\draw[slateBlue,thick,line join=round]
(0.310363,0.806813) -- (0.310771,0.823776) -- (0.312344,0.841377) --
(0.315097,0.856266) -- (0.317106,0.863242) -- (0.329358,0.863967) --
(0.378261,0.866333) -- (0.394513,0.867045) -- (0.395117,0.868599) --
(0.400230,0.878441) -- (0.406524,0.885839) -- (0.413999,0.890870) --
(0.422654,0.893683) -- (0.432489,0.894516) -- (0.443505,0.893692) --
(0.455701,0.891597) -- (0.469078,0.888643) -- (0.483635,0.885236) --
(0.499373,0.881744) -- (0.516290,0.878466) -- (0.534389,0.875615) --
(0.553668,0.873302) -- (0.574127,0.871547) -- (0.595767,0.870296) --
(0.618587,0.869456) -- (0.642587,0.868923) -- (0.667768,0.868602) --
(0.694129,0.868418) -- (0.721671,0.868318) -- (0.750393,0.868266) --
(0.780296,0.868239) -- (0.811379,0.868227) -- (0.843643,0.868221) --
(0.877087,0.868219) -- (0.911711,0.868218) -- (0.947516,0.868217) --
(0.984501,0.868217) -- (0.992040,0.868217);
\draw[burntRed,thick,line join=round]
(0.317106,0.534458) -- (0.318378,0.535689) -- (0.319639,0.536903) --
(0.320890,0.538102) -- (0.322130,0.539286) -- (0.323360,0.540454) --
(0.324579,0.541608) -- (0.325788,0.542748) -- (0.326986,0.543874) --
(0.328174,0.544987) -- (0.329351,0.546086) -- (0.330518,0.547174) --
(0.331674,0.548248) -- (0.332819,0.549311) -- (0.333954,0.550363) --
(0.335079,0.551403) -- (0.336193,0.552432) -- (0.337296,0.553450) --
(0.338389,0.554457) -- (0.339471,0.555455) -- (0.340543,0.556442) --
(0.341604,0.557420) -- (0.342655,0.558388) -- (0.343695,0.559346) --
(0.344724,0.560296) -- (0.345743,0.561237) -- (0.346752,0.562169) --
(0.347750,0.563093) -- (0.348737,0.564008) -- (0.349714,0.564915) --
(0.350681,0.565815) -- (0.351636,0.566706) -- (0.352582,0.567590) --
(0.353517,0.568467) -- (0.354441,0.569336) -- (0.355354,0.570198) --
(0.356258,0.571053) -- (0.357150,0.571902) -- (0.358032,0.572743) --
(0.358904,0.573578) -- (0.359765,0.574407) -- (0.360615,0.575229) --
(0.361455,0.576045) -- (0.362285,0.576856) -- (0.363103,0.577660) --
(0.363912,0.578458) -- (0.364710,0.579251) -- (0.365497,0.580038) --
(0.366273,0.580819) -- (0.367040,0.581596) -- (0.367795,0.582366) --
(0.368540,0.583132) -- (0.369275,0.583893) -- (0.369999,0.584648) --
(0.370712,0.585399) -- (0.371415,0.586145) -- (0.372108,0.586886) --
(0.372790,0.587622) -- (0.373461,0.588354) -- (0.374122,0.589081) --
(0.374772,0.589804) -- (0.375412,0.590522) -- (0.376041,0.591236) --
(0.376660,0.591946) -- (0.377268,0.592652) -- (0.377865,0.593354) --
(0.378452,0.594052) -- (0.379029,0.594745) -- (0.379595,0.595435) --
(0.380150,0.596121) -- (0.380695,0.596804) -- (0.381229,0.597483) --
(0.381753,0.598158) -- (0.382267,0.598829) -- (0.382769,0.599497) --
(0.383262,0.600162) -- (0.383743,0.600823) -- (0.384214,0.601481) --
(0.384675,0.602135) -- (0.385125,0.602786) -- (0.385564,0.603434) --
(0.385993,0.604079) -- (0.386412,0.604721) -- (0.386820,0.605360) --
(0.387217,0.605995) -- (0.387604,0.606628) -- (0.387980,0.607258) --
(0.388346,0.607885) -- (0.388701,0.608509) -- (0.389046,0.609130) --
(0.389380,0.609749) -- (0.389704,0.610365) -- (0.390017,0.610978) --
(0.390319,0.611589) -- (0.390611,0.612197) -- (0.390893,0.612802) --
(0.391164,0.613405) -- (0.391424,0.614006) -- (0.391674,0.614604) --
(0.391913,0.615199) -- (0.392142,0.615792) -- (0.392360,0.616383) --
(0.392568,0.616972) -- (0.392765,0.617558) -- (0.392952,0.618142) --
(0.393128,0.618724) -- (0.393294,0.619304) -- (0.393449,0.619881) --
(0.393593,0.620457) -- (0.393727,0.621030) -- (0.393850,0.621602) --
(0.393963,0.622171) -- (0.394066,0.622738) -- (0.394157,0.623303) --
(0.394239,0.623867) -- (0.394309,0.624428) -- (0.394370,0.624988) --
(0.394419,0.625545) -- (0.394458,0.626101) -- (0.394487,0.626655) --
(0.394505,0.627208) -- (0.394513,0.627875);
\draw[burntRed,thick,line join=round,-{Stealth[length=2mm,width=1.4mm]}]
(0.342655,0.558388) -- (0.343695,0.559346) -- (0.344724,0.560296) --
(0.345743,0.561237) -- (0.346752,0.562169) -- (0.347750,0.563093) --
(0.348737,0.564008) -- (0.349714,0.564915) -- (0.350681,0.565815) --
(0.351636,0.566706) -- (0.352582,0.567590) -- (0.353517,0.568467) --
(0.354441,0.569336) -- (0.355354,0.570198) -- (0.356258,0.571053) --
(0.357150,0.571902) -- (0.358032,0.572743) -- (0.358904,0.573578) --
(0.359765,0.574407) -- (0.360615,0.575229) -- (0.361455,0.576045) --
(0.362285,0.576856) -- (0.363103,0.577660) -- (0.363912,0.578458) --
(0.364710,0.579251) -- (0.365497,0.580038) -- (0.366273,0.580819) --
(0.367040,0.581596) -- (0.367795,0.582366) -- (0.368540,0.583132) --
(0.369275,0.583893) -- (0.369999,0.584648) -- (0.370712,0.585399) --
(0.371415,0.586145) -- (0.372108,0.586886);
\draw[burntRed,thick,line join=round]
(0.586536,0.615757) -- (0.586809,0.610130) -- (0.587862,0.603084) --
(0.589706,0.595758) -- (0.592339,0.588190) -- (0.595763,0.580422) --
(0.599978,0.572500) -- (0.604983,0.564479) -- (0.610778,0.556420) --
(0.617364,0.548393) -- (0.624740,0.540474) -- (0.632907,0.532751) --
(0.641864,0.525315) -- (0.651611,0.518266) -- (0.659978,0.512973);
\draw[burntRed,thick,line join=round,dash pattern=on 3pt off 2pt]
(0.659978,0.512973) -- (0.671149,0.506869) -- (0.683109,0.501414) --
(0.695860,0.496671) -- (0.709402,0.492674) -- (0.723733,0.489416) --
(0.738856,0.486854) -- (0.754768,0.484912) -- (0.771472,0.483491) --
(0.788965,0.482487) -- (0.807249,0.481802) -- (0.826323,0.481348) --
(0.846188,0.481057) -- (0.866843,0.480876) -- (0.888289,0.480766) --
(0.910525,0.480701) -- (0.933551,0.480664) -- (0.957368,0.480643) --
(0.981976,0.480632) -- (0.992040,0.480629);
\fill[black] (0.776649,0.228222) circle[radius=2.26pt];
\node[font=\footnotesize,anchor=east,inner sep=1pt]
  at (0.767332,0.204966) {30};
\fill[black] (0.310363,0.806813) circle[radius=2.26pt];
\node[font=\footnotesize,anchor=east,inner sep=1pt]
  at (0.301046,0.839759) {31};
\fill[black] (0.586536,0.615757) circle[radius=2.6pt];
\node[font=\footnotesize,text=burntRed,inner sep=1pt]
  at (0.430124,0.573643) {$B_1$};
\node[font=\footnotesize,text=burntRed,inner sep=1pt]
  at (0.572981,0.565891) {$A_1$};
\end{tikzpicture}
\caption{Filled disks mark double zeros. Numbers identify
classical zeros at their first meetings. The numbers at the
right give the limits obtained by continuation as \(a\downarrow0\). 
The dagger marks the limit obtained
from the later terminal double zero \(A_1\).}
\label{fig:q-to-0}
\label{fig:terminal-down-first-meetings}
\end{figure}

\subsection{When the parameter tends to zero}
Suppose one branch from each of two distinct normal first meetings
admits the continuation of Section~\ref{sec:terminal-down-counts}
to a simple zero of Proposition~\ref{prop:small-a-halves}.
We show that their limits are distinct. If the limits were equal,
the branches would reach the same simple zero at sufficiently
small \(a\). The nearby solution of
\(g=\ii\varepsilon\) there is unique, so its continuation toward
larger \(a\) is the same for both branches. If their meeting
parameters are equal, this gives the same meeting point.
If the parameters are unequal, the local square-root expansion
continues this root just above the smaller meeting parameter
to an incoming zero off the line in the limit
\(\varepsilon\downarrow0\). Follow the equation
\(F-\ii\varepsilon B\ampl P=0\) near that incoming zero.
The product for \(B\ampl\) in \eqref{eq:gauge}
and \eqref{eq:Aexact}, and the series for \(P\) in
\eqref{eq:sine}, make \(B\ampl P\) holomorphic for
\(0<|\Im z|<\pi a\). By normality of the smaller meeting,
the incoming zero stays simple and off the line up to and
including the larger parameter. On the compact interval from
just above the smaller meeting up to the larger parameter,
simplicity gives local continuations of the perturbed zero
for all sufficiently small \(\varepsilon>0\). They agree on
overlapping parameter intervals by local uniqueness and tend
to the simple incoming zero. At the larger parameter the same 
continuation would also
have to tend to the double zero on the line, a contradiction.

Here is a numerical example of a shared limit from two distinct
terminal double zeros. The row of Table~\ref{tab:terminal-down-returns}
for \(j=873\,944\,479\) marked ``Left'' gives the continuation from the
larger starting parameter. The starting terminal double
zero is \((A,R)\simeq
(91\,155\,988.2061521350,\ 436\,972\,239.710893836)\).
Its left branch returns to the line at the terminal double zero
\[D=(a_D,r_D)\simeq
(91\,155\,987.2809810513,\ 436\,972\,239.353326868),\]
which is of index \(873\,944\,478\). 
The computed continuation of the
left branch from \((A,R)\) then follows the right branch from \(D\).
Both numerical traces reach the simple-zero branch with
limit \(436\,972\,239.5\). For \(0<a\le1/12\),
Proposition~\ref{prop:small-a-halves} gives the unique simple
zero \(r(a)+\ii\pi a\) with
\(436\,972\,239.25<r(a)<436\,972\,239.5\)
and proves \(r(a)\to436\,972\,239.5\). 

\comment{
To see why two normal
first meetings cannot give this same continuation, fix a small
\(a>0\). The implicit function theorem gives a unique perturbed
zero there, so both reverse traces follow the same zero as \(a\)
increases. They cannot reach different starting points at the same
\(a\). If the starting parameters are different, the reverse trace
from the point with smaller \(a\) reaches the line again at the
larger starting parameter. Thus the point with smaller \(a\) cannot
be a normal first meeting, since \eqref{eq:first} requires its
incoming zero to be simple and below the line for every larger \(a\),
which concludes this argument.
}

\comment{
In the calculation we discuss,
 \(338\) half-integers were reached by two branches
and \(1{,}894\) by one. The \(2{,}570\) computed continuations
therefore give \(2{,}232\) distinct limits. Among the \(338\), 
there are \(213\) distinct terminal double
zeros with the smaller starting parameter.
}

\FloatBarrier

\smallskip
Figure~\ref{fig:terminal-down-first-meetings}(a) shows the unit step
in \(j/2\) between the first meetings of zeros 32 and 33. In panel
(b), the blue branch from \(C_1\), the first meeting of zero 31,
meets the red branch at \(B_1\) (Section~\ref{sec:later}). The
red arrow shows the direction of decreasing \(a\) along that
incoming branch, whose classical origin is unknown. The computed
ratio \(F_a/F_{rr}\) at \(B_1\) is negative by \eqref{eq:31},
so \(B_1\) fails the terminal sign condition. The disk at \(A_1\) marks
a later terminal double zero. 

\smallskip
\noindent{\bf From classical zeros to half-integers.}\,\ 
This correspondence has two stages. Begin with simple
critical-line zeros \(s_N\) in order of increasing height.

\smallskip
\noindent{\bf 1.} First meeting.
Follow the zero \(k(a)\) from its classical limit \((s_N-1)/2\)
as \(a\) decreases from infinity. Conjecture~\ref{con:trace} gives
its first meeting \((a_N^*,r_N^*)\) with its adjoint.
Conjecture~\ref{con:all-terminal}\,\textup{(i)} says this double zero
is terminal. Put \(j_N=\lfloor2r_N^*\rfloor\).

\smallskip
\noindent{\bf 2.} Limits at \(a=0\).
Continuing the two branches from this first meeting as
\(a\downarrow0\), 
Conjecture~\ref{con:terminal-down-limits} gives the following
two limits,
with the left branch first:
\[
 s_N\longmapsto (a_N^*,r_N^*)\longmapsto
 \left(\frac{j_N}{2},\frac{j_N+1}{2}\right).
\]

\noindent
Recall that the \(j_N\) are conjecturally distinct for large
\(N\). In their increasing numerical order \(J^*\), consecutive
sufficiently large indices \(J_n<J_{n+1}\) differ by two or three. 
The corresponding
pairs of half-integers are disjoint. An increment of two leaves 
no half-integer between
the pairs. An increment of three leaves only \((J_n+2)/2\).
Section~\ref{sec:unitdensity} bounds the number of increments
of three up to \(X\) by \(O(X^{11/12})\), so the omitted
half-integers have density zero.\par

In Figure~\ref{fig:terminal-down-first-meetings}(b), the computed
first-meeting indices for classical zeros 30 and 31 are \(61\)
and \(64\). The two pairs of limits are \(30.5,31\) and \(32,32.5\),
so these four branches miss \(31.5\). The dashed red continuation
from \(A_1\) reaches \(31.5\). This is the terminal double zero
where the pair from \(B_1\) returns to the line \eqref{eq:31}.
The pair \((j/2,(j+1)/2)\) in
Conjecture~\ref{con:terminal-down-limits} contains \(31.5\) precisely
for \(j=62\) and \(j=63\). The computed first meetings for
zeros 30 and 31 alone leave open whether another classical
zero has first-meeting index \(62\) or \(63\). If the conjectured
separation by at least two in \(J^*\) holds in this range,
then \(j_{30}=61\) excludes \(62\) and \(j_{31}=64\) excludes \(63\).

\subsection{Loops after first meetings}
\label{sec:four-pole-loop}

\begin{figure}[!t]\centering
\begingroup%
\definecolor{zsea}{HTML}{15676B}%
\definecolor{zplum}{HTML}{8A4265}%
\definecolor{zink}{HTML}{47434C}%
\begin{tikzpicture}[x=1cm,y=1cm,
  font=\fontsize{9}{10.2}\selectfont,inner sep=1.2pt,
  zaxis/.style={draw=black!55,line width=.45pt},
  ztick/.style={font=\fontsize{8.0}{9.0}\selectfont,inner sep=.8pt},
  ztitle/.style={font=\fontsize{9}{11}\selectfont\bfseries,inner sep=0pt},
  zhist/.style={line width=.85pt,draw=zink,line join=round,line cap=round},
  zp/.style={line width=1.05pt,draw=zsea,line join=round,line cap=round},
  zf/.style={line width=1.0pt,draw=zplum,dash pattern=on 3.0pt off 1.2pt,line
  join=round},
  zdir/.style={line width=.85pt,draw=zink,line join=round,line cap=round},
  zsmall/.style={font=\fontsize{8.0}{9.2}\selectfont}]
\node[ztitle,anchor=west] at (0.7200,10.4400) {(a)\  Zero 4 and the 
branch from the pole location \(P\)};
\node[ztitle,anchor=west] at (0.7200,5.0600) {(b)\  The two later meetings};
\node[ztitle,anchor=west] at (8.2400,5.0600) {(c)\  From \(P\) to double
  zero \(D\)};
\node[rotate=90] at (0.1400,8.1300) {$\mathrm{Im}\,k$};
\node[rotate=90] at (-0.0400,3.1100) {$\mathrm{Im}\,k$};
\node[rotate=90] at (7.6600,2.8600) {$\mathrm{Im}\,k$};
\node[anchor=center] at (7.0100,5.4800) {$\mathrm{Re}\,k$};
\node[anchor=center] at (3.7900,0.3800) {$\mathrm{Re}\,k$};
\node[anchor=center] at (10.7700,0.3800) {$\mathrm{Re}\,k$};
\draw[zaxis] (0.7200,10.1100) -- (0.7200,6.1500) -- (13.3000,6.1500);
\draw[zaxis] (1.4199,6.1500) -- ++(0,-.075);
\node[ztick,anchor=north] at (1.4199,6.0690) {$\boldsymbol{-147.5}$};
\draw[zaxis] (3.0452,6.1500) -- ++(0,-.075);
\node[ztick,anchor=north] at (3.0452,6.0690) {$-30$};
\draw[zaxis] (4.2191,6.1500) -- ++(0,-.075);
\node[ztick,anchor=north] at (4.2191,6.0690) {$-9$};
\draw[zaxis] (5.4682,6.1500) -- ++(0,-.075);
\node[ztick,anchor=north] at (5.4682,6.0690) {$-2$};
\draw[zaxis] (6.6080,6.1500) -- ++(0,-.075);
\node[ztick,anchor=north] at (6.6080,6.0690) {$0$};
\draw[zaxis] (8.6831,6.1500) -- ++(0,-.075);
\node[ztick,anchor=north] at (8.6831,6.0690) {$2$};
\draw[zaxis] (10.7581,6.1500) -- ++(0,-.075);
\node[ztick,anchor=north] at (10.7581,6.0690) {$\mathbf{4}$};
\draw[zaxis] (11.2768,6.1500) -- ++(0,-.075);
\node[ztick,anchor=north] at (11.2768,6.0690) {$4.5$};
\draw[zaxis] (11.7956,6.1500) -- ++(0,-.075);
\node[ztick,anchor=north] at (11.7956,6.0690) {$5$};
\draw[zaxis] (12.8331,6.1500) -- ++(0,-.075);
\node[ztick,anchor=north] at (12.8331,6.0690) {$6$};
\draw[zaxis] (0.7200,6.1500) -- ++(-.075,0);
\node[ztick,anchor=east] at (0.6300,6.1500) {$0$};
\draw[zaxis] (0.7200,7.0156) -- ++(-.075,0);
\node[ztick,anchor=east] at (0.6300,7.0156) {$2$};
\draw[zaxis] (0.7200,7.8811) -- ++(-.075,0);
\node[ztick,anchor=east] at (0.6300,7.8811) {$4$};
\draw[zaxis] (0.7200,8.7467) -- ++(-.075,0);
\node[ztick,anchor=east] at (0.6300,8.7467) {$6$};
\draw[zaxis] (0.7200,9.6123) -- ++(-.075,0);
\node[ztick,anchor=east] at (0.6300,9.6123) {$8$};
\draw[zaxis] (0.7200,4.7000) -- (0.7200,1.0200) -- (6.8600,1.0200);
\draw[zaxis] (1.6062,1.0200) -- ++(0,-.075);
\node[ztick,anchor=north] at (1.6062,0.9390) {$4.32$};
\draw[zaxis] (2.8722,1.0200) -- ++(0,-.075);
\node[ztick,anchor=north] at (2.8722,0.9390) {$4.34$};
\draw[zaxis] (4.1381,1.0200) -- ++(0,-.075);
\node[ztick,anchor=north] at (4.1381,0.9390) {$4.36$};
\draw[zaxis] (5.4041,1.0200) -- ++(0,-.075);
\node[ztick,anchor=north] at (5.4041,0.9390) {$4.38$};
\draw[zaxis] (6.6701,1.0200) -- ++(0,-.075);
\node[ztick,anchor=north] at (6.6701,0.9390) {$4.40$};
\draw[zaxis] (0.7200,1.3761) -- ++(-.075,0);
\node[ztick,anchor=east] at (0.6300,1.3761) {$4.0$};
\draw[zaxis] (0.7200,2.5632) -- ++(-.075,0);
\node[ztick,anchor=east] at (0.6300,2.5632) {$4.2$};
\draw[zaxis] (0.7200,3.7503) -- ++(-.075,0);
\node[ztick,anchor=east] at (0.6300,3.7503) {$4.4$};
\draw[zaxis] (8.2400,4.7000) -- (8.2400,1.0200) -- (13.3000,1.0200);
\draw[zaxis] (8.8864,1.0200) -- ++(0,-.075);
\node[ztick,anchor=north] at (8.8864,0.9390) {$-147.65$};
\draw[zaxis] (11.0493,1.0200) -- ++(0,-.075);
\node[ztick,anchor=north] at (11.0493,0.9390) {$-147.55$};
\draw[zaxis] (12.9784,1.0200) -- ++(0,-.075);
\node[ztick,anchor=north] at (12.9784,0.9390) {$\boldsymbol{-147.5}$};
\draw[zaxis] (8.2400,1.0200) -- ++(-.075,0);
\node[ztick,anchor=east] at (8.1500,1.0200) {$0$};
\draw[zaxis] (8.2400,1.8709) -- ++(-.075,0);
\node[ztick,anchor=east] at (8.1500,1.8709) {$2$};
\draw[zaxis] (8.2400,2.7217) -- ++(-.075,0);
\node[ztick,anchor=east] at (8.1500,2.7217) {$4$};
\draw[zaxis] (8.2400,3.5726) -- ++(-.075,0);
\node[ztick,anchor=east] at (8.1500,3.5726) {$6$};
\draw[zaxis] (8.2400,4.4235) -- ++(-.075,0);
\node[ztick,anchor=east] at (8.1500,4.4235) {$8$};
\draw[zhist] (6.3765,9.6196) -- (6.4857,9.6022) -- (6.6561,9.5961) --
  (6.8593,9.6044) -- (7.0883,9.6265) --
  (7.4016,9.6704) -- (7.8645,9.7477) -- (8.2726,9.8277) -- (8.7946,9.8850) --
  (9.0033,9.9156) --
  (9.4049,9.9832) -- (9.4948,9.9944) -- (9.5828,9.9987) -- (9.7018,9.9922) --
  (10.1799,9.9362) --
  (10.9921,9.8631) -- (11.3634,9.8233) -- (11.5937,9.7926) -- (11.7704,9.7644)
  -- (11.9291,9.7337) --
  (12.0643,9.7006) -- (12.1675,9.6636) -- (12.2203,9.6282) -- (12.2413,9.5947)
  -- (12.2799,9.4590) --
  (12.3284,9.3761) -- (12.4119,9.2747) -- (12.6317,9.0405) -- (12.7293,8.9131)
  -- (12.7784,8.8241) --
  (12.8066,8.7400) -- (12.8145,8.6606) -- (12.8031,8.5856) -- (12.7796,8.5266)
  -- (12.7440,8.4705) --
  (12.6971,8.4173) -- (12.6395,8.3669) -- (12.5718,8.3193) -- (12.4947,8.2745)
  -- (12.3905,8.2244) --
  (12.2942,8.1857) -- (12.1677,8.1434) -- (12.0400,8.1093) -- (11.9136,8.0842)
  -- (11.8030,8.0711) --
  (11.7126,8.0692) -- (11.6519,8.0783) -- (11.6165,8.0995) -- (11.6044,8.1355);
\draw[zf] (11.6044,8.1355) -- (11.5431,8.1330) -- (11.4767,8.1259) --
  (11.2443,8.0843) -- (11.1779,8.0767) --
  (11.1447,8.0757);
\draw[zp] (11.1447,8.0757) -- (11.1482,8.1084) -- (11.1451,8.0698) --
  (11.1158,7.9309) -- (11.1094,7.8824);
\draw[zf] (11.1447,8.0757) -- (11.1491,7.9794) -- (11.1451,7.9325) --
  (11.1364,7.9020) -- (11.1231,7.8767) --
  (11.1127,7.8697) -- (11.1094,7.8824);
\draw[zp] (11.1094,7.8824) -- (11.0622,7.8757) -- (11.0067,7.8538) --
  (10.9772,7.8371) -- (10.9398,7.8110) --
  (10.8936,7.7703) -- (10.8676,7.7420) -- (10.8407,7.7066) -- (10.8156,7.6644)
  -- (10.7968,7.6223) --
  (10.7832,7.5801) -- (10.7739,7.5380) -- (10.7638,7.4537) -- (10.7591,7.3272)
  -- (10.7581,6.2633);
\draw[zf] (11.1094,7.8824) -- (11.1422,7.8785) -- (11.1693,7.8683) --
  (11.1914,7.8538) -- (11.2180,7.8255) --
  (11.2371,7.7929) -- (11.2464,7.7703) -- (11.2625,7.7066) -- (11.2682,7.6644)
  -- (11.2739,7.5801) --
  (11.2764,7.4537) -- (11.2768,6.2633);
\draw[zdir] (11.6044,8.1355) -- (11.6465,8.1341) -- (11.6890,8.1288) --
  (11.7202,8.1214) -- (11.7549,8.1069) --
  (11.7778,8.0902) -- (11.7882,8.0786) -- (11.8042,8.0460) -- (11.8087,8.0234)
  -- (11.8097,7.9597) --
  (11.7992,7.7911) -- (11.7960,7.6225) -- (11.7956,6.2633);
\draw[zp] (11.1447,8.0757) -- (11.0451,8.0835) -- (10.7463,8.1265) --
  (10.3479,8.1666) -- (10.1155,8.1947) --
  (9.8167,8.2402) -- (9.4847,8.3004) -- (9.1859,8.3620) -- (8.8871,8.4292) --
  (7.8246,8.6851) --
  (7.3598,8.7935) -- (6.9946,8.8742) -- (6.5326,8.9702) -- (6.3887,9.0026) --
  (6.2388,9.0400) --
  (6.0677,9.0877) -- (5.9208,9.1328) -- (5.7624,9.1857) -- (5.4810,9.2889) --
  (4.9162,9.5112) --
  (4.6790,9.5956) -- (4.5617,9.6318) -- (4.4522,9.6615) -- (4.3419,9.6870) --
  (4.2355,9.7071) --
  (4.0969,9.7270) -- (3.9469,9.7413) -- (3.7984,9.7496) -- (3.6092,9.7548) --
  (3.2277,9.7572) --
  (1.1534,9.7573);
\draw[zf] (6.8600,4.0578) -- (4.9366,4.0444);
\draw[zp] (4.9366,4.0444) -- (4.9439,4.1590) -- (4.9554,4.2232) --
  (4.9719,4.2817) -- (4.9926,4.3340) --
  (5.0168,4.3795) -- (5.0436,4.4179) -- (5.0718,4.4488) -- (5.1004,4.4718) --
  (5.1280,4.4866) --
  (5.1535,4.4930) -- (5.1756,4.4907) -- (5.1930,4.4796) -- (5.2045,4.4595) --
  (5.2090,4.4303) --
  (5.2053,4.3919) -- (5.1926,4.3441) -- (5.1697,4.2870) -- (5.1360,4.2205) --
  (5.0908,4.1445) --
  (5.0333,4.0590) -- (4.9630,3.9639) -- (4.8796,3.8590) -- (4.7827,3.7444) --
  (4.5527,3.4904) --
  (4.3084,3.2359) -- (3.7248,2.6457) -- (3.5195,2.4340) -- (3.3362,2.2380) --
  (3.1773,2.0585) --
  (3.0443,1.8959) -- (2.9879,1.8210) -- (2.8955,1.6841) -- (2.8596,1.6222) --
  (2.8307,1.5647) --
  (2.8089,1.5115) -- (2.7940,1.4627) -- (2.7862,1.4183) -- (2.7848,1.3931);
\draw[zf] (4.9366,4.0444) -- (4.9439,3.9183) -- (4.9554,3.8356) --
  (4.9719,3.7498) -- (5.0168,3.5713) --
  (5.1280,3.1976) -- (5.1756,3.0077) -- (5.1930,2.9128) -- (5.2045,2.8181) --
  (5.2090,2.7238) --
  (5.2053,2.6299) -- (5.1926,2.5366) -- (5.1697,2.4439) -- (5.1360,2.3519) --
  (5.0908,2.2606) --
  (5.0333,2.1701) -- (4.9630,2.0805) -- (4.8796,1.9918) -- (4.7827,1.9041) --
  (4.6721,1.8177) --
  (4.5527,1.7360) -- (4.4310,1.6619) -- (4.3084,1.5947) -- (4.1865,1.5340) --
  (4.0663,1.4793) --
  (3.9488,1.4303) -- (3.8347,1.3868) -- (3.6195,1.3152) -- (3.4249,1.2633) --
  (3.2536,1.2304) --
  (3.1773,1.2208) -- (3.1075,1.2157) -- (3.0443,1.2151) -- (2.9879,1.2190) --
  (2.9382,1.2273) --
  (2.8955,1.2400) -- (2.8596,1.2572) -- (2.8307,1.2787) -- (2.8089,1.3046) --
  (2.7940,1.3349) --
  (2.7862,1.3696) -- (2.7848,1.3931);
\draw[zp] (2.7848,1.3931) -- (1.7334,1.3800) -- (1.2083,1.3643) --
  (0.7200,1.3444);
\draw[zf] (2.7848,1.3931) -- (3.7942,1.3800) -- (4.0295,1.3731) --
  (4.5183,1.3534) -- (5.0652,1.3227) --
  (5.6979,1.2746) -- (6.0534,1.2413) -- (6.4382,1.1996) -- (6.8600,1.1467);
\draw[zp] (4.9366,4.0444) -- (2.9110,4.0581) -- (0.7200,4.1005);
\draw[zp] (1.4199,6.1500) -- (1.4161,6.2192) -- (1.3889,6.4962) --
  (1.3482,6.9802) -- (1.2459,8.3147) --
  (1.1747,9.3245) -- (1.1579,9.6130) -- (1.1534,9.7573);
\draw[draw=zsea,line width=.8pt,densely dotted] (10.7581,6.2633) --
  (10.7581,6.1500);
\filldraw[draw=zsea,fill=white,line width=.65pt] (10.7581,6.1500)
  circle[radius=.042cm];
\draw[draw=zplum,line width=.8pt,densely dotted] (11.2768,6.2633) --
  (11.2768,6.1500);
\filldraw[draw=zplum,fill=white,line width=.65pt] (11.2768,6.1500)
  circle[radius=.042cm];
\draw[draw=zink,line width=.8pt,densely dotted] (11.7956,6.2633) --
  (11.7956,6.1500);
\filldraw[draw=zink,fill=white,line width=.65pt] (11.7956,6.1500)
  circle[radius=.042cm];
\draw[zp] (13.3000,4.5660) -- (8.5864,4.5660);
\draw[zp] (12.9784,1.0200) -- (12.9742,1.0540) -- (12.9659,1.0881) --
  (12.8956,1.2965) -- (12.8201,1.5518) --
  (12.6659,2.1198) -- (12.4651,2.8997) -- (12.2108,3.9278) -- (12.1877,3.9988)
  -- (12.1544,4.0697) --
  (12.1300,4.1051) -- (12.0966,4.1406) -- (12.0498,4.1760) -- (11.9828,4.2115)
  -- (11.8867,4.2469) --
  (11.7493,4.2824) -- (11.5555,4.3178) -- (11.2880,4.3533) -- (10.9302,4.3887)
  -- (10.4721,4.4242) --
  (9.3255,4.4951) -- (8.8073,4.5305) -- (8.5941,4.5596) -- (8.5864,4.5660);
\fill[zink] (10.1199,9.9948) -- (10.2526,9.9297) -- (10.1104,9.8892) -- cycle;
\fill[zink] (12.8080,8.9026) -- (12.8016,8.7549) -- (12.7075,8.8689) -- cycle;
\fill[zsea] (3.4354,9.8097) -- (3.5729,9.7555) -- (3.4345,9.7037) -- cycle;
\fill[zsea] (8.4380,8.5910) -- (8.5596,8.5070) -- (8.4130,8.4880) -- cycle;
\fill[zsea] (1.1978,8.2459) -- (1.2405,8.3875) -- (1.3035,8.2537) -- cycle;
\fill[zink] (11.8486,7.2660) -- (11.7956,7.1280) -- (11.7426,7.2660) -- cycle;
\fill[zsea] (10.8111,7.1393) -- (10.7581,7.0013) -- (10.7051,7.1394) -- cycle;
\fill[zplum] (11.3294,7.4767) -- (11.2768,7.3385) -- (11.2234,7.4764) -- cycle;
\fill[zsea] (4.0322,2.8810) -- (3.8974,2.8204) -- (3.9569,2.9557) -- cycle;
\fill[zplum] (5.2596,2.5871) -- (5.1751,2.4657) -- (5.1566,2.6124) -- cycle;
\fill[zsea] (1.5424,1.3222) -- (1.4027,1.3707) -- (1.5389,1.4281) -- cycle;
\fill[zsea] (11.2025,4.6190) -- (11.3405,4.5660) -- (11.2025,4.5130) -- cycle;
\fill[zsea] (11.3475,4.2941) -- (11.2154,4.3605) -- (11.3579,4.3996) -- cycle;
\fill[zsea] (12.4386,2.7883) -- (12.4562,2.9350) -- (12.5413,2.8142) -- cycle;
\filldraw[fill=white,draw=black!85,line width=.65pt] (1.1534,9.7573)
  circle[radius=.047cm];
\filldraw[fill=white,draw=zsea,line width=.9pt] (1.3699,6.1000) rectangle
  (1.4699,6.2000);
\filldraw[fill=white,draw=black!85,line width=.65pt] (11.6044,8.1355)
  circle[radius=.047cm];
\filldraw[fill=white,draw=black!85,line width=.65pt] (11.1094,7.8824)
  circle[radius=.047cm];
\filldraw[fill=white,draw=black!85,line width=.65pt] (11.1447,8.0757)
  circle[radius=.047cm];
\filldraw[fill=white,draw=zink,line width=.8pt] (6.3765,9.6196)
  circle[radius=.055cm];
\node[anchor=south east] at (6.3265,9.8696) {fourth classical zero};
\node[anchor=south west] at (1.5399,6.2200) {$\mathbf{P}$};
\node[anchor=south] at (1.1534,9.8773) {$\mathbf{D}$};
\node[anchor=south west] at (11.6444,8.2455) {$k_4^*$};
\draw[black!60,line width=.3pt] (11.1447,8.1397) -- (11.1447,8.2757);
\node[anchor=south] at (11.1447,8.2857) {$\mathbf{B}$};
\draw[black!60,line width=.3pt] (11.1094,7.8184) -- (11.1094,7.6824);
\node[anchor=north] at (11.1094,7.6724) {$\mathbf{A}$};
\filldraw[fill=white,draw=black!85,line width=.65pt] (2.7848,1.3931)
  circle[radius=.047cm];
\filldraw[fill=white,draw=black!85,line width=.65pt] (4.9366,4.0444)
  circle[radius=.047cm];
\node[anchor=north east] at (4.8066,4.0044) {$\mathbf{B}$};
\node[anchor=south east] at (2.6848,1.5131) {$\mathbf{A}$};
\node[zsmall,text=zsea,anchor=south west] at (0.9200,1.4800)
  {$k\to\mathbf{4}$};
\node[zsmall,anchor=west] at (0.9100,4.4600) {$a_B\simeq1.416333$};
\node[zsmall,anchor=west] at (0.9100,2.2300) {$a_A\simeq1.274149$};
\filldraw[fill=white,draw=zsea,line width=.9pt] (12.9284,0.9700) rectangle
  (13.0284,1.0700);
\filldraw[fill=white,draw=black!85,line width=.65pt] (8.5864,4.5660)
  circle[radius=.047cm];
\node[anchor=north] at (8.5864,4.4660) {$\mathbf{D}$};
\node[anchor=south east] at (12.8784,1.0700) {$\mathbf{P}$};
\node[zsmall,anchor=west] at (8.5000,3.3000) {$a_D\simeq2.653119$};
\node[zsmall,anchor=west] at (8.5000,2.9900)
  {$\mathrm{Re}\,k_D\simeq-147.663917$};
\node[zsmall,anchor=west] at (8.5000,1.7400) {$a_P\simeq2.655330$};
\node[zsmall,anchor=west] at (8.5000,1.4300) {$k_P=\boldsymbol{-147.5}$};
\end{tikzpicture}%
\endgroup
\caption{The small arrows point in the direction of decreasing \(a\).
The fourth classical zero reaches \(k_4^*\) at \(a\simeq1.460324\).
Its two branches tend to
\(5\) (solid gray) and \(4.5\) (dashed). The branch from
the pole location \(P\) passes through \(D\), meets the dashed
branch at \(B\) and again at \(A\), and
tends to \(\mathbf{4}\) (solid green). In (b), the branches
meet at the common parameter \(a_B\) at \(B\) and \(a_A\) at \(A\). 
Panel (a) compresses negative
\(\Re k\). Both (a) and (c) enlarge horizontal distances close to
\(\boldsymbol{-147.5}\).}
\label{fig:4th-zero}
\label{fig:four-pole-loop}
\end{figure}
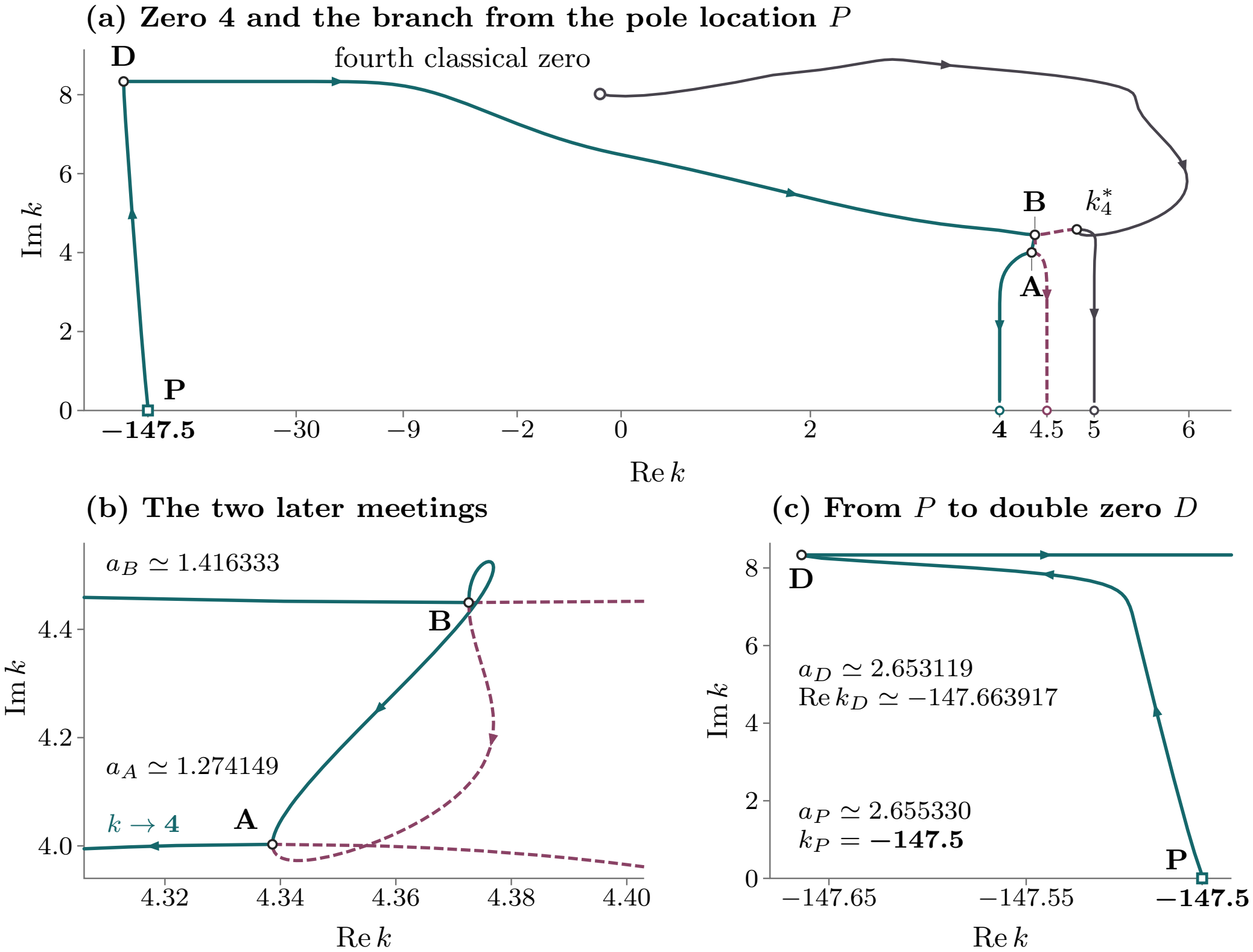

After its first meeting, a branch from the fourth classical zero
meets a zero which we can trace numerically to the real pole
location \(k=-147.5\). Figure~\ref{fig:four-pole-loop} follows the
two branches through both later meetings. Write \(r=\Re k\).

The computed first meeting of zero 4 with its adjoint is at
\(k_4^*\), with
\(a_4^*\simeq1.460323841\) and \(r_4^*\simeq4.815711912\).
Of the two zeros that
then move along \(\Im k=\pi a\), the one moving to larger \(r\)
tends to \(5\) as \(a\downarrow0\). The other meets a second
incoming zero at \(B\). The two leave the line on opposite sides
and meet there again at \(A\). The computed meeting points are
\begin{align*}
 (a_B,r_B)&\simeq(1.416332976,4.372614149),\\
 (a_A,r_A)&\simeq(1.274149461,4.338620239).
\end{align*}
At \(a=(a_B+a_A)/2\), the two zeros are approximately
\(4.3684353+\ii(\pi a\pm0.1518050)\). Traces from \(B\) and \(A\)
agree on the lower zero within \(1.2\cdot10^{-11}\) in \(k\). With the
continuation of Section~\ref{sec:terminal-down-counts}, the branch
from \(k_4^*\) follows the lower arc from \(B\) to \(A\) and then
tends to \(4.5\). The other incoming zero follows the upper arc.
After \(A\) it is the left branch from that terminal point. We
traced this branch down to \(a=1/12\). For \(0<a\le1/12\),
Proposition~\ref{prop:small-a-halves} gives exactly one line zero
in \(4<r<4.25\), and it tends to \(4\).

To find where the second zero comes from, increase \(a\) from \(B\).
It stays on \(\Im k=\pi a\), passes through \(r=-9\), and reaches
the double zero \(D\). The zero leaving \(D\) below this
line approaches the real point \(P\), with
\begin{align*}
 D:\  a_D&\simeq2.653118613, &
 k_D&\simeq-147.663917471+8.335017943\,\ii,\\
 P:\  a_P&\simeq2.655329675, &
 k_P&=-147.5 .
\end{align*}
Interval estimates give the double zero \(D\) on the branch
through \(r=-9\). At \(a=a_P\), they give a simple zero of
\((k+147.5)\IZ(a_P,k)\) at \(k=-147.5\). It follows that
\(\IZ(a_P,k)\) extends holomorphically across \(k=-147.5\)
and has a nonzero value there.

To check numerically that the arc leaving \(D\) and the zero
tending to \(P\) belong to the same trajectory, we used
\(\pi a-\Im k\) as a parameter near \(D\) and \(\Im k\) near \(P\).
At the 29 common values of these prescribed parameters, the
real parts computed with the two meshes agree within
\(3\cdot10^{-29}\).

For zero 31 the second incoming zero can be traced much farther
to the left. As \(a\) increases from \(B_1\) in \eqref{eq:31},
it passes through \(r=0\) at \(a\simeq8.297789\). Along the
resulting curve on \(\Im k=\pi a\), the function \(a(r)\) reaches
a local maximum at \(r\simeq-1681.738970\), \(a\simeq9.1558934\).
This is another double zero. Whether this branch reaches a real
pole, as in the example of zero 4, remains open.
\smallskip

The computed first-meeting real parts of classical zeros 3, 4,
and 5 satisfy \(r_3^*<r_4^*<r_5^*\).
\[
 (r_3^*,r_4^*,r_5^*)\simeq(3.339147,4.815712,5.836302).
\]
Continuing both branches from each first meeting to \(a=1/12\)
identifies the simple zeros in Proposition~\ref{prop:small-a-halves}.
Their limits as \(a\downarrow0\), in the same order, are
\[
 (3,3.5),\ \  (4.5,5),\ \  (5.5,6).
\]
Numerical continuation from \(P\) reaches the simple-zero branch
with limit \(4\).
The two limits obtained from zero 4 lie strictly between the
pairs obtained from zeros 3 and 5.

\FloatBarrier

\section{Further aspects}
\subsection{The order can change}\label{sec:order-change}
The real parts at the first meetings need not increase with
the
classical heights. Our numerical continuations gave \(31\) reversals for 
the quadratic
character modulo \(5\) with kernel \(K_5\), \(16\) for Ramanujan's
\(\Delta\) and \(3\) for the newform \(f_2(z)=\eta(z)^8\eta(2z)^8\)
of weight eight and conductor two.

For each \(L\)-function we number the classical zeros \(s_n\) in
order of increasing positive height \(\gamma_n=\Im s_n\).
In these three cases we follow each \(q\)-zero \(k_n(a)\)
as \(a\) decreases until it first meets its adjoint on \(\Im k=\pi a\).
Let \(a_n^*\) be the value of \(a\) at this meeting and put
\(r_n^*=\Re k_n(a_n^*)\). A reversal means \(r_{N+1}^*<r_N^*\).

\smallskip\noindent{\bf An example for \(K_5\).}\,\ 
Let \(N=23\,512\,432\), the smallest index at which we found
such a reversal for \(K_5\). With \(j_n=\lfloor 2r_n^*\rfloor\), 
we obtained
\[
 (j_{N-1},j_N,j_{N+1},j_{N+2})
  =(47\,025\,082,47\,025\,086,47\,025\,084,47\,025\,088).
\]
From left to right the order is \(N-1,N+1,N,N+2\).
The three successive real gaps in this order all equal \(1\)
to six decimal places.

\smallskip\noindent{\bf Checking the continuation.}\ \,
When the zeros came close, we checked that
Newton's method had not taken us from one trajectory to the other. 
At \(a\simeq1.8843\cdot10^{27}\)
the computed distance \(\lvert k_{N+1}(a)-k_N(a)\rvert\) reached a minimum
of about \(0.028306\). The imaginary parts
became equal later, at \(a\simeq9.6995\cdot10^{26}\), when
\(k_{N+1}(a)-k_N(a)\simeq-0.056179\).

For \(a\ge6.5\cdot10^{26}\) we subdivided the range of \(1/a\).
On each subinterval we applied Rouch\'e's theorem to two concentric
disks of radii \(0.001\) and \(0.0015\) in \(s=2k+1\) about each
approximate zero. Each disk contained exactly one zero counted
with multiplicity throughout the subinterval, so the zero was simple. 
The larger disks were disjoint.
At each common endpoint the smaller disk for each zero lay inside
the corresponding larger disk for the next subinterval. Thus we
could follow both zeros through the change of order of their heights.

At closest approach, at equal heights and at the leftmost point
of each trajectory, we varied the angle of the integration ray
and the spacing of the quadrature nodes. At all four values of \(a\) 
the Newton
corrections for both zeros satisfied 
\(\lvert\Delta k\rvert<2.3\cdot10^{-10}\).

We checked the subsequent numerical continuation by reverse tracing.
From the two terminal double zeros of indices \(47\,025\,086\)
and \(47\,025\,084\) we followed the respective zeros below
\(\Im k=\pi a\) back to
\(a\simeq3.05013\cdot10^{24}\). There the two zeros were about
\(0.19915\) apart. For each zero the two values of \(k\) obtained by
forward and reverse tracing agreed within \(10^{-11}\).

\subsection{The switches we found}\label{sec:switches}
For the two complex characters modulo \(5\) given by
\(\chi_\pm(2)=\pm\mathrm i\), we compare the computed limits
\(H_n=\lim_{a\downarrow0}\Re k_n(a)\).
Here the order changes if \(H_{N+1}<H_N\).
In each of the five lists we give the smaller classical index \(N\)
of each pair \(N,N+1\).

{\small\raggedright
\smallskip\noindent\hangindent=2.4em\makebox[2.4em][l]
{\(\boldsymbol{K_5}\)}%
\(23\,512\,432\), \(48\,552\,686\), \(49\,104\,401\),
\(52\,946\,056\), \(67\,623\,569\), \(72\,289\,422\),
\(73\,484\,096\), \(74\,012\,379\), \(74\,976\,039\),
\(78\,258\,539\), \(80\,833\,127\), \(85\,512\,490\),
\(92\,406\,539\), \(96\,857\,863\), \(103\,241\,184\),
\(103\,295\,067\), \(109\,231\,883\), \(109\,503\,226\),
\(111\,801\,862\), \(113\,380\,567\), \(114\,936\,341\),
\(118\,673\,948\), \(121\,897\,847\), \(123\,497\,726\),
\(123\,851\,216\), \(134\,417\,602\), \(135\,442\,248\),
\(156\,615\,617\), \(179\,873\,551\), \(206\,654\,144\),
\(225\,089\,098\).\par
\smallskip\noindent\hangindent=2.4em\makebox[2.4em][l]
{\(\boldsymbol{\Delta}\)}%
\(4\,376\,528\), \(4\,598\,051\), \(4\,888\,985\), \(6\,096\,181\),
\(6\,493\,293\), \(6\,866\,457\), \(7\,075\,976\), \(10\,399\,467\),
\(11\,699\,702\), \(11\,724\,366\), \(11\,966\,312\),
\(12\,211\,641\), \(12\,255\,437\), \(12\,646\,850\),
\(13\,031\,721\), \(13\,494\,881\).\par
\smallskip\noindent\hangindent=2.4em\makebox[2.4em][l]
{\(\boldsymbol{f_2}\)}%
\(7\,030\,400\), \(8\,887\,224\), \(9\,572\,795\).\par
\smallskip\noindent\hangindent=2.4em\makebox[2.4em][l]
{\(\boldsymbol{\chi_+}\)}%
\(10\,593\,269\), \(22\,695\,499\).\par
\smallskip\noindent\hangindent=2.4em\makebox[2.4em][l]
{\(\boldsymbol{\chi_-}\)}%
\(28\,583\,609\), \(34\,199\,610\).\par
}

For all \(50\) pairs in the three self-dual cases,
\(j_{N+1}-j_N=-2\) and the computed difference \(r_{N+1}^*-r_N^*\)
was \(-1\) to six decimal places. For all four pairs with complex 
characters,
\(H_{N+1}-H_N=-1\) numerically.

For \(16\) of the \(31\) pairs for \(K_5\) we traced \(s_{N-1}\)
and \(s_{N+2}\) as well. In each case the order was
\mbox{\(N-1,N+1,N,N+2\)}.
For the other \(15\) we checked only the relative order of the pair.

\smallskip\noindent{\bf How we found further examples for \(K_5\).}
\ \,
We looked mainly at unusually close pairs of classical
zeros, but also at pairs with unusually large gaps. 
A small gap alone was a poor guide.
At \(N=30\,555\,608\) the gap was only \(0.44\%\) of the local mean
and the order was preserved. At \(N=23\,512\,432\) the gap was
about \(31\%\) of the mean and the order changed. In 29 of the 31 
reversals for \(K_5\), the gap within the pair
was less than half the local mean. In the first three reversals
we found, the pair had an unusually large gap on one side.

Put \(t=(\gamma_N+\gamma_{N+1})/2\) and let
\(d=2\pi/\log(5t/(2\pi))\) be the local mean spacing. Write
\[
 (L,M,R)=\frac1d\big(\gamma_N-\gamma_{N-1},\
              \gamma_{N+1}-\gamma_N,\ \gamma_{N+2}-\gamma_{N+1}\big).
\]
In units of \(d\), the gap within the pair is \(M\).
Put \(A=\min(L,R)\) and \(B=\max(L,R)\).
For the three reversals that suggested using \(B\), at
\(N=23\,512\,432\), \(49\,104\,401\) and \(52\,946\,056\),
we obtained \(B\simeq3.380,\ 3.285,\ 2.779\), respectively.

\smallskip\noindent{\bf Why \mathversion{bold}{\(B\)} matters.}
\ \,
For \(L\ne R\), adjoin the nearer neighbor to the pair. Denote the
middle zero of this triple by \(s_m\) and the other member of the
pair by \(s_p\). Thus \(m=N\) if \(L<R\) and \(m=N+1\) if \(R<L\).
Suppose that all four zeros lie on \(\Re s=1/2\).
In the coordinate \(u=(s-s_m)/(s_p-s_m)\), the pair is at \(0,1\)
and its neighbors are at \(-A/M\) and \(1+B/M\).
Consider the four linear factors \(s-s_n\) of the classical
\(L\)-function. The factors for the nearer and more distant neighbors,
normalized to be \(1\) at \(u=0\) and \(u=1\), respectively, are
\[
 1+\frac{M}{A}u,\ \  1+\frac{M}{B}(1-u).
\]
Over the gap \(0\le u\le1\) these factors vary by \(M/A\) and \(M/B\).
For \(N=23\,512\,432\) we have \((L,M,R)\simeq(3.380,0.307,0.366)\).
Thus \(M/A\simeq0.838\) for \(s_{N+2}\), whereas
\(M/B\simeq0.091\) for \(s_{N-1}\). When \(A\) is comparable to \(M\)
and \(B\) is much larger, we can model this asymmetry by replacing
the more distant factor by \(1\). The product of the three remaining
factors is proportional to \(u(1-u)(A+Mu)\).

\smallskip\noindent{\bf The initial velocities.}\ \,
Put \(h=1/a\) and \(v_n=\left.\frac{d}{dh}k_n(1/h)\right|_{h=0^+}\).
Our first search for further reversals required
\[
 B>2.75,\ \  \Im v_N>0>\Im v_{N+1},\ \ 
 \Re v_m<\min(0,\Re v_p).
\]
Thus the two heights initially approach each other. The middle zero
of the triple moves to the left, and \(\Re(k_m-k_p)\) decreases.
These conditions led us to \(13\) further reversals.
Some pairs satisfying all three conditions preserved their order.

\subsection{Improving the criterion}
To distinguish pairs with similar gaps, we model \(h\) as a
function of \(u\), using the three-factor product above
and the initial velocities of the two zeros. This gives a
heuristic for selecting pairs to trace. Put
\[
 P(u)=u(1-u)(A+Mu)
 \left(\frac{A|v_m|}{(A+M)|v_p|}\right)^u e^{M^2u(1-u)}.
\]
Since \((\log P)''<0\) on \((0,1)\), \(P\) attains its maximum on
\([0,1]\) at a unique point \(x\). For \(n=m,p\) let
\(\theta_n=\arctan(-\Re v_n/|\Im v_n|)\).
This is the angle of the initial tangent with the vertical ray
pointing toward the height of the other zero, positive for motion
to the left. Keeping the two conditions on the velocities, we
predict a reversal if
\[
  B>2.10,\ \  M<1,\ \  T=(1-x)\theta_m-x\theta_p>0.
\]

The test uses only classical data and the initial velocities.
Since \(\theta_m>0\), we have \(T>0\) automatically for 
\(\theta_p\le0\).
For \(\theta_p>0\), \(T>0\) is equivalent to
\(P'(\theta_m/(\theta_m+\theta_p))<0\), since \(P'\) changes sign
from positive to negative at \(x\).

\smallskip\noindent{\bf The choice of \mathversion{bold}{$x$}.}
\ \,
We give a heuristic explanation of the angle test.
Substitute \(s=2k+1\) in \(u=(s-s_m)/(s_p-s_m)\).
Along the trajectories from \(s_m\) and \(s_p\), respectively,
we have
\[
 \frac{h}{u}\to\frac{s_p-s_m}{2v_m},\ \ 
 \frac{h}{1-u}\to-\frac{s_p-s_m}{2v_p}\ \ (h\downarrow0).
\]
Put \(\epsilon=\operatorname{sgn}(\gamma_p-\gamma_m)\).
The arguments of the two limits are \(-\epsilon\theta_m\) and
\(\epsilon\theta_p\). Interpolating these arguments 
linearly gives the following
local model for \(h\) as a function of \(u\).
\[
 h=C P(u)\exp\!\big\{-\mathrm i\epsilon
             \big((1-u)\theta_m-u\theta_p\big)\big\},\ \ 
 C=\frac{|s_p-s_m|}{2A|v_m|}.
\]
The factor raised to the power \(u\) in \(P\) gives
\(|P'(1)/P'(0)|=|v_m/v_p|\), so the model reproduces both limits.
The empirical factor \(e^{M^2u(1-u)}\) leaves them unchanged.

To see why we use \(x\), multiply both angles in the exponent
by \(\lambda\). For \(\lambda=0\) the two real solutions in
\([0,1]\) meet at \(u=x\) as \(h\) increases to \(CP(x)\).
Since \(P'(x)=0\) and \(P''(x)<0\), the corresponding critical
value of \(h\) for small \(\lambda\) is
\[
 CP(x)\bigl(1-\mathrm i\epsilon\lambda T+O(\lambda^2)\bigr).
\]
For \(T\ne0\) the sign of \(\epsilon T\) therefore determines
on which side of the real \(h\)-axis this critical value lies for
small positive \(\lambda\). The prediction of a reversal at the
first meetings for \(T>0\) remains empirical.

\smallskip\noindent{\bf Testing the refinement.}\ \,
We used \(X=(5/\pi)^2(t/2)^4/(12a)\) for both zeros of a pair.
The comparisons at \(X=4\) used a truncated large-\(a\)
approximation for the heights at the same \(a\). Among \(977\)
pairs satisfying the original conditions with \(B>2.75\), this
approximation gave \(\Im k_{N+1}(a)<\Im k_N(a)\) for \(13\)
pairs. We traced these \(13\) pairs numerically to their first
meetings and obtained \(r_{N+1}^*<r_N^*\) in every case.

To see what the angles add, consider \(N=72\,289\,422\) and
\(93\,241\,813\).
Both pairs satisfied the original conditions, with \(B\simeq3.345\)
and \(3.465\), respectively. Even the computed minima of
\(\lvert k_{N+1}(a)-k_N(a)\rvert\) for \(0\le X\le24\) were almost
the same, \(0.0048695\) and \(0.0048795\). The refined test gave
\(T\simeq0.00666\) for the first pair and \(T\simeq-0.00875\)
for the second. Only the first pair reversed order at the first
meetings.

For \(40.6\cdot10^6<\gamma_N<48.6\cdot10^6\) we examined
\(2352\) pairs satisfying \(B>2.10\) and both velocity inequalities.
The refined criterion selected six of the \(302\) pairs with
\(B>2.75\) and three of the \(2050\) with \(2.10<B\le2.75\).
Exactly these nine pairs satisfied \(\Im k_{N+1}<\Im k_N\) at
\(X=4\). All nine reversed order at their first meetings.
Thus the original bound on \(B\) would have excluded three of
the nine reversals.

In the two higher ranges
\(48.6<\gamma_N/10^6<64.6\) and \(64.65<\gamma_N/10^6<88.65\)
we tested \(680\) and \(1115\) pairs, respectively, with the
original bound \(B>2.75\) and both velocity inequalities.
In each range the refined criterion selected exactly the pairs
with \(\Im k_{N+1}<\Im k_N\) at \(X=4\), namely \(26\) and \(28\)
pairs, respectively. Of these we traced three pairs from each range
to their first meetings. All six reversed order. For the other
\(48\) pairs the order at the first meetings is unknown.
The largest index for which we found a reversal at the first
meetings was \(N=225\,089\,098\). In this case
\[
 B\simeq3.479,\ \  T\simeq0.04354,\ \ 
 (j_N,j_{N+1})=(450\,178\,666,450\,178\,664).
\]

All \(31\) reversals found for \(K_5\) satisfy the refined criterion,
including the three found before we considered \(B\).
We used some of these examples to develop the criterion and may
have missed other types of reversals. Transpositions appear to be
rare, but we suspect that they occur for arbitrarily large \(N\).
Our choice of pairs does not allow us to estimate their frequency.

\newcommand{\paperhacek}[1]{{\accent20 #1}}
\subsection{Other deformation projects}
\label{sec:other-deformation-projects}

There are other approaches to deformations of \(\zeta(s)\) and
Dirichlet \(L\)-functions. The de Bruijn--Newman deformation
multiplies the Fourier kernel of \(H_0(x)=\xi(1/2+\ii x/2)/8\) by
\(e^{tu^2}\), giving the backward heat equation
\(\partial_tH_t=-\partial_x^2H_t\). 
For \(t<0\), Rodgers and Tao~\cite[Eq.~(15)]{RodTao}
use the Gaussian integral
\[
 H_t(x)=\frac{1}{\sqrt{4\pi}}\int_{\mathbb R}
 e^{-v^2/4}H_0(x+v\sqrt{-t})\,\mathrm dv .
\]
All zeros of \(H_t\) are
real precisely for \(t\ge\Lambda\). Rodgers and Tao proved
\(\Lambda\ge0\)~\cite[Theorem~1]{RodTao}, so the Riemann hypothesis
is equivalent to \(\Lambda=0\). If \(\Lambda<0\), their argument would
force the high Riemann zeros to be too evenly spaced on average to
satisfy Montgomery's pair-correlation estimate. For spacing at
positive \(t\), see \cite[Theorem~1.5]{HeatFlow}.\par

A linear deformation can have an arithmetic progression of zeros at
a prescribed parameter. Garunk\paperhacek{s}tis and
\paperhacek{S}im\.enas~\cite[Sec.~2]{GarSim} consider
\[
 f(s,\tau)=(1-\tau)(1+5^{1/2-s})\zeta(s)+\tau L(s,\chi_5),
 \ \  0\le\tau\le1 .
\]
At \(\tau=0\) the elementary factor gives the progression
\(s=1/2+(2m+1)\pi\ii/\log 5\), \(m\in\mathbb Z\), alongside the
Riemann zeros. To find which zeros of \(f(s,1)=L(s,\chi_5)\) reach
the progression one must trace them. In Fig.~1 of \cite{GarSim},
two zeros meet on the critical line, leave it as a reflected pair,
and meet there again. The authors specify the continuation through
each collision. Of the 1,452 zeros at \(\tau=0\) with
\(0<\Im s\le1500\), 286 left the line during the deformation. 
Their examples leave open whether increasing the
initial height at \(\tau=1\) gives increasing \(m\) for the zeros
that reach the progression at \(\tau=0\). In the Hurwitz
deformation \(\zeta(s,\alpha)\), the progression at \(\alpha=1/2\)
comes from the factor \(2^s-1\) in \(\zeta(s,1/2)=(2^s-1)\zeta(s)\).
Garunk\paperhacek{s}tis and Steuding~\cite[Sec.~2]{GarSte} traced
79 of the first 501 Riemann zeros to this progression. 
See also the earlier work cited in \cite[Sec.~2]{GarSte}.

\smallskip

\noindent
{\bf The role of first meetings.}\,\
The integral \(\IZ(a,k)\) of \eqref{eq:integral} converges
absolutely and is holomorphic in \(0<\Im k<2\pi a\) for each
\(a>0\). We follow each trajectory to its first meeting with
its adjoint. The meeting parameter depends on the starting
zero. We conjecture that the zeros remain simple before this
meeting. Under this conjecture, distinct incoming trajectories
cannot meet at the same \(a\) before either first meeting.

In increasing order of real part, we expect the first
meetings to have gaps mostly close to one with occasional
gaps close to \(3/2\). In the computations, reversals of
classical order are very rare. 

For instance, the initial gap is \(9.96\%\) of the local mean,
for zeros 2909 and 2910 and the corresponding
real gap at the first meeting is \(1.000000045\). Zeros 30 and
31 give the exceptional gap \(1.492766\)
(Tables~\ref{tab:initialclose} and~\ref{tab:initialthree}).
The smallest index at which we found a reversal for \(K_5\)
is \(23\,512\,432\). 
\smallskip

We conjecture that the branches from distinct first meetings
have disjoint pairs of consecutive positive half-integers as
limits as \(a\downarrow0\), including when the first-meeting
order reverses. For \(j_1=2\) and \(j_2=4\) the limits are
\((1,1.5)\) and \((2,2.5)\). For the reversal at
\(N=23\,512\,432\), the conjectured pairs are
\[
 P_N=\{23\,512\,543,\ 23\,512\,543.5\},\ \
 P_{N+1}=\{23\,512\,542,\ 23\,512\,542.5\}.
\]
These are the pairs obtained from the indices \(j_N\) by the
rule in Conjecture~\ref{con:terminal-down-limits}: \(j_N/2\)
for the left branch and \((j_N+1)/2\) for the right branch.
See also Section~\ref{sec:terminal-down-counts}.

In Figure~\ref{fig:four-pole-loop}, the branches from the first
meeting of zero 4 tend to \(4.5\) and \(5\) after the later
meetings. The branch reaching \(4\) comes from the pole
location \(k=-147.5\).

The same \(q\)-Mellin construction applies to different
classical kernels. It uses the DAHA weights from \cite{ChD}.

\subsection{Coronidis Loco}\label{sec:concl}
How far the usage of the \(q\)-Mellin transform can go?
Recall that we replace $y^{s-1}$ by the
 DAHA measures\(\delta_k\) or
\(\mu_k\), where \(t=q^k\). Using that the
 kernels are of  Gaussian decay at
zero and infinity, the real integrals in the non-compact case
are holomorphic in \(0<\Im k<2\pi a\) for each \(a>0\).
The normalized integrals for the Dirichlet and cusp-form
examples with this decay converge locally uniformly on
\(\Im k>0\) to their classical \(L\)-functions as \(q\to1_-\).
Recall that \(s=2k+1\) for Dirichlet characters and \(s=k+3/4\)
for $\Delta$. The relation involves the Coxeter number
higher-rank theories.
\smallskip

\comment{
\noindent
{\bf A newform of conductor two.}\,\
Consider the weight-eight newform
\(f(\tau)=\eta(\tau)^8\eta(2\tau)^8\) and its primitive
\(L\)-function of degree two and conductor two.
Let \(f(\tau)=\sum_{n\ge1}b_n e^{2\pi\mathrm i n\tau}\), and 
\[
 K_f(y)=y^{15/2}\sum_{n\ge1}b_n e^{-ny^2},\ \ 
 L_f(s)=\sum_{n\ge1}b_n n^{-s-7/2}.
\]
For \(c=\sqrt2\pi\), the Fricke identity gives
\(K_f(y)=\sqrt c\,K_f(c/y)/y\). The resulting Gaussian bounds
at zero and infinity give convergence of the same real integral
against \(\delta_k\) for every \(a>0\), and the analyticity in
\(0<\Im k<2\pi a\). With \(\Gamma(k+17/4)\) in the denominator,
the normalization used for \(\Delta\) gives the limit
\(L_f(k+3/4)\) as \(a\to\infty\), locally uniformly for \(\Im k>0\).

In the computation, the first 24 classical zeros reached distinct
first meetings on \(\Im k=\pi a\). Reverse tracing from each double 
zero agreed with
forward tracing at a common value of \(a\) within \(2.5\cdot10^{-10}\)
in \(k\). The real gaps from zero 6 to zero 7 and from zero 19
to zero 20 were \(1.490489\) and \(1.002573\), respectively.
Every difference \(j_{N+1}-j_N\) in this range was \(2\) or \(3\).
\smallskip
}

\noindent
{\bf A newform of conductor two.}\,\
Let \(f(\tau)=\eta(\tau)^8\eta(2\tau)^8\) be the weight-eight
newform, where \(\eta(\tau)\) is Dedekind's eta function. The 
standard notation if $f_2$ for it. 
Write
\(f(\tau)=\sum_{n\ge1}b_n e^{2\pi\ii n\tau}\) and put
\[
 K_f(y)=y^{15/2}f\!\left(\frac{\ii y^2}{2\pi}\right),\ \
 L_f(s)=\sum_{n\ge1}\frac{b_n}{n^{s+7/2}}.
\]
For \(a>0\), put \(h=1/a\) and \(q=e^{-h}\).
Continuing with \(s=k+3/4\), as for $\Delta$, 
the corresponding  \(q\)-Mellin transform is
\[
\begin{aligned}
 I_f(a,k)&=\int_0^\infty K_f(x/\sqrt a)\delta_k(x)\dif x\\
 &=\int_0^\infty
 \left(\frac{x}{\sqrt a}\right)^{15/2}
 f\!\left(\frac{\ii x^2}{2\pi a}\right)
 \frac{(q^{2x},q^{-2x};q)_\infty}
      {(q^{k+2x},q^{k-2x};q)_\infty}\dif x .
\end{aligned}
\]
For each fixed \(a>0\), the integrand
\(K_f(x/\sqrt a)\delta_k(x)\) is \(O(e^{-x^2/(2a)})\) as
\(x\to+\infty\) and \(O(e^{-\pi^2 a/x^2})\) as \(x\downarrow0\),
uniformly for \(k\) on compact subsets of \(0<\Im k<2\pi a\).
The bound at infinity follows from the Fourier expansion of \(f\)
and the at most exponential growth of \(\delta_k(x)\). The bound
at zero follows from the Fricke identity and the bounciness of
\(\delta_k(x)\) near \(x=0\).

For real \(x\) the denominator has no zeros in
\(0<\Im k<2\pi a\). On compact subsets of this strip
\(\delta_k(x)\) grows at most exponentially in \(x\), as in
Section~\ref{sec:integral}. Thus the integral converges absolutely
and locally uniformly in \(k\) and is holomorphic in the strip
for each \(a>0\).

Recall the classical Mellin identity (in terms of \(k\)):
\[
 2\int_0^\infty K_f(y)y^{2k}\dif y
 =\Gamma(k+17/4)L_f(k+3/4).
\]
The integral converges absolutely for every \(k\in\mathbb C\).
We obtain
\[
 \frac{2\sqrt h\,(4h)^{-k}e^{-\pi\ii k-hk(1-k)/2}}
      {\Gamma(k+17/4)}\,I_f(1/h,k)
 \to L_f(k+3/4)
\]
as \(h\downarrow0\), locally uniformly for \(\Im k>0\).
By Rouch\'e's theorem, each simple classical zero \(s^\circ\) of
positive height gives a unique nearby \(q\)-zero for sufficiently
large \(a\), tending to \(s^\circ-3/4\).

For the first \(24\) classical zeros, reverse tracing from the
computed first meetings agreed with forward tracing at common
values of \(a\) within \(2.5\cdot10^{-10}\) in \(k\).
Among the first \(3013\) classical zeros the computed indices
\(j_N=\lfloor2r_N^*\rfloor\) increase, with increments \(2\) or
\(3\). In particular, \(j_1=3\), \(j_2=6\), and \(j_3=9\).
These computations support \(N_0=1\) in the spacing assertion
of Conjecture~\ref{con:trace}\,\textup{(ii)} for \(L_f\).
For reversals at higher indices, see Section~\ref{sec:order-change}.

\noindent
{\bf A mock theta function.}\,\
We also considered Ramanujan's third-order mock theta function
\[
 \mathfrak f(q)=1+\sum_{n\ge1}\frac{q^{n^2}}{\prod_{j=1}^n(1+q^j)^2},
 \ \  K(y)=f(e^{-y^2})-1 .
\]
For \(0<q<1\), the ratio of term \(n\) to term \(n-1\) is
\(q^{2n-1}/(1+q^n)^2\le1/4\). Hence \(K(0_+)=1/3\) and
\(K(y)=O(e^{-y^2})\) as \(y\to\infty\). Now we set \(s=k+1/2\).
The corresponding  classical Mellin integral is
\[
 H(s)=\int_0^\infty (\,\mathfrak f(e^{-t})-1)t^{s-1}\,\mathrm dt
     =2\int_0^\infty K(y)y^{2k}\,\mathrm dy,\ \  \Re s>0 .
\]

Write \(I(a,k)=\int_0^\infty K(x/\sqrt a)\delta_k(x)\dif x\).
As for \(K_\eta\), the kernel is bounded at zero and has Gaussian
decay at infinity. The same argument as for \(K_\eta\) gives
\[
 2\sqrt h\,(4h)^{-k}e^{-\pi\ii k-hk(1-k)/2}I(1/h,k)
 \to H(k+1/2) \ \ (h\downarrow0)
\]
locally uniformly for \(\Re k>-1/2\) and \(\Im k>0\), giving
a simple local branch at each simple classical zero.

To locate the classical starting zeros we applied the argument
principle numerically to \(sH(s)\). Multiplication by \(s\)
removes the pole at \(s=0\), since the summable derivative bounds
for the terms in the series give \(f(e^{-t})-1=1/3+O(t)\) as \(t\downarrow0\).
The count gives seven zeros in \(0<\Re s<28\), \(0<\Im s<31.5\).
Separate interval estimates and Rouch\'e's theorem give one
zero counted with multiplicity in each of seven disjoint disks
of radius \(10^{-11}\). We order the zeros by increasing
imaginary part. Starting from the corresponding \(q\)-zeros at
large \(a\), we decreased \(a\)
until each zero met its adjoint
\(\bar k+2\pi\mathrm i a\) on \(\Im k=\pi a\).
The differences \(r_N^*-r_{N-1}^*\) of the real parts
at these $1${\small st} meetings were, numerically,
\[
 2.511103,\  2.009351,\  2.496194,\  2.005887,
\  1.001097,\  2.001244,
\]
with the gap $\sim 1$  between zeros 5 and 6, and
$\sim 2,\sim 5/2$ otherwise.

\smallskip
\noindent
{\bf A zero with \mathversion{bold}{\(\Re s<0\)}.}\,\
Let  $k^\circ\approx
-2.81991967821030+0.92526104339608\,\ii;$
this zero is outside the half-plane 
of convergence
of the Mellin integral for \(H\).

\begin{figure}[!htbp]
\centering
\definecolor{mtblue}{HTML}{154D79}
\definecolor{mtred}{HTML}{A64422}
\definecolor{mtink}{HTML}{233848}
\definecolor{mtgrey}{HTML}{687783}
\definecolor{mtgrid}{HTML}{DCE1E5}
\resizebox{.99\linewidth}{!}{%
\begin{tikzpicture}[
  every node/.style={font=\small,inner sep=1.5pt,text=mtink},
  mttick/.style={font=\footnotesize},
  mtlabel/.style={text=mtblue},
  mtframe/.style={draw=mtgrey,line width=.42pt},
  mtrule/.style={draw=mtgrid,line width=.35pt},
  mtcurve/.style={mtblue,line width=1.38pt,line cap=round},
  mtadj/.style={mtred,line width=1.38pt,
    dash pattern=on 4.5pt off 2.6pt}]
\def\mtarrow#1#2#3{%
  \begin{scope}[shift={#1},rotate=#2]
    \fill[#3] (3pt,0pt)--(-3pt,2.5pt)--(-3pt,-2.5pt)--cycle;
  \end{scope}}
\def\mtdot#1{\filldraw[fill=mtblue,draw=white,line width=.5pt]
  #1 circle[radius=1.8pt];}
\def\mtend{\filldraw[fill=mtink,draw=white,line width=.55pt]
  (.161634,2.143288) circle[radius=2.55pt];}
\begin{scope}[x=1.85cm,y=1.85cm]
\foreach \X in {-3,-2,-1,0}{
  \draw[mtrule] (\X,-.19)--(\X,3.43);
  \draw[mtframe] (\X,-.19)--++(0pt,-2pt)
    node[below,mttick] {$\X$};}
\foreach \Y in {0,1,2,3}{
  \draw[mtrule] (-3.34,\Y)--(.51,\Y);
  \draw[mtframe] (-3.34,\Y)--++(-2pt,0pt)
    node[left,mttick] {$\Y$};}
\draw[mtframe] (-3.34,-.19) rectangle (.51,3.43);
\draw[mtframe] (0,-.19)--(0,3.43) (-3.34,0)--(.51,0);
\draw[mtframe,dashed] (-.5,.02)--(-.5,2.632551);
\node[above=3pt] at (-1.415,3.43)
  {(a) From $k^\circ$ to the first meeting};
\node[below=13pt] at (-1.415,-.19) {$\mathrm{Re}\,k$};
\node[rotate=90,above=11pt] at (-3.34,1.62) {$\mathrm{Im}\,k$};
\node[text=mtgrey,mttick,left] at (-.52,.82) {$\mathrm{Re}\,s=0$};
\node[text=mtgrey,mttick] at (-1.5,.17) {Poles of $H(k+1/2)$};
\foreach \X in {-2.5,-1.5,-.5}{
  \draw[mtgrey,line width=.9pt]
    (\X,0)++(-2pt,-2pt)--++(4pt,4pt)
    (\X,0)++(-2pt,2pt)--++(4pt,-4pt);}
\draw[mtcurve] (-2.81992,0.925261)
  .. controls (-2.856504,1.019249) and (-2.885416,1.12186)
     .. (-2.904501,1.229743)
  .. controls (-2.923587,1.337625) and (-2.933423,1.450501)
     .. (-2.933503,1.568517)
  .. controls (-2.933583,1.686534) and (-2.924145,1.810184)
     .. (-2.898624,1.939416)
  .. controls (-2.885863,2.004032) and (-2.868971,2.070008)
     .. (-2.846974,2.136646)
  .. controls (-2.824977,2.203284) and (-2.79785,2.270586)
     .. (-2.765003,2.337053)
  .. controls (-2.732155,2.403521) and (-2.693563,2.469124)
     .. (-2.649391,2.531775)
  .. controls (-2.605219,2.594426) and (-2.555467,2.654076)
     .. (-2.501243,2.70867)
  .. controls (-2.447019,2.763263) and (-2.388356,2.812763)
     .. (-2.327059,2.855841)
  .. controls (-2.265762,2.89892) and (-2.201872,2.935571)
     .. (-2.137315,2.965524)
  .. controls (-2.008202,3.025429) and (-1.877079,3.058102)
     .. (-1.754099,3.070695)
  .. controls (-1.631119,3.083288) and (-1.516032,3.076462)
     .. (-1.411358,3.059609)
  .. controls (-1.306684,3.042756) and (-1.212171,3.015973)
     .. (-1.126959,2.985468)
  .. controls (-1.041747,2.954964) and (-0.965735,2.920651)
     .. (-0.897234,2.885769)
  .. controls (-0.828733,2.850887) and (-0.767712,2.815361)
     .. (-0.712561,2.780693)
  .. controls (-0.65741,2.746026) and (-0.608124,2.712176)
     .. (-0.563393,2.679768)
  .. controls (-0.473931,2.614951) and (-0.402454,2.556022)
     .. (-0.341923,2.503737)
  .. controls (-0.281392,2.451451) and (-0.231924,2.405635)
     .. (-0.189512,2.365495)
  .. controls (-0.1471,2.325354) and (-0.111809,2.29085)
     .. (-0.081305,2.261048)
  .. controls (-0.050801,2.231247) and (-0.025114,2.206142)
     .. (-0.002831,2.184967)
  .. controls (0.041736,2.142619) and (0.072949,2.115815)
     .. (0.096565,2.100775)
  .. controls (0.120181,2.085734) and (0.136011,2.082508)
     .. (0.146389,2.089726)
  .. controls (0.151578,2.093335) and (0.155368,2.099586)
     .. (0.157882,2.108491)
  .. controls (0.159139,2.112943) and (0.160076,2.11806)
     .. (0.1607,2.123854)
  .. controls (0.161012,2.126751) and (0.161245,2.129825)
     .. (0.161401,2.133058)
  .. controls (0.161479,2.134674) and (0.161537,2.136087)
     .. (0.161576,2.137986)
  .. controls (0.161615,2.139885) and (0.161634,2.143288)
     .. (0.161634,2.143288);
\mtarrow{(-2.906,1.238338)}{99.75}{mtblue}
\mtarrow{(-2.56,2.64559)}{48.85}{mtblue}
\mtarrow{(-1.16,2.99693)}{-18.56}{mtblue}
\filldraw[fill=white,draw=mtblue,line width=1pt]
  (-2.819920,.925261) circle[radius=2.4pt];
\node[mtlabel,right=3pt] at (-2.819920,.925261) {$k^\circ$};
\mtdot{(-2.933504,1.569922)}
\node[mtlabel,right=3pt] at (-2.933504,1.569922) {$a=5.6231$};
\mtdot{(-1.626544,3.077161)}
\node[mtlabel,below=7pt] at (-1.626544,3.077161) {$a=1.6770$};
\mtdot{(-.5,2.632551)}
\node[mtlabel,left=3pt,yshift=-6pt] at (-.5,2.632551) {$a=1.0854$};
\mtend
\node[right=3pt,yshift=-1pt] at (.161634,2.143288) {$k^*$};
\end{scope}
\begin{scope}[xshift=4.42cm,yshift=-48.644cm,x=23.5cm,y=23.5cm]
\foreach \X in {0,0.05,0.10,0.15,0.20}{
  \draw[mtrule] (\X,2.055)--(\X,2.34);
  \draw[mtframe] (\X,2.055)--++(0pt,-2pt)
    node[below,mttick] {$\X$};}
\foreach \Y in {2.1,2.2,2.3}{
  \draw[mtrule] (-.03,\Y)--(.238,\Y);
  \draw[mtframe] (-.03,\Y)--++(-2pt,0pt)
    node[left,mttick] {$\Y$};}
\draw[mtframe] (-.03,2.055) rectangle (.238,2.34);
\draw[mtframe] (0,2.055)--(0,2.34);
\node[above=3pt] at (.104,2.34) {(b) Meeting with the adjoint zero};
\node[below=13pt] at (.104,2.055) {$\mathrm{Re}\,k$};
\node[rotate=90,above=17pt] at (-.03,2.1975) {$\mathrm{Im}\,k$};
\draw[mtcurve] (-0.03,2.211052)
  .. controls (-0.009973,2.191667) and (0.007576,2.174959)
     .. (0.023209,2.160593)
  .. controls (0.038842,2.146227) and (0.052553,2.134203)
     .. (0.064733,2.124267)
  .. controls (0.076912,2.11433) and (0.08756,2.106481)
     .. (0.096947,2.100532)
  .. controls (0.106333,2.094584) and (0.114458,2.090537)
     .. (0.121513,2.088264)
  .. controls (0.128569,2.085992) and (0.134553,2.085495)
     .. (0.139599,2.086701)
  .. controls (0.144644,2.087907) and (0.14875,2.090815)
     .. (0.152003,2.095402)
  .. controls (0.155256,2.099988) and (0.157656,2.106252)
     .. (0.15925,2.114218)
  .. controls (0.160048,2.118201) and (0.160643,2.122609)
     .. (0.16104,2.127451)
  .. controls (0.161238,2.129873) and (0.161387,2.132378)
     .. (0.161486,2.135042)
  .. controls (0.16151,2.135708) and (0.161532,2.136315)
     .. (0.161551,2.13696)
  .. controls (0.161569,2.137605) and (0.161585,2.138354)
     .. (0.161597,2.139269)
  .. controls (0.161622,2.141099) and (0.161634,2.143288)
     .. (0.161634,2.143288);
\draw[mtadj] (0.13016,2.34)
  .. controls (0.141106,2.293216) and (0.14888,2.254416)
     .. (0.154014,2.222024)
  .. controls (0.156581,2.205828) and (0.158481,2.191248)
     .. (0.159744,2.17816)
  .. controls (0.160376,2.171616) and (0.160848,2.165446)
     .. (0.161163,2.159638)
  .. controls (0.161241,2.158185) and (0.16131,2.156753)
     .. (0.161369,2.155347)
  .. controls (0.161398,2.154643) and (0.161425,2.153947)
     .. (0.16145,2.153257)
  .. controls (0.161475,2.152566) and (0.161497,2.151857)
     .. (0.161516,2.151206)
  .. controls (0.161536,2.150555) and (0.161553,2.149949)
     .. (0.161568,2.149251)
  .. controls (0.161583,2.148553) and (0.161595,2.147711)
     .. (0.161605,2.14683)
  .. controls (0.161624,2.145069) and (0.161634,2.143288)
     .. (0.161634,2.143288);
\mtarrow{(0.075,2.116105)}{-37.68}{mtblue}
\mtarrow{(0.14,2.296125)}{-77.94}{mtred}
\mtdot{(0,2.182281)}
\node[mtlabel,above right=2pt] at (0,2.182281) {$a=0.7920$};
\mtdot{(.133927,2.086065)}
\node[mtlabel,below=2pt] at (.133927,2.086065) {$a=0.7018$};
\node[mtlabel] at (.030,2.109) {$k(a)$};
\node[text=mtred,right] at (.148,2.286) {$k^\dagger(a)$};
\mtend
\node[right=3pt] at (.161634,2.143288) {$k^*$};
\end{scope}
\end{tikzpicture}%
}
\caption{The arrows indicate decreasing \(a\).
Crosses in \textup{(a)} mark the poles of \(H(k+1/2)\);
red dashed curve in \textup{(b)} gives \(k^\dagger(a)\).}
\label{fig:mock-turn}
\end{figure}
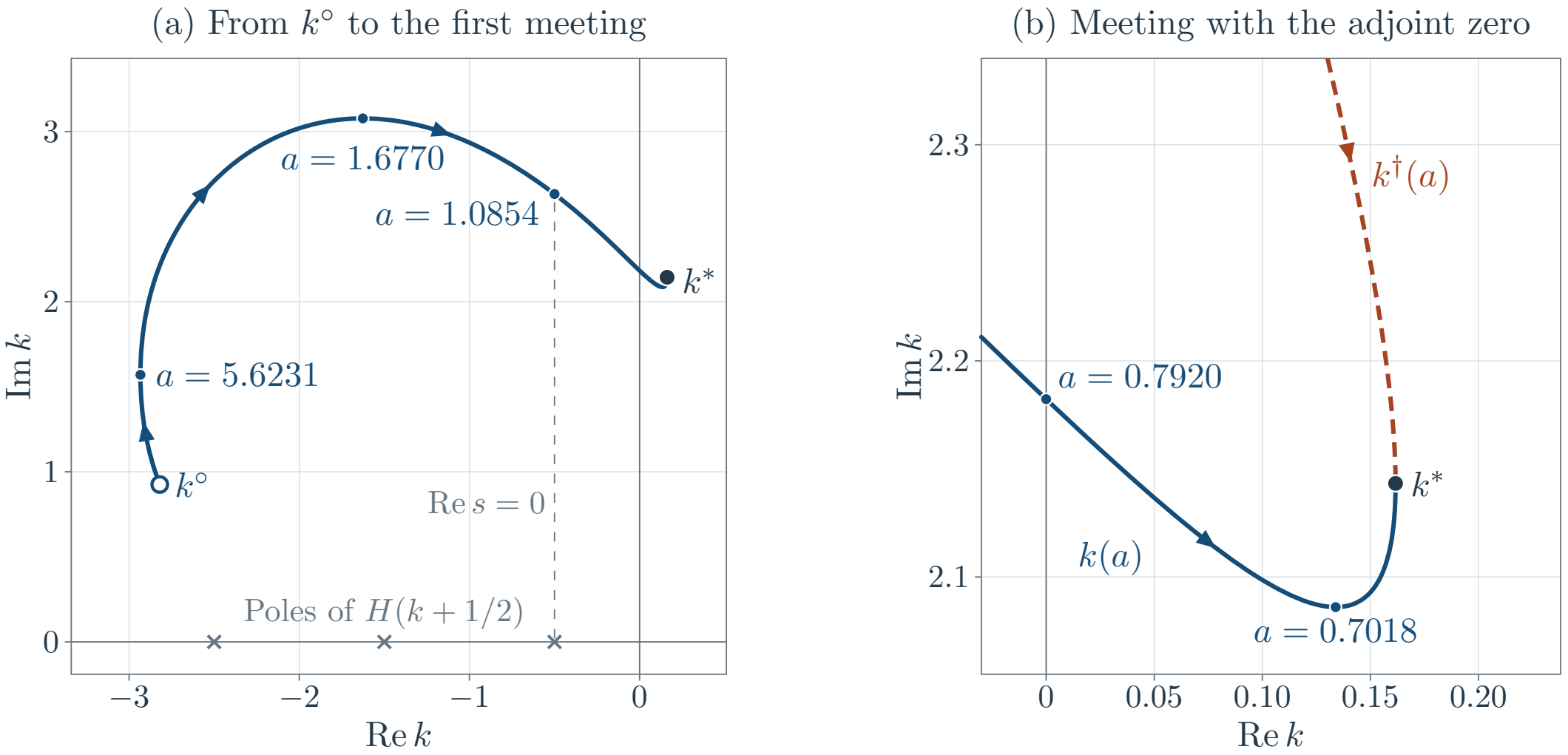

\comment{
Expanding \(K(\sqrt t)\) as \(t\downarrow0\), we obtain
\(
 K(\sqrt t)=1/3-4t/27+2t^2/81+O(t^3).
\)
Subtracting the first three terms on \(0<t<1\) and adding
\(1/(3s)-4/(27(s+1))+2/(81(s+2))\) to the resulting integral
continues \(H(s)\) to \(\Re s>-3\).
We verified by interval arithmetic and Rouch\'e's theorem that
\(H(k+1/2)\) has exactly one zero, counted with multiplicity,
in the disk of radius \(10^{-12}\) about
\[
 k_0=-2.81991967821030+0.92526104339608\,\ii .
\]
Denote this zero by \(k^\circ\). The classical limit
above extends to \(\Re s>-3\), \(\Im s>0\), with the same real
integral \(I(a,k)\). To see this, put
\(U=\sinh^2(\sqrt{ht})/h\) and subtract from \(K(\sqrt t)\)
the product of \(e^{-t}\) and the quadratic Taylor polynomial
of \(e^tK(\sqrt t)\) in \(U\) at zero.
The remainder is \(O(t^3)\) uniformly for small \(h\).
By the product formula for \(\delta_k\), the integral of the
subtracted expression reduces to Gaussian integrals at
\(k,k+1,k+2\), to which the shift relation in the
proof of Lemma~\ref{lem:gauss} applies.
}

Figure~\ref{fig:mock-turn} shows the trajectory from
\(k^\circ\) to the first meeting. As we decreased \(a\) from
\(8192\), the \(q\)-zero first moved upwards and to the left.
Its real part reached a minimum of about \(-2.933504\) at
\(a\simeq5.623108\).
It then moved to the right, crossing \(\Re k=-1/2\) at
\(a\simeq1.085429\) and \(\Re k=0\) at \(a\simeq0.792032\).
Its first meeting with its adjoint on \(\Im k=\pi a\) occurred at
\[
 (a^*,r^*)\simeq(0.682229799255,\,0.161634175797),\ 
j=\lfloor2r^*\rfloor=0.
\]

\comment{
We obtained the same coordinates independently by solving
\(F=F_r=0\) for \(F(a,r)=I(a,r+\ii\pi a)\);
here \(2F_a/F_{rr}\simeq0.694156\). This was checked 
by reverse tracing from the double
zero to \(a=8192\). 
}


\smallskip
\noindent
{\bf Complex characters.}\,\
The cusp-form examples above are self-dual. We now consider
Dirichlet \(L\)-functions of non-real characters.

For the two {\sf\em quartic} characters \(\chi_\pm\) modulo \(5\), 
with
\(\chi_\pm(2)=\pm\mathrm i\), let us take 
\[
 K_\pm(y)=y\sum_{n\ge1}n\chi_\pm(n)e^{-n^2y^2},\ \  
K_-(y)=\overline{K_+(y)}\ (y>0)
\]
and write \(I_\pm(a,k)=\int_0^\infty K_\pm(x/\sqrt a)
\delta_k(x)\,\mathrm dx\).
The classical variable is \(s=2k+1\). The adjoint of a zero \(k\) for
either character is the zero \(\bar k+2\pi\mathrm i a\) for the other.
We decrease \(a\) from the classical limit until the continued zero
first crosses its adjoint on \(\Im k=\pi a\).

We computed the first crossings for the first 80 positive-height
zeros of each character. We also traced zeros 83, 84, 106, 107,
124, 125 for \(\chi_+\) and 83, 90, 96, 97 for \(\chi_-\).
The real parts increase in classical order within each sample.
Of the 162 real gaps for consecutive classical indices, 152
are within \(0.05\) of one. For \(\chi_+\), the gap from zero
6 to zero 7 is \(0.432575\). For \(\chi_-\), the gaps from
zero 7 to zero 8 and from zero 48 to zero 49 are \(1.413942\)
and \(2.002782\). The corresponding differences in
\(\lfloor2r\rfloor\) are one, three, and four.
We conjecture that every simple positive-height classical zero
has a first crossing and that the trajectory consists of simple
zeros up to and including that point. We expect its real part
to follow classical order apart from rare exceptions.

At a computed crossing, the two integrals have a common zero
that is simple for each integral. Each trajectory therefore
continues locally through the crossing by the implicit function
theorem. The two trajectories can meet again at smaller
\(a\), so we also study their lowest crossing. Continuing a
single trajectory to \(a\downarrow0\) gives a single half-integer
limit in the examples we computed. The order of the limits
can change, as in Section~\ref{sec:switches}.
\smallskip

\noindent
{\bf Lowest meetings.}\,\ 
For \(K_5\), let \((a_j,r_j)\) be the terminal double zero
for a sufficiently large \(j\) satisfying \eqref{eq:widephase}.
By Section~\ref{sec:terminal-down-counts}, the two outgoing zeros
remain distinct and simple on \(\Im k=\pi a\) for every
\(0<a<a_j\). Neither meets another zero as \(a\) decreases.

For the quartic characters, we locate common zeros on
\(\Im k=\pi a\) directly from the integrals. The real part of
\(I_+\), whose kernel has leading term \(y e^{-y^2}\), locates
their real parts near half-integers. The limiting imaginary part
locates the values of \(a\). We give the results below and omit
the integral estimates.

The new phenomenon is the accumulation of the lowest common
zeros at a positive value of \(a\). Let \(V_+(a)\) be the limit
of \(\Im I_+(a,r+\ii\pi a)\) as \(r\to+\infty\), and let
\(a_{\mathrm{low}}\) be its least positive zero. The estimates
give \(\Im I_+(a,r+\ii\pi a)<0\) for every real \(r\) and
\(0<a\le a_{\mathrm{low}}\). For sufficiently large \(j\), the
lowest common zero near \(j/2\) is
\(k_j=r_j+\ii\pi a_j\), with \(r_j=j/2+O(j^{-1})\) and
\[
 a_j\to a_{\mathrm{low}}=0.272316236553\ldots,\ \
 \pi a_j\to \pi a_{\mathrm{low}}=0.855506688208\ldots .
\]
It is simple for both integrals. The limiting imaginary part
for \(I_-\) is \(V_-=-V_+\), so \(a_{\mathrm{low}}\) is the
same for both characters.

Each fixed higher simple zero of \(V_+\) gives another
common zero near \(j/2\) for all sufficiently large \(j\).
The saddle estimate for \(V_+\) gives arbitrarily large simple
zeros. Its leading sine factor is \(\sin(\phase(a)-\pi/6)\).
After normalization, the error and its derivative with respect
to \(a^{1/3}\) are \(O(a^{-1/6})\).

\smallskip

\noindent
{\bf Expectations.}\,\
Let us summarize which questions arise concerning the  
 $q$-Mellin transform of a given Dirichlet \(L\)-function
or the \(L\)-functions of a cusp form. First of all, the existence
of the following trajectories of $q$-zeros must be justified. They 
have to go from any {\sf\em simple} classical zeros of positive 
height to the $1${\small st} crossings in the self-dual case and
to the lowest crossings for non-self dual cusp forms. Provided 
that they are well-defined  and 
stay inside  \(0<\Im k<2\pi a\) for all \(a>0\) address
the following.

(A) Do these trajectories consist of simple zeros until their first
meetings in the self-dual case, and through its lowest crossings
in the non-self-dual case? Are the first meetings distinct  for
different initial classical zeros?

(B) In the self-dual case, order the first meetings by increasing
real parts \(r^*\) and consder increments of \(j=\lfloor2r^*\rfloor\).
Are they \(2\) or \(3\) for $j\ge j_0$ and what is this $j_0$? 
What
are the limits of the corresponding real gaps?

(C)  As \(a\downarrow0\),
do the branches after $1${\small st}
meetings in the self-dual case tend to different disjoint
pairs of consecutive positive half-integers? For non-self-dual
\(L\)-functions, do the trajectories end at distinct positive
half-integers?
\smallskip

Concerning (C), we note that the simplicity of 
the lowest meetings in the non-self-dual case
makes the tracing after them significatly
simpler than in the self-dual case. 
However, we saw real steps $1/2,2$ as $a\to 0$
for (complex) $\chi_{\pm}$, and have no reasons to expect
that $1/2$ occurs there only for small $N$. 

For the mock theta function \(\mathfrak f\) above,
two of the six real gaps were close to \(5/2\),
three were close to \(2\) and one was close to \(1\).
We found no counterexample to (A) in these calculations.
This $\mathfrak f$
is related to the Maass forms. Its value for us is mostly 
because it provides classical zeros with various $\Re(k)$. 
\smallskip

\noindent
{\bf Riemann Hypothesis unconditionally.}\, \ 
Consider only self-dual cusp-form $L$-functions.
Formally, we need the following to deduce RH for sufficiently
high zeros from (A,B). 
Assume $(A)$ and  (B) only to {\sf\em RH-zeros}
(those with $\Re s_N=1/2$). The claim that all simple zeros are
with increments $2,3$ is insufficient if only RH-zeros 
are considered
(it is a subset and the increments can jump). 
Assume additionally
that any simple {\sf\em non-RH} zero with $\Im s>0$
has a first meeting of index \(j=\lfloor2r^*\rfloor\) distant
by at least $2$ from $J^*=\{j_N\}$. 

As we discussed at the end
of Section~\ref{sec:tracing},
RH will then readily follow. This is generally for sufficiently 
high simple zeros but the corresponding $N_0,j_0$ can be 
(presumably) controlled, at least in examples we consider here.

For \(K_5\),  the computer-assisted results
discussed there confirm 
this approach. On top of the existence of first meetings,
only the claim that the incerements cannot be greater than $3$
remains open, which would give an unconditional proof
of RH.  It was replaced in step 4 from
Section \ref{sec:tracing} by the
``surjectivity".

At least for \(K_5\), we propose the following analytic
version of ``surjectivity''. We conjecture that {\sf\em every
terminal double zero \((A,R)\) of sufficiently large index
which is not a normal first meeting of a simple classical
RH-zero returns to the line \(\Im k=\pi a\) under reverse
tracing.} Namely, as \(a\) increases from \(A\), the zero
\(k(a)\) below this line remains simple in
\(0<\Im k(a)<\pi a\) until it meets its adjoint again
at some finite \(a=B>A\). This does not formally implies that
the increments are no greater than $3$, but is sufficient to 
deduce the Riemann Hypothesis for sufficiently high 
{\sf\em simple} zeros.

This claim still requires the knowledge of $J^*$, which is
the set of $j$-indices of normal $1${\small st} meetings,
not intrinsic as stated. We already have a stronger 
version of this claim that does not refer to classical zeros
and $J^*$, which is on some exceptional triples of zeros on the line
$\Im (k)=\pi a$. It was checked
for a very large number of them, but we do not
have its general justification.
Also, we need to prove 
that all sufficiently high simple classical zeros have
normal first meetings, 
and an independent verification of our
computer-assisted results would be highly desirable.

\smallskip

Let us end this discussion with the comment on the role of the
functional equation in our approach. It was used in various estimates
and, more importantly, it provides very many zeros on the critical
line, which appeared sufficient for the (conjectural) ``surjectivity".
Though its actual role in the theory of $q$-Mellin transform 
remains to be found, which seems the main challenge.

\medskip
\noindent
{\bf Working with ChatGPT.}\ \,
Let us say little something about our working with ChatGPT. There is 
nothing unusual for the author to heavily use computers for 
resreach (mostly his own code), but ChatGPT adds a new dimension.
In this paper, we used the top publicly available model.
It has issues. 
For instance, it does not learn much from working with
a particular user; the adjustment you make can be short-lived,
which is especially iritating when writing mathematical texts. 
Sometimes our communication was reduced to simple "yes" or "no" 
answers. However, it truly opens new horizons, 
and our cooperation has sometimes reached the level 
of symbiosis. The primary goal of this work was to push boundaries 
and explore 
uncharted territory in theoretical mathematics, 
and ChatGPT proved to be very helpful with this.

\comment{
\smallskip\noindent
{\bf Application to the Riemann hypothesis.}\enspace
For \(K_5\), consider the set \(\mathcal D\) from
Section~\ref{sec:tracing}. For every pair of points of
\(\mathcal D\) with consecutive indices, we omit the point
with smaller \(a\). All comparisons are made in the original
set \(\mathcal D\). We denote by \(\widetilde{\mathcal J}\)
the sequence of the remaining indices in increasing numerical
order. It starts at \(2\) and has increments \(2\) or \(3\).

Assume that all nontrivial zeros of positive height are simple
and have first meetings. By the computer-assisted separation
result, the map \(s\mapsto j=\lfloor2r^*\rfloor\) into
\(\widetilde{\mathcal J}\) is injective.
If its restriction to the critical line is surjective, no
index is left for a zero off the line. This gives RH for
\(L(s,\chi_5)\) by conjugation, since \(L(s,\chi_5)>0\)
for real \(s>0\) by strict convexity of \(x^{-s}\) applied
to successive blocks of five terms.

Suppose \(J^*\) is unbounded. Omitting one index of
\(\widetilde{\mathcal J}\) between successive members of
\(J^*\) makes their difference at least four. Thus
\(J^*=\widetilde{\mathcal J}\) if and only if \(J^*\)
starts at \(2\) and its increments are at most three.
An eventual upper bound of three leaves at most finitely
many indices for zeros off the critical line.

For self-dual cusp-form \(L\)-functions, assume
that all sufficiently high zeros are simple and have first
meetings with indices bounded below and pairwise at distance
at least two. If \(J^*\) is unbounded with increments
eventually at most three, we again obtain RH for all
sufficiently high zeros.
}

\end{document}